\documentclass[11pt,reqno]{amsart}
\usepackage[letterpaper,top=0.92in,bottom=0.94in,left=1.02in,right=1.02in]{geometry}
\usepackage{amsmath,amssymb,amsthm,booktabs,array,mathtools,tabularx}
\usepackage{longtable,needspace}
\usepackage{tikz}
\usetikzlibrary{arrows.meta}
\usepackage[authoryear,round]{natbib}
\setcitestyle{aysep={,},yysep={,},citesep={,}}
\usepackage{indentfirst}
\usepackage[hidelinks,hypertexnames=false]{hyperref}
\hypersetup{bookmarksdepth=2,pdfauthor={Debraj Das},pdftitle={High-dimensional Edgeworth expansion and bootstrap coverage for componentwise self-normalized sums},pdfsubject={Hyper-rectangle probabilities and simultaneous bootstrap coverage}}
\numberwithin{equation}{section}
\allowdisplaybreaks[2]
\newtheorem{theorem}{Theorem}[section]
\newtheorem{proposition}[theorem]{Proposition}
\newtheorem{lemma}[theorem]{Lemma}
\newtheorem{corollary}[theorem]{Corollary}
\theoremstyle{definition}
\newcounter{methodtable}[section]
\renewcommand{\themethodtable}{\thesection\Alph{methodtable}}

\newtheorem{algorithm}{Algorithm}
\newtheorem{example}[theorem]{Example}
\theoremstyle{remark}
\newtheorem{remark}[theorem]{Remark}
\newcommand{\ind}{\mathbf 1}
\newcommand{\R}{\mathbb R}

\newcommand{\PP}{\mathbb P}

\providecommand{\diag}{\operatorname{diag}}
\makeatletter
\renewcommand{\subsection}{\@startsection{subsection}{2}{\z@}%
  {.8\linespacing\@plus.3\linespacing}{.3\linespacing}{\normalfont\bfseries}}
\renewcommand{\subsubsection}{\@startsection{subsubsection}{3}{\z@}%
  {.65\linespacing\@plus.2\linespacing}{.22\linespacing}{\normalfont\itshape}}
\renewcommand{\paragraph}{\@startsection{paragraph}{4}{\normalparindent}%
  {.35\linespacing\@plus.1\linespacing}{-.5em}{\normalfont\itshape}}
\makeatother
\newcommand{\sechead}[1]{\par\smallskip\indent\emph{#1.}\enspace\ignorespaces}
\title[Expansions for self-normalized sums]{High-dimensional Edgeworth expansion and bootstrap coverage for componentwise self-normalized sums}
\author[Debraj Das]{Debraj Das}
\address{Department of Mathematics, Indian Institute of Technology Bombay, Mumbai 400076, India}
\email{debrajdas@math.iitb.ac.in}
\date{}
\thanks{\rightskip=0pt plus 1fil\relax The author was supported by Anusandhan National Research Foundation grant ANRF/ARGM/2025/001083/MTR}

\newcommand{\E}{\mathbb E}
\newcommand{\one}{\mathbf 1}

\newcommand{\eps}{\varepsilon}

\begin{document}
\begin{abstract}
We derive Edgeworth expansions for component-wise self-normalized sums over hyper-rectangles and study bootstrap coverage for one-sided and absolute maxima of the self normalized coordinates. Under polynomial moment, spectral bound on the covariance matrix and Cram\'er conditions, uniform marginal moment of order $(s+1+\delta)$ gives the remainder $O(n^{-(s-1+\delta)/2})$, $0<\delta\le1$, for the fixed-dimensional $s$-term Edgeworth expansion. In growing dimensions, we extend the $s-$term Edgeworth expansion of the fixed dimensional version and separate the effects of skewness and large observations based on two contributing factors. The dimension can grow exponentially in some fractional power of the sample size. As a consequence, we show that Gaussian approximation holds for $\log p=o(\sqrt n)$ under four moments and vanishing joint third moments. At fixed dimension, double calibration improves empirical bootstrap accuracy from first to second order for one-sided maximum and from second to fourth order for absolute maximum. Yet at $p=\lceil n(\log n)^3\rceil$ all four empirical bootstrap procedures can have acceptance probability tending to one even for independent coordinates with a consistent Gaussian approximation. The ordinary wild bootstrap of the one-sided maximum attains the nominal level. With $D=\log(enp)$, its coverage error is $O(D^{3/2}/\sqrt n)$. Under stronger assumptions, double wild bootstrap for the one-sided maximum and ordinary wild bootstrap for the absolute maximum give the coverage error $O(D^3/n)$. A two-run wild bootstrap improves from $O(D^3/n)$ to $O(D^6/n^2)$ for the absolute maximum; although the double wild bootstrap is in general fail to improve even when $p=1$. Lower bounds show that the obtained coverage results are sharp for both empirical and wild bootstrap procedures. Moreover, the wild bootstrap with Gaussian multipliers can not in general correct skewness and hence may fail to be second order accurate for the one-sided maximum. 
\end{abstract}
\maketitle
\tableofcontents
\section{Introduction}\label{sec:intro}

Let $X_1,\ldots,X_n$ be independent copies of a centered vector in $\mathbb R^p$, with $\sigma_j^2=\E X_{1j}^2>0$. For a test of a specified mean the $X_i$ are the observations minus that mean. Put
\begin{equation}\label{eq:stat}
 T_{nj}=\frac{\sum_{i=1}^n X_{ij}}{(\sum_{i=1}^n X_{ij}^2)^{1/2}},\qquad
 T_n=(T_{n1},\ldots,T_{np}),\qquad M_n=\max_{1\le j\le p}T_{nj}.
\end{equation}
By convention, a ratio of zeros is zero. The one-sided and two-sided pivotal statistics are $M_n$ and $\|T_n\|_\infty$, respectively. Set $Y_j=X_{1j}/\sigma_j$, $Y=(Y_1,\ldots,Y_p)$, $R=\E YY^\top$ and $\mu_{jkl}=\E Y_jY_kY_l$. We write $\mu=0$ when every joint third moment vanishes, including those with repeated indices. Throughout the manuscript, we assume the existence of a marginal moment bound of order $q$, i.e., $\max_j\E|Y_j|^q\le M$ with $M$ independent of $n,p$. However, both $p$ and the law of $X_1$ depend on $n$, unless otherwise specified. We use $\ell=\log(ep), D=\log(enp)$ mostly to measure the dependence on the dimension $p$. To measure the error of either  of Gaussian approximation or Edgeworth expansion, we consider the class of hyper-rectangles $\mathcal R_p$ where
$$\mathcal R_p=\Big\{\prod_{j=1}^{p}[a_j,b_j]\cap\mathbb R:-\infty\leq a_j\leq  b_j\leq \infty
~\mbox{for}~ j=1,\ldots,p \Big\}.$$
For any $A\in \mathcal R_p$, write $F_R(A)=\PP(Z\in A)$ for $Z\sim N(0,R)$ where $R$ is the correlation matrix as defined above. 

For the bootstrap approximation, consider $I_\eta=[\eta,1-\eta]$ for some $\eta$ ($\in (0, 1/2)$) independent of $n, p$. 
For some nominal coverage level $a \in I_\eta$, let $\mathcal A_a$ be the event constructed based on one of the pivotal statistics $M_n$ or $\|T_n\|_{\infty}$ and the critical value obtained by the underlying bootstrap rule. We call $\mathcal A_a$ as the acceptance region and subsequently measure the error in the bootstrap approximation by measuring the maximum departure of the probability of the acceptance region from the nominal coverage level. Thus given a pivotal statistic, we measure the quality of the underlying bootstrap rule based on
\begin{equation}\label{eq:coverage-order}
 \Delta_{n,p}=\sup_{a\in I_\eta}\big|\PP(\mathcal A_a)-a\big|.
\end{equation}
For a positive integer $j$, we call a bootstrap method \emph{$j$th-order accurate} if for any $0<\eta<1/2$,
\[
                   \Delta_{n,p}=O(n^{-j/2})\qquad(n\to\infty),
\]
whenever we keep the dimension $p$ fixed. Clearly, the constant in the above $O(\cdot)$ may depend on $p$ and $\eta$. The first four accuracy orders correspond to $n^{-1/2}$, $n^{-1}$, $n^{-3/2}$ and $n^{-2}$. If a growing $p$ bound reduces at fixed $p$ to $O(n^{-j/2}\log^k(en))$ for some fixed $k>0$, then also we say that the method is \emph{$j$th-order accurate}. For example, $O(D^3/n)$ gives second-order accuracy. For growing $p$ we retain the dependence on dimension and call the bootstrap procedure consistent if $\Delta_{n,p}\to0$. 

\Needspace{7\baselineskip}
\subsection{Main contributions}

We first find the two term Edgeworth expansion of $T_n$ uniformly over hyper-rectangles under $3<q\le4$. In Theorem~\ref{thm:qbelow}, we identify two sources of error in two term Edgeworth expansions that respond differently to dimension. For $3<q\le4$, the first correction accounts for the skewness of the numerator sum in $T_n$ and its dependence on the denominator random scale through $\E[Y_k(Y_j^2-1)]=\mu_{jjk}$. With
\[
 b_q=\frac{\ell^{q/2}}{n^{(q-2)/2}},\qquad w=\frac{\ell^{3/2}}{\sqrt n},
\]
large observations contribute $b_q$ to the remainder, with an extra logarithmic factor in the general dependent case. Products of third moments contribute $w^2$. Independence removes the extra factor on $b_q$. Vanishing of the entire third-moment tensor removes both the first correction and $w^2$. With four moments, Corollary~\ref{cor:two-growing} then gives Gaussian convergence for $\log p=o(\sqrt n)$. Example~\ref{ex:marginal-skew} shows why marginal symmetry alone is insufficient.

The same distinction persists at higher orders. For a fixed integer $s\ge2$ and $q=s+1+\delta$, $0<\delta\le1$, Theorem~\ref{thm:many} gives the Gaussian term and $s-1$ corrections. The first omitted products of skewness terms have scale $w^s$, whereas the cost of large observations still depends on $q$ as in \eqref{eq:manyhd}. At fixed $p$, Theorems~\ref{cor:two-fixed} and~\ref{cor:manyfixed} give $O(n^{-(q-2)/2})$ without any logarithmic factor. Proposition~\ref{prop:allsharp} proves sharpness using two laws that agree on every term in the expansion but differ in higher order terms. In growing dimension, Proposition~\ref{thm:front-sharp} separates the two error scales and, for each fixed $s$, gives a sequence with $\log p\asymp n^{1/3}$ on which the $s$-term error has a positive limit.

For any of the bootstrap rules, the geometry of the acceptance region determines the order of accuracy and indicates which correction matters the most to improve the order of accuracy. The one-sided maximum $M_n$ uses a lower orthant for an acceptance region. At fixed dimensions, the ordinary empirical bootstrap rule is first-order accurate, and calibrating its input level gives second-order accuracy. For the absolute maximum the acceptance region is a symmetric cube. The first odd correction integrates to zero, so the ordinary empirical bootstrap rule already gives second-order accuracy. Evaluating the fitted distribution at the observed maximum and calibrating the resulting rank gives fourth-order accuracy. Theorems~\ref{emp:oneordinary}--\ref{emp:prepivot} give the respective moment and smoothness conditions. Proposition~\ref{emp:momlow} supplies matching lower bounds over the corresponding moment classes. However when the dimension grows, all the emprical bootstrap rules can fail. Theorem~\ref{emp:dim} considers two such examples. In the first example at $p=\lceil n(\log n)^3\rceil$ and in a second example at $p=\lceil\exp(3(\log n)^2)\rceil$, Theorem~\ref{emp:dim} obtains $\Delta_{n,p}\to1-\eta$. The second example considers a construction where the underlying random vector has has every polynomial marginal moments. For the ordinary empirical bootstrap counterexamples, the failure follows from comparing the observed and bootstrapped maxima. For the prepivoted bootstrap rule which achieves fourth order accuracy, it is required to compare the ranks of the observed and bootstrapped maxima.

Unlike the empirical bootstrap, we observe that wild resampling does not break down for component-wise self normalized sums when the dimension can grow with the sample size. With fourth marginal moments and spectral bounds, the ordinary wild bootstrap with bounded, centered, variance-one multipliers gives $D^{3/2}/\sqrt n$ bound on $\Delta_{n ,p}$ when we are interested in the one-sided maximum $M_n$. This result does not require Cram\'er condition and hence allows the presence of atoms in the law of $X_1$. See Theorem~\ref{wild:th-single} for details. 
In addition to the assumptions in Theorem~\ref{wild:th-single}, if the multiplier has third moment $1$ and has Lebesgue density and if a projected Cram\'er condition on coordinates and their squares of $X_1$ is true, then the first order result of Theorem~\ref{wild:th-single} can be improved to second order. See Theorems~\ref{wild:th-double} and~\ref{thm:abs} respectively for second order bound $D^{3}/ n$ on $\Delta_{n ,p}$ for the double wild bootstrap of the one sided maximum $M_n$ and for the ordinary wild bootstrap of the two sided maximum $\|T_n\|_{\infty}$. 
For $\|T_n\|_{\infty}$, we improve the bound of Theorem \ref{thm:abs} further by two-run wild bootstrap by fitting two conditional quantiles of a Gaussian rank on the same observed data $X_1,\dots, X_n$. Theorem~\ref{hw:simple} gives the bound $O(D^6/n^2)$ on $\Delta_{n, p}$, i.e. establishes fourth-order accuracy of the wild bootstrap for the two sided maximum $\|T_n\|\infty$. The original double wild bootstrap fails to improve the second order accuracy (see Proposition~\ref{wild:momlow} when $p=1$) because the multiplier can not have the fourth moment to be $1$ beside having mean $0$, variance $1$ and third moment $1$. The two run wild bootstrap allows us to cancel the effect of the excess fourth moment of the multipliers and as a consequence achieves fourth order accuracy. 
Theorem~\ref{hw:simple} uses six marginal moments, spectral bounds and a joint Cram\'er condition on all monomials through degree four. Section~\ref{hw:examples} examines how stringent this Cram\'er condition really is. Proposition~\ref{wild:momlow} considers the $p=1$ case and shows that the first, second, fourth order accuracies obtained respectively in Theorems~\ref{wild:th-single}, Theorems~\ref{wild:th-double} or ~\ref{thm:abs} and Theorem~\ref{hw:simple} can not be improved. On the other hand, Proposition~\ref{wild:gaussian} shows that Gaussian multipliers in our wild resampling or in the form of \citet{CCrect} can not obtain second order accuracy for one sided maximum $M_n$ even after double calibration. The primary reason is the mismatch in the third moment due to the third moment of the Gaussian multiplier being $0$, not $1$.  

\subsection{Relation to earlier work}
For the scalar Student statistic, \citet{Bentkus} give a Berry--Esseen bound, \citet{HallWang} identify the leading term under domain-of-attraction assumptions, and \citet{Beckedorf} obtain nonuniform bounds and Edgeworth expansions. Classical Edgeworth expansions and higher order bootstrap approximations are developed in \citet{Hall} and in the smooth-function theory of \citet{BG78,BG88}. A critical value of the maximum of the component-wise self-normalized sums in high dimension 
can grow with the dimension. The univariate self-normalized moderate deviations of \citet{JSW} and their refinement by \citet{SangGe} give an idea about the that growth with respect to $n$.

For hyper-rectangles with independent coordinates, \citet{Das} obtains Gaussian approximation of the component-wise self-normalised sums uniformly over hyper-rectangles under different marginal moment conditions not more than $4$. 
Under a third-moment bound and a correlation gap, \citet[Theorems~2.2 and~3.2]{SuZhao} prove Gaussian convergence for $\log p=o(n^{1/3})$ and describe the effect of skewness. To control polynomial corrections at each fixed order, Theorems~\ref{thm:qbelow} and~\ref{thm:many} impose two-sided spectral bounds and the projected Cram\'er condition \eqref{eq:jointC}. Other criteria include relative tail errors for mean testing \citep{Qiu} and Berry--Esseen bounds for maxima \citep{Chang}. We study absolute probability error uniformly over all hyper-rectangles.

The empirical bootstrap of \citet{Efron79} permits two uses of a second resampling level. One may recalibrate a trial probability or calibrate a fitted probability transform, as in \citet{Beran,Beran88}. The symmetric percentile-$t$ calculation of \citet{HallSym} in the univariate setup explains the scalar cancellation for an absolute statistic. In multivariate setup, the  Gaussian or empirical bootstrap probability of a cube depends also on the estimated correlations. The positive results of section~\ref{sec:emp} accounts for the effect of the observations being used to get the critical value of the underlying pivotal statistic and also to estimate the correlation structure when the dimension $p$ is fixed. 

The wild bootstrap originates in the work of \citet{Wu86}, \citet{Liu88} and \citet{Mammen}. In regression, \citet{DasLahiri19} study how Studentization affects perturbation bootstrap accuracy. For high-dimensional sums, moment matching enters both distributional comparisons \citep{CCK,Deng,CCKo} and coverage expansions \citep{Koike}. With self-normalization one must also specify the denominator because it is random. \citet{CCrect} use Gaussian multipliers with the sample denominator held fixed. Our wild bootstrap procedures, on the other hand, recompute the denominator at each bootstrap draw. 

Table~\ref{tab:koike} compares our bounds with those of \citet{Koike} for linear sums. The two calculations share a beta family of matching multipliers and recenter the outer sample before a second fit. We retain the variance factor for linear sums because it can depend on $p$. 
\begin{table}[ht]\centering\small
\caption{Population approximation and one-sided coverage at central levels. The linear-sum coverage expansions use third-moment matching. For linear sums $v_p=\{\operatorname{Var}(\max_j Z_j)\log p\}^{1/2}/\sigma_*$, where $Z\sim N(0,\Sigma)$ and $\sigma_*^2=\lambda_{\min}(\Sigma)$.}\label{tab:koike}
\begin{tabularx}{\linewidth}{@{}>{\raggedright\arraybackslash}p{.18\linewidth}>{\raggedright\arraybackslash}X>{\raggedright\arraybackslash}X@{}}\toprule
 & Linear sums \citep[Theorems 2.1--2.4]{Koike}&Componentwise self-normalized sums\\\midrule
Statistic & Maximum of sums with deterministic normalization, independent rows & One-sided or absolute maximum of ratios, i.i.d.\ rows\\
Regularity & Marginal $\psi_1$ bounds, quantitative Stein kernels and spectral nondegeneracy & Polynomial moments and projected Cram\'er regularity for the population expansion. Single one-sided wild coverage uses fourth moments, bounded spectrum and bounded weights.\\
Rectangles & $O(\ell^3\log(en)/n)$ for bounded scale parameters and $\log^3 p\le n$ & Theorem~\ref{thm:qbelow} gives two terms. Theorem~\ref{thm:many} covers every fixed order.\\
One-sided single & Covariance correction plus $O(v_p^3D^3\log(en)/n)$ under the hypotheses of \citet{Koike} & $C\min\{1,D^{3/2}/\sqrt n\}$, including discrete row and weight distributions\\
Double & $O(v_p^4D^3\log(en)/n)$ under (2.9) of \citet{Koike} & Wild $O(D^3/n)$ under Theorem~\ref{wild:th-double}. Empirical $O(n^{-1})$ at fixed $p$ under Theorem~\ref{emp:onedouble}.\\\bottomrule
\end{tabularx}
\end{table}

In two and higher order Edgeworth expansion results of section \ref{sec:pop-main}, the derivative terms arise from improving the Gaussian approximation of a fixed hyper-rectangle. The coverage results of section~\ref{sec:emp} and~\ref{sec:wild} require a further calculation because the fitted critical value gives rise to a hyper-rectangle which is random. This distinction is relevant when comparing our results with near-parametric bounds for Gaussian approximation \citep{Lopes,CCKK,LopesMasini} and wild coverage for order statistics of linear sums \citep{SongFeng}. The Gaussian approximation barrier in \citet{Kock} concerns a marginal moment bound with unrestricted covariance. All our results impose a two-sided spectral bound on the underlying covariance matrix beside having some marginal moment bound.

\subsection{Organisation of the paper}
Section~\ref{sec:pop-main} develops the two term and higher order Edgeworth expansions for $T_n$ uniformly over hyper-rectangles. Section~\ref{sec:emp} covers empirical bootstrap algorithms and the respective coverage bounds when the dimension $p$ is fixed. Section~\ref{sec:emp} also covers the counter examples establishing the sharpness of the fixed dimensional coverage errors and the failure of the empirical bootstrap when the dimension grows. Section~\ref{sec:wild} extends the coverage results of section~\ref{sec:emp} to high dimensions by considering wild bootstrap. Section~\ref{sec:empwild} compares the the empirical and wild bootstrap procedures and explains how simulation and studentization affect their implementations. Section~\ref{sec:proof-outline} outlines the argument for each result and traces the dependencies in Section~\ref{guide:dependencies}. Section~\ref{sec:discussion} discusses a direction on the simultaneous inference on means and the choice of bootstrap calibration. Section~\ref{sec:all-proofs} contains the detailed proofs.

\section{Edgeworth expansions}\label{sec:pop-main}

We first approximate $\PP(T_n\in A)$ for a deterministic hyper-rectangle $A$. The two-term expansion separates the contribution of skewness from that of large observations. Retaining further terms reveals how the required moment order changes with the desired accuracy. Theorems~\ref{thm:qbelow} and~\ref{thm:many} display the dependence on $\ell=\log(ep)$ as $p$ grows, while Theorems~\ref{cor:two-fixed} and~\ref{cor:manyfixed} remove the logarithmic loss in $n$ for fixed $p$. Section~\ref{sec:pop-sharp} identifies the terms that are necessary. 

\subsection{The two-term expansion}\label{sec:pop-upper}

The joint third moments enter in two ways. They describe the skewness
of the numerator sums. They also describe how a numerator varies with
a denominator, since $E\{Y_k(Y_j^2-1)\}=\mu_{jjk}$. We use the
standardized row $Y$, its correlation matrix $R$ and the tensor $\mu$
from Section~\ref{sec:intro}. For $Z\sim N(0,R)$ and $A\in\mathcal R_p$, let
$D_{i_1\cdots i_h}F_R(A)$ be the indicated derivative of
$v\mapsto P(Z+v\in A)$ at $v=0$. Put
\begin{equation}\label{eq:core}
 \mathcal E_{R,\mu}(A)=
 \frac16\sum_{jkl}\mu_{jkl}D_{jkl}F_R(A)
 -\frac12\sum_j\mu_{jjj}D_jF_R(A)
 -\frac12\sum_{jkl}\mu_{jjk}R_{jl}D_{jkl}F_R(A).
\end{equation}
All indices run from $1$ to $p$. The first sum is the usual correction
for deterministic scales. The other two sums account for using the same
observations to estimate the scales. For row law $P$ define
\begin{equation}\label{eq:rdef}
 r_n(P)=\sup_{A\in\mathcal R_p}
 \big|P(T_n\in A)-F_R(A)-n^{-1/2}\mathcal E_{R,\mu}(A)\big|.
\end{equation}
The supremum includes intervals with either endpoint convention and
unbounded intervals. In particular it controls both one-sided maxima
and maxima of absolute values.

\sechead{Moment and regularity conditions}
Throughout this subsection let $q=3+\delta$ with $0<\delta\le1$.
For a nonempty $J\subseteq[p]$ let
\[
 \varphi_J(s,t)=E\exp\!\left(i\sum_{j\in J}
          [s_jY_j+t_j(Y_j^2-1)]\right),\qquad s,t\in\mathbb R^{|J|}.
\]
We use a uniform Cram\'er condition \citep[Ch.~4]{BR} on projections
of the coordinates and their centered squares,
\begin{equation}\label{eq:jointC}\tag{C}
 \sup_{\|(s,t)\|_2\ge b_{\rm C}}|\varphi_J(s,t)|\le\rho,
 \qquad b_{\rm C}>0,\quad 0\le\rho<1.
\end{equation}
A condition up to rank $m$ requires the same $b_{\rm C},\rho$ for
every $n,p$ and $1\le |J|\le\min(p,m)$. Rank one tests the pair
$(Y_j,Y_j^2-1)$ for each $j$. For fixed $p$ the condition on $[p]$
implies all the others by taking zero frequencies off $J$.
Remark~\ref{rem:uniform-C} gives examples. To state the rates, write $\log_+ x=\max(0,\log x)$ and set
\[
 b_q=\ell^{q/2}n^{-(q-2)/2},\qquad
 u=\ell^3/n,\qquad \Lambda(t)=1+\log_+(1/t)\quad(t>0).
\]
The term $b_q$ measures the contribution of large observations. The
term $u$ is the square of the scale $\ell^{3/2}/\sqrt n$ of the first
correction. The two terms respond differently to cancellation of the
third moments.

\begin{theorem}[Two-term expansion in growing dimension]\label{thm:qbelow}
Let the rows be i.i.d.\ and centered with positive marginal variances
and $\max_j E|Y_j|^q\le M$. The following bounds hold for every $n,p\ge1$.

\smallskip\noindent
\textup{(i) General dependence.}
Fix $0<\kappa\le K<\infty$. There exist $C,C_*>0$ depending only on
$q,M,\kappa,K,b_{\rm C},\rho$ such that, if
$\kappa I\preceq R\preceq KI$ and \eqref{eq:jointC} holds up to rank
$\lceil C_*\log(en)\rceil$, then
\begin{equation}\label{eq:dep-gen-new}
 \begin{aligned}
 r_n(P)&\le C\{u+b_q\Lambda(b_q+u)^{q+1}\},\\
 r_n(P)&\le C b_q\Lambda(b_q)^{q+1}
                  &&\text{if }\mu=0.
 \end{aligned}
\end{equation}
At $q=4$, for every fixed $\beta>0$, one has
$r_n(P)\le C_\beta\ell^3/n$ whenever $\ell\ge n^\beta$.

\smallskip\noindent
\textup{(ii) Independent coordinates.}
If the coordinates within a row are independent and \eqref{eq:jointC}
holds at rank one, then
\begin{equation}\label{eq:ind-new}
 r_n(P)\le C_{\rm ind}
   \bigl\{b_q+u\,\mathbf1_{\{\exists j:\,\mu_{jjj}\ne0\}}\bigr\}.
\end{equation}
The marginal laws may differ and $C_{\rm ind}$ depends only on
$q,M,b_{\rm C},\rho$.
\end{theorem}

\sechead{What the second order correction gains}
\citet[Theorem~2.2]{SuZhao} identify
$\log p=o(n^{1/3})$ as the sharp range for uniform Gaussian
approximation in their third-moment class with a fixed one-sided
correlation gap. Their class permits singular $R$. Here the lower
spectral bound gives $|R_{jk}|\le1-\kappa$ for $j\ne k$, and we also
require an upper spectral bound, a moment above three and
\eqref{eq:jointC}. Under these conditions \eqref{eq:dep-gen-new} gives
\[
 r_n(P)=o(\ell^{3/2}/\sqrt n)\qquad\text{if }\log p=o(n^{1/3}).
\]
Thus the expansion resolves the first correction throughout that range.
At $q=4$ the general bound is already $O(\ell^3/n)$ when
$\ell\ge\log^5(en)$. The skewed example in
Proposition~\ref{thm:front-sharp} shows why the term $u$ remains.

For linear sums, \citet[Theorem~2.1]{Koike} gives a two-term
rectangle expansion under exponential moment and Stein kernel
conditions. Formula~\eqref{eq:core} identifies the two changes to the
coefficient caused by self-normalization. In the remainder, the
polynomial moment assumption makes the size of $b_q$ relevant even
after the skewness correction. Remark~\ref{rem:comparison-koike-new}
compares the hypotheses and rates.

\sechead{Simplification of the formula under independence}
For $A=\prod_j I_j$ with endpoints $a_j,b_j$, put
$g_j=\Phi(b_j)-\Phi(a_j)$ and
$h_j(x)=\mu_{jjj}(1+2x^2)\phi(x)/6$, with $h_j(\pm\infty)=0$.
Here $\phi,\Phi$ are the standard normal density and distribution
function. Under independence the correction becomes
\[
 \mathcal E_{I,\mu}(A)=
 \sum_{j=1}^p\{h_j(b_j)-h_j(a_j)\}\prod_{k\ne j}g_k .
\]
The weight on each scalar correction is the probability that all
other Gaussian coordinates satisfy their interval constraints. These
weights permit a uniform bound over both endpoints of every interval.
The scalar tail estimates build on the moderate-deviation approach
of \citet{JSW} and \citet{SangGe}. In \eqref{eq:ind-new} the moment term has no
additional logarithmic multiplier.

\begin{corollary}[Gaussian approximation under vanishing joint skewness]\label{cor:two-growing}
Under the assumptions of Theorem~\ref{thm:qbelow}\textup{(i)}, suppose
that $E(Y_jY_kY_l)=0$ for all $j,k,l$. Then $\mathcal E_{R,\mu}=0$ and
\begin{equation}\label{eq:dep-zero-new}
 \sup_{A\in\mathcal R_p}|P(T_n\in A)-F_R(A)|
 \le C\,\frac{\ell^{q/2}}{n^{(q-2)/2}}
       \left[1+\log_+\!\left(\frac{n^{(q-2)/2}}{\ell^{q/2}}\right)\right]^{q+1}.
\end{equation}
In particular, $\log p=o(n^{(q-2)/q})$ suffices for uniform Gaussian
convergence.
\end{corollary}

The gain comes from removing both the term of order $n^{-1/2}$ and
the products of third moments that give $u$ in \eqref{eq:dep-gen-new}.
At $q=4$ the admissible range becomes $\log p=o(\sqrt n)$.
\citet[Theorem~3]{Das} obtains this range for independent,
identically distributed coordinates within each row under zero third
moments, allowing row laws to differ and requiring no Cram\'er
condition. Corollary~\ref{cor:two-growing} reaches the same range
under dependence with the stated spectral and smoothness conditions.
For independent coordinates, Theorem~\ref{thm:qbelow}\textup{(ii)}
gives the explicit bound $C\ell^2/n$ at $q=4$ and $Cb_q$ for $3<q<4$
when all marginal third moments vanish.

\sechead{Removal of $\log$ terms at fixed dimension}
With $p$ fixed, direct substitution in \eqref{eq:dep-gen-new} leaves
a logarithm in the upper bound. A separate comparison of the finitely
many coordinate projections removes it, even when $\mu\ne0$.

\begin{theorem}[Two-term expansion in fixed dimension]\label{cor:two-fixed}
Fix $p\ge1$ and $c>0$. Assume i.i.d.\ centered rows with positive
marginal variances, $\max_j E|Y_j|^q\le M$,
$\kappa I\preceq R\preceq KI$ with $0<\kappa\le K<\infty$, and
\eqref{eq:jointC} up to rank $\lceil c\log(en)\rceil$. For all $n\ge1$,
\begin{equation}\label{eq:fixed-new}
 r_n(P)\le C_{p,c,q,M,\kappa,K,b_{\rm C},\rho}\,n^{-(q-2)/2}.
\end{equation}
In particular, write $\Phi_R(x)=P(Z\le x)$ and let $\partial_j$
denote differentiation in the threshold $x_j$. Uniformly in
$x\in\mathbb R^p$,
\[
\begin{split}
 P(T_n\le x)=\Phi_R(x)
 &-\frac{1}{6\sqrt n}\sum_{jkl}\mu_{jkl}\partial_{jkl}\Phi_R(x)-\frac{1}{2\sqrt n}\sum_{jk}x_j\mu_{jjk}\partial_{jk}\Phi_R(x)
   +O\bigl(n^{-(q-2)/2}\bigr).
\end{split}
\]
\end{theorem}

The rank in Theorem~\ref{cor:two-fixed} reaches $p$ for all sufficiently
large $n$, however small the fixed $c>0$. The constant can depend on
$p$ and $c$. At $q=4$ the remainder is $O(n^{-1})$. With the additional
cancellation in Corollary~\ref{cor:two-growing}, \eqref{eq:fixed-new}
is a bound on the Gaussian error itself.

The last sum in the orthant formula records the effect of the random
denominators. At $p=1$ the correction to $\Phi(x)$ is
$\mu_{111}(1+2x^2)\phi(x)/(6\sqrt n)$ \citep{Hall}. Replacing the
uncentered second moment by the sample variance with divisor $n$ gives
$T_{n1}/\sqrt{1-T_{n1}^2/n}$ when defined and preserves this coefficient
at each fixed threshold. \citet{HallWang} study the
leading term for the scalar Student statistic under normal
domain-of-attraction assumptions. The smooth-function approach of Bhattacharya and Ghosh
\citet{BG78} and \citet{BG88} suggest expanding the vector of means and second
moments. A direct third absolute moment bound on that whole vector
would require sixth marginal moments. Theorem~\ref{cor:two-fixed}
uses the different scales of the linear and quadratic coordinates
to obtain $O(n^{-(1+\delta)/2})$ under $3+\delta$ marginal moments.
Theorem~\ref{cor:manyfixed} uses this distinction at every order.

\sechead{Marginal and joint skewness}
Under independence the marginal third moments determine $\mu$.
The following example shows why uncorrelatedness alone is insufficient.

\begin{example}[Zero marginal skewness with a nonzero joint correction]\label{ex:marginal-skew}
Let $S_1,S_2$ be independent fair signs and let $G\sim N(0,I_3)$ be
independent of them. For $a>0$ take
\[
 Y=\{(S_1,S_2,S_1S_2)+aG\}/\sqrt{1+a^2}.
\]
Every marginal is symmetric and $R=I_3$. Yet on $A=(-\infty,0]^3$,
\[
 P(T_n\in A)-F_I(A)
 =-\frac{\phi(0)^3}{(1+a^2)^{3/2}\sqrt n}+O(n^{-1}).
\]
Hence marginal symmetry alone cannot give \eqref{eq:dep-zero-new}.
\end{example}

Section~\ref{proof:two-term-conclusions} gives
the proofs of Theorems~\ref{thm:qbelow} and~\ref{cor:two-fixed},
Corollary~\ref{cor:two-growing} and Example~\ref{ex:marginal-skew}.

\Needspace{22\baselineskip}
\begin{remark}[Gain over Gaussian approximation]\label{rem:gauss-pop}
For $\Delta_G=\sup_{A\in\mathcal R_p}|P(T_n\in A)-F_R(A)|$, the Gaussian derivative estimate of \citet[Lemma D.4]{Koike} applied to \eqref{eq:core} gives
\[
 \Delta_G\le \frac{1}{\sqrt n}\sup_{A\in\mathcal R_p}|\mathcal E_{R,\mu}(A)|+r_n(P)
           \le C\ell^{3/2}/\sqrt n+r_n(P).
\]
For $3<q\le4$, the table gives the bounds including the logarithmic
multipliers. For independent standardized $\mathrm{Beta}(2,3)$ entries,
the errors are evaluated at $(-\infty,x]^p$ with $p\{1-\Phi(x)\}=2$,
as in Section~\ref{low:sec}.
\begin{center}\small
\begin{tabularx}{\linewidth}{@{}>{\raggedright\arraybackslash}p{.31\linewidth}>{\raggedright\arraybackslash}X>{\raggedright\arraybackslash}X@{}}
\toprule
Setting & Gaussian error & Two-term Edgeworth error\\
\midrule
Fixed $p$, general skewness
 & $O(n^{-1/2})$ & $O(n^{-(q-2)/2})$\\[3pt]
Independent coordinates, general skewness, $\ell=o(n^{1/3})$
 & $O(\ell^{3/2}/\sqrt n)$
 & $O(b_q+u)$\\[3pt]
Dependent coordinates, general skewness, $\ell=o(n^{1/3})$
 & $O(\ell^{3/2}/\sqrt n)$
 & $O(u+b_q\Lambda(b_q+u)^{q+1})$\\[3pt]
Skewed beta example, $1\ll\ell\ll n^{1/3}$
 & $\asymp\ell^{3/2}/\sqrt n$ & $\asymp\ell^3/n$\\[3pt]
Vanishing joint skewness, dependent coordinates
 & $O(b_q\Lambda(b_q)^{q+1})$ & Same as the Gaussian error\\
\bottomrule
\end{tabularx}
\end{center}

For the two general-skewness bounds with growing $p$, divide the
remainder by $w=\ell^{3/2}/\sqrt n$. The ratios $b_q/w=(\ell/n)^{(q-3)/2}$
and $u/w=w$ both tend to zero for $\ell=o(n^{1/3})$. The first
ratio still tends to zero after multiplication by $\log^{q+1}(en)$.
For the beta example the two errors have orders $w$ and $w^2$.
Proposition~\ref{thm:front-sharp}\textup{(i)} extends this comparison
to $s$ terms at a threshold chosen for each $s$. There the Gaussian
error has order $w$ and the error after $s$ terms has order $w^s$.
In the last row of the table, the gain is the larger range of
dimensions for which the Gaussian approximation holds.
\end{remark}

\begin{remark}[Linear and componentwise self-normalized sums]\label{rem:comparison-koike-new}
Both expansions control the absolute probability error uniformly over hyper-rectangles. The following comparison is with the Edgeworth expansion result in \citet[Theorem~2.1, (2.4)]{Koike}. For the rate comparison we retain all powers of $\ell=\log(ep)$ and suppress only the extra $\log(en)$ in the linear bound and the logarithmic multiplier on the fractional-moment term in \eqref{eq:dep-gen-new}. The linear-sum scale constants are bounded and the smallest covariance eigenvalue is bounded away from zero.
\begin{center}\small
\begin{tabularx}{\linewidth}{@{}>{\raggedright\arraybackslash}p{.16\linewidth}>{\raggedright\arraybackslash}X>{\raggedright\arraybackslash}X@{}}
\toprule
 & Linear sums \citep{Koike} & Self-normalized sums (Theorem~\ref{thm:qbelow}\textup{(i)})\\
\midrule
Rows and scale & Independent, possibly different row laws. Deterministic normalization. & I.i.d.\ rows. Each denominator uses the observed squares of that coordinate.\\[3pt]
Tails & Uniform marginal $\psi_1$ bounds. & A uniform marginal polynomial moment of order $3<q\le4$.\\[3pt]
Regularity & Stein kernel for each row, with uniform entrywise $\psi_{1/2}$ bounds. & Projected Cram\'er gap \eqref{eq:jointC} for the coordinates and their squares.\\[3pt]
Covariance & Positive smallest eigenvalue of the covariance of the normalized sum. & Upper and lower eigenvalue bounds on the correlation matrix.\\[3pt]
First correction & Third cumulants of the sum with deterministic scale. & Joint third moments, with two additional terms from the denominators in \eqref{eq:core}.\\[3pt]
Remainder, up to the specified log factors & $\ell^3/n$ for $(\log p)^3\le n$. & $\ell^{q/2}/n^{(q-2)/2}+\ell^3/n$ for all $n,p$. Omit $\ell^3/n$ if $\mu=0$.\\
\bottomrule
\end{tabularx}
\end{center}

Here $\|V\|_{\psi_\alpha}=\inf\{s>0:E\exp((|V|/s)^\alpha)\le2\}$. For a centered row $W$, a Stein kernel $\tau(W)$ in \citet{Koike} gives the integration-by-parts identity $E[W^\top\nabla h(W)]=E\sum_{j,k}\tau_{jk}(W)\partial_{jk}h(W)$ for smooth bounded $h$ with bounded first and second derivatives. Condition \eqref{eq:jointC} controls high frequencies in Fourier inversion after expanding the observed denominators. This permits polynomial tails. When $q<4$, the fractional-moment contribution $\ell^{q/2}/n^{(q-2)/2}$ can dominate.
\end{remark}

\Needspace{12\baselineskip}
\subsection{Higher-order expansions over hyper-rectangles}\label{sec:moreterms}

Count the Gaussian probability as the first term. With $h=n^{-1/2}$,
write
\[
 \Psi_{s,n}(P;A)=\sum_{j=0}^{s-1}h^j\mathcal E_j(P;A),\qquad
 \mathcal E_0(P;A)=F_R(A),\qquad
 \mathcal E_1(P;A)=\mathcal E_{R,\mu}(A).
\]
For brevity put
$\Delta_s(P)=\sup_{A\in\mathcal R_p}|P(T_n\in A)-\Psi_{s,n}(P;A)|$,
so that $\Delta_2(P)=r_n(P)$. The coefficients are population
quantities. Equations~\eqref{nb:symbol} and~\eqref{eq:manycoeff} give
two ways to compute them. A numerator increment $hY$ has degree one
in $h$ and a square increment $h^2Y^{\circ2}$ has degree two.
Consequently the coefficient of $h^j$ uses moments through degree
$j+2$. For example, the term after \eqref{eq:core} uses fourth
moments and products of third moments.

\begin{theorem}[Higher-order expansion in growing dimension]\label{thm:many}
Fix an integer $s\ge2$, $0<\delta\le1$ and $q=s+1+\delta$. Let the
rows be i.i.d.\ and centered with positive marginal variances,
$\max_j E|Y_j|^q\le M$ and $\kappa I\preceq R\preceq KI$ for
$0<\kappa\le K<\infty$. Set
\[
 w=\frac{\ell^{3/2}}{\sqrt n},\qquad
 b_q=\frac{\ell^{q/2}}{n^{(q-2)/2}},\qquad D_s=\Lambda(b_q+w^s).
\]
There are $C_s,C_*>0$ depending only on
$s,q,M,\kappa,K,b_{\rm C},\rho$ such that, for all $n,p\ge1$,
if \eqref{eq:jointC} holds up to rank $\lceil C_*\log(en)\rceil$, then
\begin{equation}\label{eq:manyhd}
 \Delta_s(P)\le C_s\{w^s+b_qD_s^{q+1}\}.
\end{equation}
Each $\mathcal E_j$ is a signed measure with a polynomial density of
degree at most $3j$ relative to $N(0,R)$. It uses joint moments through
degree $j+2$ and satisfies
$\mathcal E_j(P;-A)=(-1)^j\mathcal E_j(P;A)$.
\end{theorem}

\sechead{From two terms to $s$ terms}
At $s=2$ we have $w^2=u$. Lemma~\ref{proof:firstcoef} identifies the
first coefficient, so \eqref{eq:manyhd} recovers the general bound
in \eqref{eq:dep-gen-new}. Under zero joint skewness the second bound
there is sharper because it drops the additive $w^2$ and replaces
$D_2$ by $\Lambda(b_q)$. For $s\ge3$ the proof retains the curvature of the
square-root boundary on each selected projection. Even when
$\mathcal E_1=0$, the next coefficient can be nonzero. In comparison with the two-term linear-sum expansion in \citet{Koike},
Theorem~\ref{thm:many} allows any fixed expansion order and accounts
for all the observed scales. It requires no partition of the coordinates
into independent blocks. When such blocks exist, multiplying their
expansions and retaining powers through $h^{s-1}$ gives the same
coefficients, by the product rule in \eqref{nb:symbol}.

\sechead{The dominant term in the error}
Since $b_q=w^{q-2}\ell^{3-q}$, both terms in \eqref{eq:manyhd}
vanish when $\log p=o(n^{1/3})$. For $\ell\asymp n^\beta$ the ratio
\[
 \frac{w^s}{b_q}
 =n^{-(1-\delta)/2}\ell^{(2s-1-\delta)/2}
\]
absorbs $D_s^{q+1}$ if $(1-\delta)/(2s-1-\delta)<\beta<1/3$.
At $q=s+2$ it suffices that $\ell^{s-1}\ge D_s^{s+3}$.
With five moments, the three-term error is $O(w^3)$ when
$\ell\gtrsim\log^3(en)$. For $\ell\gtrsim\log^5(en)$ this improves
on the two-term bound $O(w^2)$ in \eqref{eq:dep-gen-new} when $w\to0$. At fixed $p$ the next theorem removes the logarithmic factor in \eqref{eq:manyhd}.

\begin{theorem}[Higher-order expansion in fixed dimension]\label{cor:manyfixed}
Fix integers $p\ge1$, $s\ge2$, and let $0<\delta\le1$,
$q=s+1+\delta$. Assume i.i.d.\ centered rows with positive marginal
variances, $\max_j E|Y_j|^q\le M$, $\kappa I\preceq R\preceq KI$
for $0<\kappa\le K<\infty$, and \eqref{eq:jointC} on $J=[p]$.
For every $n\ge1$, with the coefficients of Theorem~\ref{thm:many},
\begin{equation}\label{eq:many}
 \sup_{A\in\mathcal R_p}
 \big|P(T_n\in A)-\Psi_{s,n}(P;A)\big|
 \le C\,n^{-(s-1+\delta)/2}.
\end{equation}
Here $C$ depends only on $p,s,q,M,\kappa,K,b_{\rm C},\rho$. At $q=s+2$ the rate is $n^{-s/2}$.
\end{theorem}

At $s=2$, \eqref{eq:many} recovers the rate of Theorem~\ref{cor:two-fixed} under \eqref{eq:jointC} on $[p]$. With five or six moments the remainders for $s=3$ and $s=4$ are $O(n^{-3/2})$ and $O(n^{-2})$, respectively. To obtain these rates at the stated moment orders, the proof in Section~\ref{proof:fixedall} truncates each entry at $\sqrt n$ and compares samples that differ in a fixed number of rows. This allows the remainder to be integrated with exactly $q$ moments. For scalar statistics, \citet{HallMin} established Student expansions under minimal integer moment conditions and \citet{Beckedorf} give nonuniform bounds under symmetry. The bound in \eqref{eq:many} holds uniformly over hyper-rectangles and over the specified class of row laws, allowing dependence, arbitrary joint skewness and fractional moment orders.

\subsection{Sharpness at fixed and growing dimension}\label{sec:pop-sharp}
The distinction between a fixed law and a uniform class matters for sharpness. At fixed $p$, the next proposition matches the entire bound in \eqref{eq:many} by choosing a pair of laws at each $n$. For growing $p$, we use different laws to isolate the two contributions in \eqref{eq:manyhd}. A logarithmic factor on the moment term can still separate the upper and lower bounds in that case.

\begin{proposition}[Sharp fixed-dimensional rate at every order]\label{prop:allsharp}
Fix $s\ge2$, $0<\delta\le1$ and $q=s+1+\delta$. There are two sequences of centered, variance-one scalar laws $P_{n,+},P_{n,-}$ with smooth symmetric densities, a common $q$th absolute moment bound and a common gap in \eqref{eq:jointC}. Their moments through order $s+1$ agree for every $n$. For $A=[-2,2]$ and all sufficiently large $n$,
\begin{equation}\label{eq:allsharp}
 \max_{\nu\in\{+,-\}}
 \big|P_{n,\nu}^{\otimes n}\{T_n\in A\}-\Psi_{s,n}(P_{n,\nu};A)\big|
 \ge c_{s,\delta}\,n^{-(s-1+\delta)/2}.
\end{equation}
The same power is attained on $[-2,2]^p$ at each fixed $p$, with a constant also depending on $p$.
\end{proposition}

The laws have the same Edgeworth coefficients, but give different
conditional probabilities when exactly one large observation occurs.
That event has probability of order $n^{1-q/2}$, the order of the
remainder in Theorem~\ref{cor:manyfixed}. Section~\ref{proof:allsharp}
gives the construction. Thus, for a class $\mathcal P_p$ with suitable
common moment, spectral and Cram\'er bounds, we have
\[
 \sup_{P\in\mathcal P_p}\Delta_s(P)\asymp n^{-(s-1+\delta)/2}
 \qquad(p\ \text{fixed}).
\]
This is a uniform statement. The least favorable law may vary with
$n$, and a particular law can have additional cancellations, especially
when $\delta=1$. Taking $0<\delta'<\delta$ in the construction also
shows that the faster rate for $q=s+1+\delta$ cannot hold uniformly
under only $s+1+\delta'$ moments.

\sechead{The two dimension factors}
For growing $p$, test the expansion at the common-threshold rectangle
$A_x=(-\infty,x]^p$. The event is $\{M_n\le x\}$. We choose $x$
so that $p\bar\Phi(x)$ is constant, where $\bar\Phi=1-\Phi$.
The first example below uses a skewed law with all moments. The
second uses symmetric laws with matching coefficients. Both have
independent coordinates, so the lower bounds apply also to the
general class in Theorem~\ref{thm:many}.

\begin{proposition}[Two sources of error in growing dimension]\label{thm:front-sharp}
Let $s\ge2$ be fixed, $q=s+1+\delta$ and $0<\delta\le1$. Along any sequence $1\ll\ell\ll n^{1/3}$ the following hold.
\begin{enumerate}\renewcommand{\labelenumi}{(\roman{enumi})}
\item For independent entries with the centered, standardized $\mathrm{Beta}(2,3)$ law there are constants $\lambda_s\in(0,1)$ and $a_s>0$ such that, at $p\bar\Phi(x)=\lambda_s$,
\[
 w^{-s}\left|P(T_n\in A_x)-\Psi_{s,n}(P;A_x)\right|\longrightarrow a_s
\]
along every such subcritical sequence. At the same $\lambda_s$ there exist $c_s>0$ and a sequence with $\log p/n^{1/3}\to c_s$ along which the unscaled absolute error has a strictly positive limit.
\item There are two sequences of smooth symmetric product laws $P_{n,+},P_{n,-}$ with common moment, spectral and projected Cram\'er constants in Theorem~\ref{thm:many}. All their joint moments through degree $s+1$ agree. At $p\bar\Phi(x)=1$,
\[
 \max_{\nu\in\{+,-\}}\left|P_{n,\nu}^{\otimes n}(T_n\in A_x)
                         -\Psi_{s,n}(P_{n,\nu};A_x)\right|\ge c_{s,q} b_q
\]
for all sufficiently large $n$.
\end{enumerate}
Consequently a class $\mathcal P$ with fixed common bounds as in Theorem~\ref{thm:many} can be chosen so that $\sup_{P\in\mathcal P}\Delta_s(P)\ge c_{s,q}(w^s+b_q)$ throughout the stated range.
\end{proposition}

Part~\textup{(i)} identifies the first omitted power of skewness.
At the threshold of the maximum, $x\sim\sqrt{2\log p}$. The scalar
tail correction proportional to $x^3/\sqrt n$ therefore becomes
order one when $\log p$ reaches $n^{1/3}$. This explains why adding
terms improves accuracy below the boundary in \citet{SuZhao} while
any fixed order can leave a nonzero error at that boundary. Part~\textup{(ii)} uses occasional observations of size $\sqrt n/x$.
They change the scalar tail by a fixed fraction on samples containing
one such observation and preserve all the coefficients in the expansion.
Thus both powers $w^s$ and $b_q$ in \eqref{eq:manyhd} are necessary.
Whenever $b_qD_s^{q+1}=O(w^s)$ the bounds match up to constants.
Elsewhere the examples leave open the necessity of the multiplier
$D_s^{q+1}$ for general dependence.

The lower bounds also hold for rows with genuinely correlated coordinates. For example, append an independent centered bivariate Gaussian block with variances one and correlation $1/2$, and test the hyper-rectangle $A\times\mathbb R^2$. The tested probabilities and signed derivatives are unchanged by marginalization. The block has covariance eigenvalues $1/2,3/2$ and satisfies the uniform Cram\'er bound by Lemma~\ref{lem:jitter}. The independent blocks preserve that bound because a sufficiently large joint frequency has a sufficiently large projection on at least one block. The enlarged dimension changes $\log(ep)$ by $o(1)$ as $p\to\infty$.

\sechead{Explicit constants for two terms}
For $s=2$ the beta law allows an explicit constant at $p\bar\Phi(x)=2$. Write $g_p(x)=\Phi(x)^p$, $e_{n,p}(x)=n^{-1/2}\mathcal E_{I,\mu}(A_x)$ and $\gamma=EY_1^3>0$. Throughout $1\ll\log p\ll n^{1/3}$,
\[
 P(M_n\le x)-g_p(x)\sim 2e^{-2}\gamma x^3/(3\sqrt n),\qquad
 P(M_n\le x)-g_p(x)-e_{n,p}(x)
       \sim (8e^{-2}\gamma^2/9)(\log p)^3/n .
\]
At the boundary $\log p\sim c n^{1/3}$, let $d_0=\gamma(2c)^{3/2}/3$.
For every fixed $c>0$ the corrected discrepancy tends to
\[
 \exp(-2e^{-d_0})-e^{-2}(1+2d_0).
\]
This limit is positive precisely for $0<d_0<d_*$, where
$d_*\approx2.75190$ is the unique positive solution of
$\exp(2(1-e^{-d_*}))=1+2d_*$. For standard Gaussian entries the first correction vanishes.
At $p\bar\Phi(x)=1$ we have
$P(M_n\le x)-g_p(x)\sim e^{-1}(\log p)^2/n$ whenever
$1\ll\log p\ll\sqrt n$. At the larger boundary $\log p\sim c\sqrt n$,
$c>0$, the discrepancy tends to $\exp(-e^{-c^2})-e^{-1}>0$.
This example attains the order $\ell^2/n$ in
Theorem~\ref{thm:qbelow}\textup{(ii)} at $q=4$ with zero skewness.
Section~\ref{proof:manylower} proves Proposition~\ref{thm:front-sharp}.
Section~\ref{low:sec} derives the explicit constants.

\begin{remark}[Two, three and four population terms]\label{rem:orders}
At fixed $p$ write $h=n^{-1/2}$. Theorem~\ref{cor:manyfixed}
gives the following uniform remainders. Its first row also follows
from Theorem~\ref{cor:two-fixed}.
\[
\begin{array}{ccll}
s&\text{moment}&\text{terms following }F_R&\text{remainder}\\ \hline
2&3+\delta&h\mathcal E_1&O(h^{1+\delta})\\
3&4+\delta&h\mathcal E_1+h^2\mathcal E_2&O(h^{2+\delta})\\
4&5+\delta&h\mathcal E_1+h^2\mathcal E_2+h^3\mathcal E_3&O(h^{3+\delta})
\end{array}
\]
For growing $p$ the first omitted skewness scales are $w^2,w^3,w^4$.
Each row also has the moment contribution in \eqref{eq:manyhd}.
For $A_t=[-t,t]^p$ with $t\ge0$, reflection gives $-A_t=A_t$.
The parity identity in Theorem~\ref{thm:many} therefore makes every
odd coefficient zero. With $s=4$ and $q=6$, it follows that
\[
 \sup_{t\ge0}\big|P(T_n\in A_t)-F_R(A_t)-n^{-1}\mathcal E_2(P;A_t)\big|
 \le \frac{C}{n^2}\{\ell^6+\ell^3 D_4^7\}.
\]
For fixed $p$, Theorem~\ref{cor:manyfixed} improves the right side
to $C_p n^{-2}$ under the same six moments. This cancellation uses
the symmetry of the testing set and holds even for skewed rows.
Conversely, $\mu=0$ removes $\mathcal E_1$ for every rectangle but
can leave the fourth-moment correction. The fixed-dimensional empirical
prepivot also expands the fitted cutoff. The one-sided wild coverage
bound in Section~\ref{sec:wild} uses Gaussian comparison and requires
no smoothness assumption.
\end{remark}

\begin{remark}[When the uniform Cram\'er condition holds]\label{rem:uniform-C}
For a fixed $p$ and a fixed row law, a joint Lebesgue density for $Y$ suffices. Although $(Y,Y^{\circ2}-\mathbf1)$ is supported on a graph, the sum of two independent copies has a density. Its characteristic function is $\varphi_{[p]}^2$ and hence tends to zero at infinity. The change-of-variables proof is given in Section~\ref{proof:deproute}. See also \citet[Lemma~2.2]{BG78}.

For growing $p$, the gap in \eqref{eq:jointC} must be uniform. Three ways to obtain it are as follows.
\begin{enumerate}
\item Independent coordinates may have any fixed standardized density, or densities drawn from a fixed finite family. Examples include uniform, beta, Laplace and Student laws with the required moments. Factorization extends a uniform gap for the individual pairs $(Y_j,Y_j^2-1)$ to every coordinate set.
\item A standardized row $Y=V+\sqrt a\,G$, with fixed $a>0$ and $G\sim N(0,I_p)$ independent of $V$, meets the condition. This includes correlated Gaussian rows with smallest eigenvalue bounded below, and dependent heavy-tailed $V$ with the required moments.
\item A mixture may contain a component satisfying \eqref{eq:jointC} with weight bounded below. In particular, standardized multivariate Student rows with fixed degrees of freedom $\nu>q$ and uniformly well-conditioned correlation qualify by their Gaussian scale-mixture representation.
\end{enumerate}
For independent fair signs, $Y_j^2-1=0$ almost surely, so $|\varphi_{\{j\}}(0,t)|=1$ for every $t$. For centered, scaled integer counts a nonzero period in the linear frequency gives the same obstruction. Such laws fall outside \eqref{eq:ind-new}. The separate fourth-moment
product bounds \eqref{eq:product-md} and \eqref{eq:product-zero} allow
an additional $C\sqrt{\ell/n}$ for the lattice error.
Proposition~\ref{prop:lattice} shows why this term is needed.

A density at every $n$ alone gives no uniform Cram\'er condition. Take an equal mixture of bivariate standard-marginal normals with correlations $+r_n$ and $-r_n$, where $r_n\uparrow1$. Here $R=I_2$, yet $E(Y_1^2-Y_2^2)^2=4(1-r_n^2)\to0$. At any fixed quadratic frequency $(u,-u)$ the modulus therefore tends to one. Even identical Gaussian marginals can conceal this failure of joint regularity.
\end{remark}

\section{Empirical bootstrap}\label{sec:emp}
In Section~\ref{sec:pop-main} the rectangle had deterministic faces. In a bootstrap test the sample determines both the statistic and the faces. Even if a Gaussian approximation is accurate, estimating the correlation matrix generally moves the quantile of a Gaussian maximum. We first quantify the resulting coverage error and then examine how much of it a second round of resampling can remove. 

Let $\mathcal X=(X_1,\ldots,X_n)$ have i.i.d.\ rows of law $P$, centered at the tested mean. For any parent array $x$, define $T_j(x)$ by \eqref{eq:stat}, with the same zero-denominator convention, and write
\[
 M^+(x)=\max_{j\le p}T_j(x),\qquad
 M^\pm(x)=\max_{j\le p}|T_j(x)|.
\]
Following \citet{Efron79}, resample entire rows from the centered empirical law
$\widehat P_x=n^{-1}\sum_{i=1}^n\delta_{x_i-\bar x}$. Each new parent is centered at its own mean before resampling. Each statistic uses the quadratic denominators of the array on which it is evaluated. Write $\PP_*(\cdot\mid x)$ for the exact conditional law of one such draw of $n$ rows, and use lower quantiles throughout. For an acceptance event $\mathcal A_a$ at nominal coverage $a$, put
\[
 e(a)=\PP_P(\mathcal A_a)-a,\qquad
 \|e\|_\eta=\sup_{a\in I_\eta}|e(a)|,\qquad I_\eta=[\eta,1-\eta].
\]
Thus $\|e\|_\eta$ is the coverage error $\Delta_{n,p}$ of Section~\ref{sec:intro} for the rule in question. In this section $e_1^+$ and $e_1^\pm$ refer to the two ordinary empirical rules, $e_2^+$ to one-sided level calibration and $e_E^\pm$ to two-sided prepivoting.

\sechead{Uniformity in the fixed-dimensional results}
In Sections~\ref{emp:one} and~\ref{emp:two} fix $p\ge1$ and $0<\eta<1/2$. The four upper bounds also hold at $\eta=1/2$. Assume positive marginal variances and $\kappa I_p\preceq R\preceq K I_p$ with $0<\kappa\le K$. As in Section~\ref{sec:pop-main}, $Y$ denotes the standardized row. Let $M_q(P)=\max_{j\le p}\E_P|Y_j|^q$. For the results requiring smoothness, let $J_d(Y)$ list each nonconstant monomial of total degree at most $d$ once, including mixed products. We use the joint Cram\'er condition
\begin{equation}\tag{$C_d$}\label{emp:cramer}
 \sup_{\|v\|_2\ge b}\left|\E_P\exp\{i v^\top J_d(Y)\}\right|\le\rho,
 \qquad b>0,\quad 0\le\rho<1 .
\end{equation}
In particular, $J_2$ contains the products $Y_jY_k$ used in estimating correlations. The projected condition \eqref{eq:jointC} of Section~\ref{sec:pop-main} concerns the coordinates and their squares. It does not by itself impose this full polynomial condition.

Each bound holds for every $n\ge1$ and uniformly over the indicated class of laws. The constant $C$ may depend on $p,\eta,\kappa,K$, the moment bound $M$ and, where applicable, $b,\rho$ for the stated degree. For a fixed law, positive definite $R$, a finite indicated moment and, where required, a limiting characteristic modulus strictly below one at infinity supply these constants. A density for $Y$ suffices for the latter condition. Indeed, along any divergent sequence of coefficient vectors, normalize and pass to a convergent subsequence. Some partial derivative of the limiting polynomial is nonzero almost everywhere. Approximate the density in $L^1$ by smooth compactly supported functions away from its zero set and integrate by parts on those supports.

\subsection{Coverage for the one-sided maximum}\label{emp:one}
The direct empirical test compares the observed maximum with its bootstrap quantile at the nominal level. We give the construction for both maxima here so that the effect of changing the acceptance region can be seen in Section~\ref{emp:two}.
\begin{algorithm}[Ordinary empirical bootstrap]\label{alg:es}
For a parent $x$, a target $s\in\{+,\pm\}$ and a trial level $0<b<1$, proceed as follows.
\begin{enumerate}
\item Draw $I_1,\ldots,I_n$ independently and uniformly from $[n]$. Set $x_i^*=x_{I_i}-\bar x$, using the same index for all coordinates, and compute $M^s(x^*)$.
\item Form $F_x^s(t)=\PP_*\{M^s(x^*)\le t\mid x\}$ and $c_b^s(x)=\inf\{t:F_x^s(t)\ge b\}$.
\item Accept at level $a$ if $M^s(\mathcal X)\le c_a^s(\mathcal X)$. The signed error is $e_1^s(a)$.
\end{enumerate}
\end{algorithm}

\begin{theorem}[Ordinary one-sided empirical coverage]\label{emp:oneordinary}
If $M_3(P)\le M$, then $\|e_1^+\|_\eta\le C n^{-1/2}$.
\end{theorem}

Thus Algorithm~\ref{alg:es} with $s=+$ is \emph{first-order accurate} at fixed $p$, even for atomic laws. For a fixed law, finite variances and positive definite $R$ already give consistency by the conditional central limit theorem. To obtain a rate, we bound the conditional normal approximation on regular samples by a constant times the standardized empirical third moment divided by $\sqrt n$. Averaging yields the stated bound without imposing a frequency condition on either the population or the empirical measure. This covers settings in which the expansion of Theorem~\ref{cor:two-fixed} is unavailable. Even when resampling reproduces the first skewness correction, fitting the correlation on the tested observations can leave an error of order $n^{-1/2}$. Following the calibration principle of \citet{Loh87} and the iteration method of \citet{HallMartin}, we estimate the acceptance probability of the direct rule as a function of its input level. Inverting this function gives a data-dependent level for the final quantile.
\begin{algorithm}[Double empirical bootstrap]\label{alg:ed}
\begin{enumerate}
\item From a parent $x$ draw $x^*$ as in Algorithm~\ref{alg:es}. For each outer array $x^*$ use fresh inner draws from $\widehat P_{x^*}$ to compute $c_b^+(x^*)$ at trial levels $b\in I_{\eta/2}$.
\item Set $K_x(b)=\PP_*\{M^+(x^*)\le c_b^+(x^*)\mid x\}$ and
\[
 b_a(x)=\inf\{b\in I_{\eta/2}:K_x(b)\ge a\},
\]
using $1-\eta/2$ for the empty set.
\item Accept if $M^+(\mathcal X)\le c_{b_a(\mathcal X)}^+(\mathcal X)$. The signed error is $e_2^+(a)$. Evaluate the quantile at the infimum even if the infimum is unattained.
\end{enumerate}
\end{algorithm}

\begin{theorem}[Double one-sided empirical coverage]\label{emp:onedouble}
If $M_4(P)\le M$ and $(C_3)$ holds, then $\|e_2^+\|_\eta\le C n^{-1}$.
\end{theorem}

Thus Algorithm~\ref{alg:ed} is \emph{second-order accurate} at fixed $p$. To see which error is removed, let $F_R$ be the Gaussian cdf of Section~\ref{sec:pop-main} and take $t$ such that $F_R(t\one)=a$. At $t\one$, set $H_{jk}=\partial_{jk}F_R$, $u_j=\sum_kH_{jk}$ and $f=\sum_j\partial_jF_R$. The order-$n^{-1/2}$ fitting term of the ordinary rule under these stronger hypotheses has coefficient
\begin{equation}\label{emp:B}
 B(P,a)=\frac{1}{2f}\E_P\!\left[(u^\top Y)\sum_{j,k} H_{jk}
 \{Y_jY_k-R_{jk}(Y_j^2+Y_k^2)/2\}\right].
\end{equation}
The expression in braces is the influence function of a correlation entry. For $p=1$ it vanishes. Even when $R=I_2$, the off-diagonal terms involve $\E(Y_1^2Y_2)$ and $\E(Y_1Y_2^2)$. The distinction between marginal and joint skewness in Section~\ref{sec:pop-upper} therefore matters for coverage as well. The outer calibration estimates the same displacement at the empirical parent. Inverting $K_x$ compensates for it, giving the improvement over Theorem~\ref{emp:oneordinary}.

\subsection{Coverage for the two-sided maximum}\label{emp:two}
The event $M^\pm(x)\le t$ is a central cube. Integrating the odd first correction of Section~\ref{sec:pop-upper} over this cube gives zero. For a fitted critical value one must also account for the movement of the faces. The next result gives the unconditional coverage bound after that calculation.
\begin{theorem}[Ordinary two-sided empirical coverage]\label{emp:twoordinary}
Use Algorithm~\ref{alg:es} with $s=\pm$. If $M_4(P)\le M$ and $(C_2)$ holds, then $\|e_1^\pm\|_\eta\le Cn^{-1}$.
\end{theorem}

Algorithm~\ref{alg:es} with $s=\pm$ is therefore \emph{second-order accurate}. It reaches the rate of Theorem~\ref{emp:onedouble} with a single resampling level and a degree-two condition, even for skewed populations. For $p>1$ the fitted correlation can still affect coverage at order $n^{-1}$. To estimate this remaining error we use the prepivoting method of \citet{Beran,Beran88}. Evaluating a continuous cdf at a draw from that cdf gives a uniform rank. Here each sample supplies its own fitted cdf, and the outer bootstrap estimates how far the corresponding rank departs from uniformity.
\begin{algorithm}[Prepivoting empirical bootstrap]\label{alg:ep}
\begin{enumerate}
\item For a parent $x$ define $H_E(x)=F_x^\pm(M^\pm(x))$. Compute $H_E(\mathcal X)$.
\item For each outer array $x^*$, use its own centered inner draws $x^{**}$ to compute
$H_E(x^*)=\PP_*\{M^\pm(x^{**})\le M^\pm(x^*)\mid x^*\}$.
\item Let $b_a^E(x)=\inf\{u:\PP_*(H_E(x^*)\le u\mid x)\ge a\}$. Accept if
$H_E(\mathcal X)\le b_a^E(\mathcal X)$. The signed error is $e_E^\pm(a)$.
\end{enumerate}
\end{algorithm}

All ranks $H_E$ include ties. With the lower quantile convention, the acceptance event is equivalently
\[
 \PP_*\{H_E(\mathcal X^*)<H_E(\mathcal X)\mid\mathcal X\}<a .
\]
The strict comparison here is important for Theorem~\ref{emp:dim}.

\begin{theorem}[Two-sided coverage by empirical prepivoting]\label{emp:prepivot}
If $M_6(P)\le M$ and $(C_4)$ holds, then
\[
 \|e_E^\pm\|_\eta
 =\sup_{a\in I_\eta}\left|\PP_P\{H_E(\mathcal X)\le b_a^E(\mathcal X)\}-a\right|
 \le C n^{-2}.
\]
\end{theorem}

Algorithm~\ref{alg:ep} is therefore \emph{fourth-order accurate} at fixed $p$. In Theorem~\ref{cor:manyfixed}, six moments allow an order-$n^{-2}$ remainder in the population expansion. Here both the rank and its cutoff depend on fitted laws. In the proof of Theorem~\ref{emp:prepivot}, the inner remainder is controlled by $Cn^{-2}$ times one plus the empirical sixth moment. Its dependence on the moment allows the bound to be averaged through the two levels of resampling. \citet{HallSym} obtained $O(n^{-2})$ coverage error for symmetric scalar percentile-$t$ intervals under his regularity conditions. The symmetry is that of the interval about the estimate and permits skewed observations. For $p=1$ the Gaussian absolute quantile is independent of scale, and the direct two-sided rule is already fourth-order accurate under six moments and $(C_4)$, as explained in Section~\ref{emp:proof}. For general fixed $p$, Theorem~\ref{emp:prepivot} recovers this order while estimating the correlation of all coordinates. \citet{DCL25} obtain a related refinement for symmetric intervals in penalized regression. Their inference concerns relevant regression parameters under selection assumptions. The maximum here includes every coordinate, so their growing regression dimension does not supply a growing-$p$ bound for this rank.


\subsection{Sharpness of the rates}\label{emp:sharp}
The upper bounds use different moments. To compare them on the same footing, we vary the moment for one family of scalar laws. As in Section~\ref{sec:pop-sharp}, an observation of size comparable to $\sqrt n$ can change a probability by a fixed amount when it occurs. Here the event that must change is acceptance after the data have also determined the critical value.

\begin{proposition}[Sharpness in fixed dimension]\label{emp:momlow}
Fix $q>2$ and $0<\eta<1/2$. Let $\mathcal P_q$ consist of the laws of
\[
 Y=\frac{G+A\xi J}{\sqrt{1+rA^2}},\qquad
 A\ge1,\quad 0\le r\le\tfrac12,\quad rA^q\le1,
\]
where $G\sim N(0,1)$, $\xi$ is a fair sign and $J\sim\mathrm{Bernoulli}(r)$ are independent.
There exist $M,b,c>0$ and $N$ such that these smooth symmetric laws have mean zero, variance one, $M_q(P)\le M$ and $(C_d)$ with common $b$ and $\rho=3/4$ for $d=2,3,4$. For every $n\ge N$ and each signed error $e\in\{e_1^+,e_2^+,e_1^\pm,e_E^\pm\}$,
\[
 \sup_{P\in\mathcal P_q}\ \sup_{a\in I_\eta}|e_P(a)|
 \ \ge\ c\,n^{1-q/2},
\]
where $e_P$ denotes that error under $P$.
\end{proposition}

At $q=3$ the lower bound matches Theorem~\ref{emp:oneordinary}. At $q=4$ it matches both Theorems~\ref{emp:onedouble} and~\ref{emp:twoordinary}. At $q=6$ it matches Theorem~\ref{emp:prepivot}. Thus all four rates are sharp over the respective moment classes, already at $p=1$. Lowering the moment below the indicated endpoint makes the ratio of this lower bound to the corresponding upper rate diverge. The supremum permits a different mixture at each $n$, although each individual mixture has moments of all orders. The proposition leaves open the optimal rate at a specified law or a prescribed $p>1$, as well as the weakest possible smoothness condition.

\Needspace{13\baselineskip}
\subsection{Failure in high dimension}\label{emp:high}
Can the fixed-dimensional rates be extended merely by allowing logarithmic factors in $p$? The following examples rule this out under marginal moment control alone. They also separate two questions. The Gaussian law can approximate the observed maximum accurately even when the empirical procedure has coverage close to one.

\begin{theorem}[Failure of the four empirical bootstrap rules]\label{emp:dim}
Fix $0<\eta<1/2$. In each construction below the entries are independent copies of the indicated variable. The Gaussian variables $G,Z$ are independent standard normals, $\xi$ is a fair sign, and all displayed random ingredients are independent.
\begin{enumerate}
\item[\textup{(i)}] For $p=\lceil n(\log n)^3\rceil$ and $n\ge3$, take
\[
 X=G+A\xi J,\qquad A=\sqrt n(\log n)^{5/8},\qquad J\sim\mathrm{Bernoulli}(A^{-4}).
\]
The standardized fourth moments are uniformly bounded. At each $n$, all positive exponential moments of $|X|$ exist.
\item[\textup{(ii)}] For $p=\lceil\exp(3(\log n)^2)\rceil$, take either
\[
 X=G+\xi e^Z\qquad\text{or}\qquad X=G+\xi\min(e^Z,2n^2).
\]
The first is a fixed smooth law with every polynomial moment and no positive exponential moment of $|X|$. The second has uniformly bounded moments of every fixed polynomial order and all positive exponential moments at each $n$.
\end{enumerate}
All three constructions are symmetric, have $R=I_p$ and satisfy \eqref{eq:jointC} uniformly. For each of the ordinary one-sided, double one-sided, ordinary two-sided and prepivoted two-sided acceptance events $\mathcal A_a$,
\begin{equation}\label{emp:failure}
 \inf_{a\in I_\eta}\PP\{\mathcal A_a\}\longrightarrow1,\qquad
 \sup_{a\in I_\eta}|\PP\{\mathcal A_a\}-a|\longrightarrow1-\eta .
\end{equation}
For the direct quantiles of either maximum the same limits hold at any measurable data-dependent level in $I_{\eta/2}$.
\end{theorem}

An empirical draw omits a fraction of rows close to $e^{-1}$. A large entry in an omitted row still affects the mean subtracted from every draw in that column. Its square is absent from the sum of resampled squares before centering. In (i) this discrepancy can push the outer maximum above $(\log n)^{9/16}$ while the observed maximum stays below it. In (ii) every row typically has a column where omitting that row forces a resampled root close to $\sqrt n$. Reading the outer quantile at any central level, including the calibrated level in Algorithm~\ref{alg:ed}, then gives overcoverage.

Algorithm~\ref{alg:ep} needs a different argument. A small $H_E(\mathcal X)$ alone is inconclusive because the outer ranks may also be small. In (i) a typical outer sample loses some marked rows. Its inner draw can retain every surviving mark more easily than the outer draw can retain all original marks. Section~\ref{emp:proofhigh} quantifies this difference and controls the contributions of the Gaussian entries. In (ii) only permutations contribute to $H_E(\mathcal X)$ with probability tending to one. This is the smallest possible empirical rank of any parent, so the inclusive acceptance rule necessarily accepts. Thus Theorem~\ref{emp:dim} is compatible with the fixed-$p$ guarantee in Theorem~\ref{emp:prepivot}.

Independence and symmetry remove the third-order correction in Theorem~\ref{thm:qbelow}\textup{(ii)}. At $q=4$ the uniform Gaussian error over hyper-rectangles is $O(\ell^2/n)$, hence $O((\log n)^2/n)$ in (i) and $O((\log n)^4/n)$ in (ii). Both errors vanish. The discrepancy in \eqref{emp:failure} arises when the sample is used to construct a critical value or a rank.

\citet[Theorem~3.3]{FHY07} allow $\log p=o(\sqrt n)$ for bootstrap calibration of individual Studentized tests in their simultaneous testing problem under a uniform bound on the standardized errors. \citet{DHJ11} study the tail accuracy of Student's $t$ and its bootstrap in high-dimensional testing. Algorithms~\ref{alg:es}--\ref{alg:ep} use a single resampled array for all coordinates and calibrate a joint maximum or its rank. In Theorem~\ref{emp:dim}, both dimension sequences lie within that logarithmic range, but the entries lack a uniform almost-sure bound. Control of a marginal tail and control of the fitted joint cutoff are separate questions.

The corresponding results for linear sums use information about tails across the coordinates \citep{CCK,Deng,CCKo}. In (i), $\|Y_j\|_{\psi_1}\asymp A/\log A\asymp\sqrt n(\log n)^{-3/8}$. The subexponential envelope $B_n$ in \citet[Proposition~4.3]{CCK} therefore gives $B_n^2\log^7(pn)/n\gtrsim(\log n)^{25/4}$. The row-maximum fourth moment is at least $cp$, and the largest centered sample entry exceeds $cA$ with probability tending to one. Section~\ref{emp:proofhigh} checks the corresponding terms in \citet[Theorem~1]{Deng} and \citet[Theorem~3.2]{CCKo} and explains when uniform control of the quadratic denominators permits a transfer from linear sums. Part~\textup{(ii)} shows why having all fixed marginal polynomial moments still leaves room for failure.


\Needspace{17\baselineskip}
\begin{remark}[Computational cost and coverage error]\label{emp:cost}
Table~\ref{tab:empcost} gives serial work for one target and one level on dense arrays with $B$ outer replications and $K_{\rm in}$ inner replications per outer draw. The coverage bounds use exact conditional probabilities. They exclude Monte Carlo error.
\begin{center}\begin{minipage}{\linewidth}\centering\refstepcounter{methodtable}\label{tab:empcost}\small
\textsc{Table \themethodtable.} Empirical coverage and resampling work.\par\smallskip
\begin{tabularx}{\linewidth}{@{}c >{\raggedright\arraybackslash}X l l l@{}}\toprule
Algorithm & Procedure and target & Moment and gap & Fixed-$p$ error & Work\\\midrule
\ref{alg:es} & Direct, one-sided & $3$ & $O(n^{-1/2})$ & $O(npB)$\\
\ref{alg:ed} & Level calibration, one-sided & $4$, $(C_3)$ & $O(n^{-1})$ & $O(npB(1+K_{\rm in}))$\\
\ref{alg:es} & Direct, absolute & $4$, $(C_2)$ & $O(n^{-1})$ & $O(npB)$\\
\ref{alg:ep} & Prepivot, absolute & $6$, $(C_4)$ & $O(n^{-2})$ & $O(npB(1+K_{\rm in}))$\\\bottomrule
\end{tabularx}\end{minipage}\end{center}

One maximum costs $O(np)$ operations. For Algorithm~\ref{alg:ed}, store the inner count strictly below each outer maximum to invert the calibration function without repeating the simulations. For Algorithm~\ref{alg:ep}, include ties in the inner count and reuse the outer draws to estimate the observed rank. A single quantile can be selected in linear time. Section~\ref{wild:practice} discusses the effect of simulation on coverage.
\end{remark}
The limits in \eqref{emp:failure} persist with exact conditional probabilities. We next change how an extreme observation enters the resampled sum and its scale.

\section{Wild bootstrap}\label{sec:wild}

The wild bootstrap assigns a common random weight to all coordinates of a row \citep{Wu86,Liu88,Mammen}. An exceptional entry then contributes to the numerator through its weight and to the quadratic denominator through the square of that weight. This feature is particularly useful on the arrays in Theorem~\ref{emp:dim}. There $D^3/n\to0$, and the direct one-sided test below has vanishing coverage error even as the empirical acceptance probabilities tend to one. For linear sums, high-dimensional comparisons \citep{CCK,Deng,CCKK} and coverage expansions \citep{Koike} explain the roles of covariance estimation and third-moment matching. With self-normalization the scale changes on each draw as well. For the one-sided maximum we can estimate the effect of fitting the cutoff by calibrating the input level. For the absolute maximum the symmetry of the acceptance region removes the first odd correction and allows a further refinement on a probability scale.

Throughout this section the rows are i.i.d., centered under the null and have positive marginal variances. We use $Y$, $R$, $M_q(P)$, $D=\log(enp)$ and $I_\eta=[\eta,1-\eta]$ as in Sections~\ref{sec:pop-main} and~\ref{sec:emp}, with $0<\eta<1/2$. All procedures are invariant under positive rescaling of individual columns. We can therefore work with standardized rows. Write $M^+(x)$ and $M^\pm(x)$ for the one-sided and absolute maxima of Section~\ref{sec:emp}. Here $e_k^s(a)$ denotes the signed \emph{wild} coverage error, with $s\in\{+,\pm\}$ and $k=1,2$ the number of nested levels. We continue to write $\|e\|_\eta=\sup_{a\in I_\eta}|e(a)|$. The probabilities defining the error average over the data used to fit the cutoff. The conditional quantiles themselves are exact.

\subsection{Coverage for the one-sided maximum}\label{wild:single}
For the first result assume
\begin{equation}\label{wild:class}
 M_4(P)\le M,\qquad \kappa I_p\preceq R\preceq K I_p,\qquad 0<\kappa\le K.
\end{equation}
Let $W$ be independent of the rows and satisfy
\begin{equation}\label{wild:base}
 \E W=0,\qquad \E W^2=1,\qquad |W|\le B_W\quad\text{almost surely}.
\end{equation}
This includes Rademacher weights. For the higher-order ordinary rules we fix a weight distribution satisfying
\begin{equation}\tag{M}\label{wild:match}
 \eqref{wild:base},\qquad \E W^3=1,\qquad W\text{ has a Lebesgue density}.
\end{equation}
One choice is
\begin{equation}\label{wild:weights}
 W=4U_0-1,\qquad U_0\sim\mathrm{Beta}(1/2,3/2).
\end{equation}
For a centered residual vector $v$, $\E[(Wv)^{\otimes 3}]=v^{\otimes 3}$ under \eqref{wild:match}. Thus the third-order terms of the fitted sum retain the empirical third moments, including mixed moments.

\begin{algorithm}[Ordinary wild bootstrap]\label{alg:ws}
For a parent $x$, a target $s\in\{+,\pm\}$ and a trial level $0<b<1$, proceed as follows.
\begin{enumerate}
\item Draw independent copies $W_i$ of $W$ and form $x_i^*=W_i(x_i-\bar x)$. Compute $M^s(x^*)$ from the components
\[
 T_j(x^*)=\frac{\sum_i W_i(x_{ij}-\bar x_j)}
                  {\{\sum_i W_i^2(x_{ij}-\bar x_j)^2\}^{1/2}} ,
\]
assigning zero to a component with zero denominator.
\item Let $c_{b,W}^s(x)=\inf\{t:\PP_W(M^s(x^*)\le t\mid x)\ge b\}$.
\item Accept at level $a$ when $M^s(\mathcal X)\le c_{a,W}^s(\mathcal X)$.
\end{enumerate}
\end{algorithm}

For $s=+$ abbreviate $c_{a,W}^+(\mathcal X)$ to $c_a^*$. Thus
\begin{equation}\label{wild:single-definition}
 e_1^+(a)=\PP_P\{M_n\le c_a^*\}-a .
\end{equation}

\begin{theorem}[One-sided coverage of the ordinary wild bootstrap]\label{wild:th-single}
Under \eqref{wild:class} and \eqref{wild:base}, for all $n,p\ge1$,
\begin{equation}\label{wild:single-rate}
 \|e_1^+\|_\eta\le C\min\{1,D^{3/2}/\sqrt n\},
 \qquad C=C(M,\kappa,K,B_W,\eta).
\end{equation}
\end{theorem}

The bound is uniform over the stated classes of data and weight distributions. Both may have atoms and neither requires a Cram\'er condition. At fixed $p$, \eqref{wild:single-rate} reduces to $O(\log^{3/2}(en)/\sqrt n)$, so Algorithm~\ref{alg:ws} with $s=+$ is \emph{first-order accurate}. The empirical rule in Theorem~\ref{emp:oneordinary} attains the pure $n^{-1/2}$ rate with a third moment at fixed $p$. The wild bound extends to growing dimension and gives consistency whenever $\log p=o(n^{1/3})$, including both sequences in Theorem~\ref{emp:dim}. Section~\ref{proof:aux} explains how an atom at the median can prevent improvement in the power of $n$. The one-sided population expansion in Section~\ref{sec:pop-main} contains a skewness term. Even with matching weights the estimated correlation and the tested maximum depend on the same rows. A second fit estimates how the first cutoff changes when its parent changes. As in Algorithm~\ref{alg:ed}, we invert the resulting coverage curve.

\begin{algorithm}[Double wild bootstrap]\label{alg:wd}
For $s\in\{+,\pm\}$ use the same fixed weight law at both levels.
\begin{enumerate}
\item Draw $\mathcal X^*$ as in Algorithm~\ref{alg:ws}. Given $\mathcal X^*$, form $X_i^{**}=V_i(X_i^*-\bar X^*)$ with fresh independent copies $V_i$ of $W$. Recompute all denominators and obtain $c_{b,W}^s(\mathcal X^*)$ from the inner maxima.
\item Set
\[
 K_{\mathcal X,W}^s(b)=\PP_W\{M^s(\mathcal X^*)\le c_{b,W}^s(\mathcal X^*)\mid\mathcal X\},
 \qquad b_{a,W}^s=\inf\{b\in I_{\eta/2}:K_{\mathcal X,W}^s(b)\ge a\}.
\]
Use $1-\eta/2$ if the set is empty.
\item Accept when $M^s(\mathcal X)\le c_{b_{a,W}^s,W}^s(\mathcal X)$.
\end{enumerate}
\end{algorithm}

For the next two results let $\mathcal H(m)$ denote the data assumptions below with fixed parameters $M,\kappa,K,b_{\rm C},\rho$.
\begin{equation}\label{wild:higher}
 \eqref{wild:class}\quad\text{and}\quad
 \eqref{eq:jointC}\ \text{for every }J\subseteq[p]\text{ with }1\le |J|\le\min(p,m).
\end{equation}
The characteristic function here is that of the selected coordinates and their centered squares, as in Section~\ref{sec:pop-main}. A common bound on the separate coordinate pairs does not suffice for this hypothesis.

\begin{theorem}[One-sided coverage by double wild bootstrap]\label{wild:th-double}
Fix a multiplier law satisfying \eqref{wild:match}. Under $\mathcal H(\lceil5\log(en)\rceil)$, Algorithm~\ref{alg:wd} with $s=+$ satisfies, for all $n,p\ge1$,
\begin{equation}\label{wild:double-rate}
 \|e_2^+\|_\eta\le C D^3/n .
\end{equation}
The constant may depend on $\eta$, the parameters of \eqref{wild:higher} and the weight law.
\end{theorem}

Double one-sided calibration squares the nontrivial term in \eqref{wild:single-rate}. At fixed $p$, Algorithm~\ref{alg:wd} with $s=+$ is \emph{second-order accurate}, since \eqref{wild:double-rate} reduces to $O(\log^3(en)/n)$. In growing dimension it is $o(n^{-1/2})$ for $D=o(n^{1/6})$. The empirical counterpart in Theorem~\ref{emp:onedouble} attains $O(n^{-1})$ at fixed $p$ under the full degree-three condition. For linear maxima, \citet{Koike} studies double wild calibration using subexponential tails and Stein kernels. Here the second fit must also reproduce the effect of the random scales. The projected condition in \eqref{wild:higher} and a fourth marginal moment enter at this step.

\subsection{Coverage for the two-sided maximum}\label{wild:abs}

For a deterministic cube $[-t,t]^p$, changing all signs leaves membership unchanged. Consequently the first odd correction in the expansion of Section~\ref{sec:pop-main} integrates to zero. The same cancellation underlies Theorem~\ref{emp:twoordinary}. For a fitted cube the two opposite faces must be compared using the same realized scale and the same fitted correlation. The following result controls that additional displacement.

\begin{theorem}[Two-sided coverage of the ordinary wild bootstrap]\label{thm:abs}
Fix a multiplier law satisfying \eqref{wild:match}. There are constants $C,S>0$, depending only on $\eta$, the parameters of \eqref{wild:higher} and the multiplier law, such that for every $n,p\ge1$ and every row law satisfying $\mathcal H(\lceil S\log(en)\rceil)$,
\[
 \|e_1^\pm\|_\eta\le C D^3/n .
\]
\end{theorem}

For the absolute maximum a single wild fit now gives the same bound as two nested fits for the upper maximum in Theorem~\ref{wild:th-double}. Thus Algorithm~\ref{alg:ws} with $s=\pm$ is \emph{second-order accurate} at fixed $p$. To improve on this rate we return to the idea of prepivoting \citep{Beran,Beran88}. Theorem~\ref{emp:prepivot} uses an empirical probability to transform the observed maximum. For wild resampling we use the Gaussian probability of a cube with fitted correlation. Given rows $x$ about the hypothesized mean, put
\[
 \widehat C(x)=n^{-1}\sum_i x_ix_i^\top,\qquad
 G_S(t)=\PP\{\|N(0,R(S))\|_\infty\le t\},\qquad
 H(x)=G_{\widehat C(x)}(M^\pm(x)),
\]
where $R(S)=\diag(S)^{-1/2}S\diag(S)^{-1/2}$ if all diagonal entries are positive, and $R(S)=I_p$ otherwise. The Gaussian probability is defined even for singular $S$. In particular no inverse of the full scatter matrix is required.

One might try the ordinary double wild bootstrap for the absolute maximum. Algorithm~\ref{alg:wd} uses the same multiplier law at both levels to recalibrate the input probability. Here the odd correction has already canceled, and \eqref{hdf:actual} shows that the next correction to the fitted rank distribution has the form $h+(r-1)g$, where $r$ is the fourth multiplier moment. The observed rank requires the common term $h$. A single value of $r$ leaves the two contributions mixed. Two parallel fits on the same rows with different fourth moments allow us to eliminate $g$ explicitly. Proposition~\ref{wild:momlow} gives a common lower bound for both procedures. It explains the need for stronger moment control to improve uniformly on $n^{-1}$, while leaving open whether ordinary double calibration can attain the two-run rate.

\begin{algorithm}[Two-run wild bootstrap of the two-sided maximum]\label{alg:wt}
Use $W_1$ from \eqref{wild:weights}. Put $d=\sqrt6$ and take $W_2$ with density
\[
 f_2(w)=\frac{d+2}{2d^2}\ind_{\{1-d<w\le1\}}
       +\frac{d-2}{2d^2}\ind_{\{1<w\le1+d\}}.
\]
Both laws satisfy \eqref{wild:match}. Their fourth moments are $r_1=3$ and $r_2=21/5$.
\begin{enumerate}
\item Compute $H_n=H(\mathcal X)$ from the rows about the hypothesized mean.
\item In run $l=1,2$, draw independent copies $W_{li}$ of $W_l$ and form $X_i^{*(l)}=W_{li}X_i$. Recompute the scatter, the self-normalized maximum and its Gaussian rank. Let
\[
 b_{l,a}=\inf\{t:\PP_{W_l}(H(\mathcal X^{*(l)})\le t\mid\mathcal X)\ge a\}.
\]
\item Set $b_a=(8b_{1,a}-5b_{2,a})/3$ and accept if $H_n\le b_a$. The comparison applies even if $b_a$ falls outside $[0,1]$.
\end{enumerate}
\end{algorithm}

Both runs use the same original rows. For a test of $\theta_0$ these rows are the observations minus $\theta_0$, with no further subtraction of the sample mean. Each run requires just one level of resampling. Write $e_{\rm two}^\pm(a)=\PP_P(H_n\le b_a)-a$.

\begin{theorem}[Two-run coverage of the two-run wild bootstrap]\label{hw:simple}
Assume $M_6(P)\le M$, $\kappa I_p\preceq R\preceq K I_p$ and the joint condition \eqref{emp:cramer} with $d=4$ and fixed $b,\rho$. There exists $C=C(\eta,M,\kappa,K,b,\rho)>0$ such that for every $n,p\ge1$ and every such row law, Algorithm~\ref{alg:wt} satisfies
\begin{equation}\label{hw:growing}
 \|e_{\rm two}^\pm\|_\eta
 \le C\left(\frac{D^3}{n}\right)^2=C\frac{D^6}{n^2}.
\end{equation}
\end{theorem}

The two coefficients in Algorithm~\ref{alg:wt} sum to one, so they preserve the common part of the leading correction. The multiplier-dependent part cancels because
\[
 \frac83(r_1-1)-\frac53(r_2-1)=0.
\]
The combined quantile thus reproduces the correction required by the observed rank. Both quantiles and the observed statistic depend on the same sample, even in one dimension. Section~\ref{hw:proofsimple} controls the probability that the remaining displacement of this random boundary changes the decision.
The rate in \eqref{hw:growing} is the square of the bound in Theorem~\ref{thm:abs}. It tends to zero for $\log p=o(n^{1/3})$ and is $o(n^{-1})$ for $D=o(n^{1/6})$. At fixed $p$ the bound reduces to $O(\log^6(en)/n^2)$, giving \emph{fourth-order accuracy up to logarithmic factors}. When the row law is also fixed, Section~\ref{hw:fixed} improves this to $O_{p,P,\eta}(\log^3(en)/n^2)$. The empirical prepivot in Theorem~\ref{emp:prepivot} gives the pure $O(n^{-2})$ rate at fixed dimension.

The scope of the dimension-uniform result depends on $(C_4)$. This condition applies jointly to \emph{all} distinct monomials through degree four, including mixed products. For independent standardized coordinates with bounded fourth moments, the polynomial
$Y_1(1-\sum_{j=2}^pY_j^2/(p-1))$ tends to zero in $L^2$ although its coefficient norm is at least one. Such arrays cannot satisfy this uniform gap. A common random scale can change this conclusion. Section~\ref{hw:examples} verifies the condition for a Gaussian vector multiplied by an independent uniform scale and then standardized. This distinction prevents applying \eqref{hw:growing} indiscriminately to the examples in Theorem~\ref{emp:dim}.

\subsection{Sharpness of the rates at fixed dimension}\label{wild:high}
\begin{proposition}[A common scalar lower bound for five wild rules]\label{wild:momlow}
Fix $3\le q\le6$, $0<\eta<1/2$ and a multiplier law satisfying \eqref{wild:match} for the ordinary rules. Let $\mathcal P_q$ be the class of laws of
\[
 X=G+A\xi J,\qquad
 A\ge1,\quad J\sim\mathrm{Bernoulli}(\pi),\quad
 0\le\pi\le1/2,\quad \pi A^q\le1,
\]
where $G$ is standard normal, $\xi$ is a fair sign and all three random variables are independent. This symmetric class has uniformly bounded standardized $q$th moments and uniform gaps $(C_d)$ for $d=2,3,4$. There is a common $c>0$ such that for all sufficiently large $n$, each of the one- and two-sided versions of Algorithms~\ref{alg:ws} and \ref{alg:wd}, and the two-run rule in Algorithm~\ref{alg:wt}, satisfies at $p=1$
\begin{equation}\label{wild:lower}
 \sup_{P\in\mathcal P_q}\sup_{a\in I_\eta}
 |\PP_P(\mathcal A_a)-a|\ge c n^{1-q/2}.
\end{equation}
\end{proposition}
Already at $p=1$, Proposition~\ref{wild:momlow} gives $c/n$ for the double one-sided and single two-sided rules at $q=4$, and $c/n^2$ for the two-run rule at $q=6$. Thus the powers of $n$ in Theorems~\ref{wild:th-double}--\ref{hw:simple} are sharp up to logarithms for uniform bounds. Lowering the moment order worsens the corresponding power of $n$, as in Proposition~\ref{emp:momlow}. The extremal law and level may vary with $n$ and the rule. The optimal dependence on growing $p$ remains open. For the single one-sided rule, Section~\ref{proof:aux} gives a root-$n$ lower bound using fair signs.

%

\subsection{Failure of second order accuracy by wild bootstrap with Gaussian multipliers}
Here we study the coverage accuracy of the ordinary and double wild bootstrap of the one-sided maximum when the multipliers are standard Gaussian. We fix one distribution with moments of all orders. For $p=1$, put $v_i=X_i-\bar X$. Let $g_i$ be i.i.d.\ standard normals independent of the data. The Gaussian wild root of Algorithm~\ref{alg:ws} and the multiplier root of \citet[Section~3]{CCrect} are, respectively,
\[
 T^{*,G}=\frac{\sum_i g_i v_i}{(\sum_i g_i^2v_i^2)^{1/2}},
 \qquad
 T^{*,\mathrm{CC}}=\frac{\sum_i g_i v_i}{(\sum_i v_i^2)^{1/2}} .
\]
Write $e_{1,G}^+,e_{2,G}^+$ for the one-sided errors in Algorithms~\ref{alg:ws} and~\ref{alg:wd} with Gaussian weights at each fit. For the fixed denominator, write $c_a^{*,\mathrm{CC}}$ for the conditional lower $a$-quantile of $T^{*,\mathrm{CC}}$ and $e_{\mathrm{CC}}^+(a)=\PP\{T_{n1}\le c_a^{*,\mathrm{CC}}\}-a$.

\Needspace{10\baselineskip}
\begin{proposition}[Failure of second-order accuracy with Gaussian multipliers]\label{wild:gaussian}
Let $p=1$ and $X_i=1-E_i$, where the $E_i$ are independent $\mathrm{Exp}(1)$ variables. Fix $0<\eta<1/2$.

\smallskip\noindent\textup{(i) Common median error.}
At $a=1/2$ the single and double Gaussian wild rules and the fixed-denominator rule have identical acceptance events. For each $e\in\{e_{1,G}^+,e_{2,G}^+,e_{\mathrm{CC}}^+\}$,
\begin{equation}\label{wild:gamma}
 \lim_{n\to\infty}\sqrt n\,|e(1/2)|
 =\frac{1}{3\sqrt{2\pi}}>0 .
\end{equation}
In fact $e(1/2)\le -e^{-5}/(6\sqrt n)$ for every $n\ge4$.

\smallskip\noindent\textup{(ii) Fixed denominator at any fixed level.}
For every fixed nominal rejection probability $0<\alpha<1$, let $z_\alpha=\Phi^{-1}(1-\alpha)$. Then
\begin{equation}\label{wild:cc-limit}
 \lim_{n\to\infty}\sqrt n\,
 \big[\PP\{T_{n1}>c_{1-\alpha}^{*,\mathrm{CC}}\}-\alpha\big]
 =\frac{(1+2z_\alpha^2)\phi(z_\alpha)}{3}>0 .
\end{equation}
The same limit holds for $\sqrt n\,|e_{\mathrm{CC}}^+(1-\alpha)|$.
\end{proposition}

Since $1/2\in I_\eta$, \eqref{wild:gamma} rules out second-order accuracy for all three procedures. The data have third moment $-2$, while $\E g_i^3=0$. Reversing the Gaussian weights changes the numerator's sign and preserves either denominator. The fitted medians are therefore zero, even after refitting, although the observed sum is positive with probability greater than $1/2$. On the same law, the weights in \eqref{wild:weights} satisfy $\E W^3=1$ and preserve the empirical third moments. Theorem~\ref{wild:th-double} then gives $\|e_2^+\|_\eta=O(\log^3(en)/n)=o(n^{-1/2})$. Under its assumptions the improvement holds uniformly for $D=o(n^{1/6})$. 

This example also illustrates the distinction between relative size validity and a coverage refinement. Under their assumptions, \citet[Theorem~3.4]{CCrect} obtain rejection probability $\alpha\{1+o(1)\}$ for $0<\alpha\le1/4$, allowing $\alpha$ to decrease with $n$. Our example satisfies their sub-Weibull condition with exponent one. The median lies outside this range, but \eqref{wild:cc-limit} holds at every fixed level within it. Dividing the excess rejection probability by a fixed $\alpha$ gives a quantity tending to zero even though the absolute error has order $n^{-1/2}$.

\Needspace{12\baselineskip}

\begin{remark}[Computation cost and choice of calibration]\label{wild:cost}
For one candidate mean, let $B$ count outer draws and $K_0$ the inner draws per outer sample. Ordinary empirical and wild methods have the same leading cost for computing maxima. For the two-run rule, $J=1+B_1+B_2$ counts the observed and simulated arrays, and $G_p$ is the cost of a Gaussian cube probability after matrix factorization.

\par\smallskip
\refstepcounter{methodtable}\label{tab:wildcost}
\noindent\textsc{Table \themethodtable.} Wild bootstrap error and computational cost.\par\smallskip
\noindent\begin{tabularx}{\linewidth}{@{}Xll@{}}\toprule
Procedure & Exact coverage error & Work\\\midrule
Single, one-sided & $O(\min\{1,D^{3/2}/\sqrt n\})$ & $O(npB)$\\
Double, one-sided & $O(D^3/n)$ & $O(npB(1+K_0))$\\
Single, two-sided & $O(D^3/n)$ & $O(npB)$\\
Two-run, two-sided & $O(D^6/n^2)$ & $O(J(np^2+p^3+G_p))$\\\bottomrule
\end{tabularx}\par\smallskip
Each bound assumes exact conditional probabilities under the corresponding theorem. At fixed $p$ the empirical procedures avoid Gaussian integration and logarithmic losses. For growing $p$ the two-run rule improves on the direct two-sided bound under stronger assumptions, at the cost of evaluating Gaussian probabilities and refitting for each candidate mean. Section~\ref{wild:practice} discusses numerical error.

\end{remark}

\section{Comparison of empirical and wild bootstrap rules}\label{sec:empwild}

\subsection{Calibration targets and orders of accuracy}

A test against positive departures uses $M^+$, while a simultaneous band with two endpoints in each coordinate uses $M^\pm$. Once the target is fixed, a direct rule takes the conditional $a$-quantile of the maximum. A nested rule first estimates how often the direct test accepts at a trial level $b$ and chooses $b$ to make that probability close to $a$. In either case the final comparison is on the scale of the maximum. A rank procedure instead transforms each maximum to a probability computed from its own sample. Empirical prepivoting uses a resampling distribution for this transformation, and two-run wild calibration uses a fitted Gaussian cube probability. Table~\ref{tab:empwild} compares the resulting coverage guarantees.

\begin{table}[ht]\centering\small
\caption{Coverage error under the assumptions of each theorem. The final column gives the order after fixing $p$. A superscript $*$ indicates accuracy up to logarithmic factors in $n$. Here $D=\log(enp)$.}\label{tab:empwild}
\setlength{\tabcolsep}{5pt}
\renewcommand{\arraystretch}{1.17}
\begin{tabularx}{\linewidth}{@{}>{\raggedright\arraybackslash}Xcccc@{}}
\toprule
Procedure and target & Algorithm & Theorem & Error bound & Order\\
\midrule
\multicolumn{5}{@{}l}{\emph{Empirical bootstrap, fixed dimension}}\\
Direct, one-sided & \ref{alg:es} & \ref{emp:oneordinary} & $O(n^{-1/2})$ & 1st\\
Double, one-sided & \ref{alg:ed} & \ref{emp:onedouble} & $O(n^{-1})$ & 2nd\\
Direct, absolute & \ref{alg:es} & \ref{emp:twoordinary} & $O(n^{-1})$ & 2nd\\
Prepivot, absolute & \ref{alg:ep} & \ref{emp:prepivot} & $O(n^{-2})$ & 4th\\
\midrule
\multicolumn{5}{@{}l}{\emph{Wild bootstrap, uniform in dimension}}\\
Direct, one-sided & \ref{alg:ws} & \ref{wild:th-single} & $O(\min\{1,D^{3/2}/\sqrt n\})$ & 1st$^*$\\
Double, one-sided & \ref{alg:wd} & \ref{wild:th-double} & $O(D^3/n)$ & 2nd$^*$\\
Direct, absolute & \ref{alg:ws} & \ref{thm:abs} & $O(D^3/n)$ & 2nd$^*$\\
Two-run, absolute & \ref{alg:wt} & \ref{hw:simple} & $O(D^6/n^2)$ & 4th$^*$\\
\bottomrule
\end{tabularx}
\end{table}

Both resampling laws show the same progression in the powers of $n$. For a one-sided maximum it takes a second fit to obtain the power $n^{-1}$ under the stated conditions. For an absolute maximum, reflection gives this power with one fit, and calibrating a rank improves it to $n^{-2}$. The wild bounds retain powers of $D=\log n+\log(ep)$, which still grows when $p$ is fixed. For instance, the fourth-order entry for Algorithm~\ref{alg:wt} carries the factor $\log^6(en)$ at fixed dimension. For growing $p$ the error column gives the relevant comparison.

The lower bounds in Propositions~\ref{emp:momlow} and~\ref{wild:momlow} concern a supremum over laws. A particular law or dimension can permit a faster rate. At $p=1$ the Gaussian reference probability $G_S(t)=2\Phi(t)-1$ for $t\ge0$ is independent of the fitted variance. With six moments and $(C_4)$, even the direct two-sided empirical rule then attains fourth order. Section~\ref{emp:proof} gives the calculation, related to the symmetric percentile-$t$ result of \citet{HallSym}. In higher dimensions, estimating correlations can move a cube probability at order $n^{-1}$. For the upper maximum, skewness can affect coverage even in one dimension, as Proposition~\ref{wild:gaussian} shows.

\Needspace{12\baselineskip}
\subsection{Why high dimension separates the two resampling laws}\label{sec:empwild-dimension}

Return to the column $(-A,0,\ldots,0)^\top$ with $A>0$ and $n\ge2$. Its observed root is $-1$, regardless of $A$. The centered entries are $-(n-1)A/n$ and $n-1$ copies of $A/n$. If an empirical sample contains $k$ copies of the exceptional row, its root is
\[
 T^*(k)=\frac{n(1-k)}{\sqrt{k(n-1)^2+n-k}}.
\]
In particular $T^*(1)=0$, whereas $T^*(0)=\sqrt n$. The latter value occurs with probability $(1-1/n)^n\to e^{-1}$. The omitted row still contributes to the empirical mean subtracted from every draw. With all remaining entries equal, the normalized sum attains its largest possible value. Now consider wild resampling of the same column. For the centered draw in Algorithm~\ref{alg:ws}, write $s=\sum_{i=2}^n W_i$ and $v=\sum_{i=2}^n W_i^2$. When $v>0$, Cauchy--Schwarz gives
\[
 (T^*)^2=\frac{(-(n-1)W_1+s)^2}{(n-1)^2 W_1^2+v}
 \le 1+\frac{s^2}{v}.
\]
Apply the inequality to $(-(n-1)W_1,\sqrt v)$ and $(1,s/\sqrt v)$. If $v=0$, the absolute root is at most one, including the all-zero case. Since $s/\sqrt{n-1}=O_{\PP}(1)$ and $v/(n-1)\to1$ in probability, the wild root stays tight. The bound holds even when $W_1$ is close to zero. In particular, the comparison does not require a positive lower bound on $|W_1|$.

To pass from one column to a maximum, we need enough exceptional rows for a typical empirical sample to omit some of them. We also need the observed maximum to stay below the resulting cutoff. In Theorem~\ref{emp:dim}\textup{(i)} the expected number of marked entries is
\[
 npA^{-4}\sim(\log n)^{1/2},\qquad
 A=\sqrt n(\log n)^{5/8},\qquad p=\lceil n(\log n)^3\rceil .
\]
The expected count diverges even though the chance of a mark in any specified column tends to zero. The proof separates the observed and resampled maxima at $(\log n)^{9/16}$. Once the resampled maximum exceeds this threshold with conditional probability tending to one, every central lower quantile exceeds it. Changing the input level within $I_{\eta/2}$ cannot correct this effect.

For prepivoting, both sides of the comparison are ranks. In part~\textup{(i)}, the outer sample typically retains fewer marked rows than the original sample. This makes it easier for the inner draw to retain the surviving marks. In part~\textup{(ii)}, with probability tending to one, only permutations of the original rows contribute to the observed empirical rank. Every permutation of the $n$ row indices gives centered sums equal to zero. Thus every parent, including one with repeated rows, has rank at least $n!/n^n$. On this event $H_E(\mathcal X)=n!/n^n\le H_E(\mathcal X^*)$ for every outer draw. Algorithm~\ref{alg:ep} accepts because its comparison includes equality. Section~\ref{emp:proofhigh} proves the two rank comparisons.

The contrast between the two resampling laws is especially clear because the entries in both constructions are symmetric and independent. The Gaussian rectangle error is $O(\ell^2/n)$ by Theorem~\ref{thm:qbelow}\textup{(ii)}. It tends to zero, while all four empirical coverage errors tend to $1-\eta$. Theorem~\ref{wild:th-single} bounds the direct one-sided wild error by $O((\log n)^{3/2}/\sqrt n)$ in part~\textup{(i)} and $O((\log n)^3/\sqrt n)$ in part~\textup{(ii)}. This conclusion concerns the unconditional probability of the fitted acceptance event. Approximating the entire conditional distribution over all hyper-rectangles would be a different assertion.

\Needspace{8\baselineskip}
\subsection{Simulation accuracy}\label{wild:practice}

The theorems use exact conditional laws. Tables~\ref{tab:empcost} and~\ref{tab:wildcost} count operations for finite simulation budgets. To connect the two, consider the single one-sided wild test. Given the data, let $F^*$ be the cdf of a resampled maximum, $\widehat F_B$ the empirical cdf of $B$ independent draws and $\widehat c_a$ its lower $a$-quantile. At a single threshold the simulated cdf is an average of Bernoulli variables, to which the inequality of \citet{Hoeffding} applies. For the quantile comparison we need all thresholds at once. For $0<u<\eta/2$, the conditional Dvoretzky--Kiefer--Wolfowitz inequality \citep{Massart} gives
\[
 \PP\!\left(\sup_t|\widehat F_B(t)-F^*(t)|>u\,\middle|\,\mathcal X\right)
 \le 2e^{-2Bu^2}.
\]
On the complementary event, $c^*_{a-u}\le\widehat c_a\le c^*_{a+u}$ simultaneously for all $a\in I_\eta$. Indeed, below $c^*_{a-u}$ the simulated cdf is less than $a$, and at $c^*_{a+u}$ it is at least $a$. This brackets the simulated acceptance event between two events with exact cutoffs at deterministic levels in $I_{\eta/2}$, even when there are ties. Averaging over the sample and the simulation and applying Theorem~\ref{wild:th-single} at the two levels gives
\[
 \sup_{a\in I_\eta}|\PP(M_n\le\widehat c_a)-a|
 \le C_{M,\kappa,K,B_W,\eta/2}\min\{1,D^{3/2}/\sqrt n\}+u+2e^{-2Bu^2}.
\]

For a desired allowance $0<r<\eta$ in coverage probability, take $u=r/2$ and
\[
 B\ge \left\lceil 2r^{-2}\log(4/r)\right\rceil .
\]
Then the two simulation terms sum to at most $r$. This conservative budget expresses numerical and statistical error on the same scale. Increasing $B$ reduces the numerical error even on the examples of Theorem~\ref{emp:dim}, where the exact procedure itself overcovers.

How the simulation error propagates depends on the calibration. In a nested procedure each outer draw requires an inner estimate. A bound for a single conditional cdf does not control all inner decisions or the inversion of the estimated coverage curve. The two budgets should therefore be reported separately \citep{BoothHall,LeeYoung,ChangHall}. In Algorithm~\ref{alg:wt}, errors of at most $\delta_1$ and $\delta_2$ in the two rank quantiles change the combined cutoff by at most $(8\delta_1+5\delta_2)/3$. To translate this bound into coverage error, one also needs the probability that the observed rank is this close to the random cutoff. Numerical integration of the Gaussian cube probabilities adds a further error to both the fitted and observed ranks.

\Needspace{8\baselineskip}
\subsection{The Student \texorpdfstring{$t$}{t} statistic}\label{sec:student}

For $n\ge2$ let $s_j^2=(n-1)^{-1}\sum_i(X_{ij}-\bar X_j)^2$. For a nonconstant column, $\sum_i X_{ij}^2=(n-1)s_j^2+n\bar X_j^2$ gives the identity
\[
 \frac{\sqrt n\,\bar X_j}{s_j}=g_n(T_{nj}),\qquad
 g_n(t)=\frac{\sqrt{(n-1)/n}\,t}{\sqrt{1-t^2/n}},
 \quad |t|<\sqrt n .
\]
Set $g_n(\pm\sqrt n)=\pm\infty$. A nonzero constant column therefore gives the corresponding signed infinity. An all-zero column has root zero by convention and gives $g_n(0)=0$.

Since $g_n$ is strictly increasing and odd, it commutes with both maxima and preserves ties. Applying it to every draw carries each lower quantile to the corresponding quantile on the Student scale. This preserves the direct comparisons as well as the inner comparisons that determine a calibrated level. For example, let $c_a^{*,\pm}$ be the direct two-sided cutoff in Algorithm~\ref{alg:ws}. With positive sample scales the simultaneous intervals for the coordinate means are $\bar X_j\pm s_jg_n(c_a^{*,\pm})/\sqrt n$. At the population level, taking coordinatewise preimages of intervals gives the corresponding rectangle probabilities \citep[see][(3.6)]{SZZ}.

For the empirical prepivot the same transformation preserves every comparison defining $H_E$, so all observed and resampled ranks remain unchanged. For the two-run rule one must also transform the argument of the Gaussian cdf. If $u=g_n(t)$ is the Studentized absolute maximum, evaluate $G_S(g_n^{-1}(u))$, with $g_n^{-1}(+\infty)=\sqrt n$. Substituting $G_S(u)$ directly would change the rank in Theorem~\ref{hw:simple}. Section~\ref{sec:discussion} explains the implications for test inversion.

\section{Proof outline and dependencies}\label{sec:proof-outline}

The proofs differ in what is held fixed. In Section~\ref{sec:pop-main} the faces of a rectangle are specified in advance. In Sections~\ref{sec:emp} and~\ref{sec:wild} the sample determines both the statistic and the boundary against which it is compared. The central step for coverage is to bound the probability that moving this boundary changes the decision. Section~\ref{proof:shared} collects estimates used in several proofs. The table at the start of Section~\ref{sec:all-proofs} locates the full arguments.

\Needspace{6\baselineskip}
\subsection{Proofs of Theorem~\ref{thm:qbelow}, Corollary~\ref{cor:two-growing} and Theorem~\ref{cor:two-fixed}}\label{guide:population}

We begin with the scalar estimate behind Theorem~\ref{thm:qbelow}\textup{(ii)}. At a right endpoint $x$, the event for coordinate $j$ is
\[
 n^{-1/2}\sum_iY_{ij}\le x\left(n^{-1}\sum_iY_{ij}^2\right)^{1/2}.
\]
Expanding the square root about one brings the observation and its square into the same sum. The third cumulant and the change of variance together yield the Student correction
$\E(Y_j^3)(1+2x^2)\phi(x)/(6\sqrt n)$ \citep{Hall}. A maximum probes the far tail, where an absolute error of the same size at every endpoint would accumulate over coordinates. We truncate near $\sqrt n/(1+|x|)$ and tilt the law toward the endpoint, following \citet{JSW} and \citet{SangGe}. The cost of restoring the omitted observations then includes the Gaussian tail at $|x|$. Its relative size is of order $n^{1-q/2}(1+|x|)^q$ in the range of \eqref{eq:fracscalar}.

For independent coordinates we can now multiply the scalar interval probabilities. Each correction is weighted by the probability of satisfying all other intervals. Summing these weights by \eqref{eq:product-entropy} replaces powers of the endpoint by powers of $\sqrt\ell$. The cost of restoring large observations is $b_q$ and products of two skewness corrections cost $w^2$. This gives Theorem~\ref{thm:qbelow}\textup{(ii)} and explains how the product comparison in \citet{Das} extends beyond zero skewness.

For dependent coordinates, Theorem~\ref{thm:qbelow}\textup{(i)} uses the fact that a point outside the rectangle violates at least one face constraint. Inclusion--exclusion expresses this probability in terms of intersections of violations. The Gaussian H\"older inequality of \citet[Theorem~1]{CDP} controls how many intersections we must retain. On each selected set of coordinates the lower spectral bound controls the Gaussian integral and \eqref{eq:jointC} controls high frequencies. Fourier inversion \citep[Chs.~2, 4]{BR} gives \eqref{eq:sparse-relative}, and integration by parts expresses all corrections through \eqref{eq:core}. The final summation uses the Bonferroni inequalities for the sampling probability. For the signed approximation we use exact inclusion--exclusion and bound the tail by \eqref{sieve:tail}.

Corollary~\ref{cor:two-growing} follows by setting $\mu=0$, which removes the first correction and products of cubic terms. In Example~\ref{ex:marginal-skew}, $S_1S_2(S_1S_2)=1$ leaves a mixed third moment despite symmetric marginals. For Theorem~\ref{cor:two-fixed}, the dimension is fixed and a separate comparison on signed coordinate projections avoids the logarithmic cost of summing a growing collection of intersections. Section~\ref{proof:two-term-conclusions} completes these arguments.

\Needspace{6\baselineskip}
\subsection{Proofs of Theorems~\ref{thm:many}--\ref{cor:manyfixed} and Propositions~\ref{prop:allsharp}--\ref{thm:front-sharp}}

Theorem~\ref{thm:many} requires the curvature terms that a linear approximation to the square root would lose. Section~\ref{proof:manyhd} keeps the full boundary and introduces an auxiliary Fourier variable for each squared coordinate. Differentiating in these variables recovers the curvature terms. Section~\ref{proof:many} represents the coefficients by Gaussian polynomials so that their projections agree on overlapping coordinate sets. The first omitted products contribute $w^s$, while restoring truncated observations contributes $b_qD_s^{q+1}$ in \eqref{eq:manyhd}.

At fixed dimension we can sharpen the remainder without changing the coefficients. For Theorem~\ref{cor:manyfixed} we truncate each coordinate at $\sqrt n$ and interpolate between the truncated and Gaussian samples. Newton's formula separates the differences that determine the coefficients from a remainder involving $s$ row replacements. Centering each difference before Taylor expansion keeps the required moment at $q=s+1+\delta$. A block of unchanged rows provides smoothing and gives a factor $n^{-3/2}$ per replacement. Section~\ref{proof:fixedall} identifies the coefficients by uniqueness from the growing-dimensional expansion.

The lower bounds use different constructions in the two regimes. For Proposition~\ref{prop:allsharp}, two laws matching moments through order $s+1$ have the same expansion, yet a sample containing one large shifted observation separates their cube probabilities. At least one error must be at least half the separation computed in Section~\ref{proof:allsharp}. For Proposition~\ref{thm:front-sharp} we choose $x$ so that $p\bar\Phi(x)$ is constant. The first omitted coefficient of a skewed beta law grows as $x^{3s}$, yielding the $w^s$ lower bound. A second construction matches moments but permits occasional shifts of size $\sqrt n/x$ and gives the $b_q$ lower bound. Section~\ref{proof:manylower} also treats the critical scale $\log p\asymp n^{1/3}$.

\Needspace{6\baselineskip}
\subsection{Proofs of Theorems~\ref{emp:oneordinary}--\ref{emp:prepivot} on empirical coverage}

For the one-sided maximum, Theorem~\ref{emp:oneordinary} compares the observed and fitted distributions with their Gaussian references. On regular samples the empirical third moment bounds the conditional error. Averaging gives first-order accuracy even for atomic laws. To gain an order in Theorem~\ref{emp:onedouble} we track the motion of the fitted quantile. The observed statistic and estimated correlation use the same rows, and their dependence contributes $B(P,a)/\sqrt n$ through \eqref{emp:B}. The outer sample reproduces this displacement in the coverage curve. Inverting the curve compensates for it. Section~\ref{emp:proof} organizes the expansion by degree in $X/\sqrt n$ and uses a block of rows to smooth the moving faces.

For the absolute maximum, Theorem~\ref{emp:twoordinary} pairs the faces in each coordinate to cancel the odd terms, giving the direct bound of order $n^{-1}$. The fitted rank has a uniform leading distribution, so its conditional quantile can estimate the next displacement. Lemma~\ref{proof:exactrank} specifies which comparisons include ties. Lemma~\ref{proof:fitwidth} controls the effect of a fitted boundary with a remainder that depends on the sixth moment of the generating law. This dependence allows an inner estimate to be averaged over the outer empirical sample and yields the $n^{-2}$ rate in Theorem~\ref{emp:prepivot}.

\Needspace{6\baselineskip}
\subsection{Proofs of Proposition~\ref{emp:momlow} and Theorem~\ref{emp:dim} on empirical limitations}

Proposition~\ref{emp:momlow} isolates the effect of the moment assumption at $p=1$. A shift of size $A=L\sqrt n$ with probability $A^{-q}$ gives a single marked observation with probability of order $n^{1-q/2}$. Comparing coverage conditional on one mark with coverage in its absence reveals the discrepancy. For prepivoting, Section~\ref{emp:proofhigh} tracks the multiplicity of the exceptional row in both resampling levels.

Theorem~\ref{emp:dim} exploits omission of such rows as the number of columns grows. The calculation in Section~\ref{sec:empwild-dimension} leads to a deterministic threshold separating the observed and resampled maxima in joint probability. Lemma~\ref{proof:overcov} turns this separation into a simultaneous statement for all central empirical quantiles, including a data-dependent choice of level. For the prepivot, relabeling the inner draw compares two random ranks in part~\textup{(i)}. In part~\textup{(ii)} the observed rank reaches the universal lower bound supplied by permutations. Section~\ref{emp:proofhigh} gives both arguments.

\Needspace{6\baselineskip}
\subsection{Proofs of Theorems~\ref{wild:th-single}--\ref{thm:abs} on ordinary wild calibration}

For Theorem~\ref{wild:th-single}, first compare the observed maximum with a Gaussian reference at a deterministic central threshold. Then approximate the fitted cdf on a set of retained coordinates. A discarded coordinate matters only if it can determine the maximum. At large thresholds this introduces a small marginal tail probability and keeps the estimate uniform in $p$. The selection is part of the proof alone. Algorithm~\ref{alg:ws} uses every coordinate. To handle the random cutoff, Section~\ref{proof:wild-verified} bounds the fitted cdf error by two nonnegative terms, one for each half of the sample. Their means remain small under a tilt toward a coordinate attaining the maximum. Conditioning on either half leaves the other available to control the probability of crossing the fitted threshold, even with discrete multipliers.

The next two theorems achieve the same bound by different arguments. For Theorem~\ref{wild:th-double}, Section~\ref{bc:overview} compares the outer maximum with a cutoff fitted to that same draw. Inverting the coverage curve retains the covariance between the linear terms of the maximum and the fitted displacement. Third-moment matching reproduces the skewness contribution and calibration removes the leading effect of fitting the cutoff. For Theorem~\ref{thm:abs} the opposite faces of the fitted cube share their estimated scale and correlation. Section~\ref{proof:abs} adds the two orientations before taking absolute values, preserving the cancellation of odd terms. Both arguments leave a remainder bounded by $CD^3/n$.

\Needspace{6\baselineskip}
\subsection{Proof of Theorem~\ref{hw:simple} on two-run wild calibration}

Section~\ref{hw:proofsimple} first identifies a combination of quantiles that reproduces the displacement of the observed rank. For each run, \eqref{hdf:actual} gives the terms $t+h+(r_l-1)g$ in the fitted rank cdf. To first order, inversion at $a$ changes the signs of the two corrections evaluated at $a$. The weights $8/3$ and $-5/3$ sum to one and satisfy $\{8(r_1-1)-5(r_2-1)\}/3=0$. The combined quantile therefore retains the common displacement and cancels the term that varies with the multiplier. Lemma~\ref{proof:affine} makes this calculation precise.

The remaining task is to bound the chance that the error in the combined cutoff changes the observed decision. The cutoff and rank depend on the same data, so a bound on the magnitude of this error alone is insufficient. Conditioning on the rows that can move the cutoff gives a bound on the crossing probability. Lemma~\ref{proof:distinct} keeps two row indices distinct in the moment estimate, which permits the sixth-moment assumption in \eqref{hw:growing}.

\Needspace{6\baselineskip}
\subsection{Proofs of Propositions~\ref{wild:momlow} and~\ref{wild:gaussian} on wild calibration}

Proposition~\ref{wild:momlow} concerns the moment assumption. Section~\ref{cov:singleproof} conditions on a single marked observation, as in Proposition~\ref{emp:momlow}. The mark contributes to both the weighted sum and its quadratic scale. Tracking both contributions gives a discrepancy at a central level for each rule. The probability of a single mark supplies the factor $n^{1-q/2}$.

Proposition~\ref{wild:gaussian} isolates the role of the multiplier law. For $X_i=1-E_i$, reversing the Gaussian weights reverses the numerator and preserves the denominator. The three median decisions therefore agree, including the one after refitting. They reduce to the event $\sum_iE_i\ge n$. Section~\ref{bc:gauss-proof} evaluates its probability and uses the exact conditional Gaussian law to treat general fixed levels for the fixed-denominator rule.

\clearpage
\subsection{Proof dependencies for the results in Sections~\ref{sec:pop-main}--\ref{sec:wild}}\label{guide:dependencies}
Read each row from left to right. A fork identifies an estimate used in two arguments. The final column names the result proved.

\begingroup
\definecolor{mapink}{HTML}{18384C}
\definecolor{mapblue}{HTML}{325974}
\definecolor{mapedge}{HTML}{7092A1}
\definecolor{mapleaf}{HTML}{E6F3F1}
\definecolor{mapstage}{HTML}{F0F4F7}
\definecolor{mapteal}{HTML}{177064}
\tikzset{
 depbox/.style={text width=125pt,inner xsep=5pt,inner ysep=4pt,minimum height=36pt,align=center,rounded corners=2pt,font=\sffamily\fontsize{9.25}{11.2}\selectfont},
 depin/.style={depbox,draw=mapedge,line width=.45pt,text=mapink,fill=white},
 depvia/.style={depbox,draw=mapedge!60,fill=mapstage,text=mapink},
 depout/.style={depbox,fill=mapleaf,draw=mapteal!65,text=mapink},
 depline/.style={line width=.7pt,draw=mapblue,rounded corners=1pt},
 depflow/.style={depline,-{Stealth[length=3.8pt,width=3.4pt]}}
}
\def\dephead#1#2{\par\medskip\noindent{\sffamily\color{mapteal}\bfseries #1}\enspace{\sffamily\bfseries\color{mapink}#2}\par\smallskip}
\def\depstart{\par\noindent\hfil\begin{tikzpicture}[x=1pt,y=-1pt]
\foreach \x/\captext in {0/INPUT,157/PROOF STEP,314/RESULT}
\node[font=\sffamily\bfseries\scriptsize,text=mapblue] at (\x,-29){\captext};}
\def\depend{\end{tikzpicture}\hfil\par\smallskip}
\def\depL#1#2#3{\node[depin] (#1) at (0,#2) {#3};}
\def\depM#1#2#3{\node[depvia] (#1) at (157,#2) {#3};}
\def\depR#1#2#3{\node[depout] (#1) at (314,#2) {#3};}
\def\depgo#1#2{\draw[depflow] (#1.east) -- (#2.west);}
\def\depfork#1#2#3{\draw[depline] (#1.east) -- ++(11,0) coordinate (split#1);
\draw[depflow] (split#1) |- (#2.west);\draw[depflow] (split#1) |- (#3.west);
\fill[mapblue] (split#1) circle (1.3pt);}
\def\depjoin#1#2#3{\draw[depline] (#1.east) -- ++(11,0) |- (#2.east);
\draw[depflow] ([xshift=-11pt]#3.west) -- (#3.west);\fill[mapblue] ([xshift=-11pt]#3.west) circle (1.3pt);}
\def\depbar#1{\draw[mapedge!45,line width=.4pt] (-67,#1) -- (381,#1);}
\dephead{A}{Proofs of the population results, \ref{thm:qbelow}--\ref{cor:two-fixed} and \ref{thm:many}--\ref{thm:front-sharp}}
\begingroup
\tikzset{every picture/.style={yscale=1.04}}
\depstart
\depL{p1}{0}{Local faces and projections\\Lemmas \ref{lem:qface}--\ref{lem:qsieve}}
\depM{m1}{0}{First coefficient\\Lemma \ref{proof:firstcoef}}
\depR{r1}{0}{\textbf{Theorem \ref{thm:qbelow}(i)}\\Dependent coordinates}
\depgo{p1}{m1}\depgo{m1}{r1}
\depL{p2}{50}{Scalar tilt and tails\\Lemma \ref{lem:product-tilt}, Sec.~\ref{sec:product-frac-proof-new}}
\depM{m2}{50}{Multiply interval laws\\Lemma \ref{proof:product}}
\depR{r2}{50}{\textbf{Theorem \ref{thm:qbelow}(ii)}\\Independent coordinates}
\depgo{p2}{m2}\depgo{m2}{r2}
\depL{p3}{100}{Joint third tensor zero\\Theorem \ref{thm:qbelow}(i)}
\depM{m3}{100}{Remove the odd term\\Lemma \ref{proof:firstcoef}}
\depR{r3}{100}{\textbf{Corollary \ref{cor:two-growing}}\\Gaussian approximation}
\depgo{p3}{m3}\depgo{m3}{r3}
\depL{p4}{150}{Fixed projections\\Lemma \ref{lem:qfourier}, Sec.~\ref{sec:fixed-rectangle-rate}}
\depM{m4}{150}{Sum finitely many faces\\Sec.~\ref{proof:two-term-conclusions}}
\depR{r4}{150}{\textbf{Theorem \ref{cor:two-fixed}}\\Two terms at fixed $p$}
\depgo{p4}{m4}\depgo{m4}{r4}
\depbar{177}
\depL{p5}{204}{Retention and inversion\\Lemmas \ref{proof:curv}--\ref{proof:project}}
\depM{m5}{204}{Reconstruct coefficients\\Lemmas \ref{proof:mixedlocalized}--\ref{proof:global}}
\depR{r5}{204}{\textbf{Theorem \ref{thm:many}}\\$s$ terms at growing $p$}
\depgo{p5}{m5}\depgo{m5}{r5}
\depL{p6}{254}{Row differences\\Lemma \ref{proof:rowinterp}, Sec.~\ref{proof:fixedall}}
\depM{m6}{254}{Smooth the common rows\\Sec.~\ref{proof:fixedall}, Steps 3--6}
\depR{r6}{254}{\textbf{Theorem \ref{cor:manyfixed}}\\$s$ terms at fixed $p$}
\depgo{p6}{m6}\depgo{m6}{r6}
\draw[depflow] (r5.south)--(r6.north);
\depbar{281}
\depL{p7}{333}{Match moments through\\$s+1$ by Lemma \ref{proof:mommatch}}
\depM{m7}{308}{One mark on a cube\\Sec.~\ref{proof:allsharp}}
\depM{m8}{358}{One mark at a high level\\Lemma \ref{proof:delete}, Sec.~\ref{proof:manylower}}
\depR{r7}{308}{\textbf{Proposition \ref{prop:allsharp}}\\Fixed-$p$ lower bound}
\depR{r8}{383}{\textbf{Proposition \ref{thm:front-sharp}}\\The $b_q$ and $w^s$ scales}
\depL{p9}{408}{Skewed beta law\\Sec.~\ref{proof:manylower}}
\depM{m9}{408}{First omitted term\\at a Gaussian quantile}
\depfork{p7}{m7}{m8}\depgo{m7}{r7}\depgo{p9}{m9}\depjoin{m8}{m9}{r8}
\depend
\endgroup
\indent\textit{Theorems~\ref{thm:qbelow}, \ref{thm:many} and~\ref{cor:manyfixed}.}
Lemmas~\ref{proof:dilate}--\ref{proof:bonf} control the frequency range, Gaussian orthant integration and summation. Lemmas~\ref{sieve:consistency} and~\ref{proof:stail} make the signed coefficients consistent across projections. The downward arrow uses Theorem~\ref{thm:many} to identify the fixed-dimensional polynomial. The sharper error requires its own estimate. The case $s=2$ also follows from Theorem~\ref{cor:two-fixed}.

\clearpage
\dephead{B}{Proofs of the empirical results, \ref{emp:oneordinary}--\ref{emp:prepivot} and \ref{emp:momlow}--\ref{emp:dim}}
The distinction between a strict rank and an inclusive rank matters because a conditional empirical distribution has atoms. Lemma~\ref{proof:exactrank} fixes the acceptance event before the continuous approximations are introduced. The lower panel separates a comparison of maxima from a comparison of ranks.
\par\medskip
\depstart
\depL{a}{0}{A third moment and\\linearized faces, Sec.~\ref{emp:proof}}
\depM{b}{0}{Split the width and\\use Lemma \ref{proof:exactrank}}
\depR{c}{0}{\textbf{Theorem \ref{emp:oneordinary}}\\One-sided, $n^{-1/2}$}
\depgo{a}{b}\depgo{b}{c}
\depL{d}{81}{Finite-band orthants\\Lemmas \ref{proof:component} and \ref{emp:linear-four}}
\depM{e}{54}{Invert the refitted level\\Lemmas \ref{lem:bracket} and \ref{proof:exactrank}}
\depM{f}{108}{Pair opposite faces and\\apply Lemma \ref{proof:fitwidth}}
\depR{g}{54}{\textbf{Theorem \ref{emp:onedouble}}\\Double one-sided, $n^{-1}$}
\depR{h}{108}{\textbf{Theorem \ref{emp:twoordinary}}\\Two-sided, $n^{-1}$}
\depfork{d}{e}{f}\depgo{e}{g}\depgo{f}{h}
\depL{i}{162}{Smooth the raw cube\\Lemmas \ref{proof:movesmooth}--\ref{proof:finiterow}}
\depL{j}{216}{Control a fitted width\\Lemma \ref{proof:fitwidth}}
\depM{k}{189}{Invert the rank law and\\cancel the $n^{-1}$ term}
\depR{l}{189}{\textbf{Theorem \ref{emp:prepivot}}\\Prepivoted cube, $n^{-2}$}
\depjoin{i}{j}{k}\depgo{k}{l}
\depbar{244}
\depL{o}{272}{One marked row\\Lemma \ref{proof:onemark}}
\depM{q}{272}{Separate the conditional\\decisions, Sec.~\ref{emp:proofhigh}}
\depR{r}{272}{\textbf{Proposition \ref{emp:momlow}}\\Four scalar lower bounds}
\depgo{o}{q}\depgo{q}{r}
\depbar{300}
\depL{u}{355}{A large row omitted\\from an outer draw}
\depM{v}{328}{Threshold separation\\Lemma \ref{proof:overcov}}
\depM{w}{382}{Relabel the inner draw\\Lemma \ref{proof:relabelling}}
\depR{x}{328}{\textbf{Theorem \ref{emp:dim}(i),(ii)}\\Both direct rules and\\one-sided calibration}
\depR{y}{382}{\textbf{Theorem \ref{emp:dim}(i)}\\Prepivoted cube}
\depfork{u}{v}{w}\depgo{v}{x}\depgo{w}{y}
\depL{aa}{436}{A lognormal column\\in the second example}
\depM{ab}{436}{Permutation bound for\\the smallest rank}
\depR{ac}{436}{\textbf{Theorem \ref{emp:dim}(ii)}\\Prepivoted cube}
\depgo{aa}{ab}\depgo{ab}{ac}
\depend
\indent\textit{Theorems~\ref{emp:oneordinary}--\ref{emp:prepivot} and~\ref{emp:dim}.}
Lemmas~\ref{proof:centertrunc} and~\ref{proof:rowinterp} explain the common truncation and finite row expansions. In the failure examples the threshold argument reaches every admissible adaptive level for the direct quantiles. A prepivot compares two fitted probabilities, so the two bottom rows require additional arguments.

\clearpage
\dephead{C}{Proofs of the wild results, \ref{wild:th-single}--\ref{wild:momlow} and \ref{wild:gaussian}}
The first three rules resample centered residuals. The two-run rule acts on rows centered at the hypothesized mean. Its two fits use the same observed array. The two branches below must therefore be compared on a common probability space.
\par\medskip
\depstart
\depL{a}{0}{Population and fitted cdfs\\\eqref{w:pop} and \eqref{w:fit}}
\depM{b}{0}{Cross the fitted cutoff\\Lemma \ref{proof:crossing}}
\depR{c}{0}{\textbf{Theorem \ref{wild:th-single}}\\Single upper maximum}
\depgo{a}{b}\depgo{b}{c}
\depL{d}{81}{A displacement from the\\fitted correlation}
\depM{e}{54}{Keep the covariance\\Lemma \ref{proof:covmove}, \eqref{wc:dispatch}}
\depM{f}{108}{Pair opposite signs\\Lemma \ref{proof:pair}, Sec.~\ref{proof:abs}}
\depR{g}{54}{\textbf{Theorem \ref{wild:th-double}}\\Double upper maximum}
\depR{h}{108}{\textbf{Theorem \ref{thm:abs}}\\Single absolute maximum}
\depfork{d}{e}{f}\depgo{e}{g}\depgo{f}{h}
\depbar{136}
\depL{i}{164}{Fitted rank expansion\\\eqref{hdf:actual}}
\depM{j}{164}{Combine the two quantiles\\Lemma \ref{proof:affine}}
\depL{k}{218}{Observed rank expansion\\\eqref{hdf:poplaw} and \eqref{hdf:strip}}
\depM{l}{218}{Bound the random strip\\Lemma \ref{proof:distinct}}
\depR{m}{191}{\textbf{Theorem \ref{hw:simple}}\\Two-run absolute maximum\\$O(D^6/n^2)$}
\depgo{i}{j}\depgo{k}{l}\depjoin{j}{l}{m}
\draw[depflow] (j.south)--(l.north);
\depbar{246}
\depL{n}{274}{One marked row\\Lemma \ref{proof:onemark}}
\depM{o}{274}{Separate five scalar\\decisions, Sec.~\ref{cov:singleproof}}
\depR{p}{274}{\textbf{Proposition \ref{wild:momlow}}\\Moment lower bounds}
\depgo{n}{o}\depgo{o}{p}
\depL{q}{328}{Gaussian lower medians\\Lemma \ref{proof:gaussmedian}}
\depM{r}{328}{Invert the trial level\\and evaluate a gamma tail}
\depR{s}{328}{\textbf{Proposition \ref{wild:gaussian}(i)}\\Three equal median errors}
\depL{u}{382}{Scalar expansion\\Theorem \ref{cor:two-fixed}}
\depM{v}{382}{Evaluate at $z_\alpha$ for the\\fixed denominator}
\depR{w}{382}{\textbf{Proposition \ref{wild:gaussian}(ii)}\\Every fixed test level}
\depgo{q}{r}\depgo{r}{s}\depgo{u}{v}\depgo{v}{w}

\depend
\indent\textit{The two fits in Theorem~\ref{hw:simple}.}
Steps 4--6 of Section~\ref{hw:proofsimple} give estimates for each signed intersection. Steps 7 and 8 sum the estimates and restore the original observations. In Step 9, Lemma~\ref{proof:affine} cancels the multiplier-dependent term. Lemma~\ref{proof:distinct} controls the chance that the resulting random width changes the decision. It uses two distinct rows so that no twelfth marginal moment is required.

\smallskip\indent\textit{Propositions~\ref{wild:momlow} and~\ref{wild:gaussian}.}
Lemma~\ref{proof:onemark} also enters Proposition~\ref{emp:momlow}. At $\alpha=1/2$, the last two rows give the same coefficient. The median argument also covers refitting, whereas the fixed-level calculation uses the exact standard normal law of the fixed-denominator statistic.

\endgroup

\clearpage
\section{Discussion}\label{sec:discussion}

\subsection{From a test of a mean vector to simultaneous confidence limits}

Let $V_1,\ldots,V_n$ be independent copies of a vector with mean $\theta$. To test the candidate $\theta_0$, form $X_i=V_i-\theta_0$ and choose a nominal acceptance probability $a=1-\alpha\in I_\eta$. All coordinates of a subject must stay together in a resampling draw. For example, a wild draw uses one weight for the entire row. If $\mathcal C_a$ is the set of candidates accepted by the procedure, then
\[
 \PP_\theta\{\theta\in\mathcal C_a\}=\PP_\theta(\mathcal A_a),
 \qquad
 \big|\PP_\theta\{\theta\in\mathcal C_a\}-a\big|\le\Delta_{n,p}.
\]
Thus the error controls simultaneous coverage of the vector. The probability averages over the sample used to construct the set.

For the ordinary one-sided wild test, the resampled rows depend on the candidate only through
\[
 (V_i-\theta_0)-(\bar V-\theta_0)=V_i-\bar V.
\]
The same fitted cutoff $c_a^*$ therefore works for every candidate. Let $s_j$ be the usual sample standard deviation of column $j$. With $n\ge2$ and positive sample scales, the Student transformation in Section~\ref{sec:student} turns acceptance into the simultaneous inequalities
\[
 \theta_{0j}\ge L_j,\qquad
 L_j=\bar V_j-\frac{s_j}{\sqrt n}\,g_n(c_a^*),\qquad 1\le j\le p .
\]
Theorem~\ref{wild:th-single} bounds the error in $\PP_\theta\{\theta_j\ge L_j\text{ for every }j\}$. All lower limits use the quantile of one joint maximum. Calibrating each coordinate at the same marginal level would give a different event.

With a direct centered two-sided cutoff $c_a^{*,\pm}$, acceptance is equivalent to
\[
 |\bar V_j-\theta_{0j}|\le \frac{s_j}{\sqrt n}\,g_n(c_a^{*,\pm})
 \quad\text{for every }j.
\]
For a degenerate column the extended comparisons of Section~\ref{sec:student} specify the event directly and avoid multiplying a zero standard error by an infinite cutoff.

Algorithm~\ref{alg:wt} multiplies the rows $V_i-\theta_0$ themselves. Both the observed scatter and the two conditional rank distributions can change as $\theta_0$ varies. To invert this test, retain a candidate precisely when its observed rank does not exceed its combined cutoff. Each candidate requires a new evaluation of both fits. Theorem~\ref{hw:simple} controls coverage of this inverted set without requiring it to be a rectangular band.

\subsection{Choosing a calibration for a given target}

With a fixed number of contrasts, the choice turns first on the direction of the alternatives. For one-sided inference a third moment suffices for first-order accuracy of the direct empirical rule, even with discrete observations. A fourth moment and $(C_3)$ permit second-order accuracy through an additional resampling level. For two-sided inference, a single fit with a fourth moment and $(C_2)$ already gives second order. If six moments and $(C_4)$ are justified, prepivoting yields fourth order. All these comparisons retain the spectral assumptions of Section~\ref{sec:emp}. The gain from symmetry applies when the scientific question calls for two-sided inference.

When the number of outcomes grows, a direct one-sided wild fit is useful when the distribution may have atoms or high-dimensional smoothness is difficult to justify. Its dimension-uniform guarantee requires fourth moments, spectral bounds and bounded standardized multipliers. Under the projected smoothness and matching conditions, the double one-sided and single two-sided procedures both give $O(D^3/n)$. For a two-sided application, Algorithm~\ref{alg:wt} improves the bound to $O(D^6/n^2)$ under stronger conditions. Its numerical cost includes Gaussian integration for each fitted array. Table~\ref{tab:wildcost} makes this distinction explicit.

To see the effect of dimension, take $p=\lceil\exp(n^\gamma)\rceil$ with $0<\gamma<1/3$. Then $D\asymp n^\gamma$, and the three wild bounds, in the order just discussed, become
\[
 O\!\left(n^{-(1-3\gamma)/2}\right),\qquad
 O\!\left(n^{-(1-3\gamma)}\right),\qquad
 O\!\left(n^{-2(1-3\gamma)}\right).
\]
Each expression applies under its own theorem's hypotheses. For instance, at $\gamma=1/6$ the powers are $1/4$, $1/2$ and $1$. This dependence on dimension is why fixed-$p$ order alone is insufficient for choosing a method when the number of outcomes increases.

\subsection{Dependence, smoothness and moment requirements}

The spectral bounds control the joint behavior of coordinates. In particular, a lower eigenvalue bound $\kappa$ implies $|R_{jk}|\le1-\kappa$ for $j\ne k$ by considering the two-coordinate principal submatrix. A bound on each pair alone need not prevent a linear dependence among many coordinates. This matters when the list of outcomes includes redundant contrasts. The ability to evaluate a Gaussian probability at a singular \emph{sample} scatter matrix in Algorithm~\ref{alg:wt} leaves the assumptions on the \emph{population} matrix $R$ unchanged.

The required smoothness also depends on the procedure. Theorems~\ref{wild:th-double} and~\ref{thm:abs} use projections of coordinates and their squares. Theorem~\ref{hw:simple} uses all mixed monomials through degree four jointly. Even independent smooth coordinates can fail this uniform condition as $p$ grows. Section~\ref{hw:examples} illustrates how a common scale can yield an admissible family. A decision to use two runs therefore calls for checking the joint assumption as well as the marginal sixth moments.

Moment assumptions play different roles in the two approximation problems. Under $3<q<4$ moments, Theorem~\ref{thm:qbelow} bounds the contribution of large observations to the population error by $n^{-(q-2)/2}\ell^{q/2}$ up to the stated logarithmic factor. For a fitted cutoff the proof of Theorem~\ref{wild:th-single} must also control realized quadratic denominators, and it uses fourth moments at this step. The population bound alone therefore yields no corresponding wild coverage rate below four moments. Theorem~\ref{emp:dim} illustrates the distinction even with independent coordinates. An entry omitted from an empirical draw can still move the fitted cutoff through the sample mean. In a wild draw the same weight enters the sum and, through its square, the denominator.

\subsection{Limits of the accuracy claims}

Our guarantees concern central levels with fixed $\eta$ and exact conditional cutoffs. For rejection probabilities tending to zero, a small absolute error can still be large relative to the nominal probability. For a simulated cutoff the replication budgets and, where relevant, the accuracy of Gaussian integration also affect coverage, as discussed in Section~\ref{wild:practice}. Two further issues concern the bounds themselves. The moment lower bounds restrict the attainable powers of $n$, but leave open whether the logarithmic losses for wild resampling can be removed at fixed $p$ and how far one can weaken joint smoothness while retaining \eqref{hw:growing}.

\setcounter{secnumdepth}{4}
\section{Proofs}\label{sec:all-proofs}
\numberwithin{equation}{subsection}
\numberwithin{theorem}{subsection}
For a deterministic rectangle we sum errors over coordinate projections. For coverage we control the probability of crossing a critical value fitted on the same observations. The following table locates the two arguments.
\begin{center}
\small\begin{tabularx}{\linewidth}{@{}p{.235\linewidth}X@{}}\toprule
Result & Location of the proof\\\midrule
Two-term expansion & Section~\ref{proof:two-term-conclusions} proves Theorems~\ref{thm:qbelow} and~\ref{cor:two-fixed}, Corollary~\ref{cor:two-growing} and Example~\ref{ex:marginal-skew}.\\
Higher-order expansions & Sections~\ref{proof:manyhd} and~\ref{proof:many} give the comparison and the coefficients. Section~\ref{proof:fixedall} proves the fixed-dimensional rate.\\
Sharpness & Sections~\ref{proof:allsharp} and~\ref{proof:manylower} separate the skewness and moment lower bounds.\\
Empirical bootstrap & Section~\ref{emp:proof} treats the four fixed-dimensional rules. Section~\ref{emp:proofhigh} proves the moment lower bound and overcoverage examples.\\
One-sided wild bootstrap & Section~\ref{proof:wild-verified} compares the retained cdf at both endpoints and controls crossings of the fitted cutoff.\\
Higher-order wild analyses & Sections~\ref{bc:overview} and~\ref{proof:abs} treat fitted cutoffs. Section~\ref{hw:proofsimple} treats the two-run rank.\\

Wild lower bounds & Section~\ref{cov:singleproof} proves Proposition~\ref{wild:momlow} for all five rules. Section~\ref{proof:aux} gives the discrete median example.\\
Gaussian multiplier obstruction & Section~\ref{bc:gauss-proof} compares three medians and evaluates the fixed-denominator error at every fixed level.\\\bottomrule
\end{tabularx}
\end{center}
\subsection*{Notation used in the proofs}
\indent\emph{Rows, coordinates and rates.}
Write $[p]=\{1,\ldots,p\}$. The $X_i$ are independent copies of a centered
row with law $P_X$, positive marginal variances $\sigma_j^2$, and standardized
coordinates $Y_{ij}=X_{ij}/\sigma_j$. Write $Y$ for one standardized row,
$Q_j=Y_j^2-1$, $R_{jk}=E(Y_jY_k)$ and $\mu_{jkl}=E(Y_jY_kY_l)$.
For a row array $x$, $T_j(x)$ denotes its $j$th sum divided by the square
root of its $j$th sum of squares, with value zero for a zero denominator,
and $M(x)=\max_{j\in[p]}T_j(x)$. Thus
$T_n=(T_j(X))_{j\in[p]}$ and $M_n=M(X)$.
Writing $S_j=n^{-1/2}\sum_iY_{ij}$ and
$V_j=n^{-1/2}\sum_i(Y_{ij}^2-1)$ gives the exact identity
$T_{nj}=S_j/\sqrt{1+V_j/\sqrt n}$ whenever the denominator is positive.
We use $\epsilon=n^{-1/2}$, $\ell=\log(ep)$ and $D=\log(enp)$. For $q=3+\delta$, $0<\delta\le1$, set
\[
 b_q=n^{-(q-2)/2}\ell^{q/2}.
\]
Here $\log_+(v)=\max(0,\log v)$. Other auxiliary parameters, including logarithmic
cutoffs in the Fourier estimates, are specified where their ranges change.

\smallskip\indent\emph{Gaussian probabilities and faces.}
For a positive definite matrix $V$, let $F_V(A)=P(Z\in A)$ for
$Z\sim N(0,V)$. The class $\mathcal R_p$ consists of coordinate hyper-rectangles
with arbitrary endpoint conventions, including infinite endpoints.
Write $A_t=(-\infty,t]^p$, $g_V(t)=F_V(A_t)$, $f_V=g_V'$,
and $g_V^{-1}(a)$ for its $a$-quantile.
The symbols $\phi,\Phi,\bar\Phi$ are the standard normal density, CDF and
upper tail. In $D_{j_1\cdots j_h}F_V(A)$ the derivatives are in the translation
$v$ of $P(Z+v\in A)$ at zero. For a lower orthant with variable threshold $x$,
the translation derivative of order $h$ is $(-1)^h$ times the threshold
derivative $\partial_{j_1\cdots j_h}F_V((-\infty,x])$.
A finite face is written $sT_j\le t$ with $s=1$ for an upper endpoint and
$s=-1$ for a lower endpoint. A subscript $J\subset[p]$ restricts a vector
or matrix to those coordinates; when signs have been absorbed, the covariance
is $\operatorname{diag}(s)R_J\operatorname{diag}(s)$.
Use $\|\cdot\|_2$ for Euclidean norm, $\|\cdot\|_{\max}$ for the largest
absolute entry, $\|\cdot\|_{\mathrm{op}}$ for matrix operator norm and
$\langle\cdot,\cdot\rangle$ for contraction over all corresponding entries.
In particular, $y^{\otimes h}$ has entries $y_{j_1}\cdots y_{j_h}$.
The inequalities $\kappa I\preceq R\preceq KI$ bound every correlation
eigenvalue. The constants $b_{\rm C},\rho$ in \eqref{eq:jointC} are the
frequency threshold and characteristic-function bound for $(Y,Q)$.
The signed population approximation is
$F_R+\epsilon\mathcal E_{R,\mu}$, with $\mathcal E$ as in
\eqref{eq:core} and hyper-rectangle remainder $r_n(P_X)$ as in \eqref{eq:rdef}.

\smallskip\indent\emph{Coverage.}
$M_0=M(X)$, $M_1=M(X^*)$ and $M_2=M(X^{**})$ are the observed, outer and inner maxima in Section~\ref{sec:wild}. All conditional probabilities used in the coverage statements are exact. All inverses of distribution functions are left quantiles. We use $L=\ell=\log(ep)$ locally in the coverage proofs.
\subsection{Lemmas used in more than one proof}\label{proof:shared}
The first lemmas control the cost of deleting observations and turn bounds on coordinate projections into a rectangle bound. The next group controls the cost of truncation, replaces rows by Gaussian reference rows, and inverts a perturbed rank. The last lemma constructs the pairs of laws used to test sharpness.

\begin{lemma}[Deleting observations from a self-normalized sum]\label{proof:delete}
For a list $x$ of real numbers write $T(x)=\sum x_i/(\sum x_i^2)^{1/2}$, with value zero when the denominator vanishes. If $I$ contains $k$ entries and $y=x_{I^c}$, then
\[
 (T(x)_+)^2\le (T(y)_+)^2+k.
\]
In particular $T(x)>t>\sqrt{k}$ implies $T(y)>\sqrt{t^2-k}$. The same implication holds after reversing all signs.
\end{lemma}
\begin{proof}
Let $a=\|y\|_2$ and $b=\|x_I\|_2$. The positive part of the total numerator is bounded by $aT(y)_++b\sqrt k$, including when one of the norms vanishes. By Cauchy--Schwarz its square is at most $(a^2+b^2)(T(y)_+^2+k)$. Divide by $a^2+b^2$ if it is positive. The assertion at zero follows from the convention.
\end{proof}

For $0\le k\le t^2/2$, the two-sided Mills bounds at $t$ and $\sqrt{t^2-k}$ give $\bar\Phi(\sqrt{t^2-k})/\bar\Phi(t)\le C e^{k/2}$. For $k>t^2/2$ and integer $k\ge1$, $1\le C e^{2k}\bar\Phi(t)$ by the same bounds. These estimates explain why the deletion cost can be charged to a rare face even when the full sample contains more than one large observation.

\begin{lemma}[From scalar interval errors to a product]\label{proof:product}
Let $g_j$ and $g_j+e_j$ belong to $[0,1]$, put $s_j=1-g_j$ and $S=\sum_j s_j$. Suppose $|e_j|\le s_j/2$, and let $c_j$ be any first correction. Then
\[
 \left|\prod_j(g_j+e_j)-\prod_jg_j-\sum_j c_j\prod_{i\ne j}g_i\right|
 \le e^{1-S}\sum_j|e_j-c_j|
       + e^{1-S/2}\left(\sum_j|e_j|\right)^2 .
\]
If all $c_j=0$, the left-hand side also admits the bound
$e^{(1-S)/2}\sum_j|e_j|$.
\end{lemma}
\begin{proof}
Put $F(u)=\prod_j(g_j+ue_j)$ for $0\le u\le1$. Then
$0\le g_i+ue_i\le1-s_i/2\le e^{-s_i/2}$.
In $F''(u)$ at most two factors are absent, and $s_i\le1$, so
$|F''(u)|\le e^{1-S/2}(\sum_j|e_j|)^2$.
Taylor's integral remainder after the linear term is bounded by half this quantity. In $F'(0)$, $\prod_{i\ne j}g_i\le e^{1-S}$, which controls the replacement of $e_j$ by $c_j$. If $c_j=0$ integrate $F'(u)$ instead, dropping just one factor. None of these steps requires division by $g_j$.
\end{proof}

\begin{lemma}[Extending a characteristic-function gap to smaller frequencies]\label{proof:dilate}
Let $\varphi(u)=\E e^{iu^\top V}$ and suppose $|\varphi(u)|\le\rho<1$ for $\|u\|\ge b>0$. For $0<\|u\|< b$ put $m=\lceil b/\|u\|\rceil$. Then
\[
 1-|\varphi(u)|^2\ge (1-\rho^2)/m^2 .
\]
For a gap only up to radius $B$ the same conclusion holds whenever $m\|u\|\le B$. The constants apply to every member of a family satisfying the same gap.
\end{lemma}
\begin{proof}
For an independent copy $V'$, the deficit is $\E[1-\cos(u^\top(V-V'))]$. Since $|\sin(mx)|\le m|\sin x|$ for integers $m\ge1$, $1-\cos(mx)\le m^2(1-\cos x)$. Take the expectation and use the assumed gap at $mu$. The same proof permits other frequency coordinates to be present when the gap at $mu$ is uniform in them.
\end{proof}

\begin{lemma}[Integrating a tilted density bound on an orthant]\label{proof:gaussorth}
Let $G=N(0,R_J)$ on $\mathbb R^k$, $\kappa I\preceq R_J\preceq K I$ and $O=\{y:y\ge t\}$. Let $x_*$ minimize $x^\top R_J^{-1}x/2$ over $O$, set $v=R_J^{-1}x_*$, and choose $a(y)=v+\operatorname{sgn}(y-x_*)$ coordinatewise. Then
\[
 \int_O e^{a(y)^\top R_J a(y)/2-a(y)^\top y}\,dy\le C_{\kappa,K}^k G(O).
\]
In particular, a pointwise error at $y$ bounded by $d$ times the integrand has integrated error at most $d C_{\kappa,K}^k G(O)$.
\end{lemma}
\begin{proof}
Strict convexity gives a unique minimizer. Increasing any coordinate is feasible, so $v_j\ge0$; both directions are feasible at a slack coordinate, so $v_j(x_{*,j}-t_j)=0$. Put $I_*=x_*^\top v/2$, $z=y-x_*$ and $u=\operatorname{sgn}z$. The exponent equals
$-I_*-v^\top z-\|z\|_1+u^\top R_Ju/2$, and $u^\top R_Ju\le Kk$.
When $v_j>0$, $z_j\ge0$ and its one-dimensional integral equals $(1+v_j)^{-1}$. Otherwise it is at most two. The left side is thus at most $C_K^k e^{-I_*}\prod_j(1+v_j)^{-1}$.
For the reverse comparison integrate the Gaussian density at $x_*+z$ on $0\le z_j\le(1+v_j)^{-1}$. There $v^\top z\le k$ and $z^\top R_J^{-1}z\le k/\kappa$. The Gaussian normalizing constant is at least $(2\pi K)^{-k/2}$. Multiplying this density lower bound by the box volume proves the claim.
\end{proof}

\paragraph*{Removing Gaussian smoothing at open or closed faces.}
Let $O$ be an intersection of $k$ coordinate half-lines, $P$ a probability measure, $\nu=gG$ a finite signed measure with $g\in L^2(G)$, and $G=N(0,R_J)$ with unit marginal variances. Write $\gamma_\sigma=N(0,\sigma^2 I_k)$. For a vector $Z\sim P$, set
\[
 Q_j(d)=\sup_x P(|Z_j-x|\le d),\qquad
 t_\sigma(d)=\Pr_{\gamma_\sigma}\{\|z\|_\infty>d\},\qquad d>0.
\]
If the noise is at most $d$ in each coordinate and membership of $O$ changes, the starting point lies within $d$ of a face. This holds at an atom for either endpoint convention. Coupling the convolution by an independent noise vector and integrating absolute values gives
\begin{align}
 |P(O)-\nu(O)|
 &\le |(P*\gamma_\sigma)(O)-(\nu*\gamma_\sigma)(O)|
       +\sum_{j=1}^k Q_j(d)+t_\sigma(d) \notag\\
 &\quad+\|g\|_{L^2(G)}
        \big\{\min(1,Ckd)^{1/2}+t_\sigma(d)\big\}.
 \tag{F1}\label{eq:transferface}
\end{align}
Indeed the Gaussian mass of the union of the $k$ strips is at most $\min(1,Ckd)$, and $\int |g|\,dG\le\|g\|_2$. A useful scalar estimate follows by bounding the interval indicator by $e^{1/2}\exp[-(Z_j-x)^2/(2d^2)]$ and using Fourier inversion of this Gaussian:
\[
 Q_j(d)\le\frac{e^{1/2}d}{\sqrt{2\pi}}
          \int_{\mathbb R}e^{-d^2u^2/2}|\varphi_{Z_j}(u)|\,du .
\]
In particular, $|\varphi_{Z_j}(u)|\le B e^{-c\min(u^2,N)}$ gives $Q_j(d)\le C_c B(d+e^{-cN})$. These are absolute bounds. To deduce a relative bound one must also control $G(O)$ from below at the projection orders used in each proof.

\begin{lemma}[From intersections to a rectangle]\label{proof:bonf}
Let $A=\bigcap_{j=1}^p E_j^c$, let $P$ be a probability law, and let $S$ be a finite signed measure of total mass one. Put $E_J=\bigcap_{j\in J}E_j$. For $1\le m\le p$,
\[
 |P(A)-S(A)|\le
 \sum_{k=1}^{m}\sum_{|J|=k}|P(E_J)-S(E_J)|
 +\sum_{k=m}^{p}\sum_{|J|=k}|S(E_J)|.
\]
If $m=p$ the last sum can be omitted. If $G$ is a probability law, $N=\sum_j\mathbf1_{E_j}$, and each projection error for $|J|\le m$ is at most $\epsilon c^{|J|}G(E_J)$, the first sum is at most $\epsilon\,\E_G[(1+c)^N-1]$.
\end{lemma}
\begin{proof}
For any measure $Q$, write $B_r(Q)=1+\sum_{k=1}^r(-1)^k\sum_{|J|=k}Q(E_J)$. For $Q=P$, the two consecutive sums $B_{m-1}(P)$ and $B_m(P)$ bracket $P(A)$ by Bonferroni. Replace the probabilities in each endpoint by the corresponding signed masses. The error at either endpoint is at most the first displayed sum. Finite inclusion--exclusion gives $B_p(S)=S(A)$, so either signed endpoint lies within the stated absolute tail of $S(A)$. For $m=p$ compare the two full sums directly. Finally $\sum_{|J|=k}G(E_J)=\E_G\binom Nk$, by counting the violated subsets for each outcome. Sum in $k$ and use the binomial formula. For a two-sided interval take $E_j$ to be the union of its two disjoint exterior faces and distribute each intersection over compatible choices of signs.
\end{proof}

\begin{lemma}[Centered truncation at a fixed moment order]\label{proof:centertrunc}
Let $\E X=0$, $K_q=1+\E\|X\|^q<\infty$, $q>2$, and $u\ge1$ with $K_q u^{-q}\le1/2$. There is a centered law $P_u$ supported on $\|x\|\le u$ such that, for every integer $1\le j\le q$,
\[
 d_{\rm TV}(P_X,P_u)\le C K_q u^{-q},\qquad
 \big\|\E X^{\otimes j}-\E_{P_u}X^{\otimes j}\big\|_{\max}
       \le C K_q u^{j-q}.
\]
Replacing $n$ independent rows costs at most $CnK_qu^{-q}$ in the probability of any event in the experiment, including events that use further resampling with the same conditional rule.
\end{lemma}
\begin{proof}
Let $P_0$ be the law given $\|X\|\le u$ and put $m=\E_{P_0}X$. Markov's inequality bounds the removed probability by $K_qu^{-q}$. Centering of $P_X$ gives $\|m\|\le2K_q u^{1-q}$. If $m\ne0$, mix $P_0$ with an atom at $-um/\|m\|$ of mass $\alpha=\|m\|/(u+\|m\|)$; otherwise use $P_0$. The mean of the mixture is zero and $\alpha\le2K_qu^{-q}$. For the moment bound, the tail costs at most $\E[\|X\|^j;\|X\|>u]\le K_qu^{j-q}$. The change of the contribution inside the ball from conditioning, and the subsequent mixture perturbation, each cost at most a constant times $u^j K_q u^{-q}$. Couple rows independently and sum their mismatch probabilities. On agreement use identical resampling randomness.
\end{proof}

\begin{lemma}[Expansion in the row laws]\label{proof:rowinterp}
For finite-dimensional row laws $P_i,G_i$, set $\Delta_i=P_i-G_i$ and $G_i(t)=G_i+t\Delta_i$. Use $*$ for convolution, $\Delta_I=*_{i\in I}\Delta_i$, and use unit mass at zero for an empty convolution. For $1\le k\le n$,
\begin{align*}
 *_{i=1}^{n}P_i
 & =\sum_{|I|<k}\Delta_I*\mathop{*}_{i\notin I}G_i\\
 &\quad+k\sum_{|I|=k}\int_0^1(1-t)^{k-1}
             \Delta_I*\mathop{*}_{i\notin I}G_i(t)\,dt .
\end{align*}
Suppose each integral integrand, tested against the event under consideration, has absolute value at most $C\prod_{i\in I}d_i$ for deterministic $d_i\ge0$. Then the remainder is at most $C(\sum_i d_i)^k/k!$.
\end{lemma}
\begin{proof}
Against any bounded measurable test, $H(t)=*_{i}G_i(t)$ is a polynomial. Because each factor is affine, its $j$th derivative is $j!\sum_{|I|=j}\Delta_I*(\mathop{*}_{i\notin I}G_i(t))$. Taylor's formula for $H(1)$ about zero gives the identity. Integrating $k(1-t)^{k-1}$ gives one. Expanding $(\sum_i d_i)^k$ counts each product of $k$ distinct factors $k!$ times and has only nonnegative additional terms.
\end{proof}

For identical rows the sum of order $m$ has multiplicity $\binom nm$. Conditional on a wild-bootstrap design the row laws usually differ and the subset sum must be kept. The estimates on derivatives of the smoothed test, proved below for each experiment, are what permit the use of the remainder bound.

\begin{lemma}[A quantile bracket in rank units]\label{lem:bracket}
Let $F$ be a CDF, $G$ strictly increasing on a central interval, and $F(G^{-1}(b))=b+h(b)+e(b)$ there. Suppose $\|e\|_\infty\le v$, $\|h\|_\infty\le u$ and $|h(b)-h(c)|\le u|b-c|$ with $u\le1/4$. For interior $a$ whose distance to the endpoints exceeds $2u+3v$, the generalized inverse is bracketed by $G^{-1}(a-h(a)\pm 2(v+u^2))$, interpreting the lower endpoint by a limit.
\end{lemma}
\begin{proof}
At $b=a-h(a)\pm d$ the error in $h(b)-h(a)$ has absolute value at most $u(u+d)$. Take $d=2(v+u^2)+\epsilon$. Then $d>v+u(u+d)$, so the two evaluations of $F$ lie strictly below and above $a$. Use monotonicity and let $\epsilon\downarrow0$. For the small fixed gates used below $d+u$ stays within the enlarged interval; equivalently one can impose this inclusion directly. Taylor expansion of $G^{-1}$ with $G'\asymp f$ and $|G''|/f^2\le C$ converts the rank bound into a statistic width $O((v+u^2)/f)$.
\end{proof}

\begin{lemma}[Separating laws with matching moments]\label{proof:mommatch}
Fix $m\ge0$ and a function $g$ on a set $I\subset[0,\infty)$ containing more than $m+1$ points. If $g$ does not agree on $I$ with a polynomial of degree at most $m$ in $t^2$, there are two probability measures $H_+,H_-$ supported on a common set of $m+2$ points of $I$ whose even moments agree through degree $2m$, yet $\int g\,dH_+\ne\int g\,dH_-$.
\end{lemma}
\begin{proof}
Interpolate $g$ in $t^2$ at $m+1$ distinct points. Choose one more point where the interpolant differs from $g$. The matrix whose rows are the evaluations of $1,t^2,\ldots,t^{2m}$ has rank $m+1$ by the Vandermonde determinant. The vector of $g$-values lies outside its row space. Hence a vector in the nullspace has nonzero scalar product with those values. Its coordinates sum to zero because the first row consists of ones. Divide its positive and negative parts by their common positive mass. The resulting measures have the stated properties.
\end{proof}

In both lower-bound applications the retained Edgeworth value is the same for the two laws. If their actual probabilities differ by $d$, at least one approximation error is at least $d/2$ by the triangle inequality.

\begin{lemma}[One exceptional row and a coverage lower bound]\label{proof:onemark}
Mark the $n$ rows independently with probability $\pi$. Given the number $N$ of marks, suppose that the conditional acceptance probability $g_N$ is independent of $\pi$. Write $C_\pi$ for unconditional acceptance and $\lambda=n\pi$. Then
\[
 |C_\pi-C_0-\lambda(g_1-g_0)|\le \tfrac32\lambda^2 .
\]
If $\lambda\to0$ and $|g_1-g_0|\ge d>0$ eventually, at least one of $|C_\pi-a|,|C_0-a|$ is at least $d\lambda/4$ for all sufficiently large $n$.
\end{lemma}
\begin{proof}
Subtract $g_0$ in the binomial mixture. The single-mark probability differs from $\lambda$ by $\lambda[1-(1-\pi)^{n-1}]\le\lambda^2$. The remaining terms have total absolute value at most $\PP(N\ge2)\le\lambda^2/2$. Thus $|C_\pi-C_0|\ge d\lambda/2$ eventually. The triangle inequality proves the second assertion.
\end{proof}

\subsection{Independent coordinates and sharpness}\label{proof:indroute}
We first develop the fourth-moment argument. Section~\ref{sec:product-frac-proof-new} gives the scalar and product bounds used in Theorem~\ref{thm:qbelow}\textup{(ii)} throughout $3<q\le4$. In both arguments Lemma~\ref{proof:product} is the step that introduces $p$.
The scalar fourth-moment input comes from \citet[Corollary~2.4]{SangGe}, building on the self-normalized moderate-deviation theory of \citet{JSW}. The passage from marginal to hyper-rectangle probabilities uses independence, as in \citet{Das}. Here we retain the first correction in the product. 
\subsubsection{Independent coordinates}
\label{sec:product}
Let $Y_{ij}=X_{ij}/(E X_{ij}^2)^{1/2}$, where all marginal means
are zero and variances are positive. The rows are iid and coordinates
within each row are independent, with possibly different marginal laws.
We assume $\max_j E|Y_{1j}|^4\le M$. Put
$T_j=\sum_iY_{ij}/(\sum_iY_{ij}^2)^{1/2}$ with value zero for a zero
denominator, $\ell=\log(ep)$, $\gamma_j=E Y_{1j}^3$, and
$h_j(x)=\gamma_j(1+2x^2)\phi(x)/6$, with $h_j(\pm\infty)=0$.
For $A=\prod_j[a_j,b_j]$, write
\[
 g_j=\Phi(b_j)-\Phi(a_j),\qquad d_j=h_j(b_j)-h_j(a_j),
 \]
 \[
 G(A)=\prod_jg_j,\qquad D(A)=\sum_j d_j\prod_{k\ne j}g_k.
\]
The correction $D$ is well-defined for zero-width intervals. The
univariate polynomial agrees with the studentized correction discussed
by \citet{HallWang}.

\begin{theorem}\label{thm:product-md}
There are constants $C,c>0$ depending only on $M$ such that, if
$\ell^3\le cn$,
\begin{equation}
 \sup_A|P(T\in A)-G(A)-n^{-1/2}D(A)|
 \le C\{\sqrt{\ell/n}+\ell^3/n\}.
 \label{eq:product-md}
\end{equation}
If all $\gamma_j=0$, then for $\ell^2\le cn$,
\begin{equation}
 \sup_A|P(T\in A)-G(A)|\le C\{\sqrt{\ell/n}+\ell^2/n\}.
 \label{eq:product-zero}
\end{equation}
The bounds apply to every choice of open or closed finite endpoints.
\end{theorem}

\begin{proof}
Write $r(x)=1-\Phi(x)$ for $x\ge0$ and $h=1+x$.
By Corollary~2.4 of \citet{SangGe}, for each scalar
coordinate $U$, standardized to have mean zero and variance one, and
$S=\sum_i U_i/(\sum_i U_i^2)^{1/2}$,
\begin{equation}
 P(S\ge x)= r(x)\exp\{-\gamma x^3/(3\sqrt n)+O_M(h^4/n)\}
               (1+O_M(h/\sqrt n)).
 \label{eq:product-sg}
\end{equation}
Here the truncated third-moment contribution is bounded by the fourth
moment using $E|U|^3{\bf1}_{|U|>\sqrt n/(1\vee x)}
\le M(1\vee x)/\sqrt n$.
The estimate applies in both ranges below. The convention for zero
denominators costs at most $(1-1/M)^n$, absorbable in the errors there.
The right tail with a strict endpoint follows by taking thresholds
decreasing to $x$, and the left tail by reflection. Mills' bounds give
$(1+2x^2)\phi(x)/(6r(x))=x^3/3+O(1+x)$.
For $x\le H=\delta n^{1/6}$, Taylor expansion now approximates
$P(S\ge x)$ by $r(x)-n^{-1/2}\gamma(1+2x^2)\phi(x)/6$
with absolute error $C_M r(x)(h/\sqrt n+h^6/n)$.
When $\gamma=0$ the analogous error is
$C_Mr(x)(h/\sqrt n+h^4/n)$ up to $H=\delta n^{1/4}$.
Choose $\delta>0$ sufficiently small in terms of $M$.

We may remove endpoints beyond $H$ in absolute value, at error $O(n^{-2})$
if $c$ in the dimension assumption is sufficiently small. For instance,
a finite upper endpoint $>H$ can be replaced by $+\infty$, while a
constraint requiring $T_j>H$ has probability at most $C r(H)$. The
other tails follow by reflection. Truncating all endpoints changes the
product two-term Edgeworth expansion by at most a polynomial in $p$ and $H$
times $e^{-H^2/2}$, by telescoping its explicit formula. The same
bound applies when an entire hyper-rectangle lies beyond a cutoff.
Choose $c$ so that $p^3(1+H)^4e^{-H^2/2}\le n^{-2}$
for all large $n$. These arguments also cover inequalities with equality at their
endpoints. Constants can be increased for bounded $n$.

Let $s_j=1-g_j$, $S_0=\sum_j s_j$ and
$e_j=P(T_j\in[a_j,b_j])-g_j$. Every finite face of magnitude $x$ has
$r(x)\le s_j$. To bound the change in an interval probability, we
may use the small tail on either side of each face, including its
proper strict or non-strict version. Thus the preceding estimates
bound $|e_j-d_j/\sqrt n|$ by the sum of the two corresponding
tail remainders. They give $|e_j|\le s_j/2$ by the choice of $\delta$
and for large $n$. For each fixed $k\ge0$,
\begin{equation}
 \sum_{\rm faces}r(x)(1+x)^k\le C_k(1+S_0)\ell^{k/2}.
 \label{eq:product-entropy}
\end{equation}
Indeed, for $x\le\sqrt{4\ell}$ sum $r(x)\le 2S_0$, and for larger
$x$ bound each summand by $C_k\ell^{k/2}p^{-2}$.
Apply Lemma~\ref{proof:product} with $c_j=d_j/\sqrt n$. By \eqref{eq:product-entropy},
$\sum_j|e_j|\le C(1+S_0)\ell^{3/2}/\sqrt n$ and the first term of that lemma is at most
$C e^{-S_0}(1+S_0)(\sqrt{\ell/n}+\ell^3/n)$. The quadratic remainder is $O(\ell^3/n)$ since $(1+S_0)^2e^{-S_0/2}$ is bounded. Independence identifies the product with the rectangle probability, giving \eqref{eq:product-md}.
In the zero-skewness case $d_j=0$ throughout. The first-derivative
bound on $[0,1]$ and \eqref{eq:product-entropy} with $k=1,4$ give
\eqref{eq:product-zero}.
\end{proof}

\begin{remark}
For fixed $p$ the term $O(n^{-1/2})$ in these estimates cannot be
removed without a smoothing assumption: centered Rademacher coordinates
give $P(T_1=0)\asymp n^{-1/2}$ along even $n$. Under
$\ell\gtrsim n^{1/5}$ the general bound is $O(\ell^3/n)$,
and under $\ell\gtrsim n^{1/3}$ the zero-skewness bound is
$O(\ell^2/n)$. The corresponding convergence ranges are
$\log p=o(n^{1/3})$ and $\log p=o(\sqrt n)$, respectively.
The latter dimension scale agrees with that of \citet{Das}
under the zero-third-moment assumptions of his Theorem~3. The hypothesis
in \eqref{eq:product-zero} is a zero signed third moment; symmetry
is sufficient. The scalar work of \citet{Beckedorf} provides higher nonuniform expansions under its own
regularity and symmetry assumptions.
\end{remark}

\paragraph{Sharpening the product bound under a uniform marginal Cram\'er condition}
\label{sec:product-cramer}
Assume in addition that, for fixed $0<b_{\rm C}<\infty$ and $0<\rho<1$,
\begin{equation}
 \sup_j\ \sup_{s^2+t^2\ge b_{\rm C}^2}
 \left|E\exp\{isY_{1j}+it(Y_{1j}^2-1)\}\right|\le\rho .
 \label{eq:product-cramer}
\end{equation}
The uniform Cram\'er condition for the full row implies
\eqref{eq:product-cramer} by restriction to a single coordinate.

\begin{lemma}\label{lem:product-tilt}
Let $U$ be a standardized scalar marginal satisfying the fourth-moment
and Cram\'er bounds above. Write $\gamma=EU^3$, $h=1+x$ and
$c_1(x)=\gamma(1+2x^2)\phi(x)/6$. Uniformly for $0\le x\le\delta n^{1/6}$,
\[
 |P(T_1\ge x)-r(x)+c_1(x)/\sqrt n|
 \le C r(x)h^6/n.
\]
If $\gamma=0$ this holds with $h^4/n$ instead and
$0\le x\le\delta n^{1/4}$. Constants depend only on $M,b_{\rm C},\rho$.
Both statements apply to the strict upper tail.
\end{lemma}

\begin{proof}
Put $\tau=\sqrt n/h$, $U'=U{\bf1}_{|U|\le\tau}$,
$Q=(U')^2-1$, $W=U'-xQ/(2\sqrt n)$,
$D=n^{-1}\sum_i Q_i$ and $B=n^{-1/2}\sum_iW_i$.
Use the (uncentered) truncated variables first. Changing $\tau$ by a
factor between $1/2$ and $2$ affects only constants in the following
estimates. Set $a=1\vee x$ and $u=x/(2\sqrt n)$.
The bound $|W|\le C(|U'|+n^{-1/2}h)$ follows from $u\tau\le1/2$,
so $E|W|^4\le C$ and $a|W|/\sqrt n\le C$. Direct expansion yields
\begin{align}
 |EW|&\le Ch^3/n^{3/2},&
 EW^2&=1-x\gamma/\sqrt n+O(h^2/n),\nonumber\\
 EW^3&=\gamma+O(h/\sqrt n).\label{eq:prod-cumulants}
\end{align}
For example, $|E(U')^m-EU^m|\le M\tau^{m-4}$ for $1\le m\le3$
and $E|U'|^m\le M\tau^{m-4}$ for $m\ge4$.
These inequalities applied to the expansions of $(U'-uQ)^m$ give
\eqref{eq:prod-cumulants}. Let $m(z)=E\exp(zW/\sqrt n)$.
For $z=a+it$ with $|t|\le C_0\sqrt{\log(en)}$, the fourth-order
Taylor bound for $e^v$ uses only $e^{(\mathrm{Re}\,v)_+}|v|^4$.
Together with the Taylor series of $\log(1+v)$ at zero this gives
\begin{align}
 n\log m(z)&=z^2/2+
 P_x(z)/\sqrt n+O((h+|t|)^4/n),\nonumber\\
 P_x(z)&=\gamma(z^3/6-xz^2/2).\label{eq:prod-logmgf}
\end{align}
The logarithm is the branch at $1$; $m(z)-1=O((h+|t|)^2/n)$.
Here and below bounded $n$ can be absorbed into the constants.

We record two consequences under the row law tilted by
$e^{aW/\sqrt n}/m(a)$; denote its expectation by $E_a$. The tilted
law of $W$ differs in total variation by $O(h/\sqrt n+\tau^{-4})$
from the law of $U-u(U^2-1)$. This follows by coupling the truncation
and using $E|e^{aW/\sqrt n}-1|\le C a E|W|/\sqrt n$.
Its characteristic function therefore has modulus at most
$(1+\rho)/2$ outside $[-b_{\rm C},b_{\rm C}]$ for all sufficiently large $n$, since
the original two-dimensional frequency is $(t,-ut)$. At a smaller
frequency $v\ne0$, choose the smallest integer $k$ with $k|v|\ge b_{\rm C}$.
Applying $1-\cos(kz)\le k^2(1-\cos z)$ to the symmetrized variable
yields the modulus bound $e^{-c\min(v^2,1)}$ at every frequency.
The full sum $B$, or a sum over half the sample still divided by
$\sqrt n$, thus has characteristic function under the tilt bounded by
\begin{equation}
 \exp\{-c\min(t^2,n)\}.
 \label{eq:prod-cf-tilt}
\end{equation}
In particular its probability in any interval of length $d$ is at most
$C(d+n^{-2})$. To see this directly, center the nonnegative kernel
$(\sin w/w)^2$ at the interval midpoint and scale it by
$d+n^{-2}$. Its Fourier transform has compact support, and the resulting
bound is $C(d+n^{-2})\int_{|t|\le 2/(d+n^{-2})}
e^{-c\min(t^2,n)}dt$.

The second consequence concerns the tilted square fluctuations. Set
$A_0=h/\sqrt n$ in general, and $A_0=h^2/n$ when $\gamma=0$.
Then
\begin{equation}
 |E_aQ|\le C A_0,\qquad E_a Q^2\le C.\label{eq:prod-D}
\end{equation}
Indeed, $EQ=O(h^2/n)$, $E(QW)=\gamma+O(h/\sqrt n)$, and
$E[|Q|W^2]\le C$. Expand the tilt through degree one and use its
bounded real exponent. For either half-sum $D_0=n^{-1}\sum_{i\in I}Q_i$,
and every fixed $C_1>0$, these bounds give
\begin{equation}
 E_a e^{C_1 h^2 |D_0|}\le C,\qquad
 E_a[D_0^2 e^{C_1h^2 |D_0|}]
 \le C(n^{-1}+A_0^2+h^4/n^2).\label{eq:prod-dexp}
\end{equation}
For details, let $K(v)=\log E_a e^{vD_0}$. For $|v|\le C_1 h^2$,
each exponent $v Q_i/n$ is bounded in absolute value. Under this
additional tilt the second moment of $Q_i$ is bounded uniformly by
\eqref{eq:prod-D}. Thus $0\le K''(v)\le C/n$,
$|K'(0)|\le C A_0$ and $|K(v)|\le C(|v|A_0+v^2/n)\le C$ in the
specified ranges. Evaluate the moment generating function and its
second derivative at both endpoints to prove \eqref{eq:prod-dexp}.

\emph{Linear tail.}
One may invert the characteristic function of the exponentially tilted
$B$ on the line $\mathrm{Re}\,z=a$ to obtain its tail. For absolute
convergence first add an independent $n^{-4}N(0,1)$ to $B$. The
Bromwich formula for the smoothed tail is
\[
 \frac{1}{2\pi}\int_{\mathbb R}
 e^{-zx}\, m(z)^n e^{n^{-8}z^2/2}\,\frac{dt}{z},
 \qquad z=a+it .
\]
It follows by Fourier inversion of the smoothed density and integration
of $e^{-ay}$ over $y\ge x$. Removing the noise costs
$O(e^{-x^2/2} n^{-2})$: the probability that its magnitude exceeds
$n^{-2}$ is $O(e^{-n^4/4})$, and the remaining disagreement is bounded
using \eqref{eq:prod-cf-tilt} on the interval $[x-n^{-2},x+n^{-2}]$
after tilting back. Here $m(a)^ne^{-ax}\le C e^{-x^2/2}$ by
\eqref{eq:prod-logmgf}. High frequencies $|t|>C_0\sqrt{\log(en)}$
contribute at most $C e^{-x^2/2} n^{-3}$ by \eqref{eq:prod-cf-tilt}
and the Gaussian multiplier (choose $C_0$ large).
On the remaining frequencies use \eqref{eq:prod-logmgf} to replace
$m(z)^n$ with $e^{z^2/2}(1+P_x(z)/\sqrt n)$. The absolute integral
error is bounded by
\[
 C e^{-x^2/2}\int_{\mathbb R} e^{-t^2/2}
 \frac{(h+|t|)^m}{na}\,dt
 \le C r(x)h^m/n,
\]
with $m=6$ in general and $m=4$ if $\gamma=0$. Indeed, the real Gaussian factor is exactly $e^{a^2/2-t^2/2}$, and
$|P_x(z)|/\sqrt n+ (h+|t|)^4/n\le C$ on the low-frequency
range, and the square of $P_x(z)/\sqrt n$ is absent in the latter
case. Constants absorb $e^{a^2/2-ax+x^2/2}\le e^{1/2}$.
Deleting the smoothing multiplier in the Gaussian polynomial integral
has smaller error, by $|e^{n^{-8}z^2/2}-1|\le
Cn^{-8}|z|^2 e^{n^{-8}a^2/2}$. Gaussian inversion gives
$r(x)+\gamma\{\phi''(x)/6+x\phi'(x)/2\}/\sqrt n
=r(x)-c_1(x)/\sqrt n$. This proves the stated bound for $B$.

\emph{Return to the nonlinear statistic.}
For a positive truncated denominator the original truncated event
is $B\ge x-xr_0(D)$, where
$r_0(v)=1+v/2-\sqrt{1+v}\ge0$ for $v\ge-1$.
The bounds $r_0(v)\le C\min(v^2,|v|)$ hold throughout this domain.
A zero truncated denominator has probability $O(e^{-cn})$, since
$E(U')^2\ge1/2$ and $E(U')^4\le M$. Split $D=D_1+D_2$ into two
half-sums. If the nonlinear and linear indicators disagree, then,
for one of $i=1,2$,
\[
 x-C x\min(D_i^2,|D_i|)\le B\le x .
\]
Conditional on half $i$ under the tilt, the other half has interval
probability bounded as in \eqref{eq:prod-cf-tilt}. Tilting back costs
at most $C e^{-x^2/2}e^{Ch^2|D_i|}$ on that interval.
By \eqref{eq:prod-dexp} the nonlinear error divided by $r(x)$ is
at most $C h\{x(n^{-1}+A_0^2+h^4/n^2)+n^{-2}\}$,
since $e^{-x^2/2}/r(x)\le C h$.
This is $O(h^4/n)$ in both stated ranges. This argument works with
either strict or non-strict inequalities.

\emph{Restore the deleted observations.}
For $x\le2$ the probability of any deleted observation is
$O(n\tau^{-4})=O(1/n)$. For $x>2$, inclusion of a deleted observation
can affect the upper tail only if one of the original and truncated
statistics exceeds $x$ (allowing equality). For the original statistic,
removing its marked row forces the remaining statistic to be at least
$\sqrt{x^2-1}$, since $(s+z)/\sqrt{1+z^2}\le\sqrt{1+s_+^2}$.
Equation \eqref{eq:product-sg} for the retained rows yields the bound
$C r(\sqrt{x^2-1})\le C' r(x)$ in both ranges (here
$s_+=\max(s,0)$). For the truncated statistic the marked observation
is zero, and the retained truncated tail at $x$ is at most $Cr(x)$
by the already proved truncated estimate with $n-1$ rows and the same
cutoff. If necessary choose $\delta$ half as large in the conclusion
as in the truncated estimate to allow for $n-1$.
Independence from the deleted row and summation over its possible
indices give a total cost at most $C nP(|U|>\tau)r(x)
\le C r(x)h^4/n$. This proves the lemma.
\end{proof}

\begin{theorem}\label{thm:product-cramer}
Under the product fourth-moment assumptions and \eqref{eq:product-cramer},
\[
 \sup_A|P(T\in A)-G(A)-n^{-1/2}D(A)|
 \le C\ell^3/n\qquad (\ell^3\le cn).
\]
If all $\gamma_j=0$, then
$\sup_A|P(T\in A)-G(A)|\le C\ell^2/n$ for $\ell^2\le cn$.
\end{theorem}
\begin{proof}
Use Lemma~\ref{lem:product-tilt} in place of
\eqref{eq:product-sg} in the product proof, reflecting each lower
face. Equation~\eqref{eq:product-entropy} then bounds the aggregate
linear remainder by $C(1+S_0)\ell^3/n$ (respectively
$C(1+S_0)\ell^2/n$). The interpolation estimates and truncation argument
are unchanged.
\end{proof}

\subsubsection{Lower bounds from product laws}\label{low:sec}
For these constructions all scalar entries are independent copies of a centered,
variance-one random variable $Y$. Set $M_{n,p}=\max_{j\le p}T_{nj}$,
$g_p(x)=\Phi(x)^p$, and
\[
  e_{n,p}(x)=\frac{p\,\Phi(x)^{p-1}}{\sqrt n}\,
       \frac{E Y^3}{6}(1+2x^2)\phi(x).
\]
Thus $g_p+e_{n,p}$ is the classical first additive studentized expansion on
the hyper-rectangle $(-\infty,x]^p$. The maximization over hyper-rectangles permits us
to use just this family to give lower bounds for the ordinary and corrected
errors. The results concern the raw self-normalized statistic, in contrast
to the ordinary normalized sum treated in \citet{Koike}.

\begin{proposition}[Nonzero skewness]\label{low:skew}
One may take $Y$ bounded with a continuous density and
$\gamma=E Y^3>0$. Let $x$ solve $p\bar\Phi(x)=2$ and set
$d=\gamma x^3/(3\sqrt n)$. As $\log p\to\infty$ with $\log p=o(n^{1/3})$,
\[
 P(M_{n,p}\le x)-g_p(x)\sim 2e^{-2}d .
\]
If also $n^{1/5}=o(\log p)$, then
\[
 P(M_{n,p}\le x)-g_p(x)-e_{n,p}(x)
 \sim e^{-2}d^2\sim \frac{8e^{-2}\gamma^2}{9}\frac{(\log p)^3}{n}.
\]
At $\log p\sim c n^{1/3}$, the limits of $P(M_{n,p}\le x)$,
$g_p(x)$ and $g_p(x)+e_{n,p}(x)$ are respectively
$\exp(-2e^{-d_0})$, $e^{-2}$ and $e^{-2}(1+2d_0)$,
where $d_0=\gamma(2c)^{3/2}/3$. Their difference (first minus third) is positive for $0<d_0<d_*$, zero at $d_*$, and negative for $d_0>d_*$, with $d_*$ as in Section~\ref{sec:pop-sharp}.
\end{proposition}
\begin{proof}
Take a centered, standardized beta variable with parameters $2,3$.
Write $h=\bar\Phi(x)=2/p$ and
$u=P(T_{n1}>x)/h$. Corollary~2.4 of \citet{SangGe} gives
\[
 u=\exp\{-d+O((1+x)^4/n)\}\{1+O((1+x)/\sqrt n)\}.
\]
Here $x\sim\sqrt{2\log p}$ and continuity removes endpoint distinctions.
In the first range $u=1-d+o(d)$.
In the second range $(1+x)/\sqrt n=o(d^2)$ and $(1+x)^4/n=o(d^2)$,
so $u=1-d+d^2/2+o(d^2)$. With $f_p(v)=(1-hv)^p$ one has
$f_p(1)=g_p(x)$, $f_p'(1)\to-2e^{-2}$ and
$f_p''(1)\to4e^{-2}$, with third derivative bounded near $1$.
Independence gives $P(M_{n,p}\le x)=f_p(u)$. Mills' ratio yields
$e_{n,p}(x)=-f_p'(1)[d+O((1+x)/\sqrt n)]$.
Taylor expansion at $v=1$ proves both equivalent orders. At the
boundary $u\to e^{-d_0}$ and the three limits follow directly.
For the sign of the limit write $H(d)=\exp(2(1-e^{-d}))-1-2d$. The discrepancy is $e^{-2}H(d_0)$. Direct differentiation gives $H(0)=H'(0)=0$ and
\[
 H''(d)=2e^{-d}(2e^{-d}-1)\exp(2(1-e^{-d})).
\]
Thus $H'$ increases up to $\log 2$, then decreases strictly to $-2$. It has exactly one positive zero. The function $H$ increases up to that zero, then decreases to $-\infty$. It follows that $H$ has exactly one positive root $d_*$ and has the stated sign on either side. Also $H(d)=d^2+O(d^3)$ at zero. For a sequence exceeding this boundary
one may test only $\lfloor\exp(c n^{1/3})\rfloor$ coordinates with
$c>0$ small.
\end{proof}

\begin{proposition}[Sharp remainder for the two-term Edgeworth expansion throughout the subcritical range]
\label{low:allskew}
For the standardized beta $(2,3)$ law in Proposition~\ref{low:skew}, the
signed-error equivalent in that proposition holds whenever
$\log p\to\infty$ and $\log p=o(n^{1/3})$, without a lower growth
restriction.
\end{proposition}
\begin{proof}
This marginal satisfies \eqref{eq:product-cramer}. Indeed its compactly
supported density has bounded variation. The integral against
$e^{i(sy+vy^2)}$ tends to zero uniformly as $|(s,v)|\to\infty$:
if $|v|$ is large, the quadratic phase estimate is $O(|v|^{-1/2})$
(split at distance $|v|^{-1/2}$ from the stationary point and integrate
by parts on the two remaining intervals). For bounded $v$ and
$|s|\to\infty$ the phase derivative is bounded away from zero and a
single integration by parts suffices. The modulus is strictly less
than one at all nonzero frequencies since the density is positive on
an interval and the phase polynomial is nonconstant. The same scalar
argument and the symmetrization argument of \eqref{eq:prod-cf-tilt}
give a bound $\exp\{-c\min(1,s^2+v^2)\}$ on the characteristic function modulus of the marginal pair. Multiplication shows the dimension-uniform joint
condition for the product law.

Take $x$ with $p\bar\Phi(x)=2$ and $d=\gamma x^3/(3\sqrt n)$.
Thus $x\to\infty$ and $x=o(n^{1/6})$. The cutoffs in
Lemma~\ref{lem:product-tilt} exceed the support eventually.
In its linear-tail inversion keep the additional term
$P_x(z)^2/(2n)$ when exponentiating \eqref{eq:prod-logmgf}.
On the low-frequency range $z=x+it$ the error after dividing by the
absolute Gaussian factor is bounded by
\[
 C\{(1+x+|t|)^4/n+(1+x+|t|)^9/n^{3/2}\}.
\]
This follows directly from the quartic log-transform remainder and
the cubic Taylor error in the exponential of $P_x(z)/\sqrt n$.
Gaussian integration with the factor $1/z$ bounds the relative tail
error by $O((1+x)^4/n+(1+x)^9/n^{3/2})=o(d^2)$.
The high-frequency and desmoothing errors from the lemma are also
$o(\bar\Phi(x)d^2)$, including the Gaussian times the polynomial of
degree six. Its nonlinear shell estimate is
$O(\bar\Phi(x)(1+x)^4/n)=o(\bar\Phi(x)d^2)$.
The additional term contributes the relative amount
\[
 \frac{e^{-x^2/2}}{4\pi n\bar\Phi(x)}
 \int_{\mathbb R} e^{-t^2/2}\frac{P_x(x+it)^2}{x+it}\,dt
 \ \sim\ \frac{\gamma^2 x^6}{18n}=\frac{d^2}{2}.
\]
Indeed $P_x(x+it)/x^3\to-\gamma/3$ for fixed $t$, $x/(x+it)\to1$,
and their normalized product is bounded by $C(1+|t|)^6$.
Mills' ratio and dominated convergence prove the equivalent.

Write $b=c_1(x)/(\sqrt n\bar\Phi(x))$ as in
Lemma~\ref{lem:product-tilt}, so $b\sim d$. We have proved
$u=P(T_{n1}>x)/\bar\Phi(x)=1-b+d^2/2+o(d^2)$.
For $f_p(v)=(1-2v/p)^p$ the two-term Edgeworth expression is exactly
$f_p(1)-f_p'(1)b$. This identity retains all finite-$p$ terms even
when $1/p$ exceeds $d^2$. Since $f_p'(1)\to-2e^{-2}$,
$f_p''(1)\to4e^{-2}$ and $f_p'''$ is uniformly bounded near one,
\[
 P(M_{n,p}\le x)-g_p(x)-e_{n,p}(x)
 = f_p'(1)\,d^2/2+ f_p''(1)\,b^2/2+o(d^2)
 \sim e^{-2}d^2
 \sim \frac{8e^{-2}\gamma^2}{9}\frac{(\log p)^3}{n}.
 \qedhere
\]
\end{proof}

\begin{proposition}[Zero skewness]\label{low:sym}
Take $Y$ standard normal, so that the entire first correction vanishes.
Let $p\bar\Phi(x)=1$. If $\log p\to\infty$ and
$\log p=o(\sqrt n)$, then
\[
 P(M_{n,p}\le x)-g_p(x)
     \sim e^{-1}\frac{(\log p)^2}{n}.
\]
At $\log p\sim c\sqrt n$, the true maximum probability tends to
$\exp(-e^{-c^2})$ and the Gaussian maximum probability tends to $e^{-1}$.
Thus a uniform zero-skewness result allowing $\log p\asymp\sqrt n$
is impossible even with Gaussian entries. This gives a necessary
dimension restriction. For $\log p=o(\sqrt n)$, sufficiency under the
spectral and projected Cram\'er conditions follows from
Corollary~\ref{cor:two-growing} at $q=4$.
\end{proposition}
\begin{proof}
The scalar statistic has the law of $\sqrt n$ times a coordinate of a
uniform point on the unit sphere in $\mathbb R^n$. On $|t|<\sqrt n$ its
density divided by $\phi(t)$ is
\[
 r_n(t)=\frac{\sqrt2\,\Gamma(n/2)}{\sqrt n\,\Gamma((n-1)/2)}
             e^{t^2/2}(1-t^2/n)^{(n-3)/2},
\]
and it is zero outside this interval. Stirling's formula and Taylor's
formula give, for $0\le t\le\sqrt{n/2}$,
\[
 \log r_n(t)=-\frac{t^4}{4n}
       +O\left(\frac{1+t^2}{n}+\frac{t^4+t^6}{n^2}\right).
\]
Moreover $r_n(t)$ is bounded uniformly in $t,n\ge6$:
its logarithmic derivative on the positive half-axis is
$t(3-t^2)/(n-t^2)$, so its maximum occurs at $\sqrt3$.
Using the lower Taylor bound for the logarithm on $t^2/n\le1/2$
therefore gives $|1-r_n(t)|\le C(1+t^4)/n$ there; outside this range
the same inequality follows from boundedness. Write $t=x+v/x$ in the
Gaussian tail integral. Its conditional density in $v\ge0$ is
$\phi(x+v/x)/(x\bar\Phi(x))\to e^{-v}$ and is bounded by $C e^{-v}$.
For $x\to\infty$, $x^4/n\to0$, one has
$(1-r_n(x+v/x))/(x^4/n)\to1/4$ pointwise with bound
$C(1+v)^4$. Dominated convergence gives
$P(T_{n1}>x)/\bar\Phi(x)=1-x^4/(4n)+o(x^4/n)$.
For $x^4/(4n)\to c^2>0$ the same argument, now using the uniform
bound on $r_n$, gives a tail ratio tending to $e^{-c^2}$.
For $p\bar\Phi(x)=1$, apply $v\mapsto(1-v/p)^p$ to these ratios,
using its derivative at $1$, which tends to $-e^{-1}$.
\end{proof}

Both examples have $R=I_p$ and satisfy a uniform Cram\'er condition for $(Y_j,Y_j^2-1)_{j\le p}$. Indeed the scalar
pair's characteristic function tends to zero at infinity: this follows
by truncation to a compact interval, smooth approximation of the density,
and the elementary first- or second-derivative oscillatory integral bound
for a linear--quadratic phase. Its modulus is strictly below one away
from the origin, and the pair has positive definite covariance. It follows
that the scalar modulus is bounded by
$\exp[-c\min(1,s^2+t^2)]$. Independence gives a uniform bound strictly
below one whenever the full frequency has norm at least one.

\begin{proposition}[A lattice lower bound]\label{prop:lattice}
Take independent Rademacher entries. There is an absolute $c>0$ such that, for large $n$ and $\ell\le c n$,
\[
 \sup_t|P(M_n\le t)-\Phi(t)^p|\ \ge\ c\sqrt{\ell/n}.
\]
Together with Proposition~\ref{low:sym} this identifies both orders in the zero-skewness bound of Theorem~\ref{thm:product-md} over its class.
\end{proposition}
\begin{proof}
Each coordinate, hence also the maximum, belongs to a lattice of span $2/\sqrt n$. Let $u=\Phi^{-1}(2^{-1/p})$. Throughout $|x-u|\le2/\sqrt n$, Mills' bounds and $\ell\le cn$ imply $p\bar\Phi(x)\asymp1$ and $p\phi(x)\asymp\sqrt\ell$, uniformly for $p\ge2$ (for bounded $p$ use continuity). Hence $p\phi(x)\Phi(x)^{p-1}\ge c_1\sqrt\ell$. Integrate this density across the lattice cell with endpoint or interior containing $u$. The sample CDF is constant on its interior. Its maximum distance from the continuously increasing Gaussian CDF there is at least half of the latter's increase. The same argument at $p=1$ uses the normal density near zero.
\end{proof}

\subsubsection{Fractional moments for product laws}\label{sec:product-frac-proof-new}
\paragraph*{Relative scalar and product bounds for Theorem~\ref{thm:qbelow}.}
Assume the singleton gap and write $s=q\in(3,4]$ and $a_s(n,p)=\ell^{s/2}/n^{(s-2)/2}$.
The following argument includes the endpoint $q=4$ treated separately in Theorem~\ref{thm:product-cramer}.
Write $r(x)=\bar\Phi(x)$, $h=1+x$, $\gamma=EU^3$ for a standardized
scalar coordinate $U$, and put $b_s(h)=h^s n^{1-s/2}$.
We first prove that, for either upper-tail endpoint convention,
\begin{equation}
 \left|P(T_1\ge x)-r(x)+
     n^{-1/2}\gamma(1+2x^2)\phi(x)/6\right|
 \le C r(x)\{ b_s(h)+ {\bf1}_{\{\gamma\ne0\}}h^6/n\}.
 \label{eq:fracscalar}
\end{equation}
Here $x\ge0$, $b_s(h)\le c$, and $h^3/\sqrt n\le c$ if $\gamma\ne0$. We first compare the scalar tangent to its signed Gaussian law, then restore the exact denominator and the discarded observations.

\paragraph{A relative expansion for the adaptive scalar tangent.}
Let $3\le q\le4$, $E Y=0$, $E Y^2=1$, $E|Y|^q\le M$, and
$\gamma=E Y^3$. Assume the two-dimensional Cram\'er bound
$|E\exp(iuY+iv(Y^2-1))|\le\rho_0<1$ for $u^2+v^2\ge b^2$.
Take $r=n^{-1/2}$, $x\ge0$, $a=1\vee x$, $a\le h$,
$\tau=(rh)^{-1}$, $V=Y\mathbf 1_{|Y|\le\tau}$, and
$B=\sum_{i=1}^n r\{V_i-xr(V_i^2-1)/2\}$. With
$\lambda=n(rh)^q$ and $u=|\gamma|rh^3$ there exist $c,C>0$,
depending only on $b,\rho_0,M,q$, such that $\lambda+u\le c$ implies,
for each choice $\triangleright\in\{>,\ge\}$,
\[
 \left|P(B\triangleright x)-\bar\Phi(x)
       +\frac{\gamma r}6(1+2x^2)\phi(x)\right|
       \le C\bar\Phi(x)(\lambda+u^2).
\]
Here and below $h$ can be shared over the deletion recursion when the same cutoff is used at each smaller sample size.

Write $W=r\{V-xr(V^2-1)/2\}$, $m(z)=Ee^{zW}$ and $z=a+it$.
Put $d=1+|t|/h$ and $K(z)=\gamma r(z^3/6-xz^2/2)$.
We justify the transform comparison at once for small and moderate $x$.
On $|Y|\le\tau$, $|\Re(zW)|\le 2$.
The same bound holds on the complementary event, since then
$W=xr^2/2$. Taylor expansion through order three with the integral
remainder gives a bound $C d^8\tau^{-q}$ for the fourth-order
remainder: indeed $|Wz|^4\le
C d^4[(|V|/\tau)^4+(|V|/\tau)^8+\tau^{-8}]$,
$\tau\ge1$, and $E( |V|/\tau)^k\le M\tau^{-q}$ when $k\ge q$.
In the first three terms retain the linear and quadratic numerator terms,
the numerator--square cross term, and the cubic numerator term.
Each discarded mixed term has total physical degree at least four,
or contains an extra deterministic factor $\tau^{-2}$ from centering the square.
Bounding the integral over $|Y|\le\tau$ by
$E|V|^k\le(1+M)\tau^{(k-q)_+}$ and using
$E[|Y|^k\mathbf 1_{|Y|>\tau}]\le M\tau^{k-q}$ for $k\le q$
gives
\[
 m(z)=1+r^2 z^2/2+ r^2 K(z)+O((1+M)d^8\tau^{-q}).
\]
For clarity, the discarded terms in $E(zW)^2$ and $E(zW)^3$ have
factors $[xr^2z(V^2-1)]^2$ and
$(rzV)^j[xr^2z(V^2-1)]^{3-j}$, $0\le j\le2$.
Every such factor has an overall scale bounded by $d^3\tau^{-k}$
where $k\ge4$ is its physical degree before expanding the centering.
Cutting off the retained expectations of $V,V^2-1,V(V^2-1),V^3$
instead of using the original variables costs the same remainder.
The quadratic term in the expansion of $\log m$ costs at most
$C d^8\tau^{-q}$ whenever $n d^8\tau^{-q}$ is sufficiently small:
$\|r^2 z^2/2+r^2 K(z)\|\le C(rhd)^2$ there and
$(rhd)^4\le d^8\tau^{-q}$. Exponentiating $n\log m$ consequently gives
\[
 |m(z)^n-e^{z^2/2}(1+K(z))|
 \le C e^{(a^2-t^2)/2}\big(\lambda d^8+u^2 d^6\big)               \tag{A$_{\rm tan}$}
\]
as soon as $C\lambda d^8\le1$ and $u d^3\le 1$. Set $T=\tau^{1/16}$. For $|t|\le T$ the split at $T/h=1$ gives
$\lambda(1+T/h)^8\le 256(\lambda+rT^8)$, using $nr^q\le r$.
Likewise $u(1+T/h)^3\le4(u+|\gamma|rT^3)$.
Since $r\tau\le1$ and $|\gamma|\le1+M$, the additional terms are arbitrarily small for sufficiently large $\tau$. Thus reducing the class constant in $\lambda+u\le c$ suffices for the whole central band. For each fixed $c_1>0$, $e^{-c_1T^2/2}\le C\tau^{-4}\le C\lambda$ because $q\le4$.

For the complement of this band, tilt each row by $e^{aW}/m(a)$.
The tilted law of $(V,V^2-1)$ has a characteristic modulus at most
$\rho=(1+\rho_0)/2$ outside the same ball: truncation changes the old
characteristic function by at most $2M/\tau^q$, and the tilt changes
it by at most $2e^4 E|aW|\le C(M)(rh+(rh)^2)$. Both vanish uniformly
as $n\to\infty$ since $(rh)^q\le c/n$. If a scalar frequency $t$
generates a vector $v$ inside that ball, use the integer
$j=\lceil b/\|v\|\rceil$. Symmetrization gives
$1-|\psi(jv)|^2\le j^2(1-|\psi(v)|^2)$, by
$1-\cos(js)\le j^2(1-\cos s)$. Since $\|v\|\ge r|t|$, independence
gives $|m(a+it)|^n\le m(a)^n\exp\{-c_1\min(t^2,n)\}$,
where $c_1>0$ depends only on $b,\rho_0$.
At $t=0$ (A$_{\rm tan}$) gives $m(a)^n\le C e^{a^2/2}$.
The Gaussian proxy has modulus at most $C e^{a^2/2-t^2/4}$ globally,
because $(1+|K(a+it)|)e^{-t^2/4}\le C(1+u)$.

The Gaussian proxy is the transform of the signed density
$k(y)=\phi(y)\{1+\gamma r[(y^3-3y)/6-x(y^2-1)/2]\}$.
This follows by three Gaussian integrations by parts.
Let $D$ be the difference of the two transforms. Choose $g>0$ smaller than one eighth of the exterior damping exponent and put $\sigma=e^{-gn}$. Then
(A$_{\rm tan}$) and the Cram\'er damping outside $[-T,T]$ give
\[
 \int_{\mathbb R}e^{-\sigma^2t^2/2}|D(a+it)|\,dt
 \le C e^{a^2/2}\{\lambda+u^2+e^{-(c_1\wedge1/4)T^2/2}
                              +\sigma^{-1}e^{-c_1 n/2}\}
 \le C e^{a^2/2}(\lambda+u^2).
\]
In the last inequality use $\lambda\ge n^{-1}$. Fourier inversion after
convolution with $N(0,\sigma^2)$ bounds the absolute density difference
at $y$ by $C e^{-ay+\sigma^2a^2/2+a^2/2}(\lambda+u^2)$. Integrating on
$[x,\infty)$ gives $C\bar\Phi(x)(\lambda+u^2)$ by the lower Mills
inequality if $x\ge1$, and by $\bar\Phi(1)>0$ otherwise.

To remove smoothing set $d_0=\sqrt\sigma$. For each open or closed upper half-line, sandwich the actual probability between the two smoothed probabilities with thresholds $x\pm d_0$, with error at most $\sigma^2/d_0^2$. Apply the tilted density estimate on the shifted half-lines, keeping the signed proxy frozen at the original $x$. The extra factor $e^{ad_0}$ is bounded. By Cauchy--Schwarz, the absolute signed mass of the strip of width $2d_0$ is at most $C\sqrt{d_0}$: its Gaussian density is multiplied by a degree-three polynomial whose Gaussian $L^2$ norm is bounded because $|\gamma|rh^3\le1$. Convolving the signed density gives the same strip bound plus $C\sigma^2/d_0^2$. Both errors are $O(\bar\Phi(x)\lambda)$ uniformly. Indeed $x\le h=\sqrt{n}/\tau$, and for sufficiently large $\tau$ this gives $x^2\le gn/4$. Use the lower Gaussian tail bound and $\lambda\ge1/n$. The remaining bounded-$\tau$ region is excluded by reducing the small constant on $\lambda$: since $n=h^2\tau^2$ and $h\ge1$, $\lambda\ge\tau^{2-q}$. This verifies both choices of endpoint.
Finally direct differentiation of
$-[(y^2-1)/6-xy/2]\phi(y)$ gives
$\int_x^\infty k(y)\,dy=\bar\Phi(x)-\gamma r(1+2x^2)\phi(x)/6$.

\paragraph{A three-point estimate for the nonlinear scalar strip.}
Put $r=m^{-1/2}$, $a=1\vee x$, $a\le h$, $\tau=(rh)^{-1}\ge1$, $U=Y\mathbf1_{|Y|\le\tau}$, $Q=U^2-1$, $W=U-rxQ/2$, and $\lambda=h^2$. For a block $I$ of $k$ rows let $V_I=r^2\sum_{i\in I}Q_i$ and put $B=r\sum_{i=1}^m W_i$. For $d=0,\pm2\lambda$ use
\[
 M(d)=E\exp\{\alpha U+\beta_d Q\},\qquad
 \alpha=ar,\quad \beta_d=r^2(d-ax/2).
\]
The three sources satisfy $|\alpha|\tau\le1$, $|\beta_d|\tau^2\le 5/2$. For $3\le q\le4$, Taylor expansion and the hard-cutoff moment comparisons used for the scalar tilted transform give
\[
 \log M(d)=\alpha^2/2+\gamma(\alpha^3/6+\alpha\beta_d)+O_M(\tau^{-q}).
\]
For clarity, expanding $e^{A+B}$ through $1+A+A^2/2+B+A^3/6+AB$, with $A=\alpha U$, $B=\beta_d Q$, costs at most $C E(|A|^4+|A|^2|B|+|B|^2)\le C_M\tau^{-q}$. Replacing the first three clipped moments by population moments costs at most $C_M\tau^{-q}$, since the degree-$j$ clipping bias is bounded by $M\tau^{j-q}$. The squared error on taking the logarithm is $O_M(\tau^{-4})$. All constants are uniform in $m,k,x,h$.

Write $N_d=e^{-a^2/2}E e^{aB+d V_I}=e^{-a^2/2}M(0)^{m-k}M(d)^k$. The identity $mr^2=1$ and the preceding equation give $\log N_d=L_d+O_M(m\tau^{-q})$, where
\[
 L_d=\gamma\{m(\alpha^3/6+\alpha\beta_0)+k\alpha r^2d\}.
\]
In particular $L_{2\lambda}+L_{-2\lambda}=2L_0$ and $|L_d|\le C|\gamma|m\tau^{-3}$. If $m\tau^{-q}$ and $|\gamma|m\tau^{-3}$ are sufficiently small, then
\[
 |N_d-1-L_d|\le C_M\eta,\qquad
 \eta=m\tau^{-q}+\gamma^2m^2\tau^{-6}.
\]
At zero skewness the second summand vanishes throughout. For $u\ge0$, $e^u-e^{-u}\ge e^{u/2}u/2$, and hence for every real $u$,
$u^2e^{|u|}\le4(e^{2u}+e^{-2u}-2)$. Integrating with $u=\lambda V_I$, the affine terms cancel in the second difference. Consequently
\[
 e^{-a^2/2}E[e^{aB+\lambda|V_I|}]\le C_M,\qquad
 e^{-a^2/2}E[e^{aB+\lambda|V_I|}V_I^2]\le C_M\eta/\lambda^2.
\]
These are unnormalized expectations; the same product likelihood compensates both blocks.

For $V=r^2\sum Q_i\ge-1$, the exact difference of the two denominator scales equals $1+V/2-\sqrt{1+V}=V^2/[2(1+\sqrt{1+V})^2]\le\min(V^2/2,|V|/2)$. A discrepancy at a positive threshold lies inside $x-\min(2x V_I^2,x|V_I|)\le B\le x$ for one of the two deterministic halves. If the total energy is zero, the self-normalized root equals zero and $B=x/2$, so the same implication holds for either endpoint convention. At $x=0$ both decisions agree even at zero energy. Under the product tilt the inverse likelihood on this strip is at most $e^{-ax+a x|V_I|}$ times the full normalizer. Conditional on the selected block, interval concentration of the other block bounds its probability by $C(x V_I^2+e^{-cm})$. Since $ax\le\lambda$, integrating and multiplying by the two-block bounds above gives an unconditional crossing cost
\[
 C_M e^{a^2/2-ax}\{x\eta/\lambda^2+e^{-cm}\}
 \le C_M\bar\Phi(x)\eta.
\]
Here $a x\le h^2$, $h\ge1$, $\eta\ge m^{-1}$ and $a\le\sqrt m$; Mills' inequality bounds $e^{a^2/2-ax}\le C a\bar\Phi(x)$. To restore the original coordinate, fix the original cutoff throughout the deletion argument. Let $H_j(z)$ and $H_j^\tau(z)$ denote weak upper tails of the raw and clipped roots in $j$ rows, and let $\pi=P(|Y|>\tau)$. At $z\ge2$, deleting a marked row gives
\[
 H_j(z)\le H_j^\tau(z)+j\pi H_{j-1}(\sqrt{z^2-2}).
\]
Indeed a nonzero last observation contributes a vector of self-normalized length at most one: Cauchy--Schwarz gives $T_j\le\sqrt{1+(T_{j-1})_+^2}$ when the remaining energy is positive, and $T_j\le1$ otherwise. The slight weakening from $z^2-1$ to $z^2-2$ accommodates either endpoint convention. Induction preserves $j-z^2/2\ge m-x^2/2$. At a nonterminal pair this inequality and $z\le x\le h$, $m=\tau^2h^2$, $\tau\ge1$ imply $z\le h_j=\sqrt j/\tau$; in particular $1\vee z\le h_j$. The same clipped upper bound $H_j^\tau(z)\le C\bar\Phi(z)$ therefore applies, with $j\tau^{-q}$ and $|\gamma|j\tau^{-3}$ bounded by the original costs. From $\bar\Phi(\sqrt{z^2-2})\le2e\bar\Phi(z)$ for $z\ge2$, and the bounded central range, the induction yields $H_j(z)\le C'\bar\Phi(z)$ whenever $2em\pi\le1/2$. For a disagreement between the raw and clipped decisions, at least one row is marked and either the raw or the clipped root attains the threshold. Charging this marked row and applying the two preceding upper bounds gives $C m\pi\bar\Phi(x)$ for $x\ge2$. For $0\le x<2$, the union bound $m\pi$ gives the same relative order since $\bar\Phi(2)>0$. Markov's inequality yields $m\pi\le M m\tau^{-q}$. Thus the same-sample discrepancy between the original decision and its clipped tangent is at most $C\bar\Phi(x)\eta$ for both upper-face conventions.

Take $m=n$, $h=1+x$ and $\tau=\sqrt n/h$. Then
\[
 \eta=n\tau^{-q}+\gamma^2n^2\tau^{-6}
      =b_s(h)+\gamma^2 h^6/n,\qquad s=q.
\]
The moment bound gives $|\gamma|\le M^{3/q}$. Combining the
same-sample comparison just proved with the signed tangent estimate
proves \eqref{eq:fracscalar} for either endpoint convention.

\paragraph{From signed tails to interval probabilities.}
For a product law $R=I$ and $\mu_{jkl}=0$ unless $j=k=l$.
The linear term obtained by multiplying the scalar expansions is
$n^{-1/2}D(A)$ with $D(A)$ as in Section~\ref{sec:product}.
To see that $D(A)=\mathcal E_{I,\mu}(A)$, write
$g_j(v)=\Phi(b_j-v)-\Phi(a_j-v)$ for the endpoints of the $j$th
interval. The shifted Gaussian probability is $\prod_j g_j(v_j)$.
In \eqref{eq:core} the $j$th diagonal term is
\[
 \mu_{jjj}\{-\tfrac13g_j^{(3)}(0)-\tfrac12 g_j'(0)\}
                \prod_{k\ne j}g_k(0)
 =\{h_j(b_j)-h_j(a_j)\}\prod_{k\ne j}g_k(0),
\]
since $\Phi^{(3)}(x)=(x^2-1)\phi(x)$. The Gaussian derivatives are
unchanged at open or closed endpoints.

Apply \eqref{eq:fracscalar} at both faces of every interval,
reflecting the lower face. Under $a_s(n,p)\le c'$ and, in the
general case, $\ell^3/n\le c'$, discard faces beyond a small
constant times $n^{(s-2)/(2s)}$ in the zero-skewness case and
$n^{1/6}$ otherwise, exactly as in the proof of
Theorem~\ref{thm:product-md}. The discarded errors are $O(n^{-2})$.
The face entropy bound \eqref{eq:product-entropy} with powers $s$ and
$6$ and the same product interpolation sum the relative errors to
$O(a_s(n,p)+{\bf1}_{\{\exists j:\gamma_j\ne0\}}\ell^3/n)$.
In the general case the quadratic interpolation cost is bounded by
$C\{\ell^{3/2}/\sqrt n+a_s(n,p)\}^2$,
which is absorbed by the result. Outside the small-constant ranges
use $|n^{-1/2}D(A)|\le C\ell^{3/2}/\sqrt n$ by the same face entropy
bound. If $a_s(n,p)>c'$ but $\ell^3/n\le c'$ the signed error is
bounded by a constant; if $\ell^3/n>c'$ then $1+\ell^{3/2}/\sqrt n
\le C\ell^3/n$. The zero-skewness error is always at most one.
\hfill$\square$

\subsection{Dependent coordinates and the fixed-dimensional bound}\label{proof:deproute}
The localization step reduces a hyper-rectangle to a controlled collection of face events. A relative approximation on small intersections and Lemma~\ref{proof:bonf} then yield the rectangle bound. The face calculation and Fourier inversion are given first at the basic cutoff. The four lemmas beginning with Lemma~\ref{lem:qface} give the changes for a fractional moment, including the case where the square has infinite variance.
\paragraph*{Verification of condition (C) in Remark~\ref{rem:uniform-C}.}
For independent copies $Y,Y'$ with a joint density in fixed dimension, consider the map
$(y,y')\mapsto(y+y',y^{\circ2}+(y')^{\circ2}-2\mathbf1)$.
Its absolute Jacobian determinant is $2^p\prod_j|y_j-y'_j|$, positive almost surely. On each region specified by the signs of $y_j-y'_j$ the map is one-to-one with nonsingular derivative. Change of variables gives a density for the image. The Riemann--Lebesgue lemma applied to that density gives $|\varphi_{[p]}(s,t)|\to0$ at infinity. Zeroing the unused frequencies yields all projections. This argument uses the convolution principle in \citet[Lemma~2.2]{BG78} for the particular map formed by means and squares.

Under independence suppose the singleton gap holds at radius $b_{\rm C}$ with bound $\rho$. For a frequency pair $z=(s_j,t_j)$ Lemma~\ref{proof:dilate} bounds $1-|\varphi_{\{j\}}(z)|^2$ below by $c\min(1,\|z\|_2^2)$ uniformly in $j$.
Multiplying the singleton moduli bounds the joint modulus by
$\exp\{-c\sum_j\min(1,s_j^2+t_j^2)\}$, which has a uniform gap outside a fixed ball. For a finite family of densities one takes the largest singleton radius and the largest bound below one.

\begin{lemma}[Regularity supplied by Gaussian noise]\label{lem:jitter}
If $Y=V+\sqrt a\,G$ is standardized, $G\sim N(0,I_p)$ is independent of $V$, and $a>0$ is fixed, then \eqref{eq:jointC} holds uniformly in $p$ and the law of $V$.
\end{lemma}
\begin{proof}
Since $Y$ is standardized, $\max_j EV_j^2\le1$. Conditioning on $V$, the modulus of the joint characteristic function of the row and its squares is at most the expectation of
\[
 \prod_j(1+4a^2t_j^2)^{-1/4}
 \exp\!\left\{-\frac a2\sum_j\frac{(s_j+2t_jV_j)^2}{1+4a^2t_j^2}\right\}.
\]
If $\|t\|_2\ge u>0$, the product is at most $(1+4a^2u^2)^{-1/4}$. If $\|(s,t)\|_2\ge1$ and $\|t\|_2<u$, take $u$ sufficiently small. Then $\|s\|_2\ge3/4$, and Markov's inequality applied to $4\sum t_j^2 V_j^2$ shows that with probability at least $1/2$, $\|2t\circ V\|_2\le1/4$. On this event the exponential is bounded above by a constant strictly less than one. This proves the claim. 
\end{proof}

Lemma~\ref{lem:jitter} proves the Gaussian noise case. For a mixture with a good component of mass $\alpha>0$, the triangle inequality gives the modulus bound $1-\alpha(1-\rho)$ in the common standardized coordinates. For the Student example write $Y=\sqrt{(\nu-2)/U}\,Z$, $U\sim\chi^2_\nu$ independent of $Z\sim N(0,R)$. On any fixed compact interval of positive scales with positive probability, the linear and quadratic frequencies for $Z$ are multiplied by the scale and its square, respectively. Their transformed norm is bounded below by a positive constant times the original norm. The Gaussian gap is therefore uniform on that event, which suffices by the mixture bound.

\paragraph*{Dependency and constant choices for the dependent expansion.}
For the first bound in \eqref{eq:dep-gen-new} take $w=\ell^{3/2}/\sqrt n$ for every law. For the second bound, when $\mu=0$, carry out the calculation with $w=0$. In each case put $r=b_q+w^2$ and $D=\Lambda(r)$. The target is $C(b_qD^{q+1}+w^2)$. The constants in this paragraph may depend on the moment, spectral and Cram\'er bounds.
\begin{enumerate}
\item Truncate at $\tau=\sqrt{n/\ell}/D$. Then $u=\tau\sqrt{\ell/n}=1/D$ and $v=n\tau^{-q}=b_qD^q$. On rectangles of Gaussian mass at least $r^4$, the sum of all Gaussian face-tail probabilities is $O(D)$. Lemma~\ref{lem:qface} pays $O(v)$ per unit tail probability, so the face reduction costs $O(vD+r)$ including the remote and small rectangles.
\item In the projected Fourier estimate let $C_0$ be the exponential base from \eqref{eq:sparse-relative}. The Gaussian count $N_Z$ of exits satisfies $E(1+C_0)^{N_Z}\le\exp(CD)$ by Gaussian H\"older. First choose the required relative precision $N^{-B}$, $N=1/r$, to absorb that fixed exponential factor. Then choose $B_1$ for the Taylor degree $m=\lceil B_1D/\log D\rceil$ in Lemma~\ref{lem:qfourier}. A disk of radius $D^{1/4}$ suffices. Its Taylor error absorbs every prescribed power $N^{-B}$.
\item Choose $A_0$ last so that the inclusion--exclusion tail beyond $k_0=\lceil A_0D\rceil$ costs $O(r^3)$ as in Lemma~\ref{lem:qsieve}. For the full polynomial, Lemma~\ref{lem:qdegree} gives $O(v+w^2)$: it sums the ordered Taylor coefficients and the Gaussian derivatives by degree and retains the two original cubic factors at their actual size. Thus only $b_q$ receives the additional logarithmic factor.
\end{enumerate}

The direct fourth-moment argument below uses $\ell^{1/2-a}\le n^{-\beta/8}$ for the cutoff exponents $a\ge5/8$. In \eqref{eq:spS1} one may use $\varepsilon=\min(\beta,1)/32$ and any integer $m>(B+3)/\varepsilon-1$. This absorbs the powers of $\log(eN)$ in the disk estimates, with $N=n/\ell^3$. Thus $\beta$ enters the constants through a fixed Taylor degree of order $1/\min(\beta,1)$ and the threshold beyond which the logarithmic factors are absorbed. The same $C_{\beta_0}$ works throughout $\beta\ge\beta_0>0$ by inclusion of bands; the proof provides no constant uniform down to $\beta=0$.

\subsubsection{Truncating the linear approximation at each face}
\label{sec:face-reduction}
Throughout this section the rows $Y_i$ are independent copies of a centered
vector with unit marginal variances, $\max_j E|Y_{1j}|^4\le M$ and
$\kappa I\preceq R=\operatorname{Cov}(Y_1)\preceq KI$.
The within-row law is unrestricted. Assume the uniform marginal Cram\'er condition \eqref{eq:product-cramer}; this follows by projection
from \eqref{eq:jointC}. Write $Z\sim N(0,R)$,
$G(A)=P(Z\in A)$, $r(x)=1-\Phi(x)$ for $x\ge0$, and $\ell=\log(ep)$.
In the initial fixed-band argument $\ell\ge n^\delta$ with fixed $\delta>0$.
The statements about Gaussian geometry hold for every $n,p$.
The approximation-by-linear-faces conclusions also hold for
$0<\beta<1/2$ if each marginal third moment is zero and $\max_j E|Y_{1j}|^6\le M_6$.

For a finite face $f$ of $A=\prod_j[a_j,b_j]$, use the signed
upper constraint $\varepsilon_f T_{j(f)}\le t_f$. The upper face has
$(\varepsilon_f,t_f)=(1,b_j)$ and the lower face
$(\varepsilon_f,t_f)=(-1,-a_j)$. Every assertion holds with strict
inequalities at any subset of faces.

\paragraph*{Controlling the sum of face weights.}
Let $s_j=P(N\notin[a_j,b_j])$ for $N\sim N(0,1)$.
The Gaussian H\"older inequality of \citet[Theorem 1]{CDP} gives
\begin{equation}
 G(A)\le \prod_j (1-s_j)^{1/K}
 \le \exp\{-K^{-1}\sum_j s_j\}.
 \label{eq:faces-holder}
\end{equation}
Indeed, in that theorem the block functions are the interval indicators,
the covariance domination is $R\preceq\operatorname{diag}(K R_{jj})=KI$,
and the $K$th moment of an indicator is its expectation.
For each finite face $r(|t_f|)\le P(\varepsilon_f N>t_f)$ regardless
of the sign of $t_f$. In particular
$\sum_f r(|t_f|)\le\sum_j s_j$ since the two rejected half-lines for
each positive-width coordinate interval are disjoint; the equality
endpoint has Gaussian mass zero. For every fixed $k\ge0$ it follows that
\begin{equation}
 \sum_f r(|t_f|)(1+|t_f|)^k
 \le C_k \ell^{k/2}\{1+K\log(1/G(A))\},\qquad G(A)>0 .
 \label{eq:faces-weights}
\end{equation}
For $|t_f|\le\sqrt{4\ell}$ sum the preceding inequality on face
probabilities. Above this cutoff each weighted Gaussian tail is
at most $C_k\ell^{k/2}p^{-2}$ by Mills' inequality, with bounded $p$
absorbed by increasing $C_k$.

\paragraph*{Truncation and linearization at one face.}
Use the same truncation level in every coordinate and at both faces:
\[
 \tau=\sqrt n\,\ell^{-b},\qquad
 (q,b)=(4,3/4)\quad\hbox{or}\quad (q,b)=(6,5/8)
\]
in the general and zero-skewness regimes, respectively. For a finite face write $t=t_f$, $h=1+|t|$ and
$U_i=\varepsilon_f Y_{i,j(f)}$. Introduce the statistics
\begin{align}
 U_i'&=U_i{\bf1}_{\{|U_i|\le\tau\}},&
 D_f&=n^{-1}\sum_{i=1}^n\{(U_i')^2-1\},\nonumber\\
 B_f&=n^{-1/2}\sum_{i=1}^n
 \{U_i'-t((U_i')^2-1)/(2\sqrt n)\}.\label{eq:faces-B}
\end{align}
For $|t|\le H=C_0\sqrt{\log(enp)}$,
\begin{equation}
 P\left(\{\varepsilon_f T_{j(f)}\le t\}
            \mathbin{\triangle}\{B_f\le t\}\right)
 \le C\, r(|t|)\{n\tau^{-q}+h^4/n\} .
 \label{eq:faces-onediff}
\end{equation}
Here $\triangle$ is symmetric difference on the original sample space.
The bound controls indicators under the same coupling, which is
stronger than a difference of one-dimensional probabilities.

We detail the scalar estimates for the common cutoff. For a positive
tail at $x=|t|$, write $h=1+x$, $a=1\vee x$, $u=x/(2\sqrt n)$,
$Q=(U')^2-1$ and $W=U'-uQ$. Since $h\tau/\sqrt n=O(1)$,
$E|W|^4\le C$. Direct expansion gives
\begin{align*}
 |EW|&\le C(\tau^{1-q}+|u|\tau^{2-q}),&
 |EW^2-1|&\le C\{\tau^{2-q}+|u|(|\gamma|+\tau^{3-q})+u^2\},\\
 |EW^3-\gamma|&\le C(\tau^{3-q}+|u|),&\gamma&=EU^3 .
\end{align*}
Indeed $|EQ|\le C\tau^{2-q}$ and
$E(U'Q)=\gamma+O(\tau^{3-q}+\tau^{1-q})$.
Terms of higher degree satisfy $E|U'|^m\le C\tau^{m-4}$ for $m\ge4$,
and products $|u|\tau$ are bounded. Since $a|W|/\sqrt n\le C$,
Taylor expansion through the third term for the exponential gives
\[
 n\log E e^{aW/\sqrt n}-a^2/2
 =O\{h\sqrt n\tau^{1-q}+h^2\tau^{2-q}
 +( |\gamma|+\tau^{3-q})h^3/\sqrt n+h^4/n\}=O(1).
\]
For $q=4$ the first two truncation terms at $h=O(\ell^{1/2})$
are $O(\ell^{11/4}/n+\ell^{5/2}/n)$ and $\ell^{3/2}/\sqrt n=O(1)$.
For $q=6$ they are $O(\ell^{29/8}/n^2+\ell^{7/2}/n^2)$ and $\gamma=0$.

Under the tilt $e^{aW/\sqrt n}/Ee^{aW/\sqrt n}$ the row law of $W$
differs in total variation from that of $U-u(U^2-1)$ by at most
$C(h/\sqrt n+\tau^{-q})$. This follows by coupling the truncation
and bounding the tilt density change using its bounded exponent.
Thus the uniform marginal Cram\'er bound transfers uniformly outside a
fixed frequency interval. By the symmetrization and concentration
argument in \eqref{eq:prod-cf-tilt}, the full and half normalized
sums of these independent tilted variables have interval probabilities
bounded by $C(d+n^{-2})$ for intervals of length $d$.
Divide $[x,\infty)$ into intervals of length $1/a$ and tilt back:
their probabilities are bounded by $Ce^{-x^2/2}e^{-k}(1/a+n^{-2})$,
$k=0,1,\ldots$. Thus the linear upper tail is at most $Cr(x)$.

Let $E_a$ be tilted expectation. Expanding its bounded density, using
$E[|Q|W^2]\le C$, yields
\[
 E_a Q^2\le C,\quad |E_a Q|\le C A_0,\qquad
 A_0=\tau^{2-q}+\frac{h}{\sqrt n}(|\gamma|+\tau^{3-q})+h^2/n.
\]
For $q=4$, $A_0\le Ch/\sqrt n$; for $q=6$ and $\gamma=0$,
$A_0\le Cn^{-1/2}$ since $h^2\le C\ell=o(\sqrt n)$ and
$\tau^{-4}=\ell^{5/2}/n^2$. In both regimes $h^2A_0+h^4/n\le C$.
For each half sum $D_i$ of squares $Q$ normalized by $n$, a
further tilt with $|v|\le C_1 h^2$ has bounded single-row exponent
$vQ/n$, so its variance for $D_i$ is $O(1/n)$. Differentiating the
half-sum moment generating function as in \eqref{eq:prod-dexp} yields
\[
 E_a[D_i^2e^{C_1h^2|D_i|}]\le C(n^{-1}+A_0^2+h^4/n^2),
 \qquad E_a e^{C_1h^2|D_i|}\le C .
\]
For $v\ge-1$ the remainder $1+v/2-\sqrt{1+v}$ lies between zero
and $C\min(v^2,|v|)$. Consequently, splitting $D=D_1+D_2$, a
crossing between the truncated nonlinear and linear positive-tail
indicators requires $B_f$ to lie in $[x-Cx\min(D_i^2,|D_i|),x]$
for one of the halves. Conditional on that half under the tilt, the
other half obeys the above interval bound. Tilting back costs at most
$Ce^{-x^2/2}e^{Ch^2|D_i|}$. Hence the crossing probability divided
by $r(x)$ is at most
\[
 C h\{x(n^{-1}+A_0^2+h^4/n^2)+n^{-2}\}\le C h^4/n .
\]
A zero truncated denominator costs $O(e^{-cn})$ since
$E(U')^2\ge1/2$ and $E(U')^4\le M$. This also bounds the truncated
positive tail by $Cr(x)$. The same proof for $n-1$ rows uses the
same cutoff, since all above inequalities change only by constants.

Restoring discarded entries costs $Cr(x)n\tau^{-q}$ in symmetric
difference. A given row $i$ is discarded with probability at most
$M_q\tau^{-q}$. For $x>2$, if the original tail occurs and row
$i$ is discarded, the retained original statistic must be at least
$\sqrt{x^2-1}$ since $(s+z)/\sqrt{1+z^2}\le\sqrt{1+(s_+)^2}$;
if the retained denominator vanishes, exceeding $x>2$ is impossible.
If the truncated tail occurs with $i$ discarded, the retained
truncated statistic must itself be at least $x$. The original retained
probability is $O(r(x))$ by \eqref{eq:product-sg} and Mills' inequality;
the retained truncated probability satisfies the same bound by the
tilted calculation. Both retained samples are independent of row $i$.
Sum over $i$. For $x\le2$ use the unweighted union bound. Reflection
and complements handle negative thresholds: if $t=-x$, use $-U_i$
and $B_{-U,x}=-B_{U,-x}$. The strip argument includes either endpoint
convention.

\paragraph*{Aggregate bound.}
Fix $b_0>0$. For $A$ with $G(A)\ge n^{-b_0}$ and all finite endpoints
bounded in absolute value by $H$,
\begin{equation}
 \left|P(T\in A)-P\left(\bigcap_f\{B_f\le t_f\}\right)\right|
 \le C_{b_0}\log(en)\{n\tau^{-q}+\ell^2/n\}.
 \label{eq:faces-aggregate}
\end{equation}
Indeed sum \eqref{eq:faces-onediff} over faces, then use
\eqref{eq:faces-weights} with $k=0,4$. For $q=4$,
$n\tau^{-4}=\ell^3/n$; in the $q=6$ zero-skewness band,
$n\tau^{-6}=\ell^{15/4}/n^2\le C\ell^2/n$.
The two statistics for the two
faces of coordinate $j$ in \eqref{eq:faces-B} use the same truncated
observation with different linearization coefficients. They are defined
on the same rows. Equation~\eqref{eq:faces-aggregate} requires
no independence among the resulting constraints.

\paragraph*{Gaussian signed measure on small hyper-rectangles.}
For $F_A(v)=P(Z+v\in A)$ and each fixed $k\ge1$,
\begin{equation}
 \sum_{i_1,\ldots,i_k}|\partial_{i_1\cdots i_k}F_A(0)|
 \le C_{\kappa,k}\ell^{k/2}\,G(A)^{1/2}.
 \label{eq:faces-local-deriv}
\end{equation}
To verify this bound, write $Z=W+\sqrt\kappa G_0$, where $W$ is
Gaussian, $G_0$ has independent standard normal coordinates and the two
are independent. Conditional on $W$, the shifted probability is a
product of scalar interval probabilities, denoted by $g_j(v_j)$.
Write $q=\prod_j g_j(0)$. Identically zero conditional probabilities
arising from a zero-width interval give zero derivatives, so assume
$q>0$. Gaussian differentiation through order $h$ introduces a
Hermite polynomial of degree $h$ and a factor $\kappa^{-h/2}$. If
$g=g_j(0)\le1/2$, this bounds $|g_j^{(h)}(0)|/g$ by
$C_{h,\kappa}(1+\log(1/g))^{h/2}$. If $g>1/2$, integration
over the complement gives a bound
$C_{h,\kappa}(1-g)(1+\log(1/(1-g)))^{h/2}$ on the same ratio.
Both assertions follow by integrating the Gaussian polynomial tail on
a set of the indicated probability: split $|G_0|$ at
$\sqrt{2\log(1/u)}$ for a set of mass $u$. The complement bound includes
$g=1$ by continuity. For $g\le1/2$ there are at most
$\log(1/q)/\log 2$ such coordinates and each $g\ge q$.
For $g>1/2$ split $1-g$ at $(ep)^{-2}$, and use
$\sum_j(1-g_j(0))\le\log(1/q)$. This proves
\[
 \sum_j |g_j^{(h)}(0)|/g_j(0)
 \le C_{h,\kappa}\ell^{h/2}(1+\log(1/q))^{1+h/2}.
\]
The product rule grouped by partitions of $\{1,\ldots,k\}$ bounds
the sum of all absolute derivatives by
$C_{\kappa,k}q\ell^{k/2}(1+\log(1/q))^{3k/2}$.
Now $q(1+\log(1/q))^{3k/2}\le C_k\sqrt q$, and
$E\sqrt q\le\sqrt{G(A)}$. This proves \eqref{eq:faces-local-deriv}.

Let $\nu(A)=G(A)+n^{-1/2}\mathcal E(A)$ be the two-term Edgeworth approximation, with $\mathcal E(A)$ the general
translation-derivative coefficient given by \eqref{eq:core}.
Bounded marginal fourth moments and $|R_{jk}|\le1$ imply
\begin{equation}
 |\nu(A)-G(A)|\le C_{M,\kappa}n^{-1/2}\ell^{3/2}G(A)^{1/2}.
 \label{eq:faces-small}
\end{equation}
Thus it suffices to prove an absolute error bound for the two-term Edgeworth expansion
$\Delta\ge n^{-1}$ for all hyper-rectangles of mass at least $n^{-4}$.
For any smaller hyper-rectangle, including a point or a zero-width box,
enlarge continuously to a hyper-rectangle $A'\supset A$ with
$G(A')=n^{-4}$. Monotonicity gives $P(T\in A)\le P(T\in A')$.
When $\ell^3\le n$, \eqref{eq:faces-small} yields
$|\nu(A')|+|\nu(A)|\le C n^{-2}$, and the bound on $A'$ proves
the assertion on $A$ with error $\Delta+Cn^{-2}$.
If every joint third moment is zero the same argument uses $\nu=G$
and has no dimension restriction.

Finally, an outward face at $t_f>H$ may be removed with sample error
at most $Cr(H)$ by \eqref{eq:product-sg}; a face at $t_f<-H$ makes
the entire event have probability at most $Cr(H)$. Removal of several
outward faces changes the signed measure by at most
$C p\{r(H)+n^{-1/2}\ell^{3/2}\sqrt{r(H)}\}$: remove them successively,
expressing each difference as a hyper-rectangle contained in one Gaussian
tail, then use \eqref{eq:faces-small}. The estimate also applies to a
box already contained in one remote tail. Choosing $C_0$ large makes
all truncation errors smaller than $n^{-2}$. In particular the task
remaining after \eqref{eq:faces-aggregate} is a joint comparison for
the truncated linear face statistics in boxes of nonnegligible Gaussian
mass. Section~\ref{sec:sparse-contour} proves this comparison by Fourier inversion.

\paragraph{A cutoff under six moments}
\label{sec:faces-six-uniform}
Assume $\max_j E|Y_j|^6\le M_6$. Take $(d,a)=(3,3/4)$ in the
general case and $(d,a)=(2,5/8)$ in the case of vanishing marginal
third moments. Put
\[
 N=n/\ell^d\longrightarrow\infty,\qquad
 \tau=\sqrt n\,\ell^{-a}N^{-1/16},\qquad
 H=C_0\sqrt{\ell+\log(eN)} .
\]
No lower bound on $\ell$ beyond $\ell=\log(ep)\ge1$ is required.
With these common cutoffs \eqref{eq:faces-onediff} holds with $q=6$.
Moreover, for $G(A)\ge N^{-4}$ the truncated linear face comparison
satisfies
\begin{equation}
 \left|P(T\in A)-P\!\left(\bigcap_f\{B_f\le t_f\}\right)\right|
 \le C\{n\tau^{-6}+\ell^2/n\}\log(eN)
 \le C\log(eN)/N
 \label{eq:faces-six-final}
\end{equation}
after removing the remote endpoints as above, including their negligible
error. The same reduction for hyper-rectangles below this mass applies to a
signed-approximation target once the bound is proved on boxes of mass
at least $N^{-4}$. In the $d=2$ reduction for the signed target assume
the entire third-moment tensor vanishes, so that $\nu=G$.

Here are details ensuring uniformity for bounded, slowly growing and
very large $\ell$. Write $D=\log(eN)$ for this verification and
$c=d/2-a$. In the two cases $c=3/4$ and $3/8$, respectively.
Then
\[
 n=N\ell^d,\quad \tau=N^{7/16}\ell^c,\quad
 1+H\le C\ell^{1/2}D^{1/2},\qquad
 n\tau^{-6}=N^{-13/8}\ell^{d-6c}\le N^{-13/8}.
\]
In particular $h\tau/\sqrt n\le CD^{1/2}N^{-1/16}=o(1)$ for
$h=1+|t|\le1+H$, and $\tau\to\infty$. The variance, third-moment and
tilted-moment calculations preceding \eqref{eq:faces-aggregate}
therefore apply using the sixth-moment bound. In the log moment
generating function their two truncation terms satisfy
\[
 h\sqrt n\,\tau^{-5}
 \le C D^{1/2}N^{-27/16}\ell^{(1+d)/2-5c},\qquad
 h^2\tau^{-4}\le CD N^{-7/4}\ell^{1-4c}.
\]
The displayed powers of $\ell$ are nonpositive in both cases.
The third truncation term obeys
\[
 h^3\tau^{-3}/\sqrt n\le C D^{3/2}N^{-29/16}\ell^{(3-d)/2-3c}=o(1).
\]
Furthermore,
$h^4/n\le C D^2/N=o(1)$, and, if $\gamma$ can be nonzero
($d=3$), $h^3/\sqrt n\le CD^{3/2}/\sqrt N=o(1)$.
Consequently the real tilt changes the linear tail by a bounded
factor uniformly down to bounded thresholds. The estimates also give
$H=o(n^{1/6})$ for $d=3$ and $H=o(n^{1/4})$ for $d=2$, as required
for the original retained tail in \eqref{eq:product-sg}.

For the tilted square fluctuations observe that
$\tau^{-4}\le n^{-1/2}$, $h^2/\sqrt n\le CD/\sqrt N=o(1)$,
and $h\tau^{-3}\le C D^{1/2}N^{-21/16}\ell^{1/2-3c}=o(1)$.
It follows that $A_0\le Ch/\sqrt n$ in general and
$A_0\le C/\sqrt n$ when $\gamma=0$. Thus
$h^2A_0+h^4/n\le C$ throughout both regimes, including $\ell=O(1)$.
All hypotheses of the tilted half-sum interval and moment arguments
used to prove \eqref{eq:faces-onediff} are verified, both with $n$
and with $n-1$ observations keeping the same cutoff. Hence each face
costs $Cr(|t|)(n\tau^{-6}+h^4/n)$ in coupled probability.

For $G(A)\ge N^{-4}$, \eqref{eq:faces-weights} with $k=0,4$ now
bounds the sum by $C\{n\tau^{-6}+\ell^2/n\}D$ independently of $H$.
Since $\ell^2/n\le1/N$, this proves \eqref{eq:faces-six-final}.
For the general signed measure, $n^{-1/2}\ell^{3/2}=N^{-1/2}$
when $d=3$; in the zero-tensor case its coefficient vanishes.
Thus \eqref{eq:faces-small} and monotone enlargement to $G(A')=N^{-4}$
cost only $O(N^{-2})$. Finally
$p\sqrt{r(H)}=O(N^{-3})$ if $C_0$ is sufficiently large. The sample
and signed-Gaussian remote-face estimates following
\eqref{eq:faces-small} are then $O(N^{-2})$. This proves the claimed
uniform reduction.

\paragraph*{A sharper face rate in fixed exponential bands.}
Let $\ell\asymp n^\beta$ for a fixed $\beta>0$ in the relevant range.
In the general fourth-moment case take
$\tau=\sqrt n\,\ell^{-5/8}$. Here $h\tau/\sqrt n=O(\ell^{-1/8})$,
$n\tau^{-4}=\ell^{5/2}/n$, $\tau^{-2}=\ell^{5/4}/n\le n^{-1/2}$
and $\tau\to\infty$. The altered real-tilt truncation terms are
$h\sqrt n\,\tau^{-3}=O(\ell^{19/8}/n)$ and
$h^2\tau^{-2}=O(\ell^{9/4}/n)$; the cubic and fourth-order terms
retain their previous bounds. Consequently the $q=4$ estimates proving
\eqref{eq:faces-onediff} continue to apply, including
$A_0\le Ch/\sqrt n$. Summation gives
\[
 C\log(en)\{\ell^{5/2}/n+\ell^2/n\}
 =o(\ell^3/n).
\]
In the sixth-moment zero-skewness case use $\tau=\sqrt n\,\ell^{-5/8}$
and the already proved $A_0\le C/\sqrt n$. The tilted nonlinear strip
cost divided by $r(x)$ improves from $Ch^4/n$ to $Ch^2/n$, since
$h^4/n^2\le C/n$. Use \eqref{eq:faces-weights} with $k=2$ to obtain
\[
 C\log(en)\{\ell^{15/4}/n^2+\ell/n\}=o(\ell^2/n)
 \qquad(0<\beta<1/2).
\]
Indeed the ratios to $\ell^2/n$ are
$O(\log(en)\ell^{7/4}/n)$ and $O(\log(en)/\ell)$.

With the tightened sixth-moment cutoff of
Section~\ref{sec:faces-six-uniform}, the same removal of the
logarithmic multiplier in the face error holds whenever
$\ell\ge\log(eN)$. The large-row part is
$O(N^{-13/8}\log(eN))=O(N^{-1})$.
For $d=3$ the strip part is
$O(\ell^2\log(eN)/n)=O(N^{-1})$; for $d=2$, use $A_0\le C/\sqrt n$
and the sharper relative strip error $Ch^2/n$ to obtain
$O(\ell\log(eN)/n)=O(N^{-1})$. These conclusions concern the
reduction to linear faces. Other steps in a full Edgeworth comparison
must be controlled separately at the same target rate.

\subsubsection{Sparse orthant comparison by Fourier inversion}
The inversion and smoothing argument follows the classical characteristic-function method for nonlattice Edgeworth expansions \citep[Chs.~2, 4]{BR}. Here the dimension of the projection can grow. The bounds below track both that dimension and the Gaussian probability of the intersecting faces.
\label{sec:sparse-contour}
Fix an exponential dimension band. In this argument $n^{\delta}\le\ell=\log(ep)$ for a fixed $\delta>0$.
The two cases use the following parameters:
\[
 (q,d,a)=(4,3,3/4)\quad\hbox{or}\quad(6,2,5/8),\qquad
 N=n/\ell^d,\qquad \tau=\sqrt n/\ell^a.
\]
Assume $N\to\infty$, $E|Y_j|^q\le M$, and, in the second
case, $E[Y_iY_jY_l]=0$ for every triple of coordinate indices.
The constants can depend on $\delta$ and the fixed moment, spectral
and Cram\'er constants. Set $U_j=Y_j1_{\{|Y_j|\le\tau\}}$.
All calculations below are unchanged by deterministic changes of the
signs of coordinates.

Fix $A_0,H_0,B>0$, a set $J$ of $k\le A_0\log N+1$ distinct signed
coordinates, and $|t_j|\le H_0\sqrt\ell$ on $J$. Work in these signed
coordinates, denote their population covariance by $R_J$, and put
\[
 L_j=U_j/\sqrt n-t_j(U_j^2-1)/(2n),\quad
 M_t(z)=E e^{z^\top L},\qquad g(z)=z^\top R_J z .
\]
The vector $L$ is one truncated row. It need not be centered.
For an integer $m$, let $P_{m,t}(z)$ be the Taylor polynomial in the
scalar $v$ of the function
\[
 v\longmapsto \exp\{n\log M_t(vz)-v^2 g(z)/2\}
\]
through degree $m$, evaluated at $v=1$. The definition uses the
branch analytic near $v=0$. Its coefficients are polynomials in $z$ and
$t$, of degree at most $m$ in $z$. Let $\nu_{m,t,J}$ denote the signed
measure with Laplace transform $e^{g(z)/2}P_{m,t}(z)$. It is a finite
linear combination of Gaussian density derivatives. With
$O_t=\prod_{j\in J}[t_j,\infty)$ and $G_J=N(0,R_J)$ the comparison is
\begin{equation}
 \left|P\left\{\sum_{i=1}^n L_i\in O_t\right\}
                   -\nu_{m,t,J}(O_t)\right|
 \le C_0^k N^{-B}G_J(O_t).
 \label{eq:sparse-relative}
\end{equation}
Here $m$ can be chosen as a fixed integer depending on the stated
constants and $B$. The base $C_0$ multiplying the dimension in
\eqref{eq:sparse-relative} can be chosen independently of $B$; a fixed
prefactor depending on $B$ can be absorbed by first proving the
estimate with $B+1$. Open or closed endpoints are allowed.

\paragraph*{Moment and analytic estimates.}
For deterministic $a_0,\xi\in\mathbb R^k$ satisfying
$\|a_0\|_2\le C\sqrt{k\ell}$ and
$\|\xi\|_\infty\le\log(eN)$, write $z=a_0+i\xi$.
In the following estimates a factor denoted by $D$ is bounded by a fixed
power of $\log(eN)$; the power can change from line to line.
The cutoff and $a>1/2$ imply
\[
 |z^\top L|\le D\ell^{1/2-a}.
\]
We record estimates that explain the importance of the distinction
between signed and absolute third moments. Define $V=z^\top L$.
Minkowski, H\"older and $|t_j|\tau/\sqrt n=O(1)$ give
$n E|V|^4\le D\ell^2/n$.
The following bounds hold in both cases:
\begin{align}
 n|EV|&\le D/N,&
 |n EV^2-g(z)|&\le
  D\{N^{-1}+1_{\{q=4\}}N^{-1/2}\},\notag\\
 n|EV^3|&\le
  D\{N^{-1}+1_{\{q=4\}}N^{-1/2}\}.             \label{eq:sparse-small-cum}
\end{align}
Here $EV^2$ and $EV^3$ are complex algebraic moments. For details,
a trilinear or lower moment of $U$ differs from that of $Y$
by at most $C\tau^{h-q}$ when the monomial has degree $h\le3$:
on the event that any factor was cut, apply H\"older and Markov.
For monomials with more factors use
$E|\prod_{l=1}^h U_{j_l}|\le C_h\tau^{(h-q)_+}$.
In expanding $V^r$, $s$ uses of the square term and $r-s$ uses of
the linear term have weighted degree $h=r+s$. The coefficient after
multiplication by $n$, the $z$'s and the $t$'s, is at most
$D n^{1-h/2}\ell^{h/2}$ times its moment.
Terms of smaller polynomial degree from $U_j^2-1$ obey the same
bound with this weighted degree. In the first moment use
$EU_j=O(\tau^{1-q})$ and $E(U_j^2-1)=O(\tau^{2-q})$.
In the second moment retain the covariance of $Y$ as $g(z)$.
At weighted degree three the two possible original moments are the
third tensor and $E[Y_j(Y_l^2-1)]$. Both vanish in the second case.
All terms of weighted degree at least four satisfy the stated bounds.
These computations prove \eqref{eq:sparse-small-cum}.

Since $N\le n$, the lower bound $\ell\ge n^\delta$ permits choosing
$\varepsilon>0$ small enough that $|vV|=o(1)$ pointwise throughout
$|v|\le N^\varepsilon$. Reduce $\varepsilon$ so that also
$D N^{4\varepsilon-1/2}=o(1)$. The expansion of $e^{vV}$
through degree three has expectation remainder at most
$C|v|^4 E|V|^4$. On this disk the logarithm is regular; replacing
$M_t(vz)-1$ by $\log M_t(vz)$ costs at most
$Cn|M_t(vz)-1|^2=o(1)$ after multiplication by $n$, since
$|g(z)|\le D\ell$, $\ell^2/n\le N^{-1}$ and
\eqref{eq:sparse-small-cum} holds. These inequalities give
\[
 \sup_{|v|\le N^\varepsilon}
 |n\log M_t(vz)-v^2g(z)/2|=o(1).
\]
Consequently Cauchy's estimate gives, for all the $z$ above,
\[
 |M_t(z)^n-e^{g(z)/2}P_{m,t}(z)|
  \le 4N^{-\varepsilon(m+1)}|e^{g(z)/2}|.
 \tag{S1}\label{eq:spS1}
\]
Take $\varepsilon(m+1)>B+3$. The approximation disk here requires
the stated lower bound on $\ell$ (or an explicit substitute that
makes $N^\varepsilon D\ell^{1/2-a}=o(1)$).

\paragraph*{Shifted inversion.}
Minimize $x^\top R_J^{-1}x/2$ over $x\ge t$; write its minimizer
as $x_*=R_Jw$. Strict convexity and the first-order conditions give
$w\ge0$, $x_*\ge t$, and $w_j(x_{*,j}-t_j)=0$. Comparing with $t_+$
gives $\|w\|_2\le C\sqrt{k\ell}$. For a point $y\in O_t$ choose
$a_0=w+\operatorname{sgn}(y-x_*)$ componentwise, with $\operatorname{sgn}(0)=0$.
This choice is solely for density inversion at $y$. It satisfies the
bound on $a_0$ used in \eqref{eq:spS1}. We give details at large frequencies as a
pointwise expansion near the origin alone would not imply a relative
orthant approximation.

The law tilted by $e^{a_0^\top L}/M_t(a_0)$ differs in total variation
from the unweighted truncated row law by $o(1)$ uniformly, by the
pointwise bound on $V$ at $\xi=0$. In comparing the row characteristic
functions before and after truncation of the $k$ coordinates, the
additional difference is at most $2kM\tau^{-q}=o(1)$. For frequencies
$\|\xi\|_2\ge b_{\rm C}\sqrt n$, the original linear and quadratic frequency vector has first
block $\xi/\sqrt n$ and second block $-t\circ\xi/(2n)$, so condition
(C) supplies a bound $\rho'<1$ under the tilted law as well.
At smaller frequencies apply
$1-\cos(lx)\le l^2(1-\cos x)$ with
$l=\lceil b_{\rm C}\sqrt n/\|\xi\|_2\rceil$ to the difference of two
independent tilted rows. Hence
\[
 |M_t(a_0+i\xi)/M_t(a_0)|^n
 \le \exp\{-c\min(\|\xi\|_2^2,n)\}.              \tag{S2}\label{eq:spS2}
\]
Add independent $N(0,\sigma^2 I_k)$ noise to both measures, where
$\sigma=\exp(-c_1 n/k)$ with $c_1$ sufficiently small.
Inverting the tilted finite measures is legitimate by this Gaussian
factor. The absolute error of the resulting densities at $y$ is bounded by
\[
 C_1^k N^{-B-1}\exp\{g(a_0)/2-a_0^\top y\}.       \tag{S3}\label{eq:spS3}
\]
In fact, the region $\|\xi\|_\infty\le\log(eN)$ is covered by \eqref{eq:spS1}
and the integral of $e^{-\kappa\|\xi\|^2/2}$ is $C^k$. In its
complement with $\|\xi\|_2\le b'\sqrt n$, the bound in \eqref{eq:spS2} is
$e^{-c'\|\xi\|^2}$ for fixed $b'$. On that complement the Gaussian
polynomial is controlled by
$|P_{m,t}(a_0+i\xi)|\le C_m(1+\|\xi\|_2)^m$.
To see this without any factor growing with $n$, restrict this
polynomial to the line from $a_0$ in the imaginary direction of $\xi$;
it has degree at most $m$ and is uniformly bounded on the line segment
with parameter in $[-1,1]$ by the Cauchy estimate above. Ordinary
polynomial interpolation at $m+1$ fixed nodes gives the asserted
growth. The Gaussian tail integral including this factor is bounded by
$C_m C^k(1+k)^m\exp(-c'\log^2(eN))$. For $\|\xi\|>b'\sqrt n$,
\eqref{eq:spS2} and the smoothing factor give a bound $e^{-c'n}(C/\sigma)^k$
for the true transform after division by $M_t(a_0)^n$.
Gaussian tails handle the polynomial transform directly.
The real factor $\exp(\sigma^2\|a_0\|^2/2)$ is bounded by two.
These bounds prove \eqref{eq:spS3} for large $N$.

Integrate \eqref{eq:spS3} using Lemma~\ref{proof:gaussorth} with $v=w$. This gives the relative comparison for the smoothed measures.

For clarity, removing the Gaussian noise does not assume a density
for the sample. From \eqref{eq:spS2} at $a_0=0$ the scalar concentration
inequality bounds the mass of an interval of length $h$ of a marginal
of the sum by $C(h+e^{-c'n})$ for $h\ge e^{-c'n}$ (decrease $c'$
if necessary). Indeed integrate the characteristic function to $1/h$.
Use $h=\sqrt\sigma$ and sum over faces. The corresponding total variation
near the faces of the signed measure is bounded by $n^{C_m}h$.
Its density consists of fixed-order Gaussian derivatives with
polynomial coefficients bounded by $n^{C_m}$, including the at most
$k^m$ summands. Gaussian conditioning or Cauchy--Schwarz gives
the same estimate with $h^{1/2}$, which also suffices. The noise falling
outside $[-h,h]^k$ is negligible even times the total variation.
These absolute errors are $o(N^{-B}G_J(O_t))$ because the preceding
box lower bound is at least $\exp(-C k\ell-Ck\log(en))$, whereas
$k^2(\ell+\log n)=o(n)$. This proves \eqref{eq:sparse-relative}.

\paragraph*{Size of the recombined polynomial.}
Projection consistency of this finite polynomial is shown in the
signed-sieve argument. Here we verify the coefficient estimates needed
both for summing that sieve and for evaluating the resulting single
full-dimensional signed measure $\mathcal S$. Use the same cutoff in
both faces of every coordinate. For a monomial arising from
$n\log M_t(vz)-v^2g(z)/2$, let $r$ be its $v$-degree (also the total
number of $z$ factors), $s$ the number of square slots, and $h=r+s$.
Before elimination its tensor is multiplied by $s$ threshold factors.
Give each indexed coefficient the weight $\ell^{h/2}$. The number of
distinct algebraic tensor patterns is bounded solely in terms of the
fixed cutoff order $m$; each pattern carries a sum over its free
coordinate indices.

Each such coefficient has modulus at most
$C_m n^{1-h/2}\tau^{(h-q)_+}$ for $h\ge4$.
Indeed expand a joint cumulant as a finite sum over partitions. In
each block, H\"older bounds the moment by
$C_m\tau^{(h_b-q)_+}$, where $h_b$ is its weighted degree and $\tau\ge1$.
The sum of these positive powers is at most $(h-q)_+$.
If $4\le h\le q$, the weighted bound is at most
$C_m\ell^2/n$. If $h>q$, it is at most
\[
 C_m (n\tau^{-q})(\tau\sqrt{\ell/n})^h\le C_m/N.
\]
Here $n\tau^{-4}=1/N$ in the fourth-moment case, and
$n\tau^{-6}=\ell^{15/4}/n^2\le1/N$ in the sixth-moment case.
For $1\le h\le3$, errors from replacing the truncated moments by
their original values have weighted bound
$C_m (n\tau^{-q})(\tau\sqrt{\ell/n})^h\le C_m/N$ by H\"older,
also for cumulant partitions. At degrees one and two the original
mean and covariance cancel, including $E(Y_j^2-1)=0$. The only
uncancelled original terms of weighted degree three have Laplace symbols
\[
 \frac1{6\sqrt n}\sum_{i,j,l}\mu_{ijl}z_i z_j z_l
 -
 \frac1{2\sqrt n}\sum_{i,j}t_j\mu_{jji}z_i z_j .
 \tag{S4}\label{eq:spS4}
\]
Their weighted sizes are $O(N^{-1/2})$ for $q=4$, and they vanish for
the zero-third-tensor case. Taylor coefficients of the exponential
are products of the preceding cumulant coefficients; weights multiply.
Consequently, except for the constant and the two displayed linear
contributions \eqref{eq:spS4}, all indexed coefficients of $P_{m,t}$ have
weighted size at most $C_m/N$. The ordinary cutoff must include
degrees two and three, as our choice of $m$ does.

After eliminating all threshold factors, every derivative order $u$
is at most $h$. The number of resulting tensor patterns is fixed,
coefficients from the covariance have modulus at most one, and the
index contractions in the elimination identify indices still present
among the derivatives. Thus the weighted entrywise coefficient bound
holds also with the output weight $\ell^{u/2}$. For complete clarity,
products of coefficients carry their total weighted degree, obtained
by summing the $h$'s of their factors. When indices in such products
coincide one can split into the finitely many equality patterns;
the factor $\nu_j-1$ in threshold elimination identifies a surviving
index and never generates a free trace. The Gaussian derivative
bound \citep[Lemma D.4]{Koike} therefore bounds all full-rectangle
terms other than the Gaussian and its first correction by $C_m/N$.
In signs of translation derivatives \eqref{eq:spS4} gives precisely the
studentized coefficient stated in the theorem.

This estimate also removes any polynomial-in-$n$ prefactor in the
signed sieve. On a projection of size $k$, a single derivative of
order $u$ costs at most
$C_{u,\kappa}(1+\log(1/G_J(O_t)))^{u/2} G_J(O_t)$ by H\"older applied
to its Gaussian Hermite polynomial. Integrating on $[t,t+1]$ gives
$\log(1/G_J(O_t))\le Ck(1+\ell)$. The weighted bounds above,
even including \eqref{eq:spS4}, give
\[
 |\mathcal S(B_J)|\le C_m(1+k)^{C_m}\,G_J(O_t).
 \tag{S5}\label{eq:spS5}
\]
Here $B_J$ denotes the compatible projected violation intersection.
Thus when the total marginal Gaussian exit probability is
$O(\log(eN))$, the Gaussian count generating function and \eqref{eq:spS5}
justify a cutoff of order $\log(eN)$ in the signed sieve, even if
$\log n$ is larger. In the unsigned error sum, \eqref{eq:spS3} contributes only
$C_0^k$; taking $B$ sufficiently large absorbs its generating function.

\paragraph*{Sparse comparison in all dimensions under sixth moments.}
\label{sparse:allsix}
Assume $\max_j E|Y_j|^6\le M_6$. Allow arbitrary $p$ and omit the
lower bound $\ell\ge n^\delta$. With unrestricted skewness take
$(d,a)=(3,3/4)$; with all joint third moments zero take
$(d,a)=(2,5/8)$. In both cases let $N=n/\ell^d\to\infty$ and now use
the common cutoff
\[
 \tau_{6}=\sqrt n\,\ell^{-a}N^{-1/16}.
 \tag{S6}\label{eq:spS6}
\]
For $k\le A_0\log(eN)+1$ and $|t_j|\le C\sqrt{\ell+\log(eN)}$,
\eqref{eq:sparse-relative} holds with this cutoff; \eqref{eq:spS4} and the
$C_m/N$ absolute bound for the remaining full-rectangle terms also
hold. The signed inclusion--exclusion remainder is $O_B(N^{-B})$
after $A_B\log(eN)$ levels on the class with total marginal Gaussian
violation mass $O(\log(eN))$.

\emph{Proof.}
Write $H=C\sqrt{\ell+\log(eN)}$. For clarity,
\[
 \tau_6=N^{7/16}\ell^{d/2-a},\qquad
 (n\tau_6^{-6})N=
 \begin{cases}
 N^{-5/8}\ell^{-3/2},&d=3,\\
 N^{-5/8}\ell^{-1/4},&d=2 .
 \end{cases}
\]
In particular $\tau_6\to\infty$, $n\tau_6^{-6}\le 1/N$ and
$\tau_6\sqrt{\ell/n}=\ell^{1/2-a}N^{-1/16}\le N^{-1/16}$.
Since $H\le\sqrt{\ell}\,C\sqrt{1+\log(eN)}$, replacing a bound
$C\sqrt\ell$ by $H$ in the \emph{projected} moment estimates loses
at most a fixed power of $\log(eN)$. The estimates
\eqref{eq:sparse-small-cum} consequently hold with the skew term
$N^{-1/2}$ present when $d=3$, and absent when $d=2$. In their proof
use $q=6$ for the moments and the truncation errors in both cases:
terms with $h=4,5,6$ are bounded after weighting by
$C_m(n^{-1}\ell^2)(\ell/n)^{(h-4)/2}\le C_m/N$;
those with $h>6$ are bounded by
$C_m(n\tau_6^{-6})(\tau_6\sqrt{\ell/n})^h$.
At $h\le3$ the truncation error obeys the same latter bound.
These inequalities also prove the full indexed coefficient bounds
with their \emph{original} weights $\ell^{h/2}$, without a factor
$\log(eN)$, since after threshold elimination they do not involve $H$.

On the contour the deterministic bound on $|V|$ becomes
$(\log(eN))^{C}N^{-1/16}$. Indeed
$|U|/\sqrt n\le\ell^{-a}N^{-1/16}$,
$|t|\tau_6/\sqrt n=O(1)$, and the bound on
$\|a_0\|$ in the saddlepoint argument is $C\sqrt{k}H$.
Thus one can, for example, choose
$\varepsilon=1/64$ in the analytic disk proof, independently of $p$.
All powers of $\log(eN)$ in that proof are absorbed by a positive power
of $N$. In particular the quadratic logarithm error is bounded using
$\ell^2/n\le N^{-1}$.
The large-frequency Cram\'er transfer still applies:
$k\tau_6^{-6}=o(1)$, and a row's real exponent is uniformly $o(1)$.
The smoothing removal uses $k^2(H^2+\log n)=o(n)$, since
$k=O(\log n)$ and $\ell\le\sqrt n$.
Hence the sparse relative approximation holds as before.

For the signed sieve, Hermite derivatives on a projected orthant
now cost $C_u(1+k(1+H)^2)^{u/2}$ times its probability. Since
$1+H^2\le C\ell\log(eN)$, the coefficient argument for \eqref{eq:spS5} gives
$C_m(1+k)^{C_m}(\log(eN))^{C_m}G_J(O_t)$. This extra fixed power
of $\log(eN)$ is absorbed in the generating-function tail beyond
$A_B\log(eN)$, increasing $A_B$ if necessary. Dominating the
$C_0^kN^{-B}$ errors from \eqref{eq:sparse-relative} uses the
same Gaussian generating-function bound as in the fixed band.
This proves the extended sparse comparison.\hfill$\square$

\paragraph*{Cutoff refinement on a fixed exponential band.}
\label{sparse:sharpcut}
For the general fourth-moment case on $\ell\ge n^\delta$,
all sparse estimates remain valid with $a=5/8$ in place of
$3/4$ and the unchanged $N=n/\ell^3$. The deterministic
coordinate bound in the disk proof is then
$D\ell^{-1/8}$, which still permits a fixed positive $\varepsilon$.
In the coefficient bounds $n\tau^{-4}=\ell^{5/2}/n\le1/N$ and
$\tau\sqrt{\ell/n}=\ell^{-1/8}\le1$. All cutoff moment errors
therefore have the required weight. The reason for this change is
that $n\tau^{-4}\log(en)=o(1/N)$ on this band, making the
large-observation comparison cost smaller than the signed
polynomial remainder. No claim using this disk argument at
bounded $\ell$ is entailed for fourth moments alone.

\subsubsection{Projection and the signed inclusion--exclusion remainder}
\label{sieve:sec}

The following argument concerns the finite polynomial in the projected Gaussian approximation. It does not apply the positive-measure Bonferroni inequality to a signed measure. Write $R_J$ for a principal submatrix of the population correlation and suppose $\kappa I\preceq R\preceq KI$. All constants below may depend on the fixed degree of the polynomial.

For each coordinate let the violations be its upper and lower exterior half-lines. Opposite violations in the same coordinate are disjoint. An intersection $B_J$ of $k$ compatible violations involves $k$ distinct coordinates, with sign vector $s\in\{-1,1\}^J$. In the coordinates $y'_j=s_j y_j$ the violations are $y'_j\ge t_j$. Write $P_J=P(Z\in B_J)$, $Z\sim N(0,R)$. Half-lines can be open: the Gaussian signed measures below have densities and all identities hold for either convention. For the sample Bonferroni step the same coordinate cutoff must be used at both faces. This is essential for applying the consistency lemma. With this common cutoff the linearized face inequalities share the scale factor $1+(2n)^{-1}\sum_i(U_{ij}^2-1)\ge1/2$, so their opposite violations are disjoint also for the sample. Suppose that all thresholds under consideration are truncated to $|t_j|\le H$.

Let $U$ be a bounded row used in a truncated comparison, and put $Q_j=U_j^2-1$. The cutoff in $U_j$ is assumed coordinatewise and equivariant under sign changes. Write $P_{J,t}(z)$ for the finite polynomial obtained from the projected row Laplace transform of
\[
 X_{t,j}=s_j U_j/\sqrt n-t_j Q_j/(2n),\quad j\in J,
\]
by the stated cumulant expansion (including subtraction of the quadratic form of the signed principal Gaussian covariance $R_{J,s}=\operatorname{diag}(s)R_J\operatorname{diag}(s)$). A fixed ordinary degree Taylor cutoff in the scalar variable $v$ after substituting $vz$ preserves coordinate projections exactly. Any further selection of monomials must depend solely on degree or on an index-equality pattern invariant under projection. In the expansion before eliminating $t$, every occurrence of a threshold $t_j$ is multiplied by a factor $z_j$. Thus a monomial $c t^\alpha z^\nu$ satisfies $\alpha_j\le\nu_j$. Its differential operator acting on a translated Gaussian probability is the one associated to the Laplace transform multiplier $z^\nu$, namely $\partial_v^\nu P(Z+v\in B_J)|_{v=0}$. When working in the signed face thresholds themselves, translations introduce $(-1)^{|\nu|}$.

\begin{lemma}[Consistency of the projected Gaussian polynomials]\label{sieve:consistency}
All projected finite-polynomial approximations just described are the restrictions to $B_J$ of one finite signed measure $\mathcal S$ on $\mathbb R^p$, a finite linear combination of a centered Gaussian density and its derivatives of fixed order. Its coefficients can depend on $n$ and $R$, but are independent of the thresholds. In particular its hyper-rectangle value equals its exact, untruncated inclusion--exclusion sum over violations.

\end{lemma}
\begin{proof}
For $F(t)=P(Z_j\le t_j,\ j\in J)$, or with all signs of the inequalities reversed, Gaussian integration by parts on the $j$th face gives
\[
 t_j\partial_jF=-\sum_{l\in J}(R_{J,s})_{jl}\partial_{jl}F.
\]
Differentiation by $\partial^{\nu-e_j}$ gives the recursion, valid whenever $\nu_j\ge1$,
\begin{equation}\label{sieve:eliminate}
 t_j\partial^\nu F
 =-\sum_{l\in J}(R_{J,s})_{jl}\partial^{\nu+e_l}F
 -(\nu_j-1)\partial^{\nu-e_j}F.
\end{equation}
\sechead{The common signed measure and its projected coefficients}
Here is a direct construction of the signed measure used in the finite
inclusion--exclusion identity. It applies in every finite dimension and
requires no estimate uniform in the dimension. Let $Z\sim N(0,R)$ with
$R$ positive definite, and let $\phi_R$ denote its density. For real
parameters $u,v$ near zero write $D(v)=\operatorname{diag}(d(v_j))$.
For the actual source derivatives of the Edgeworth approximation use
$d(t)=\sqrt{1+t}$. For a linearized-face calculation use $d(t)=1+t$.
These are different parameterizations of the same family near zero,
since $\sqrt{1+2t+t^2}=1+t$ there. For every Borel set $B$,
\[
 H_B(u,v):=\Pr\{D(v)^{-1}(Z+u)\in B\}
   =\int_B K(u,v;y)\,dy,\qquad
 K(u,v;y)=\det D(v)\,\phi_R(D(v)y-u).
\]
In particular the integrand is independent of $B$. On a compact
parameter neighborhood of zero choose $0<b\le d(v_j)\le b^{-1}$ and
$\|u\|_2\le M$. Each derivative of $K$ of any fixed finite order is
$\phi_R(D(v)y-u)$ multiplied by a polynomial in $y$ whose coefficients
are bounded on that neighborhood. This follows by differentiating the
determinant and the quadratic exponent, and uses bounded derivatives of
$d$ through the relevant order. Moreover
\[
 (D(v)y-u)^\top R^{-1}(D(v)y-u)
    \ge \lambda_{\min}(R^{-1})
          \bigl(b^2\|y\|_2^2/2-M^2\bigr).
\]
Thus all derivatives through any prescribed order have a common
integrable majorant $C(1+\|y\|_2^h)e^{-c\|y\|_2^2}$.
Successive dominated differentiation proves, for every ordered source
word $w$, that
\[
  \partial^w H_B(0,0)=\int_B \partial^w K(0,0;y)\,dy .
\]
For the finite row-cumulant operator $L=\sum_w c_w\partial^w$, the
function $\sum_w c_w\partial^w K(0,0;\cdot)$ therefore defines a finite
signed measure. It is a Gaussian density times a polynomial. This
also proves exact finite additivity and inclusion--exclusion without
applying a positive-measure inequality to the signed measure.

To identify its projected values, let $B$ depend only on coordinates
$J$. Then $H_B(u,v)$ depends only on $(u_J,v_J)$ and is just the boundary
functional for $N(0,R_J)$. A word involving a source outside $J$
therefore vanishes. The coefficient of every surviving word is
calculated from mixed moments of the selected coordinates of the same
row and its centered squares. Taking a logarithm, multiplying the
finite series and truncating by scalar degree preserve this statement:
every coefficient of a retained word comes only from factors whose
concatenation is that word. This proves the asserted cylinder identity
for the actual Edgeworth operator.

For clarity, consider separately the polynomial from a bounded
linearized row, whose inputs are the signed face parameters. Before
inserting a threshold, use formal variables $a_j$ for its $U_j$
contribution and $b_j$ for its centered-square contribution (absorb
$1/\sqrt n$ and $1/(2n)$ in their coefficients). Use $a^\top R a$
for the Gaussian covariance subtraction. The specified finite
Taylor operations yield a threshold-independent polynomial $C(a,b)$.
For an intersection of exterior half-lines $s_j y_j\ge t_j$,
$j\in J$, fixing $d(v)=1+v$ changes the numerator translation
in the signed Gaussian orthant to $s_j u_j-t_jv_j$.
Consequently $C(\partial_u,\partial_v)H_B(0,0)$ is exactly the
Gaussian translation polynomial with symbol
$C((s_j z_j)_{j\in J},(-t_j z_j)_{j\in J})$, setting both variables
to zero outside $J$. This is the transform polynomial of the
linearized rows by construction, provided every face uses the same
coordinate cutoff and the same scalar Taylor selection. Opposite
violations remain disjoint in the transformed event. Thus no measure
on $2p$ independent physical coordinates and no common Fourier
representation hypothesis is required to glue the face calculations.
The argument proves existence and consistency; quantitative
total-variation or relative-orthant estimates require their own bounds.
\end{proof}

By \eqref{eq:spS5}, the absolute signed mass on a compatible intersection of $k$ faces is bounded by its Gaussian probability times a fixed polynomial in $k$.
\begin{lemma}[Tail of the signed inclusion--exclusion sum]\label{proof:stail}
If the sum of the marginal Gaussian violation probabilities is at most $C_0'\log(eN)$ and the signed mass on a level-$k$ intersection is bounded in absolute value by $C(1+k)^d$ times its Gaussian probability, then for each $D>0$ the absolute tail beyond $A_D\log(eN)$ is at most $C_DN^{-D}$ for sufficiently large $A_D$.
\end{lemma}
\begin{proof} Define $N_Z=\sum_{j=1}^p\mathbf1_{\{Z_j\notin A_j\}}$. For each fixed $z>1$ Gaussian H\"older (Brascamp--Lieb), using $R\preceq KI$ and unit diagonal, gives
\[
 E(1+z)^{N_Z}\le
 \prod_j\left[1+\big((1+z)^K-1\big)P(Z_j\notin A_j)\right]^{1/K}
 \le N^{C_z}
\]
up to a constant. The Gaussian H\"older inequality applies also to a union of both exterior faces in one coordinate. Consequently for each prescribed $D>0$ there is $A_D$ depending only on the fixed constants such that, whenever $r\ge A_D\log(eN)$,
\begin{equation}\label{sieve:tail}
 \sum_{k>r}\sum_{|J|=k}\sum_{s\ {\rm compatible}} |\mathcal S(B_{J,s})|
 \le C_D N^{-D}.
\end{equation}
Indeed, the sum of positive Gaussian probabilities at level $k$ equals $E\binom{N_Z}{k}$, so the left side is bounded by $C\sup_{k>r}(1+k)^d z^{-k}\,E(1+z)^{N_Z}$. The same estimate applies to either of the two boundary levels of a Bonferroni sandwich after increasing $A_D$. Thus one may use positive Bonferroni on the sample and exact inclusion--exclusion with an absolutely bounded tail on the approximating signed measure. Applying Lemma~\ref{proof:bonf} proves the claimed transfer to a rectangle.
\end{proof}

Hyper-rectangles whose total marginal exit probability exceeds the stated cutoff require the separate small-Gaussian-mass reduction.

\paragraph{The fourth-moment bound for $\ell\ge n^\beta$}\label{sec:complete}
Fix $\beta>0$ and assume $\ell\ge n^\beta$ and $q=4$ as in
Theorem~\ref{thm:qbelow}\textup{(i)}. Put $N=n/\ell^3$. We first
consider $N\to\infty$. Discard remote faces and enlarge very small hyper-rectangles as in Section~\ref{sec:face-reduction}. On the remaining class the total Gaussian marginal exit probability is $O(\log(eN))$. Use the cutoff $G(A)\ge N^{-4}$ even when $\log N$ grows slowly. The lower bound on $\ell$ implies $H=C_0\sqrt{\ell+\log(eN)}=O(\sqrt\ell)$. When $N\to\infty$ this is $o(n^{1/6})$ and the scalar estimates used in Section~\ref{sec:face-reduction} apply. Let $L_A$ be the count of distinct coordinate violations of the linearized face inequalities, using the common cutoff. Both opposite violations for a coordinate cannot occur, because their common scale $1+\sum_i (U_{ij}^2-1)/(2n)$ is strictly positive. For $k=0$ use the convention that the intersection probability is one. Choose consecutive even and odd truncation orders at $A_0\log(eN)$ (or perform the full finite sum when $p$ is smaller). Lemma~\ref{proof:bonf} brackets $P(L_A=0)$ using these two partial sums. On each partial sum, \eqref{eq:sparse-relative} costs in absolute value at most
\[
 N^{-B}\sum_k C_0^k E\binom{N_Z}{k}
 \le N^{-B}E(1+C_0)^{N_Z}\le C N^{-B+C'}
\]
with $N_Z$ the Gaussian number of coordinate violations. The exponent $C'$ depends on $C_0,K$ and the mass cutoff; $C_0$ is independent of the desired power $B$. First fix $B>C'+3$, then choose the Taylor order $m$, and last the truncation order constant $A_0$ large enough for the signed tail. The estimates of Section~\ref{sec:sparse-contour} allow every fixed $A_0$ with that $m$: $A_0$ enters only a fixed prefactor on powers of $\log(eN)$ absorbed by the chosen power slack. By \eqref{sieve:tail} both approximating sums are within $O(N^{-2})$ of $\mathcal S(A)$. The weighted coefficient estimate in Section~\ref{sec:sparse-contour} bounds $|\mathcal S(A)-F_R(A)-n^{-1/2}\mathcal E_{R,\mu}(A)|$ by $C/N$. This completes the linear comparison.

Choose $\tau=\sqrt n\,\ell^{-5/8}$ in both steps. The total face cost
on $G(A)\ge N^{-4}$ is bounded by $C(\ell^{5/2}+\ell^2)\log(eN)/n$,
which is $O_\beta(\ell^3/n)$ since $\log(eN)\le\log(en)$ and
$\ell\ge n^\beta$. The remote-face and monotone-enlargement errors
are $O(N^{-2})$ by the tail and localized Gaussian derivative bounds
with this $H$. The disk estimate only requires $\ell\ge n^\beta$
and $N\to\infty$.

For $N$ bounded above, the unit probability bound and
$n^{-1/2}\sup_A|\mathcal E_{R,\mu}(A)|\le C/\sqrt N$
give $r_n(P)\le 1+C/\sqrt N\le C_\beta/N$ after enlarging the
constant. This proves the stated bound for all sample sizes.

\subsubsection{Fractional moments under general dependence}
\paragraph*{Setup for Theorem~\ref{thm:qbelow}.}
We give the modifications of the face, sparse Fourier, and signed sieve arguments, with special attention to the square variable, whose variance can be infinite. Use $r=b_q+w^2$, with $w=\ell^{3/2}/\sqrt n$ for the general bound. When $\mu=0$, the cubic coefficients of both the numerator and the quadratic-face expansion vanish. For the improved bound start with $w=0$ and hence $r=b_q$. Consider first sufficiently small $r$. In this proof alone, put $N=1/r$ (the inverse error scale) and $D=\log(eN)$ (its logarithm) and use the cutoff
\[
 \tau=\sqrt{n/\ell}/D,\qquad
 u=\tau\sqrt{\ell/n}=D^{-1},\qquad v=n\tau^{-q}=b_q D^{q}.
\]
All bounds below are uniform when $r$ is sufficiently small. Write $a\lesssim_D b$ if $a\le C D^C b$ for fixed constants. We have $r\ge n^{-(q-2)/2}$, $\ell\le n^{1-2/q}$ and $\tau\to\infty$ (indeed $\tau^q=n/v$). Keep thresholds of magnitude at most $H=C_0\sqrt{\ell+D}$. Then $(1+H)\tau/\sqrt n\le C D^{-1/2}=o(1)$. In particular $H^2=o(n)$.

\begin{lemma}[Fractional moments at a face]\label{lem:qface}
Use the assumptions of Theorem~\ref{thm:qbelow} and the preceding $r,N,D,\tau,H$. For a rectangle with Gaussian mass at least $r^4$ and $|t|\le H$ at every retained face, replacing the observed ratios by the truncated linearized faces costs at most $C vD$ in probability for the retained faces. Remote faces and small rectangles add $O(r)$.
\end{lemma}
\begin{proof}
In signed coordinates write $U=Y_j\mathbf1_{\{|Y_j|\le\tau\}}$, $Q=U^2-1$, $x=|t|$, $h=1+x$, $a=1\vee x$, and $W=U-xQ/(2\sqrt n)$. Set $J_4=1+\tau^{4-q}$, $V_4=J_4/n$. Absolute moments of $U$ of degree $m\ge4$ are at most $C_m\tau^{m-q}$. Its moments of degrees $j=1,2,3$ differ from those of the original coordinate by at most $C\tau^{j-q}$. At the tilt $a/\sqrt n$ expand through third order. Since $|aW|/\sqrt n$ is bounded and $E|W|^4\le C J_4$, this gives
\[
 \left| n\log Ee^{aW/\sqrt n}-a^2/2\right|
 \le C\left\{v\sum_{j=1}^3(h\tau/\sqrt n)^j
       + |EY_j^3|h^3/\sqrt n+h^4 V_4\right\}=o(1).
\]
In fact $h^4V_4\lesssim_D vu^4$ and the skew term is bounded by $C D^{3/2}\sqrt r$ when present. The quadratic error in replacing the logarithm by its linear term is $O(h^4/n)$ and is included. Under this tilt and any additional tilt of $Q$ of magnitude $C h^2/n$, the single-row exponent is bounded, $E_a Q^2\le C J_4$, and
\[
 |E_a Q|\le C A_0,\qquad A_0=\tau^{2-q}
   +(h/\sqrt n)(|EY_j^3|+\tau^{3-q})+(h^2/n)J_4
\]
before the additional tilt. To see the last term, use $E(|Q|W^2)\le C J_4$ in the second-order remainder and use $E(UQ)=EY_j^3+O(\tau^{3-q})$ in the linear term. Thus $h^2 A_0\lesssim_D v+\mathbf1_{\{\mu\ne0\}}\ell^{3/2}/\sqrt n=o(1)$ and $h^4 V_4=o(1)$. For each half-sample $D_i$ of $\sum Q/n$ the log moment generating function under the first tilt has first derivative $O(A_0)$ at zero and second derivative $O(V_4)$ throughout $|z|\le C h^2$. Differentiating the exponential twice yields
\[
 E_a[D_i^2e^{Ch^2|D_i|}]\le C\{V_4+A_0^2+h^4 V_4^2\},
 \qquad E_a e^{Ch^2|D_i|}\le C.
\]
For one face use the singleton condition on $(Y_j,Q_j)$. For simultaneous
faces with coordinate set $J$ the original row is evaluated at
$\varphi_J(\xi/\sqrt n,-t\circ\xi/(2n))$ in signed coordinates.
Whenever $\|\xi\|_2\ge b_{\rm C}\sqrt n$, the norm of this pair is at least
$b_{\rm C}$, so \eqref{eq:jointC} supplies the same gap for every such $J$.
Truncation and the real tilt change the projected row law in total
variation by $o(1)$ under the same quadratic map. Hence the Cram\'er concentration bound in the proof of \eqref{eq:faces-onediff} applies to either tilted half. Its interval estimate and the square-root Taylor inequality in that proof bound the probability of a crossing between truncated nonlinear and linear indicators, divided by $\bar\Phi(x)$, by
\[
 C h\{x(V_4+A_0^2+h^4 V_4^2)+n^{-2}\}\lesssim_D r.
\]
In fact the last bound is $Cv$. To see this, $h\tau/\sqrt n$ is bounded and $\tau\ge1$, so $h^4 V_4\le Cv$. Multiplying the three cutoff terms of $A_0$ by $h^2$ gives at most $Cv$ for each, using $h^2\tau^{2-q}=v(h\tau/\sqrt n)^2$ and $h^3\tau^{3-q}/\sqrt n=v(h\tau/\sqrt n)^3$. The original third moment contributes only $C h^4/n$ to $h^2 A_0^2$. Hence $h^2 A_0^2\le C(v^2+h^4/n)\le Cv$, $h^6 V_4^2\le C v^2$ and $hn^{-2}\le Cv$. A zero truncated denominator costs $O(\exp(-cn))$ since $P(c<|Y_j|<C)>c$ for fixed constants by the variance and $q$-moment bound. The same tilted interval estimate on $[x,\infty)$ bounds the truncated linear tail by $C\bar\Phi(x)$, and hence also bounds the truncated nonlinear tail.

To restore the original scalar tail at a face, apply \citet[Corollary~2.4]{SangGe} to the $n-1$ remaining rows after one deletion. For $0\le x\le H$, their truncated third--fourth moment error is at most $C(1+x)^q n^{1-q/2}$ by splitting at $\sqrt n/(1\vee x)$. This error and the skewness exponent are bounded in the ranges above, so the positive tail at $\sqrt{x^2-1}$ is at most $C\bar\Phi(x)$ for $x\ge2$, by Mills' inequalities. The bounded-$x$ range is immediate. A union over the deleted row and the truncated-tail bound for the remaining rows therefore cost $C n\tau^{-q}\bar\Phi(x)$ at each face, as in the proof of \eqref{eq:faces-onediff}.

For $F_R(A)\ge r^4$, inequality \eqref{eq:faces-holder} bounds the sum of Gaussian face-tail weights by $CD$. The coupled face reduction therefore costs at most $C D v$. Remote faces cost $O(r^2)$ on taking $C_0$ sufficiently large. Smaller hyper-rectangles are handled by enlargement to Gaussian mass $r^4$ and \eqref{eq:faces-small}, whose proof uses only bounded third moments. When the correction is nonzero its prefactor is bounded by $C\sqrt r$.
\end{proof}

\begin{lemma}[Relative error on one coordinate projection]\label{lem:qfourier}
With the preceding truncation, fix $A_0,B>0$. For every compatible $k$-face intersection, $k\le A_0D+1$, the signed approximation of degree $m=\lceil B_1D/\log D\rceil$ satisfies \eqref{eq:sparse-relative} when $D$ is sufficiently large and $B_1$ sufficiently large in terms of $B$. Its relative factor is $C_0^k N^{-B}$ and $C_0$ can be chosen independently of $B$.
\end{lemma}
\begin{proof}
Use the Euclidean ball $\|\xi\|_2\le D$ for the low-frequency integral, put $z=a_0+i\xi$ and $V=z^\top L$. With $k\le A_0D+1$, $\|a_0\|_2\le C\sqrt{k}(1+H)$ and $H=C_0\sqrt{\ell+D}$, Cauchy--Schwarz gives
$\|z\|_1\le C D^{3/2}\sqrt\ell$. Since $H\tau/\sqrt n=O(D^{-1/2})$, one has $|L_j|\le C\tau/\sqrt n$ and $|V|\le C D^{1/2}$. Write $g(z)=z^\top R_Jz$. The coefficient bounds through weighted degree three follow from the mixed moment cutoff errors $C\tau^{j-q}$; the two original cubic terms are of size at most $C D^C w$, with the choice of $w$ made above. Each additional threshold satisfies $H\le C\sqrt{\ell D}$. At weights four through six in the first three moments use $C\tau^{j-q}$ and $n^{1-j/2}\ell^{j/2}\tau^{j-q}=vu^j$. Consequently
\[
 n|EV|+|nEV^2-g(z)|+n|EV^3|\le C D^C(v+w).
\]
Also $nE|V|^4\le C D^6\ell^2(1+\tau^{4-q})/n\le C D^6 vu^4$ by Minkowski's inequality and the coordinate fourth-moment bound on $\sqrt n L_j$. These estimates concern the real and imaginary parts on the same contour.

On the complex disk $|v_0|\le D^{1/4}$, Taylor's formula through degree three bounds the fourth-order remainder in $nM_t(v_0z)$ by $C D\,nE|V|^4\exp(CD^{3/4})=o(1)$. Indeed $v=b_qD^q\le rD^q$ and $r=e^{1-D}$. The lower-order errors above are $o(1)$ on the disk as well. For taking the logarithm, $|g(z)|\le CD^2\ell$, $\ell^2/n\le b_q\le r$, and hence $n|M_t(v_0z)-1|^2=o(1)$ uniformly. This proves
\[
 \sup_{|v_0|\le D^{1/4}}|n\log M_t(v_0z)-v_0^2g(z)/2|=o(1).
\]
The logarithm is the branch with $\log M_t(0)=0$. Cauchy's estimate on this disk gives \eqref{eq:spS1} with remainder $O(D^{-(m+1)/4})$ relative to $|e^{g(z)/2}|$. For any prescribed $B$, increasing $B_1$ in $m=\lceil B_1D/\log D\rceil$ gives $O(N^{-B-2})$.

For high frequencies the real tilt still preserves the projected Cram\'er gap. Indeed $E|e^{a_0^\top L}-1|\le e^{C\sqrt D}(E|a_0^\top L|^2)^{1/2}=o(1)$ by the same second-moment bound, $|g(a_0)|\le CD^2\ell$ and $\ell/n\le r$. Truncation costs $O(k\tau^{-q})=o(1)$ in total variation. Thus \eqref{eq:spS2} holds for the tilted law.

The Taylor polynomial $P_{m,t}(a_0+i v_0 e_0)$ for any real unit vector $e_0$ has modulus at most two on the real segment $-1\le v_0\le1$, by the disk estimate. Chebyshev expansion there bounds it by $(C(1+|v_0|))^m$ on the whole real line. Hence its Gaussian Fourier integral on $\|\xi\|_2>D$ is bounded by $C^k\exp\{Cm\log(em)-cD^2\}$: absorb half the Gaussian exponent into $(1+\|\xi\|_2)^m$ and integrate the remaining Gaussian tail. This is $o(N^{-B})$ even after a fixed exponential factor in $k$. The shifted inversion and its saddlepoint integration therefore give the same relative error $C_0^kN^{-B}G_J(O_t)$ with $C_0$ independent of $B$. For smoothing removal apply \eqref{eq:transferface} at $d=\sqrt{\sigma}$ with $\sigma=\exp(-c_1n/k)$. At zero real tilt, \eqref{eq:spS2} on a single coordinate gives $Q_j(d)\le C(d+e^{-cn})$, and Chebyshev's inequality gives $t_\sigma(d)\le k\sigma$. Each signed density is a sum of Gaussian derivatives of orders at most $m$ with $\exp(O(m\log(en)))$ as an upper bound for the sum of absolute coefficients and their Gaussian $L^2$ scores. For example the number of projected terms is at most $(Ckm)^{Cm}$, and each fixed entry in a Taylor coefficient has magnitude at most $(Cn(1+H)(1+\tau)^2m)^{Cm}$, by expanding the logarithm and exponential to order $m$. A Gaussian derivative score of order $m$ has $L^2$ norm at most $(Cm)^{Cm}$ by the spectral lower bound and Gaussian moments. Cauchy--Schwarz on a smoothing boundary strip thus suffices. The desmoothing exponent $cn/k$ dominates $m\log(en)+k(H^2+\log(en))+B\log N$ since $k,m=O(D)$, $D=O(\log(en))$ and $\ell\le n^{1-2/q}$. These verifications justify \eqref{eq:sparse-relative} at the indicated growing degree.
\end{proof}

\begin{lemma}[Contraction on a full rectangle]\label{lem:qdegree}
With $u=D^{-1}$ and $w$ as in the setup, on every retained rectangle the full consistent signed polynomial differs from $F_R+n^{-1/2}\mathcal E_{R,\mu}$ by at most $C(v+w^2)$.
\end{lemma}
\begin{proof}
\emph{An absolute Gaussian derivative bound.}
For $j\ge1$ we first prove
\begin{equation}\label{eq:opt-gauss-factorial}
 \sum_{i_1,\ldots,i_j}|D_{i_1\cdots i_j}F_R(A)|
        \le C j! (C\sqrt\ell)^j .
\end{equation}
Split off independent $N(0,\kappa I)$ noise as in \eqref{eq:faces-local-deriv} and condition on the other summand. The rectangle probability is now a product of one-dimensional factors $g_i$. Work first in units of the independent standard normal noise. For a single interval let $s=1-g_i(0)$, and take $d=c/\sqrt\ell$ for a sufficiently small absolute $c$. By expanding the shifted Gaussian density $\phi(z)e^{tz-t^2/2}$ over the complement $E$ of the interval, one has
\[
 \sum_{j\ge1}|g_i^{(j)}(0)|d^j/j!
 \le E\big[\mathbf1_E\{e^{d|Z|+d^2/2}-1\}\big],\qquad Z\sim N(0,1).
\]
For $s\ge(ep)^{-2}$ this is at most $s/2$. Indeed, put $L=1+\log(1/s)$ and apply H\"older with exponent $b=\sqrt L/d\ge1$:
\[
 E(e^{d|Z|}\mid E)\le (2/s)^{1/b}e^{bd^2/2}
 \le e^{C d\sqrt L}.
\]
Here $L\le1+2\ell$, so the assertion follows after including $e^{d^2/2}$. For $s<(ep)^{-2}$, Cauchy--Schwarz bounds the Taylor sum by $C\sqrt{s}$. Consequently the product of the absolute Taylor series, evaluated at $d$ in every coordinate, is bounded by $\exp(Cp/(ep))$: the ordinary factors are at most $1-s/2$, and each exceptional factor is at most $1+C/(ep)$. The bound also holds at $s=0$. Extract the terms of total degree $j$, multiply by $j!$, average over the conditioning, and restore the scale $\sqrt\kappa$. This gives \eqref{eq:opt-gauss-factorial}, uniformly in $A$.

\emph{Coefficient sums before threshold elimination.}
Work with ordered coordinate slots in the ordinary power series for $M_t(z)$, before collecting like monomials. A linear slot has weight one and a square slot (including its threshold) has weight two. For a pattern of total weight $h$, use $\ell^{h/2}$ times the supremum norm of its indexed coefficient array. Sums over the coordinate indices are performed only when contracting with the Gaussian derivatives. In the series for $n\log M_t-g/2$, after subtracting \eqref{eq:spS4}, the sum of these norms at weight $h$ is at most $C^h v u^h$. To verify the count, expand $\log(1+x)=\sum_{b\ge1}(-1)^{b-1}x^b/b$ with $x=M_t-1$. Each product is specified by the ordered sequence of linear or square slots and cuts between consecutive slots to mark its moment factors. The choices of slot types, cuts and ordinary degree cost at most $C^h$. There is no permutation factor: each moment is the ordered coordinate sum coming from a power of $z^\top L$, with its Taylor factorial in the denominator. Absolute scalar coefficients are bounded by one. For $h\ge4$ each moment block of weight $j$ costs $C^j\tau^{(j-q)_+}$ by H\"older and truncation; expanding any centered square adds at most two choices. Since $\sum(j-q)_+\le h-q$, the weight is bounded by $C^h n^{1-h/2}\ell^{h/2}\tau^{h-q}=C^h v u^h$. For $h\le3$, the uncancelled errors in the mean, covariance and cubic moments satisfy the same estimate by the cutoff tail bound; the two original cubic patterns themselves have weight at most $Cw$.

Exponentiation adds cuts between consecutive factors and scalar coefficients at most one. If at least one factor is a cutoff error, use $v\le1$ on all but one such factor and $w\le u^3$ on the original cubic factors. The combined norm at weight $h$ is at most $C^h v u^h$. If all factors are original cubic terms, the norm for $k$ factors is at most $C^{3k}w^k$ at weight $h=3k$. Dropping patterns beyond the ordinary Taylor degree $m$ preserves all these absolute bounds.

\emph{Threshold elimination and summation.}
Keep the derivative slots labelled. Assign each threshold to the derivative slot that introduced its factor $t_i z_i$, and process these thresholds in a fixed order. In \eqref{sieve:eliminate} the covariance branch adds a derivative slot, with a covariance entry of modulus at most one. The other branch deletes the assigned slot: write its multiplicity $\nu_i-1$ as a sum over the other surviving slots with label $i$. Identify the deleted index with the chosen surviving index. Thus the coefficients remain bounded arrays on the surviving index slots and all unprocessed thresholds keep their assigned slots. This representation requires no prior enumeration of index-equality patterns. With $b$ deletions there are at most $2^h h^b$ branch and slot choices, and the final derivative order is $j=h-2b$. The same constant-coefficient derivative operators act on the full rectangle by the construction following \eqref{sieve:eliminate}. By \eqref{eq:opt-gauss-factorial}, contraction of each initial pattern costs at most $C^h h^h$ times its weighted norm: use $h^b j!\le h^h$ and $\ell^{j/2}\le\ell^{h/2}$, absorbing the sum over $b$ in $C^h$.

It remains to sum for $h\le2m=O(D/\log D)$. All terms with a cutoff error cost at most
$ v\sum_{h=1}^{2m}(Ch/D)^h=O(v)$, since $2Cm/D<1/2$ for sufficiently large $D$. For the pure cubic products with $k\ge2$, the majorants $(C\,3k)^{3k}w^k$ have consecutive ratio at most $C'(k+1)^3w=o(1)$ uniformly for $3k\le2m$, because $w\le\sqrt r$. Their sum is $O(w^2)$. The terms of orders zero and one in the cubic are precisely the retained Gaussian and Student terms. This proves the lemma.
\end{proof}

\begin{lemma}[Summation of projected errors]\label{lem:qsieve}
With the parameters chosen after Lemma~\ref{lem:jitter}, the tail of the signed inclusion--exclusion sum and the two terminal positive Bonferroni levels have total size $O(N^{-3})$ at order $\lceil A_0D\rceil$. The total error made by replacing the truncated sample intersections by the consistent polynomial, including the terminal levels, is $O(N^{-3})$, with the projection precision chosen below.
\end{lemma}
\begin{proof}
For any compatible $k$-fold Gaussian violation $E$ of positive probability, truncated to thresholds of magnitude at most $H$, we have $\log(1/P(E))\le Ck(1+H^2)$. A given projected partial derivative of order $j$ has modulus at most $(Cj)^{Cj}(1+\log(1/P(E)))^{j/2}P(E)$ by the Gaussian score bound and H\"older. One can obtain the same score bound for correlated coordinates by writing it as a Wick product of $j$ centered Gaussian linear forms with variances bounded by $\kappa^{-1}$: its elementary expansion has at most $(Cj)^{Cj}$ terms. There are at most $k^j$ index choices. Using the weighted coefficient bounds above, $1+H^2\le C\ell D$, and the constant and cubic terms, the total signed intersection probability has modulus at most
\[
 P(E)\exp\{C m\log(em)+C m\log(eD)+C m\log(1+k)\}.
\]
This bound is valid even for $k>A_0D$, since it uses only consistent projections of the full polynomial. For the sum of the absolute signed tail on $k>A_0D$, use the Gaussian count $N_Z$ and its bound $E3^{N_Z}\le\exp(CD)$ on the retained hyper-rectangles. After weighting by $2^k$, the remaining factor is bounded by
\[
 \exp\{CD+Cm\log(emD)\}\,
 \sup_{k>A_0D}\exp\{Cm\log(1+k)-k\log2\}.
\]
For fixed $B_1$ this is $O(N^{-3})$ on choosing $A_0$ large. Indeed $m=O(B_1D/\log D)$, the supremum is achieved at the first admissible integer for large $D$, and $m\log(1+A_0D)=O(B_1D)$. The two terminal Bonferroni levels satisfy the same estimate. For the projected errors $C_0^kN^{-B}$, choose first $B$ to absorb $E(1+C_0)^{N_Z}$, then $B_1$, and finally $A_0$. Fixed constants depending on $A_0$ in the sparse comparison do not change the power estimates. Apply Lemma~\ref{proof:bonf} to the resulting level sums to get the claimed error. For the final theorem, when $r$ stays above a fixed positive constant, the unit probability bound and the Gaussian derivative bound give $O(1+\sqrt r)=O(r)$.
\end{proof}

The four estimates will be combined in Section~\ref{proof:two-term-conclusions}.
We next justify the curvature comparison for the vanishing third tensor and
establish the separate fixed-dimensional estimate.

\paragraph{Curvature under zero skewness.}
The square-source disk estimate in Lemma~\ref{proof:project} covers $s=2$, $3<q\le4$, with $r=b_q$ if the third tensor vanishes. We verify the two transfers needed outside that disk. For one signed face $x\in[0,H]$, write $a=1\vee x$, $W=U-x(U^2-1)/(2\sqrt n)$ and $\theta=aW/\sqrt n$. Since $(1+H)\tau/\sqrt n=O(D^{-1/2})$, $|\theta|\le C$ pointwise. Also $E|U|\le1$ and $E|U^2-1|\le2$, so
\[
 E\left|\frac{e^\theta}{Ee^\theta}-1\right|
 \le 2e^{2C}E|\theta|\le C\{(1+H)/\sqrt n+(1+H)^2/n\}=o(1).
\]
The truncation coupling changes a row with probability at most $M\tau^{-q}$. For $|v|\ge b_{\rm C}$ the original row is evaluated at $(v,-xv/(2\sqrt n))$, whose Euclidean norm exceeds $b_{\rm C}$. Thus the tilted characteristic function of $W$ has modulus bounded by a constant $\rho'<1$ throughout this exterior. Integer dilation gives $1-|\varphi_{W,a}(v)|\ge c\min(v^2,1)$ everywhere: apply $1-|\varphi(kv)|^2\le k^2(1-|\varphi(v)|^2)$ with $k=\lceil b_{\rm C}/|v|\rceil$ below $b_{\rm C}$. The characteristic function of either tilted half-sum with the $\sqrt n$ divisor is therefore bounded by $e^{-c\min(v^2,n)}$. The concentration inequality of Ess\'een gives, for all interval lengths $d>0$, concentration at most $C d\int_{-1/d}^{1/d} e^{-c\min(v^2,n)}dv\le C(d+e^{-cn})$. The bound extends to $d=0$ by monotonicity. This estimate remains valid after conditioning on the other tilted half. At $\lambda=0,\pm\Lambda$ the real disk estimate gives $E_a e^{\pm\Lambda V_i}\le C$ for both halves. Undoing the tilt on the crossing strip and using its interval bound now gives relative error $C e^{-\Lambda b/4}=O(r^B)$ at each face, for any fixed $B$. This retains the normal tail prefactor even if $D$ is very small relative to $L$.

On a retained projection the same total-variation proof uses $E|a^\top B_{\rm row}|\le h\|a\|_1+h^2\|t\circ a\|_1$ and $|a^\top B_{\rm row}|\le C\sqrt D+C$. The expectation is at most $C D^C\sqrt{L/n}$, which follows from $k=O(D)$, $H=O(\sqrt{L+D})$, $L\ge1$ and $L/n\le1$. Also $\sqrt{L/n}\le e^{(1-D)/q}$ since $b_q=n(\sqrt{L/n})^q$. Hence truncation and tilting preserve the exterior gap in both characteristic blocks. The signed smoothing argument uses $k^2(1+H)^2+mk\log(en)=o(n)$, which follows here from $k=O(D)$, $m=O(D/\log D)$, $D=O(\log(en))$ and $L\le n^{1-2/q}\le \sqrt n$. No restriction involving $L^{3/2}/\sqrt n$ enters. In the cumulant reconstruction the only possible genuine factor outside the Gaussian at weight $a\le3$ is cubic; its numerator and numerator--square entries are all zero. Every remaining nonconstant product thus contains at least one cutoff or high-weight factor with weighted size $v_0D^{-a}$. The geometric remainder is bounded by $C v_0\sum_{d=1}^m(Cd/D)^d=O(v_0)$. Terms on the full space or a localized box reduce at retained order to the Gaussian measure, including outside the small-$r$ range. Together with the face error this gives $O(Dv_0)=O(b_qD^{q+1})$ for the zero-skew calculation, after applying the projected-coefficient identities and signed inclusion--exclusion bound proved in Section~\ref{proof:manyhd}.

\subsubsection{Fixed-dimensional fractional bounds without a power loss}\label{sec:fixed-rectangle-rate}
The smooth-function expansion of \citet{BG78,BG88} explains the form of the coefficient for a fixed vector of sample moments. We control the linear and square coordinates separately below, so that the moment order in Theorem~\ref{cor:two-fixed} applies to the original standardized coordinates.
\paragraph{The log-free fixed-dimensional remainder.}
Write $b_n=n^{1-q/2}$, where $3\le q\le4$, and fix the original
dimension $p$. For a nonempty interval write its indicator as one minus
the indicators of its two disjoint exterior half-lines. Reflect the
coordinate as needed and express each exterior indicator as either
a positive-threshold half-line indicator (threshold zero is allowed)
or one minus such an indicator. The sum of the absolute coefficients
is at most $1+2+2=5$. Multiplying over coordinates shows that a uniform
error $E$ on positive orthants in all signed coordinate projections
implies an error at most $5^p E$ over rectangles. Empty rectangles have
zero error. Taking complements interchanges strict and weak inequalities,
so this argument also covers atoms at finite endpoints.
Projection and coordinate reflection preserve the moment, spectral and
Cram\'er bounds and commute with the signed Gaussian differential expansion.
Coordinates with vacuous conditions disappear. A positive threshold above
$h_n=\{(1+\log n)/c_M\}^{1/2}$ contributes at most $C_p n^{-1}$ by the
self-normalized marginal tail and the localized signed Gaussian estimate.
It suffices to treat $k\le p$ remaining coordinates, $0\le t_j\le h_n$.
Below, constants may depend on the fixed dimension and the model bounds.

Let $r=n^{-1/2}$, $H=1+\max_jt_j$, $\tau_j=[r(1+t_j)]^{-1}$ and
$\tau=(rH)^{-1}$. For $u_v(y)=y\mathbf1_{\{|y|\le v\}}$, define the
row contribution
\[
 W_j(v;y)=r u_v(y_j)-\tfrac12t_jr^2\{u_v(y_j)^2-1\}.
\]
The scalar curvature estimate, applied at $\tau_j$, bounds the probability
of a change of the strict or weak decision upon passing from the
self-normalized root of the truncated observations to
$\sum_iW_j(\tau_j;Y_i)$ by $Cb_n$. The original-to-truncated change has
the same order. Indeed, if $t_j\ge2$, delete any marked row. A change of
decision requires the retained self-normalized root to exceed
$\sqrt{t_j^2-2}$ in absolute value or another row to be marked.
Independence of the deleted and retained rows gives
\[
 n d\{4e^{-c_M(t_j^2-2)}+(n-1)d\},\qquad
 d\le pM\tau_j^{-q}.
\]
Here $nd\le pM b_n(1+t_j)^4$; the exponential absorbs the fourth power and
$b_n(1+h_n)^8\le1$ eventually. For $t_j<2$ the direct bound $nd$ suffices.
A union bound over the $k$ coordinates uses probabilities of actual
symmetric differences on the same observations. Bounds on the signed
difference of two scalar probabilities alone would not justify this step.

We next replace all native cutoffs $\tau_j$ in the tangent sum by their
minimum $\tau$. Let $j_*$ attain the largest threshold. Both procedures
already agree in that coordinate. A change of the orthant decision requires
some marked row and, after deleting that row, an exceedance of
$t_{j_*}-2$ by the retained tangent in coordinate $j_*$.
The possible shift from deleting the row is at most two since
$|W_{j_*}(\tau;Y_i)|\le2$. The one-coordinate real tilted moment
$\{E\exp W_{j_*}(\tau;Y_1)\}^{n-1}$ is bounded uniformly on the retained
window, as the central transform estimate at unit real tilt shows.
Independence thus bounds this replacement cost by
$Cb_nH^q e^{-t_{j_*}}=O(b_n)$.

For the resulting common-cutoff tangent, apply Fourier inversion on the
real contour $a=(1,\ldots,1)$. If $z=a+i\xi$, its population approximation is
$e^{z^\top Rz/2}\{1+rP_t(z)\}$, where
\[
 P_t(z)=\tfrac16\sum_{i,j,l}\mu_{ijl}z_i z_j z_l
        -\tfrac12\sum_{i,j}\mu_{ijj}t_jz_i z_j .
\]
The mixed summand is the covariance between the linear and scatter
parts of the tangent. Differentiating the nonlinear scatter shift on
the tested orthant gives the same multiplier $-t_jz_j/2$ for its one
scatter slot. Consequently the Wick density of this frozen polynomial
integrates on that orthant to the original two-term expansion, including
mixed strict and weak endpoints. Its squared $L^2$ norm under $N(0,R)$
is bounded uniformly in $n,t$ by the degree-three Gaussian polynomial
estimate after whitening and $rH^3\le1$. In the smaller Fourier band
$1+\|\xi\|\le n^{1/64}$, the row expansion, iid exponentiation, and
the spectral lower bound give error at most
$C b_nH^8(1+\|\xi\|)^8e^{-\kappa\|\xi\|^2/2}$. The full
coordinate Cram\'er gap suppresses the remaining frequencies for the
Gaussian smoothing bandwidth $n^{-10}$; the tilted row transform itself,
including its real normalizer, is used here. The integrated error is at
most $Cb_nH^{16}$. Integrating $e^{-a^\top y}$ over the testing orthant
yields the factor $e^{-\sum t_j}$, and
$H^{16}e^{-\sum t_j}\le e\,16!$. Remove the smoothing by sandwiching
the sample between shifts of width $n^{-4}$ and keeping the same frozen
Gaussian density on both shifted tests. Its uniform $L^2$ bound, the
univariate Gaussian marginal density bound, and the noise-tail estimate
give an additional $O(n^{-1})$. Combining the three comparisons proves
the fixed-dimensional $O(n^{1-q/2})$ remainder. Uniformly bounded sample
sizes are absorbed into the constant using the finite-signed-coefficient
bound. No assertion about the sign of the cubic tensor was used.

\setcounter{secnumdepth}{3}
\subsection{Proofs of the two-term and higher-order expansions over hyper-rectangles}\label{proof:manyhd}
We work with $s\ge2$, $L=\ell$, $r=b_q+w^s$, $D=D_s$, $h=n^{-1/2}$, $T=T_n$, and $G_R=F_R$. There is a second choice when $s=2$ and the full third tensor vanishes. In that case use $r=b_q$ and $D=1+\log_+(1/b_q)$ throughout. The zero-skewness localization and the common reconstruction are given below; neither uses a general-skewness error bound as an input. We suppress $P$ in the coefficients and write $\mathcal E_{j,p}=\mathcal E_j$. The letter $D$ in this proof denotes the logarithmic factor in Theorem~\ref{thm:many}.

\subsubsection{Coefficients and the curvature of the denominator}
Use two formal sources $z,\lambda\in\R^p$. For each $d\ge3$ let
\[
 C_d(z,\lambda)=[a^d]\log\E\exp\{a z^\top Y+a^2\lambda^\top(Y^{\circ2}-\one)\}.
\]
Here and below a formal coefficient uses the finite Taylor jet of the row moments, so no moment generating function of $Y$ is assumed. For a lower or upper orthant, and more generally $A\in\mathcal R_p$, put
\[
 \Gamma_A(u,v)=\PP\{Z+u\in\diag(\sqrt{1+v_j})A\},\qquad Z\sim G_R,
\]
near $(u,v)=(0,0)$. Then
\begin{equation}\label{nb:symbol}
 \mathcal E_{j,p}(A)=[a^j]\left.
 \exp\!\left(\sum_{d=3}^{s+1}a^{d-2} C_d(\partial_u,\partial_v)\right)
 \Gamma_A(u,v)\right|_{u=v=0}.
\end{equation}
Indeed, in the formal row Laplace transform one factors the Gaussian numerator transform out of $[\E e^{h z^\top Y+h^2\lambda^\top(Y^{\circ2}-\one)}]^n$. Translation derivatives in $u,v$ represent the remaining finite jet. Equivalently expand the $n$-fold row convolution about the reference row $(hZ,h^2\one)$ with raw squares. A product of $m$ row differences of degrees $d_i\ge3$ has power $\sum_i(d_i-2)$, finite-multiplicity factor $\prod_{i=0}^{m-1}(1-ih^2)/m!$, and remaining reference covariance and scatter scaled by $1-mh^2$. This gives \eqref{eq:manycoeff} from the fixed-dimensional calculation. Subtracting $h^2\one$ from every square increment merely shifts the aggregate reference scatter to zero.

\begin{lemma}[The first coefficient in both expansions]\label{proof:firstcoef}
For every rectangle $A$ the coefficient of $a$ in \eqref{nb:symbol} is $\mathcal E_{R,\mu}(A)$ in \eqref{eq:core}.
\end{lemma}
\begin{proof}
The only term of order $a$ in the exponential is $C_3$. Centering $Y$ and $Y^{\circ2}-\one$ gives
\[
 C_3(z,\lambda)=\tfrac16\sum_{i,j,k}\mu_{ijk}z_i z_j z_k
                 +\sum_{i,j}\mu_{ijj}z_i\lambda_j .
\]
The first term acts on the numerator translations and gives the first term of \eqref{eq:core}. For the mixed term, write $\phi_R$ for the Gaussian density. Changing variables in $\Gamma_A(u,v)$ back to $A$ and differentiating its Jacobian and its density gives
\[
 \partial_{u_i}\partial_{v_j}\Gamma_A(0,0)
 =-\tfrac12\int_A\{\partial_i\phi_R(y)+y_j\partial_{ij}\phi_R(y)\}\,dy .
\]
Differentiation is justified since each differentiated integrand in a neighborhood of zero is bounded by an integrable Gaussian times a polynomial, for each finite $p$. Differentiate $y_j\phi_R=-\sum_l R_{jl}\partial_l\phi_R$ in $i$ and $j$, and substitute in the integral. Since $D_{i_1\cdots i_m}F_R(A)=(-1)^m\int_A\partial_{i_1\cdots i_m}\phi_R$, this gives
\[
 \partial_{u_i}\partial_{v_j}\Gamma_A(0,0)
 =-\tfrac12\big\{\mathbf1_{\{i=j\}}D_jF_R(A)
                  +\sum_l R_{jl}D_{ijl}F_R(A)\big\}.
\]
Multiplying by $\mu_{ijj}$ and summing recovers the remaining two terms. For $p=1$ and $A=(-\infty,x]$, $D_1=-\phi(x)$ and $D_{111}=(1-x^2)\phi(x)$, so the coefficient is $\mu_{111}(1+2x^2)\phi(x)/6$.
\end{proof}

The first new issue at three terms occurs already in one Gaussian coordinate. Write $S=n^{-1/2}\sum Y_i$, $V=n^{-1}\sum Y_i^2$, $R_n=\sqrt V$. The exact inequality at $x>0$ is $S\le xR_n$. Its tangent approximation is $T\le x(R_n+R_n^{-1})/2$. The sphere direction $T$ is independent of $R_n$ and its density and first derivative converge locally to $\phi$ and $\phi'$; this follows from the beta density of the first coordinate of a uniform sphere. Since $nV\sim\chi^2_n$,
\[
 n\E\frac{(R_n-1)^2}{2R_n}\longrightarrow\frac14.
\]
For example use the gamma ratios for $\E R_n$ and $\E R_n^{-1}$; the fourth centered moment of $R_n$ is $O(n^{-2})$ and both fixed tails are exponentially small. Taylor expansion of the sphere distribution at $x$ therefore gives a tangent probability excess asymptotic to $x\phi(x)/(4n)$. A proof based on the absolute difference between the actual and tangent indicators would retain this error. We keep the curvature of each denominator as a function of its empirical square.

\subsubsection{Localization and a bounded curvature function}
Only $r\downarrow0$ requires estimates. In the arbitrary-skewness calculation $w\le r^{1/s}$ and every fixed power of $D$ times $w$ tends to zero. Both choices satisfy $b_q\le r$ and $D=\log(e/r)$. In the zero-skewness calculation no smallness of $w$ is needed. Set
\begin{equation}\label{nb:cut}
 u_0=D^{-1},\quad \tau=\frac{u_0}{h\sqrt L},\quad
 v_0=n\tau^{-q}=b_qD^q,\quad b=\frac{D^{-5/4}}{L},\quad
 H=C_1\sqrt{L+D}.
\end{equation}
In particular $\tau\to\infty$ since $\tau^q=n/(D^q b_q)$. Put $U_j=Y_j\one_{\{|Y_j|\le\tau\}}$, $Q_j=U_j^2-1$, and $V_j=n^{-1}\sum_i Q_{ij}$. Let $g(d)=\sqrt{1+d}-1-d/2$ for $d\ge-1$. Set $g_b(d)=\chi(d/b)g(d)$, with a smooth $0\le\chi\le1$ equal to one on $[-1,1]$ and zero off $[-2,2]$. Extend $g_b$ by zero. The common scale $1+V_j/2+g_b(V_j)$ is positive when $D$ is large. The upper violation at a signed threshold $t_j$ for the truncated, modified statistic is
\begin{equation}\label{nb:sur}
 C_j=B_j-t_j g_b(V_j)>t_j,\qquad
 B_j=h\sum_i U_{ij}-t_j V_j/2,
\end{equation}
using the signed numerator. The two violations of a coordinate interval remain disjoint.

\begin{lemma}[Reduction to retained faces]\label{proof:curv}
Under the assumptions and cutoffs above, it suffices to compare rectangles inside $[-H,H]^p$ of Gaussian mass at least $r^4$. On each such rectangle the change from the sample faces to \eqref{nb:sur} costs at most $C(Dv_0+r^2)$. With $C_1=c_M^{-1/2}$ as chosen below, the reduction to these rectangles adds $O(r)$ to a uniform error bound. Since $r=b_q+a$ with $a=w^s$ or $a=0$, this cost is included in the claimed bound. For the signed probabilities this uses the Gaussian coefficient bound \eqref{eq:manycoefbound}, proved in Lemma~\ref{proof:global} solely from the polynomial coefficients.
\end{lemma}
\begin{proof}
\sechead{Gaussian estimates used in the proof}
We use the absolute Gaussian derivative bound \eqref{eq:opt-gauss-factorial} at every order and the localized bound \eqref{eq:faces-local-deriv} at each fixed order. For $F_A(u)=G_R(A-u)$ these bound the sum of absolute order-$d$ derivatives by $C d!(C\sqrt L)^d$ and $C_{d,\kappa} L^{d/2}\sqrt{G_R(A)}$, respectively.

\paragraph{Localization of the expansion and of the sample.}
Write $G(B)=\Pr(Z\in B)$ and $\Psi(B)$ for the retained signed
expansion. The localized coefficient estimate gives
$|\Psi(B)|\le C_{s,\kappa,M}\sqrt{G(B)}$ when $w\le1$. Under zero joint skewness at $s=2$, $\Psi=G$ and the same bound holds for every $w$.
Put $Q_h=[-h,h]^p$. Intersecting $B$ successively with its $2p$
one-sided faces removes a rectangle at each step. Each such rectangle
has Gaussian mass at most $2e^{-h^2/4}$, since a standard normal
$U$ satisfies $\mathbb E e^{U^2/4}=\sqrt2$. Additivity of the expansion,
which has an integrable signed density, gives
\[
 |\Psi(B)-\Psi(B\cap Q_h)|\le4pC_{s,\kappa,M}e^{-h^2/8}.
\]
For $B_0=B\cap Q_h\ne\varnothing$, write $B_0=\prod I_j$, choose
$z\in B_0$, and set
$B_t=Q_h\cap\prod_j(I_j\cup[z_j-t,z_j+t])$.
These sets are rectangles. For each $t$ the moving endpoints form
a Gaussian null set, so dominated convergence gives continuity of
$G(B_t)$. As $t$ increases from $0$ to $2h$, it takes every value
between $G(B_0)$ and $G(Q_h)$. For empty $B_0$, start at the singleton
$\{0\}$. Thus whenever $G(B_0)<\varepsilon^4\le G(Q_h)$ there is a
retained $E\supseteq B_0$ inside $Q_h$ with
$|\Psi(B_0)|+|\Psi(E)|\le2C_{s,\kappa,M}\varepsilon^2$.

For completeness the same trimming costs exponentially little for
the actual sample, even for nonsymmetric rows. In one standardized
coordinate write $S=\sum X_i$, $V^2=\sum X_i^2$, and assume
$\mathbb E|X|^q\le M$, $q\ge3$. Put $a=[2(1+M)]^{-1}$ and
$c_M=\min(1/128,a^2/4)$. Then
\[
 \Pr(|S|/V>h)\le4e^{-c_Mh^2},\qquad h>0.
\]
To prove this, let $u(z)=z\mathbf 1_{\{|z|\le1\}}$ and
$b(z)=\mathbf 1_{\{|z|>1\}}$. The elementary bounds
$e^{u(z)}\le1+z+2z^2$, $e^{b(z)}\le1+2z^2$ and
$e^{-z^2}\le1-z^2+|z|^3$ follow by Taylor's inequality on
$[-1,1]$ and direct comparison on its complement.
Consequently $\mathbb E e^{u(\pm\beta X)},\mathbb E e^{b(\beta X)}
\le e^{2\beta^2}$, and $\mathbb E e^{-a^2X^2}\le e^{-a^2/2}$.
Choose $\beta=h/(16\sqrt n)$. If $V\ge\sqrt n/2$ and
$\sum b(\beta X_i)<h^2/4$, Cauchy--Schwarz bounds the contribution of
the omitted observations by $hV/2$. Hence $|S|>hV$ implies
$\sum u(\beta X_i)>h^2/64$ or $\sum u(-\beta X_i)>h^2/64$.
The product exponential Markov inequality bounds each of these events
by $e^{-h^2/128}$, the excess-count event by $e^{-31h^2/128}$,
and $V<\sqrt n/2$ by $e^{-a^2 n/4}$. For $h\ge\sqrt n$ the
original strict exceedance is empty. This proves the displayed claim
including the zero-denominator convention. A union bound over $p$
coordinates at $h=\sqrt{(\ell+D)/c_M}$ costs at most
$4e^{-1-D}$. In particular this choice depends only on $M$ through
the multiplicative constant in the truncation height.

On a retained box of Gaussian mass at least $r^4$, the Gaussian product inequality \citep[Theorem~1]{CDP} gives $\sum_j P(Z_j\notin I_j)\le K\log(1/G(A))\le4KD$. For a finite endpoint $t$ orient the small Gaussian tail at $|t|$ towards positive infinity. If $t$ has the opposite sign to the original inequality, complement the indicator and exchange its strict and weak conventions. The probability of a change of the decision is invariant under complementation. Each of the two tails $\bar\Phi(|t|)$ of a coordinate is at most $P(Z_j\notin I_j)$, so the sum over the $2p$ faces is at most $8KD$. This argument also covers intervals lying wholly on one side of zero.

\paragraph{A direct scalar tail estimate for the clipped sample.}
Let $m$ satisfy $n-H^2/2-1\le m\le n$, with the same cutoff $\tau$, and $0\le x\le H$. Use $h_m=m^{-1/2}$, $a=1\vee x$, $U_i=Y_i\mathbf 1_{|Y_i|\le\tau}$, $V=m^{-1}\sum(U_i^2-1)$, and $B=h_m\sum U_i-xV/2$. Split $B=B_1+B_2$ and $V=V_1+V_2$ across deterministic halves. Under the product tilt by $e^{aB}$, every interval of length $1/a$ for $B_i$ has mass at most $C(1/a+e^{-cm})$. For $u=0,\pm\Lambda$, let $Z(u)=E\exp\{a h_m U_1+(u-ax/2)h_m^2(U_1^2-1)\}$ and $Z_a=Z(0)^m$. Because $n/m\le2$ and $a,x\le C\sqrt{\ell D}$, the numerator loading is at most $C D^{1/2}\sqrt{\ell/n}$ and the square loading is at most $C D^{5/2}\ell/n$. Apply the real-source disk bound at the original cutoff to obtain $[Z(u)e^{-a^2/(2m)}]^n\le2$. The same bound holds at each integer power between zero and $n$, by distinguishing a base above or below one. Thus for a block of size $k$, $Z_a E_a e^{u V_i}=Z(u)^k Z(0)^{m-k}\le4e^{a^2/2}$. This identity avoids estimating an inverse normalizer. The exponentially tilted characteristic deficit for $m_i\ge m/3$ independent rows with divisor $\sqrt m$ applies in both halves as before.

The following conditioning step preserves the normal tail prefactor. For $a>0$, suppose every interval of length $1/a$ under the law of $T$ has probability at most $W$. Splitting $[y,\infty)$ into the intervals $[y+l/a,y+(l+1)/a]$ gives $E[e^{-a(T-y)}\mathbf1_{T\ge y}]\le W/(1-e^{-1})$, uniformly in $y$. On the event that the clipped root exceeds $x$, the inequality $0\le 1+V/2-\sqrt{1+V}\le C|V|$ gives $B\ge x-Cx\max_i |V_i|$. Condition on $(B_i,V_i)$ in the half attaining the maximum after taking the union over $i$. The other half supplies the preceding interval bound at the endpoint $x-Cx|V_i|-B_i$. Therefore
\[
 P(T_m(U)\ge x)\le C Z_a e^{-ax}(1/a+e^{-cm})\sum_i E_a e^{Cax|V_i|}
 \le C\bar\Phi(x).
\]
Here $Cax\le\Lambda/2$ and $x^2=o(m)$. At zero denominator the root is zero and any positive threshold is excluded. For a discrepancy between exact and capped roots at this same face we also have $|V|>b$ and one of the two roots at or above $x$. The capped scale $1+V/2+\chi(V/b)g(V)$ lies between the exact scale and the tangent, so the same necessary numerator inequality holds. Select a maximizing half as above. It has $|V_i|>b/2$, whence $E_a[e^{Cax|V_i|}\mathbf1_{|V_i|>b/2}]\le e^{-\Lambda b/4}E_a e^{\Lambda |V_i|}$. This gives the relative face-crossing cost $C e^{-\Lambda b/4}\bar\Phi(x)$ for either endpoint convention. Reflection treats the other side, and at zero the two scales have the same sign and give the same decision.

To restore the original data, let $p_m(t)$ and $c_m(t)$ be the original and clipped weak upper tails and $\pi=P(|Y|>\tau)$. At $t\ge2$ split according to the presence of a mark. On the marked event a weak excursion at $t$ is a strict excursion at $\sqrt{t^2-1}$; deleting that observation leaves a root above $u=\sqrt{t^2-2}$. Independence gives $p_m(t)\le c_m(t)+m\pi p_{m-1}(u)$. Moreover $\bar\Phi(u)\le 2e\bar\Phi(t)$. Induct on $m$ within the domain $0\le t\le H$, $m-t^2/2\ge n-1-H^2/2$. The step stays in this domain since $(m-1)-u^2/2=m-t^2/2$. At $t<2$ use $1\le \bar\Phi(t)/\bar\Phi(2)$. If $c_m(t)\le K\bar\Phi(t)$, then $B=\max\{2K,1/\bar\Phi(2)\}$ works for the original tail throughout the domain because $2e n\pi\le1/2$ for sufficiently small $r$. This applies in particular at $m=n,n-1$. It supplies the two leave-one-out tail inputs to the single marked-row bound from the clipped tail alone. This localization proof does not assert the signed scalar Edgeworth remainder used in the independent-coordinate refinement.

For the scalar exponential estimates in this proof, the common mark parameter is $\Lambda=L D^{5/2}$. In particular $\Lambda b=D^{5/4}$, so $D\exp(-\Lambda b/4)\le C r^2$ for sufficiently large $D$. The weak- and strict-endpoint estimates apply to the same modified experiment in \eqref{nb:sur}. Adding the deletion cost and summing the marked crossing bounds over the retained faces proves the lemma.
\end{proof}

\subsubsection{Relative approximation on a coordinate projection}
Take a compatible set of $k\le A_0D+1$ signed face violations, $|t_j|\le H$. All vectors, $Q$, and the covariance $R_J$ in this section are in these signed coordinates, with squares unchanged. Write $O_t=\prod_j(t_j,\infty)$, $G_J=N(0,R_J)$, $G(z)=z^\top R_Jz$, and $T_z=t\circ z$. Use $B,V,C$ for the vectors of sums in \eqref{nb:sur}. \begin{lemma}[Relative error on a retained projection]\label{proof:project}
For every prescribed $P>0$ there is a polynomial $P_t(z)$, of degree $O_P(D/\log D)$ independent of $k$, such that its Gaussian signed measure $\nu_t$, with Laplace transform $e^{G(z)/2}P_t(z)$, satisfies
\begin{equation}\label{nb:relative}
 |\PP(C\in O_t)-\nu_t(O_t)|\le C_0^k r^P G_J(O_t).
\end{equation}
The base $C_0$ may be chosen independently of $P$ and $A_0$; fixed prefactors are absorbed by proving the estimate initially with one extra power of $r$.

\end{lemma}
\begin{proof}
\sechead{A fourth-weight bound for the marked row transform}
The following argument proves the disk estimate used for the nonlinear denominator, including the fractional fourth-moment case. Write $L=\log(ep)$, $h=n^{-1/2}$, $w=L^{3/2}h$, $b_q=n(h\sqrt L)^q$, and $D=1+\log(1/r)$ for $r<1$. For the nonlinear projection take $r=b_q+w^s$ for $s\ge2$, or, when $s=2$ and every third moment vanishes, take $r=b_q$. Assume $\max_j E|Y_j|^q\le M$, $EY_j=0$, $EY_j^2=1$, and write $R=EYY^\top$. With $U_j=Y_j1_{\{|Y_j|\le\tau\}}$, $Q_j=U_j^2-1$, set
\[
 \tau=(Dh\sqrt L)^{-1},\quad v_0=n\tau^{-q},\quad
 \Lambda=LD^{5/2},\quad H=C_1\sqrt{L+D}.
\]
Uniformly for $k\le A_0D+1$, $|t_j|\le H$, $z=a+i\xi$ with $\|a\|_2\le C_2\sqrt k(1+H)$, $\|\xi\|_2\le D$, $\|\lambda\|_1\le\Lambda$, and $|v|\le D^{1/8}$, the function
\[
 F(v;z,\lambda)=e^{-v^2z^\top R_J z/2}
 \{E\exp(v h z^\top U+v^2h^2(\lambda-t\circ z/2)^\top Q)\}^n
\]
satisfies $|F-1|=o(1)$ as $D\to\infty$. The threshold for $D$ may depend on $s,q,M,A_0,C_1,C_2$. Here and below complex quadratic forms have no conjugation.

Set $A=v h z^\top U$, $B=v^2 h^2 (\lambda-t\circ z/2)^\top Q$, $G=v^2z^\top R_Jz/(2n)$, $u=|v|h\|z\|_1$, and $b=|v|^2h^2\|\lambda-t\circ z/2\|_1$. The assumed geometry gives $\|z\|_1\le C D^{3/2}\sqrt L$ and $\|t\circ z\|_1\le CD(L+D)$, by Cauchy--Schwarz applied separately to the two real vectors. Consequently $u\le CD^2 h\sqrt L$, $b\le CD^3h^2L$ and, for $\tau\ge1$, $|A|+|B|\le u\tau+b(1+\tau^2)\le CD^{3/4}$, using the sharper exponents $D^{13/8}$ and $D^{11/4}$ in the last inequality. The identity $\tau^q=n/(b_qD^q)$ ensures $\tau\ge1$ for large $D$.

The exact expansion $e^{A+B}=e^A+Be^A+e^A(e^B-1-B)$ yields
\[
 \left|e^{A+B}-1-A-\tfrac12A^2-B-\tfrac16A^3-AB\right|
 \le e^{|A|+|B|}\bigl(|A|^4/24+|A|^2|B|/2+|B|^2/2\bigr).
\]
Put $J_4=1+M^{4/q}$ if $q\ge4$ and $J_4=1+M\tau^{4-q}$ otherwise. By H\"older, $E|A|^4\le u^4 J_4$, $E|B|^2\le 2b^2J_4$, and $E|A|^2|B|\le2u^2bJ_4$. Uniformly in the indices and $1\le d\le3$, clipping changes a mixed product of $d$ raw coordinates in expectation by at most $dM\tau^{d-q}$: on each changed coordinate apply H\"older to the product and the event, with exponents $q$ for each factor and $q/(q-d)$ for the event. Markov's inequality finishes. Expanding $Q_j=U_j^2-1$ then bounds all degree-one through degree-three clipping biases after multiplying by $n$ by
\[
 C v_0\{u\tau+b\tau^2+(u\tau)^2+(u\tau)^3+(u\tau)(b\tau^2)\}\le C D^C v_0.
\]
The lower-weight term in $E(AB)$ resulting from the constant in $Q$ obeys the same bound since $\tau\ge1$. The untruncated linear and square means vanish, the quadratic numerator term gives $G$, and the untruncated cubic terms have absolute sum at most $C(u^3+ub)$ by H\"older. If every $E(Y_iY_jY_l)$ vanishes, both cubic terms vanish. Therefore, writing $I=0$ in this latter case and $I=1$ otherwise,
\[
 n\left|Ee^{A+B}-1-G\right|
 \le C D^C \{ v_0+I w+e^{CD^{3/4}} (L^2/n)J_4\}.
\]
All three remainders in the complex expansion have weighted degree four. Thus no fifth or higher moment is hidden in this inequality. When $3<q\le4$, $(L^2/n)\tau^{4-q}=b_qD^{q-4}$ and $L^2/n\le b_q$ for $L\le n$, which follows from $b_q<1$. When $q\ge4$, $L^2/n\le w^2$. Thus the right side tends to zero in the ranges stated, since $r=e^{1-D}$, $v_0=b_qD^q$, and in the general-skewness range $w\le r^{1/s}$. Finally $|G|\le u^2/2$, $n|G|^2\le CD^C L^2/n=o(1)$, and
\[
 n |e^{-G}Ee^{A+B}-1|\le
 n e^{|G|}|Ee^{A+B}-1-G|+\tfrac n2 e^{2|G|}|G|^2=o(1).
\]
The binomial inequality $|(1+x)^n-1|\le e^{n|x|}-1$ proves the assertion directly.

\sechead{Passing to the capped sample marks}
With either choice of $r$, put $d_*=(LD)^{-1}$, $b_*=D^{-5/4}/L$, $R_*=d_*/b_*=D^{1/4}$, and $m=\lceil B_1D/\log D\rceil$. Let $V=n^{-1}\sum Q_i$, $B_0=h\sum U_i-(t/2)\circ V$, $C=B_0-t\circ g_{b_*}(V)$, where $g(d)=\sqrt{1+d}-1-d/2$ near zero and $g_{b_*}$ is any real cap equal to $g$ on $[-b_*,b_*]$ and bounded by $C b_*^2$. Define the physical polynomial $K_m(y)$ to be the first $m+1$ homogeneous terms of $K(y)=\exp(-\sum_j z_jt_jg(y_j))$. Put $J_*=\exp(Cd_*^2\|t\circ z\|_1)$, bounded in the displayed geometry. In one complex variable $w$, $K(wy)$ is analytic for $\|wy\|_\infty<1$ and has modulus at most $J_*$ for $\|wy\|_\infty\le d_*$. Hence on $\|V\|_\infty\le b_*$ the absolute error is at most $J_*R_*^{-(m+1)}/(1-R_*^{-1})$. For any $y$ the homogeneous term of degree $j$ is at most $J_*(\|y\|_\infty/d_*)^j$. Since $m\le\Lambda d_*/4$ for all sufficiently large $D$, $x^j e^{-\Lambda x/2}\le(2j/(e\Lambda))^j$ implies $|K_m(y)|\le2J_*e^{\Lambda\|y\|_\infty/2}$. The capped factor has modulus at most $J_b=\exp(Cb_*^2\|a\circ t\|_1)$.
 
At the real tilt, the disk bound at $v=1$ and $\lambda=0,\pm\Lambda e_j$ gives $Ee^{a^\top B_0}\le2e^{a^\top R_Ja/2}$ and $Ee^{a^\top B_0\pm\Lambda V_j}\le2e^{a^\top R_Ja/2}$. The deterministic inequality
\[
 1_{\{\|V\|_\infty>b_*\}}e^{\Lambda\|V\|_\infty/2}
 \le e^{-\Lambda b_*/2}\sum_j(e^{\Lambda V_j}+e^{-\Lambda V_j})
\]
then proves
\[
 \frac{|Ee^{z^\top C}-E[e^{z^\top B_0}K_m(V)]|}{e^{a^\top R_Ja/2}}
 \le 2J_*\frac{R_*^{-(m+1)}}{1-R_*^{-1}}
     +4k(J_b+2J_*)e^{-\Lambda b_*/2}.
\]
Since $\Lambda b_*=D^{5/4}$, the right side is $O(r^P)$ for any fixed $P$, e.g. on choosing $B_1>4(P+1)$. No independence between $B_0$ and $V$ is required. This controls the physical mark replacement in the low-frequency region. The finite proxy also requires replacing the differentiated square-source transform by its radial jet, and inversion requires a separate bound off that region.

\sechead{The actual Gaussian polynomial on the low-frequency ball}
For $z$ fixed let $P_m(z,\lambda)=\sum_{d=0}^m[v^d]F(v;z,\lambda)$, and let $H_\alpha(z)=[y^\alpha]K(y)$. Define
\[
 \mathcal L_z f=\sum_{|\alpha|\le m}H_\alpha(z)\partial_\lambda^\alpha f(0),
 \qquad P_t(z)=\mathcal L_z P_m(z,\cdot).
\]
These are finite expressions. Since each numerator source contains one factor of $v$ and each square source two, $P_m$ is a polynomial of total degree at most $m$ in $(z,\lambda)$. A coefficient $H_\alpha$ has degree at most $\lfloor |\alpha|/2\rfloor$ in $z$ because $g(0)=g'(0)=0$. More precisely a monomial of $P_m$ with $j$ square sources has degree at most $m-2j$ in the other sources (the factors involving $t\circ z$ each cost two or one power of $v$ per $z$, as appropriate). Consequently the degree of $P_t(z)$ is at most $m$. For bounded sample coordinates, differentiation under the expectation at fixed $n,p$ is justified by boundedness. Thus
\[
 e^{z^\top R_Jz/2}\mathcal L_z F(1;z,\cdot)
 =E[e^{z^\top B_0}K_m(V)]
\]
exactly. For an analytic $f$ on the source ball with $\sup|f|\le E_*$, Cauchy integration on the active coordinate circles of radii $\Lambda\alpha_j/|\alpha|$ gives $|\partial^\alpha f(0)|\le E_*(|\alpha|/\Lambda)^{|\alpha|}$. This follows from $\alpha_j!\le\alpha_j^{\alpha_j}$; a limiting argument allows the circles to reach the boundary. The other Cauchy bound gives $|H_\alpha|\le J_*d_*^{-|\alpha|}$. There are $\binom{k+j-1}{j}\le[e(k+j)/j]^j$ multi-indices of order $j\ge1$. Therefore
\[
 |\mathcal L_z f|\le J_* E_*\sum_{j=0}^m \{e(k+m)/(\Lambda d_*)\}^j\le 2J_*E_*,
\]
as $\Lambda d_*=D^{3/2}$. With $R_v=D^{1/8}$, the disk estimate and scalar Cauchy give
$\sup_{\|\lambda\|_1\le\Lambda}|F(1;z,\lambda)-P_m(z,\lambda)|
\le 2R_v^{-(m+1)}/(1-R_v^{-1})$.
Since $|e^{z^\top R_Jz/2}|\le e^{a^\top R_Ja/2}$, combining the last inequality with the physical mark estimate proves, for each fixed $P>0$ and $B_1>8(P+1)$,
\[
 \sup_{\|\xi\|_2\le D}
 e^{-a^\top R_Ja/2}
 |Ee^{(a+i\xi)^\top C}-e^{(a+i\xi)^\top R_J(a+i\xi)/2}P_t(a+i\xi)|
 \le C_{P,A_0,C_1,C_2} r^P .
\]
This is an absolute comparison of complex transforms at a real tilt. Relative probabilities require the exterior Fourier estimates and the smoothing step.

\sechead{Exterior frequencies, inversion and removal of the smoothing}
Assume here $s\ge2$, $\kappa I\preceq R_J\preceq KI$ and the uniform joint Cram\'er bound (C) on the retained projections. Use the manuscript's smooth cap $g_{b_*}=\chi(\cdot/b_*)g$ with fixed twice continuously differentiable $\chi$ supported on $[-2,2]$ and equal to one on $[-1,1]$. The previous comparison holds for any prescribed precision, so apply it first at precision $2P+8$, choosing $B_1>8(2P+9)$ for the radial degree.

Write $B_{\rm row}=hU-t\circ Q/(2n)$ for the contribution of a single row. The tilt by $e^{a^\top B_{\rm row}}$ changes the one-row distribution of $(U,Q)$ in total variation by $o(1)$ uniformly. Indeed $|a^\top B_{\rm row}|\le C\sqrt D+C$ by $\|a\|_1\le Ck(1+H)$, $h\tau=1/(D\sqrt L)$, and $k\le A_0D+1$. Also
\[
 E|a^\top B_{\rm row}|\le h\|a\|_1+h^2\|t\circ a\|_1
 \le CD^C\sqrt{L/n}.
\]
Indeed $E|U_j|\le1$, $E|Q_j|\le2$, $k=O(D)$, $H=O(\sqrt{L+D})$ and $L\le n$. The essential bound for the exponent then gives
$E|e^{a^\top B_{\rm row}}-1|=o(1)$ because $\sqrt{L/n}\le e^{(1-D)/q}$.
This uses only second moments at this step.

Truncation changes the original augmented row on at most $kM\tau^{-q}=o(1)$ of its mass. Thus the projected two-block characteristic gap persists after both changes. For a frequency $(\xi,\eta)$ of the numerator $B_0$ and scatter $V$, the first frequency block in the original row coordinates is $h\xi$ and the second block is arbitrary. If $0<\|h\xi\|<b_{\rm C}$, dilate the full phase by the integer $l=\lceil b_{\rm C}/\|h\xi\|\rceil$. For the one-row characteristic function $\varphi$, symmetrization gives $1-|\varphi(lu)|^2\le l^2(1-|\varphi(u)|^2)$, since $|\sin(lx)|\le l|\sin x|$. At larger numerator frequencies use (C) directly. Independence under this row tilt and the real normalizer therefore imply
\[
 |Ee^{(a+i\xi)^\top B_0+i\eta^\top V}|
 \le2 e^{a^\top R_Ja/2}e^{-c\min(\|\xi\|^2,n)}
 \quad(\xi,\eta\in\mathbb R^k).
\]
The constant $c>0$ depends only on the class gap parameters, once $D$ is large.

The Fourier multiplier bound has an explicit
absolutely integrable majorant. In the variable $y=v/b$ put
$q_b(y)=\chi(y)g(by)$ on $[-2,2]$ and extend by zero. For $b\le1/4$,
$g(0)=g'(0)=0$, $g''(u)=-[4(1+u)^{3/2}]^{-1}$ on $|u|\le1/2$, and
the product rule gives
$\max(\|q_b\|_\infty,\|q_b'\|_\infty,\|q_b''\|_\infty)\le Q=C_\chi b^2$.
For $\theta=-t_j z_j$ and $f(y)=e^{\theta q_b(y)}-1$ set
$M=e^{|\Re\theta|Q}$ and $u=|\theta|Q$. Then $\|f\|_1\le4(M+1)$
and $\|f''\|_1\le4M(u^2+u)$. With the $2\pi$ Fourier convention,
two integrations by parts yield
\[
 (1+s^2)|\widehat f(s)|\le\|f\|_1+\|f''\|_1,
 \qquad
 \|\widehat f\|_1\le4\pi[M+1+M(u^2+u)].
\]
Fourier inversion therefore represents $e^{\theta q_b(y)}$ pointwise
by the spectrum $\delta_0+\widehat f(s)\,ds$. Tensorize these spectra by
Fubini, using their absolute norms. Their product acts on the joint
transform of $(B,V)$ at square frequencies $2\pi s_j/b$. The original
coordinates may be arbitrarily dependent, since the product operation
in this argument is only on the auxiliary Fourier variables.

\paragraph*{Changing back from the tilted rows.}
The square-root cap couples all observations through the sample squares.
The factor needed when undoing the row tilt can nevertheless be computed
before applying Fourier inversion. Let $f$ denote the truncated real
row exponent, $Z=Ee^f$, and $dP_f=e^f\,dP/Z$. For every bounded measurable
complex function $H$ of the entire sample,
\[
 E_{P^{\otimes n}}\!\left[e^{\sum_i f(Y_i)}H(Y_1,\ldots,Y_n)\right]
       = Z^n E_{P_f^{\otimes n}}H(Y_1,\ldots,Y_n).
\]
Indeed, on a measurable product set the restriction of $P^{\otimes n}$
is the product of the restricted row measures. Integrating the product of
the row likelihoods on such a set gives the product of its tilted row
probabilities. Uniqueness of the product measure proves the identity
also for a cap depending on all observations.

For clarity, let $U_j=Y_j1_{\{|Y_j|\le\tau\}}$ and
$Q_j=U_j^2-1$. Write
$S(u,v)=\sum_i\sum_{j\in J}(u_jU_{ij}+v_jQ_{ij})$ and let
$V_d=S(0,D_d)$ be arbitrary real square marks. With the $2\pi$ Fourier
convention the phase of the capped numerator at auxiliary frequency
$\eta$ is exactly
\[
 e^{iS(u,v)}\prod_d e^{2\pi i\eta_dV_d}
       = e^{iS(u,\,v+2\pi\sum_d\eta_dD_d)}.
\]
Consequently its row frequency always has length at least $\|u\|_2$,
uniformly over $\eta$. Integer dilation under the tilted row law gives
the factor
$\exp\{-n(1-\rho_1^2)\min(1,\|u\|_2^2/b_{\rm C}^2)/8\}$,
where $\rho_1<1$ includes the proved row deletion and tilt costs.
The common factor $Z^n$ is outside the product of the multiplier norms.

Here are explicit estimates for that product. For $Q=C_\chi b_*^2$ let
$x_j=Q|\Re\theta_j|$, $y_j=Q|\Im\theta_j|$ and $u_j'=Q|\theta_j|$.
The factor from Fourier inversion is at most
$(1+8\pi)e^{x_j}(1+u'_j)^2$. Since $u'_j\le x_j+y_j$, the product over
the $k$ marks is bounded by either
\[
 (1+8\pi)^k e^{3\sum_jx_j+2\sum_j y_j}
 \quad\hbox{or}\quad
 (1+8\pi)^k e^{3\sum_jx_j}(1+\max_j y_j)^{2k}.
\]
These follow respectively from $1+u'_j\le e^{x_j+y_j}$ and
$1+u'_j\le e^{x_j}(1+\max_jy_j)$. Thus the inner band requires control
of $Q\|\xi\circ t\|_1$, and the outer band needs only
$Q\|\xi\circ t\|_\infty$. This keeps the multiplier constant per
coordinate independent of the chosen power of the relative error.

Fubini over the product of these measures gives
\[
 e^{-a^\top R_Ja/2}|Ee^{(a+i\xi)^\top C}|
 \le C^k e^{C\|a\circ t\|_1b_*^2}e^{-c\min(\|\xi\|^2,n)}
 \begin{cases}
 C_*,&\|\xi\|\le D,\\
 (1+\|\xi\|)^{2k},&\|\xi\|> D .
 \end{cases}
\]
Here $C_*$ may depend on $A_0,C_1,C_2$, while $C$ is absolute: for inner frequencies $\sum_j|\xi_jt_j|b_*^2\le\sqrt k D H b_*^2=O_{A_0,C_1}(1)$, and for outer frequencies $Hb_*^2\le1$ eventually. Also $\|a\circ t\|_1b_*^2=O_{A_0,C_1,C_2}(1)$. The proxy has inner damping $C_* e^{-\kappa\|\xi\|^2/2}$ by the preceding uniform bound on $P_t$. Taking the geometric mean of the inner absolute and damped bounds and integrating leaves $C_* C^k r^{P+4}$, after division by $e^{a^\top R_Ja/2}$. Fixed prefactors depending on the sieve constants are absorbed by one extra power of $r$.

\paragraph*{Bounds for the signed law from the local polynomial.}
Write $P(z)$ for the real-coefficient polynomial multiplying
$\exp(z^\top R_Jz/2)$ in a given projection. The local estimate applies to
$z=a+i\xi$ uniformly over the indicated real tilts and
$\|\xi\|_2\le D$. Enlarge the real-tilt radius by one when proving this
local estimate. This changes its fixed constant for $k\ge1$. It then covers
$z=a+iwv$, for every real unit vector $v$ and complex $|w|=1$, whenever
$a$ is subsequently used for inversion. Indeed its real part is
$a-(\Im w)v$ and its imaginary part is $(\Re w)v$. If the local
polynomial bound is $M_0$, the Fourier coefficient of
$w\mapsto P(a+iwv)$ on the unit circle has magnitude at most $M_0$ at
each degree. For $P$ of degree $m$ this gives, at all real $r$,
\[
 |P(a+irv)|\le (m+1)M_0\max(1,|r|)^m .
\]
Multiplication by the Gaussian factor therefore gives the exterior bound
\[
 (m+1)M_0 e^{a^\top R_Ja/2-\kappa r^2/2}\max(1,|r|)^m .
\]
The same local polynomial that appears in the disk comparison controls this
estimate.

For desmoothing, choose a real invertible factor $A$ with
$AA^\top=R_J$. Let $G=A U$ for $U\sim N(0,I_k)$ and express the whitened
polynomial as $P(A^{-\top}z)=\sum_\alpha c_\alpha z^\alpha$, combining
equal monomials. Set $r_0=1$. For $|z_j|\le1$,
both real and imaginary parts of $A^{-\top}z$ have Euclidean norm at
most $\sqrt{k/\kappa}$, since $\|A^{-\top}\|_{\rm op}\le\kappa^{-1/2}$.
For $k\le A_0D$ and sufficiently large $D$ this lies inside the
imaginary-frequency disk of radius $D$. The real part is inside the
retained real-tilt range $C\sqrt k(1+H)$, after enlarging its fixed
constant. Thus the same local bound $M_0$ applies. If $W_j$ are independent uniform points on
the complex unit circle, then
$E(W^\alpha\overline{W^\gamma})=\mathbf1_{\alpha=\gamma}$. Evaluation
at $r_0W$ proves
\[
 \sum_\alpha |c_\alpha|^2r_0^{2|\alpha|}\le M_0^2 .
\]
For the probabilists' Hermite polynomials set
$g(y)=\sum_\alpha c_\alpha\prod_j H_{\alpha_j}((A^{-1}y)_j)$. The
identity $E[H_l(U_j)e^{vU_j}]=v^l e^{v^2/2}$ shows that $g$ has the
required transform $P(z)e^{z^\top R_Jz/2}$ on the entire contour. By
Hermite orthogonality and $\prod_j\alpha_j!\le |\alpha|!\le m!$,
\[
 \|g\|_{L^2(N(0,R_J))}^2
   =\sum_\alpha |c_\alpha|^2\prod_j\alpha_j!
   \le m!\,M_0^2 .
\]
These bounds hold equally for a signed approximation whose coefficients
depend on the fixed face thresholds. The thresholds are kept fixed
during the smoothing comparison.

Smooth both laws with $N(0,\sigma^2 I)$, $\sigma=e^{-c_1n/k}$, $c_1=c/8$. The modulus of its tilted transform is $e^{\sigma^2\|a\|^2/2-\sigma^2\|\xi\|^2/2}$; the first factor is uniformly bounded. For $D<\|\xi\|<\sqrt n$ the normalized true transform integral is at most $C_*C^k e^{-c'D^2+Ck\log(ek)}$, by absorbing $(1+\|\xi\|)^{2k}$ into half the Gaussian exponent. For $\|\xi\|\ge\sqrt n$ the bound is $C_*C^k e^{-cn+3k\log(1/\sigma)+Ck\log(ek)}$, by rescaling the Gaussian integral and using its $2k$th radial moment. For the signed transform, the preceding one-dimensional circle bound gives an absolute Gaussian tail of at most $C_* C^k e^{-c'D^2+C m\log(em)}$ on $\|\xi\|>D$.

Since $k=O(D)$ and $m=O(D/\log D)$, all these tails are $o(r^{P+3})$ for the fixed sieve parameters. 

For clarity, the power of the smoothing bandwidth in the high-frequency
bound includes the polynomial introduced by the cap. Write $u=\|\xi\|^2$.
If the tilted difference on $u>D^2$ is bounded by
$V(1+u)^m e^{-cu}+A(1+u)^k e^{-cn}$, then
\[
 (1+u)^m e^{-cu}\le (2/c)^m m! e^{c/2-cD^2/4}e^{-cu/4}.
\]
Here $m$ can be taken to be the larger of the two intermediate-band
polynomial degrees. For $0<\sigma\le1$, put $z=\sigma\xi$.
Since $x^k\le k!e^x$ for $x\ge0$,
\[
 (1+\|z\|^2/\sigma^2)^k\le(4/\sigma^2)^k k!e^{1/4}e^{\|z\|^2/4},
 \qquad \int e^{\|z\|^2/4}\,d\gamma_k(z)=2^{k/2},
\]
where $\gamma_k=N(0,I_k)$. Including the Fourier inversion factor
$(\sqrt{2\pi}\sigma)^{-k}$ gives a plateau contribution bounded by
$A\exp\{-cn+3k\log(1/\sigma)+O(k\log(ek))\}$.
Thus $\sigma=e^{-c_1 n/k}$ requires $3c_1<c$. On the low-frequency
band a pointwise bound $Ue^{-cu}$ contributes at most $UC_c^k$.
The intermediate band contributes at most
$VC_c^k(2/c)^m m!e^{c/2-cD^2/4}$. In particular the constants from
integrating the intermediate polynomial do not multiply the inverse
bandwidth.

Shifted Fourier inversion of the smoothed measures at any retained real tilt $a$ now bounds their density difference at $y$ by
\[
 C_0^k r^{P+2}\exp(a^\top R_Ja/2-a^\top y).
\]
For each $y\in O_t$, choose $a=v_*+\operatorname{sgn}(y-x_*)$ where $x_*$ minimizes $x^\top R_J^{-1}x/2$ over the closed orthant and $v_*=R_J^{-1}x_*$. Comparing with $t_+$ shows $\|a\|_2\le C_{\kappa,K}\sqrt k(1+H)$. The orthant integral lemma proved earlier in the manuscript bounds the integral of the displayed envelope by $C_{\kappa,K}^k G_J(O_t)$. This establishes the relative comparison for the smoothed measures.

The Hermite bound above gives $\log(1+\|d\nu_t/dG_J\|_2)\le C_*+C_\kappa m\log(e m k)$ for $k,m\ge1$.

Keep the truncated row law and the polynomial $P_t$ fixed while moving the
\emph{test} thresholds. Let $O_t$ allow an arbitrary mixture of strict and
weak faces, let $N$ denote the smoothing noise, set
$\tau_d=P(\|N\|_\infty>d)$, and write $S_\pm=O_{t\pm d\one}$.
For every law $P$, direct comparison of indicators gives
\[
 (P*\gamma_\sigma)(S_+)-\tau_d\le P(O_t)
 \le (P*\gamma_\sigma)(S_-)+\tau_d .
\]
The polynomial $P_t$ and its signed measure $\nu_t=g_tG_J$ are the
same at the two comparisons. The shifted-density bound is uniform in the
real tilt, and hence applies on both test orthants: use $H+d$ in the tilt
radius of Lemma~\ref{proof:gaussorth}. No transform at a different
truncation threshold is required. If $\|N\|_\infty\le d$, membership of
$y$ in $O_t$ and of $y+N$ in either $S_\pm$ can differ only for
$|y_j-t_j|\le2d$ for some $j$. By Cauchy--Schwarz and the standard normal
marginals,
\[
 |(\nu_t*\gamma_\sigma)(S_\pm)-\nu_t(O_t)|
 \le \|g_t\|_2\{(4kd/\sqrt{2\pi})^{1/2}+\tau_d\}.
\]
Also $G_J(S_\pm)\le G_J(O_t)+2kd/\sqrt{2\pi}$. Apply the smoothed
relative bound on each side of the sandwich. This argument covers atoms
of the unsmoothed sampling law.
With $\sigma=e^{-c_1 n/k}$, $d=\sqrt\sigma$ and a unit Gaussian noise
vector, Chebyshev's inequality and a union bound give $\tau_d\le k\sigma$.
For $|t_j|\le H$ the box $\prod_j[t_j,t_j+1]$ gives
$G_J(O_t)\ge (2\pi K)^{-k/2}
\exp\{-k(H+1)^2/(2\kappa)\}$, including open faces.
The existing bound $\log(1+\|g_t\|_2)
\le C m[\log(en)+\log(emk)]$ and $r=e^{1-D}$ suffice to absorb
all the additive errors into $r^P G_J(O_t)$. Indeed $k,m,D=O(\log(en))$
and $H^2=O(n^{1/3}+\log(en))$ in the arbitrary-skewness case. For $s=2$ with $r=b_q$, $L\le n^{1-2/q}\le\sqrt n$ and hence $H^2=O(\sqrt n+\log(en))$. In both cases, uniformly over the admissible projections
\[
 k\{m[\log(en)+\log(emk)]+k(H+1)^2+PD+\log(ek)\}
 =O(\sqrt n\,\log^2(en)+\log^3(en))=o(n).
\]
The exponentially decaying factor $\sqrt d=e^{-c_1 n/(4k)}$ therefore
dominates the displayed costs. The Gaussian masses in the two relative
smoothing bounds differ from $G_J(O_t)$ by at most a negligible relative
factor. The exponential base $C_0$ for the resulting bound
$C_0^k r^P G_J(O_t)$ is independent of $P$ and $A_0$.
\end{proof}
\subsubsection{Summing projections and recovering the population coefficients}
We first prove a derivative bound for the full Gaussian boundary. It controls numerator and square sources in the same coordinates in which the cumulant polynomial is defined. This avoids eliminating thresholds one derivative at a time when bounding the sum over all coordinate labels.
\begin{lemma}[Localized mixed derivatives under translation and diagonal scaling]\label{proof:mixedlocalized}
Let $R$ be a $p\times p$ correlation matrix with $R\succeq\kappa I$ for some $0<\kappa\le1$, and let $Z\sim N(0,R)$. For a hyper-rectangle $B=\prod_i B_i$ put
\[
 \Gamma_B(u,v)=\PP\!\left\{\left((Z_i+u_i)/\sqrt{1+v_i}\right)_{i=1}^p\in B\right\},\qquad L=\log(ep).
\]
For $a,b\ge0$ and $d=a+2b\ge1$, the sum over all ordered coordinate choices obeys
\[
 \sum_{i_1,\ldots,i_a}\sum_{j_1,\ldots,j_b}
 \left|\partial_{u_{i_1}}\cdots\partial_{u_{i_a}}
 \partial_{v_{j_1}}\cdots\partial_{v_{j_b}}\Gamma_B(0,0)\right|
 \le (C_\kappa d)^d L^{d/2}\sqrt{F_R(B)}.
\]
The same estimate holds with any prescribed ordering of the two derivative types. The constant is independent of $a,b,p$ and the rectangle.

\end{lemma}
\begin{proof}
First consider translation alone.   Split $G=Y+\sqrt\kappa\,Z$ into
independent Gaussian vectors with $Z\sim N(0,I)$. For each coordinate,
conditional on $Y$, let $I$ be the standardized translated interval.
Writing $\gamma=N(0,1)$, its translation probability has generating
function $f_I(t)=\int_I\exp(tx-t^2/2)\,d\gamma(x)$. Its constant
coefficient is $h=\gamma(I)$. All positive-order coefficients for
$\mathbb R$ vanish because $f_{\mathbb R}\equiv1$.
Take $c=1/65536$ and $r=c/(4\sqrt L)$.  Expanding both factors of the
exponential absolutely shows that at radius $r$ the sum of absolute
positive-order coefficients at each $x$ is at most
$e^{r|x|+r^2/2}-1\le J(x)=e^{c(1+x^2/L)}-1$.
The majorant is Gaussian integrable, which also justifies termwise
integration. Thus for every $m$ the degree-$m$ absolute series norm
$N=h+\sum_{j=1}^m |[t^j]f_I(t)|r^j$ satisfies
\[
 N-h\le\min\{\int_I J\,d\gamma,\,\int_{I^c}J\,d\gamma\}.
\]
For $x^2\le64L$ use $e^u-1\le ue^u$ and $u\le65c$. For
$x^2>64L$ use $c(1+x^2/L)+4L\le x^2/4$. Together these yield
$J(x)\le1/16+e^{-4L}e^{x^2/4}$. Also $1+x^2\le16e^{x^2/16}$
and $e^{c(1+x^2/L)}\le3e^{x^2/16}$ give $J(x)\le48c e^{x^2/8}$.
Since $\int e^{x^2/4}d\gamma=\sqrt2$, the contribution from $I$
is at most $\sqrt h/8$ by Cauchy--Schwarz, and the contribution
from its complement is at most $(1-h)/16+2e^{-4L}$. If $h\le1/2$
use $h+\sqrt h/8\le\sqrt h$; if $h\ge1/2$ use
$h+(1-h)/16\le\sqrt h$ and $\sqrt h\ge1/2$. In either case
$N\le\sqrt h(1+4e^{-4L})$.  Multiplying over coordinates costs at
most $\exp(4p e^{-4L})\le e^4$ and leaves the square root of the
conditional rectangle mass. A degree-$j$ multivariate coefficient with
multiplicities $\alpha_1,\ldots,\alpha_p$ occurs $j!/\prod_i\alpha_i!$
times among the ordered derivatives, each equal to $\prod_i\alpha_i!$
times that coefficient. Integrating over $Y$, Cauchy--Schwarz gives
$\mathbb E\sqrt{P(G\in B\mid Y)}\le \sqrt{\gamma_R(B)}$. The
power-series bound is uniform in $Y$ and hence permits differentiation
under its law. This proves the translation derivative bound
$e^4j!(r\sqrt\kappa)^{-j}\sqrt{\gamma_R(B)}$, also valid at $j=0$.

For the scatter directions differentiate the Gaussian density itself. Put $x_i=
\sqrt{1+v_i}\,y_i-u_i$, $H=R^{-1}$, $z=Hx$, and let $k$ denote the
density at $y$ of the affine Gaussian. Direct differentiation gives
$k_{u_i}=z_i k$, $k_{u_i u_j}=(z_i z_j-H_{ij})k$, and
$2(1+v_j)k_{v_j}=(1-(x_j+u_j)z_j)k$.
Since $Rz=x$ and $RH=I$, integration over $B$ gives
\[
 2(1+v_j)\partial_{v_j}H_B
 =-u_j\partial_{u_j}H_B-\sum_iR_{ji}\partial_{u_i}\partial_{u_j}H_B .
\]
All differentiations on compact parameter neighborhoods are dominated by
a polynomial times an integrable Gaussian density at each fixed order.
Let $M_{a,b}$ denote the sum of the absolute ordered derivatives at zero.
Apply $a$ location and $b-1$ scatter derivatives to this identity. Each
derivative falling on $v_j$ forces its scatter index to equal $j$; the
sum over the resulting words is exactly $M_{a,b-1}$ for each of the
$b-1$ positions. Each derivative falling on $u_j$ similarly forces its
location index and costs $M_{a,b-1}$ for each of the $a$ positions.
The covariance term costs at most $M_{a+2,b-1}$ since $|R_{ij}|\le1$.
Therefore, for $d=a+2b$ and $b\ge1$,
\[
 M_{a,b}\le \frac{d-2}{2}M_{a,b-1}+\frac12 M_{a+2,b-1}.
\]
If $M_{m,0}\le K m!B_0^m$ with $B_0\ge1$, induction on $b$ yields
$M_{a,b}\le Kd! B_0^d$: indeed $(d-2)(d-2)!\le d!$.
Taking $B_0=(r\sqrt\kappa)^{-1}$, $K=e^4\sqrt{\gamma_R(B)}$
gives the claimed mixed bound.

\end{proof}

\begin{lemma}[Reconstruction and coefficient bounds]\label{proof:global}
The projected polynomials constructed in Lemma~\ref{proof:project} extend to one signed measure $\mathcal S$ of total mass one. Its distance over rectangles from $\Psi_{s,n}$ is at most $C_s(v_0+w^s)$, and each retained coefficient satisfies \eqref{eq:manycoefbound}.
\end{lemma}
\begin{proof}
\sechead{One signed measure for all projections}
Let $Q_m(z,\lambda)$ be the radial Taylor polynomial before the affine replacement $\lambda\mapsto\lambda-t\circ z/2$. Keep the same full, coordinatewise truncated row for every projection. Setting omitted coordinates of both sources to zero commutes with expectation, radial truncation, multiplication and subtraction of the Gaussian quadratic form. The resulting symbol is exactly the one computed from the marginal row.

For a Borel set $B$, define $\mathcal S(B)=[Q_m(\partial_u,\partial_v)\Gamma_B](0,0)$ using Lemma~\ref{proof:mixedlocalized}. This is a finite signed measure. Indeed, with $D(v)=\operatorname{diag}(\sqrt{1+v_j})$, the translated and rescaled Gaussian density on the fixed set $B$ is $\det D(v)\phi_R(D(v)y-u)$. On $\|u\|\le1$, $\|v\|_\infty\le1/2$, each finite derivative of orders $a,b$ is bounded by $C_{p,a,b,R}(1+\|y\|)^{a+2b}\exp(-\|y\|^2/(8K))$. Differentiate the density under the integral. Its mass on all of space is $Q_m(0,0)=1$. On a cylinder $\Gamma_B$ depends only on the retained sources, so any word containing an omitted slot vanishes, whatever its position in the word.

\sechead{The signed proxy on a shifted Fourier contour}
Fix a compatible selection of faces and use its signed Gaussian
coordinates. Denote their thresholds by $t$, and put
$g(v)=\sqrt{1+v}-1-v/2$. Write $Q(z,\lambda)$ for the actual
finite radial polynomial of the truncated sample, before substitution
of the affine scatter sources. The truncation is a polynomial operation
on finitely many real truncated mixed moments, including the Gaussian
quadratic subtraction. Let $N_i=h\sum_{v=1}^n U_{vi}$ and
$V_i=h^2\sum_{v=1}^n Q_{vi}$ be the two retained sample sums.
Before inserting a threshold the radial generating function is
$\E\exp\{v z^\top N+v^2(\lambda^\top V-z^\top Rz/2)\}$.
Its Taylor polynomial through degree $m$ is explicitly
\[
 Q(z,\lambda)=
 \sum_{a+2b+2c\le m}\frac{(-1)^c}{2^c a!b!c!}
 (z^\top Rz)^c\,\E\big[(z^\top N)^a(\lambda^\top V)^b\big].
\]
The integers $a,b,c$ are nonnegative. For example the coefficient
contributed by fixed ordered labels in the last expectation is
$\E[N_{i_1}\cdots N_{i_a}V_{j_1}\cdots V_{j_b}]$ multiplying
$z_{i_1}\cdots z_{i_a}\lambda_{j_1}\cdots\lambda_{j_b}$.
Thus one finite array of real coefficients defines the polynomial at
every complex frequency. Boundedness of the retained rows justifies
the expectation term by term without a Laplace transform for the
untruncated law.

Define a family of translated Gaussian measures, depending on this fixed
threshold, by
\[
 \nu_{t,u,v}=\mathcal L\bigl(Z+u-t\circ(\sqrt{1+v}-1)\bigr).
\]
Use physical signs in $u$ and the Gaussian covariance when the selected
coordinates are reflected. On the selected exterior orthant, this law
has exactly the same probability as the nonlinear scaled law
$\mathcal L((Z+u)/\sqrt{1+v})$ throughout a neighborhood of zero.
Thus $\nu_t=[Q(\partial_u,\partial_v)\nu_{t,u,v}]_{u=v=0}$
and the global signed measure from the preceding construction agree on
this orthant. The measure $\nu_t$ has a Gaussian density times a real
polynomial, since every parameter enters a smooth translation and there
are only finitely many derivatives.

For every $z=a+i\xi\in\mathbb C^k$, the same $\nu_t$ satisfies
\[
 \int e^{z^\top y}\,d\nu_t(y)
 = e^{z^\top Rz/2}
   \left[Q(z,\partial_v)
     \exp\{-\textstyle\sum_i t_i z_i(\sqrt{1+v_i}-1)\}\right]_{v=0}.
\]
To justify the exchange, on any compact parameter neighborhood the
derivatives of the translated density are dominated by
$C(1+\|y\|^h)e^{-c\|y\|^2}$. Multiplying by
$e^{a^\top y}$ preserves integrability for every fixed $a$, uniformly
in $\xi$. Equality is exact for each $a,\xi$; this argument asserts no
uniform upper bound in $a$.

\paragraph{Identification of the truncated polynomial.}
The coefficient array used in the Gaussian operator can be constructed
before the threshold or the complex frequency is chosen. On the bounded
sample let $U$ and $V$ denote the numerator and scatter vectors on the
selected coordinates and let $R$ denote the numerator reference covariance.
For indeterminates $z,\lambda$, define the real polynomial
\[
 Q_m(z,\lambda)=
 \sum_{a+2b\le m}\frac{1}{a!b!}
 \mathbb E\!\left[(z^\top U)^a
   (\lambda^\top V-z^\top Rz/2)^b\right].
\]
Its coefficients require only finite products of bounded sample variables.
One explicit construction chooses a coordinate in each of the $a$ numerator
factors. In each of the $b$ other factors it chooses either a scatter
coordinate $j$ with amplitude $V_j$, or an ordered numerator pair $(i,j)$
with amplitude $-R_{ij}/2$. Multiply the selected amplitudes, take the
expectation and divide by $a!b!$. Concatenating the selected source letters
gives the corresponding derivative word. Summing over the choices gives
exactly $Q_m$ by the distributive law. In particular the quadratic
subtraction uses both off-diagonal entries of the covariance with their
original weights.

Write $c_j=t_jz_j$ in signed coordinates (equivalently $c_j=s_jt_jz_j$ with the physical source and face sign $s_j$), $g(u)=\sqrt{1+u}-1-u/2$, and
$C_\beta(c)=[v^\beta]\exp\{-\sum_j c_jg(v_j)\}$. For each
monomial $z^\alpha\lambda^\gamma$ occurring in $Q_m$, the derivative
of the translated Gaussian transform, after its Gaussian factor is
removed, is
\[
 z^\alpha\,\partial_v^\gamma
  \left. e^{-\sum_jc_j(\sqrt{1+v_j}-1)}\right|_{v=0}
 =
 z^\alpha\sum_{\beta\le\gamma}C_\beta(c)
   \prod_j(\gamma_j)_{\beta_j}(-c_j/2)^{\gamma_j-\beta_j}.
\]
Indeed the exact mark is the product of its curvature and affine
exponentials. The one-variable Cauchy product at order $r$ gives the
factor $(r)_h=r!/(r-h)!$ for a curvature coefficient of order $h$.
Taking the product over coordinates counts every multi-index once.
A term with $\beta_j>\gamma_j$ vanishes, and $|\gamma|\le m$.
The right side is therefore exactly
$z^\alpha\sum_{|\beta|\le m}C_\beta(c)
\partial_x^\beta(x-c/2)^\gamma|_{x=0}$. Along real parameter lines
the same identity holds because the germ is complex analytic at zero.
Summing over the explicit moment words proves that the contour transform
of the signed Gaussian proxy is
\[
 e^{z^\top Rz/2}\sum_{|\beta|\le m} C_\beta(c)
    \left.\partial_x^\beta Q_m(z,x-c/2)\right|_{x=0}.
\]
This is an exact identity for the finite sample polynomial at every
frequency. The cap on the number of marks introduces no additional error
in this identification.

\paragraph{Passage from the sample polynomial to the row logarithm.}
For each fixed pair of bounded scalar row sources $A,B$, put
$F(t)=\mathbb E\exp(tA+t^2B)$ and write $r_j=[t^j]F(t)$.
The function $F$ is entire and $F(0)=1$. In a neighborhood of zero
the normalized sample generating function therefore satisfies
\[
 e^{-t^2G/2}F(t)^n=\exp\{n\log F(t)-t^2G/2\}.
\]
For an ordered composition $c=(d_1,\ldots,d_k)$ of $d$ write
$|c|=k$; the unique composition of zero is empty. The logarithmic
coefficient for positive $d$ and the corrected exponent coefficient are
\[
 L_d=\sum_{c\vDash d}\frac{(-1)^{|c|+1}}{|c|}
               \prod_{i=1}^{|c|}r_{d_i},
 \qquad K_d=nL_d-\mathbf 1_{\{d=2\}}G/2.
\]
The degree-$d$ sample coefficient is exactly
$\sum_{c\vDash d}(|c|!)^{-1}\prod_i K_{d_i}$, with constant
coefficient one. These formulas follow from the convergent power series
of the logarithm at one and of the exponential at zero. Every part of
a composition of a positive $d$ lies between one and $d$. Consequently,
for each $d\le m$ the same coefficient is obtained from the entire
function $\exp(\sum_{j=1}^m K_jt^j)$. No logarithm is taken near a
possible zero of $F$ on an integration contour.

\paragraph{Uniform control of the actual marked polynomial and the cap error.}
Write $d$ for the logarithmic cutoff and $\ell=\log(ep)$. Set
\[
 m=\lceil B d/\log d\rceil,\quad r=d^{1/8},\quad
 R_*=d^{1/4},\quad u=(\ell d^{5/4})^{-1},\quad
 L=\ell d^{5/2},\quad \delta=R_*u=(d\ell)^{-1}.
\]
For a retained signed coordinate projection let $B_n$ and $V_n$ denote its
clipped linear and square sums. Let $z=a+i\xi$ and
$c_j=z_j t_j$. Assume $k,|J|\le Cd$, $|t_j|\le H\le C\sqrt{\ell d}$,
$\|a\|_2\le C\sqrt{k}(1+H)$ and $\|\xi\|_2\le d$.
The bounds hold for every fixed $C\ge1$, so enlarging $C$ by a fixed amount
also covers unit perturbations of the real tilt.
Write $f_x(v)=e^{-v^2 z^\top Rz/2}
\mathbb E\exp\{v z^\top B_n+v^2(x-c/2)^\top V_n\}$.
On the entire ball $\sum_j |x_j|\le L$, the radial remainder bound at
degree zero gives $|f_x(1)|\le2$. The radial bound at degree $m$ then gives
\[
 \left|\sum_{j=0}^m [v^j]f_x(v)\right|
 \le 2+\frac{2r^{-(m+1)}}{1-r^{-1}}\le4,\qquad r\ge2.
\]
The sum inside the absolute value is an entire polynomial in $x$.
For any ordered $h$-fold partial derivative at zero, Cauchy's
inequality on the $\ell^1$ ball gives $4(h/L)^h$.
The degree-$h$ curvature coefficient on the polydisk of radius
$\delta$ has modulus at most $J_0\delta^{-h}$, where
$J_0=\exp\{\|c\|_1\delta^2/2\}$. There are
$\binom{k+h-1}{h}$ such multi-indices for $h\ge1$. Consequently their
total contribution is at most $4J_0[ e(k+h)/(L\delta)]^h$.
Since $L\delta=d^{3/2}$, $e(k+m)\le L\delta/2$ for all sufficiently
large $d$. After summing in $h$, the Gaussian-factor-free signed
polynomial is bounded by $8J_0$, uniformly on this tube. In particular
$\|c\|_1\delta^2\le [C^2(1+C)+C]C$ by Cauchy--Schwarz and the displayed
bounds on $a,\xi,t$. This argument estimates the polynomial before
multiplication by its Gaussian factor.

For clarity, let $Z(a)=e^{a^\top R a/2}$, $G=z^\top Rz$,
$J_b=\exp(2\|c\|_1u^2)$, and
$M_0=2\exp\{(a^\top R a-\Re G)/2\}$.
The modulus of the normalizing factor $e^{G/2}$ times $M_0$ is
exactly $2Z(a)$, and $|e^{G/2}|\le Z(a)$ because $R$ is positive
semidefinite. Thus the bound for the difference between the transform
of the physical capped observation and the signed transform, divided by
$Z(a)$, is at most
\[
  2J_0\frac{R_*^{-(m+1)}}{1-R_*^{-1}}
  +4k(J_b+2J_0)e^{-Lu/2}
  +4J_0\frac{r^{-(m+1)}}{1-r^{-1}} .
\]
Here $J_b,J_0$ are bounded independently of $k,p,n,d$ and
$Lu=d^{5/4}$. For a prescribed $P\ge0$, take $B\ge8(P+3)$.
The two radial terms are then $O(e^{-(P+2)d})$ and the middle term is
$O(d e^{-d^{5/4}/2})$. Their sum is bounded by $e^{-Pd}$ for all
sufficiently large $d$, uniformly over the retained projections.

\sechead{Bounds for the polynomial before summing the sieve}
Fix an ordered word $b$ of $r\ge1$ slots, with repetitions allowed.
A numerator slot has weight one and value $Y_j$, a scatter slot
has weight two and value $Y_j^2-1$. Write $a$ for the sum of the
slot weights, $m(b)$ for the expectation of the product divided by
$r!$, and $m_\tau(b)$ for the same quantity with each $Y_j$ replaced
by $Y_j1_{\{|Y_j|\le\tau\}}$. Coordinates and slot types can be
arbitrary. Put $M=\max_j\E|Y_j|^q$, $B=4(1+M)$ and $\tau\ge1$.
Then
\begin{align*}
 a\le q:\quad&
 |m(b)|\vee |m_\tau(b)|\le B^a,\qquad
 |m_\tau(b)-m(b)|\le B^a\tau^{a-q},\\
 a\ge q:\quad& |m_\tau(b)|\le B^a\tau^{a-q}.
\end{align*}
Indeed, with $U=1\vee\max_{j\text{ in }b}|Y_j|$, every slot
product is bounded by $2^r U^a$, and its clipped version by
$2^r(U\wedge\tau)^a$. When $a\le q$, the difference vanishes unless
$U>\tau$, where $U^a\le \tau^{a-q}U^q$; when $a\ge q$,
$(U\wedge\tau)^a\le\tau^{a-q}U^q$. Since
$\E U^q\le1+rM$ and $2^{r+1}(1+rM)\le B^a$, these estimates
also cover a scatter slot whose value after clipping is $-1$.

The coefficient $c(b)$ of this ordered word in the row logarithm is
\[
 c(b)=\sum_{(b_1,\ldots,b_k)}
 \frac{(-1)^{k-1}}k\prod_{i=1}^k m(b_i),
\]
where the sum runs over the $2^{r-1}$ ways to cut the word into
nonempty consecutive pieces. This identity follows by expanding
$\log(1+u)$ and concatenating its $k$ nonconstant row factors.
The formula gives the same tensor polynomial after the variables
are made commuting; this ordered representation retains the factorials
for repeated labels. Write $c_\tau$ for the corresponding coefficient
of the clipped logarithm, and $a_i$ for the weight of the $i$th
piece. If $a\le q$, telescoping a product over the changed piece
gives
\[
 \left|\prod_i m_\tau(b_i)-\prod_i m(b_i)\right|
 \le B^a\sum_i\tau^{a_i-q}\le k B^a\tau^{a-q}.
\]
If $a\ge q$, each clipped product is bounded by
$B^a\tau^{\sum_i(a_i-q)_+}\le B^a\tau^{a-q}$.
Indeed, if at least one $a_i\ge q$, subtracting $q$ on those
pieces spends at least $q$ of the total weight, and if none does
then the exponent is zero. Thus for a constant $C=C(M)$ independent
of the dimension and of $a$,
\[
 |c(b)|\le C^a\ (a\le q),\qquad
 |c_\tau(b)-c(b)|\le C^a\tau^{a-q}\ (a\le q),\qquad
 |c_\tau(b)|\le C^a\tau^{a-q}\ (a\ge q).
\]
For $a=1,2$, subtracting the true Gaussian logarithm removes the
true coefficients. For $3\le a\le s+1$, the true terms, after
multiplication by $nh^a L^{a/2}$, have modulus at most
$C^a w^{a-2}$. Every cutoff difference and every entire factor of
weight $a\ge s+2$ costs at most $C^a v_0u_0^a$, since $q\le s+2$.
These bounds use the entrywise supremum over labels.

\paragraph{From the clipped exponential to the actual Edgeworth operators.}
Write $x=\sqrt L$, $H=hx$, $u=\tau H$, $v=n\tau^{-q}$ and
$w=h x^3$.  For an ordered word $b$ let $d(b)$ be its physical degree
and $r(b)$ its number of slots. Let $c^G(b)$ be $R_{ij}/2$ for the
two numerator slots $(i,j)$ and zero otherwise. At degrees one and
two, $c(b)=c^G(b)$: the mean numerator and centered scatter vanish
and the covariance term in the logarithm is $R_{ij}/2$. Write $f(b)$
for $nH^{d(b)}(c_\tau(b)-c^G(b))$, and $g(b)$ for
$nH^{d(b)}c(b)1_{\{3\le d(b)\le s+1\}}$.
The preceding estimates give
\[
 |f(b)-g(b)|\le v(Cu)^{d(b)},\qquad C=32(1+M).
\]
This bound has no dependence on $n/\tau^3$. If $n\le\tau^3$,
then also $|g(b)|\le(Cu)^{d(b)}$ by $n\le\tau^{d(b)}$ on the
support of $g$. With $v\le1$ both coefficients are bounded by
$(2Cu)^{d(b)}$ on nonempty words. For a product of $k$ nonempty
blocks, telescope in the changed block. At most $r$ terms occur.
At most $2^r$ cuts are available at each $k$, and
$\sum_{k\le m}1/k!\le e$. The difference of the exponentials,
truncated to $m$ factors, is therefore bounded on a word of degree
$d$ by $e2^r r v(2Cu)^d$. The physical-degree truncation of the
polynomial simply retains words with $d\le m$.

For $s=2$ and a vanishing joint third tensor the only allowable
genuine weight is three. A raw word of weight three is a cubic
moment or a cubic moment minus a first moment. In every proper
cut of such a word, at least one block has weight one. The mean
zero assumption therefore makes all the genuine factors vanish.
The preceding telescoping bound now applies, with $Cu$ in place
of $2Cu$, using only $v\le1$. In particular the zero-skewness
argument never requires $n\le\tau^3$ or any upper bound on $w$.

In the general case a surviving product of $k$ genuine factors
has $3k\le d$ and $j=d-2k$. Its factor $n^kH^d$ is exactly
$h^j x^d$, since $nh^2=1$. Hence all $j<s$ terms are the
coefficients of \eqref{nb:symbol} with their original $1/k!$, as
$k\le j$ and $d\le3j\le m$. For the remaining terms,
$x^d\le x^{3j}$ gives a per-word bound
$2^r C^d w^j$. For fixed $d$ the number of slot-type patterns
is at most $(d+1)2^d$; the coordinate labels are summed using
Lemma~\ref{proof:mixedlocalized} before summing over those patterns.
Consequently, for some $A_s\ge1$ the total difference is bounded
by $\sqrt{F_R(B)}$ times
\[
 v\sum_{d=1}^m (A_s d u)^d+
 \sum_{d=0}^m\sum_{\substack{k\le d/3\\ d-2k\ge s}}
        (A_s d)^d w^{d-2k}.
\]
The first sum is bounded by $v$ when $A_s m u\le1/2$. For the
second write $j=d-2k$. At most $j+1$ values of $k$ occur for
each $j$, with $d\le3j$. Thus it is at most
$\sum_{j=s}^m (6A_sj)^{3j}w^j$. If
$e^3(6A_s m)^3w\le1/2$ the last display is bounded by
$2(6A_s s)^{3s}w^s$, by the geometric argument below.
In the zero-skewness case just proved, the entire double sum is
absent. This establishes the polynomial comparison, using the mixed-derivative bound proved above.

For an explicit summation, take $m\le D/(2C_s)$ for the cutoff
terms. For the genuine factors put $a_j=(C_sj)^{3j}w^j$.
Writing $j=s+t\le m$ and using $(1+t/s)^s\le e^t$ gives
\[
 a_{s+t}\le a_s\{e^3(C_sm)^3 w\}^{t}.
\]
Since $m=O(D/\log D)$ and $w\le e^{(1-D)/s}$, the expression
in braces is at most $1/2$ for large $D$, and the omitted terms
sum to at most $2a_s$.
All terms with $j<s$ are retained when $m\ge3(s-1)$. They equal $h^j\mathcal E_{j,p}$ from \eqref{nb:symbol}. In detail, the affine mark substitution $\lambda\mapsto\lambda-T_z/2$ is the operator $\exp(-T_z^\top\partial_\lambda/2)$ on finite polynomials. The mark Taylor operator for $g$ commutes with these derivatives, and their composition has symbol $\exp\{-\sum_j t_jz_j(\sqrt{1+d_j}-1)\}$. Acting on the Gaussian orthant it precisely differentiates the test $Z+u\in\diag(\sqrt{1+d_j})A$. The true cumulants yield the other factor in \eqref{nb:symbol}. This proves
\begin{equation}\label{nb:global}
 \sup_{A\in\mathcal R_p}\left|\mathcal S(A)-\sum_{j<s}h^j\mathcal E_{j,p}(A)\right|
 \le C_s(v_0+w^s).
\end{equation}
The same finite-order description and Lemma~\ref{proof:mixedlocalized} give
\begin{equation}\label{eq:manycoefbound}
 |\mathcal E_{j,p}(A)|\le C_j L^{3j/2}\sqrt{G_R(A)}
\end{equation}
for each fixed $j$ for which the required moments exist. This estimate justifies localization. The moment dependence, Gaussian polynomial degree and parity stated in the theorem also follow from \eqref{eq:manycoeff}, as detailed in Section~\ref{proof:many}.

\end{proof}

\begin{proof}[Conclusion of the proof of Theorem~\ref{thm:many}]
\sechead{A bound for the signed measure on rare intersections}
A square root of the Gaussian mass, as in Lemma~\ref{proof:mixedlocalized},
suffices for the full rectangle. Summing the discarded inclusion--exclusion
levels requires the full mass of each intersection. We prove the stronger
estimate here. Work with one signed $k$-dimensional orthant $E=O_t$ and write
$P_E=G_J(E)>0$, $T=2-\log P_E$, and $Z=R_J^{1/2}g$ with $g\sim N(0,I_k)$.
For a complex mean shift $l$, put $v+\mathrm i w=R_J^{-1/2}l$ and define
\[
 F_E(l)=\mathbb E\!\left[\mathbf1_{\{Z\in E\}}
  \exp\{(v+\mathrm i w)^\top g-(v+\mathrm i w)^\top(v+\mathrm i w)/2\}\right].
\]
For real $l$ this is $P(Z+l\in E)$ by a Gaussian change of variables.
The function is entire because on every compact complex set the absolute
integrand and each finite derivative are bounded by an integrable
polynomial in $\|g\|$ times $\exp(C\|g\|)$.

We give the dependence on $P_E$ explicitly. For $T\ge1$ and real $x,a$,
$e^x\le e^a+e^{a-Ta}e^{Tx}$, by separating $x\le a$ and $x>a$.
Apply this on $E$ to $x=v^\top g$ with
$a=1+T\|v\|^2/2$. The Gaussian moment generating function and
$e^{-T}\le P_E$ give
$E[\mathbf1_E e^{v^\top g}]\le 2P_Ee^a$, with $\mathbf1_E$ denoting
$\mathbf1_{\{Z\in E\}}$. Taking the modulus of the complex Gaussian
factor shows that
\[
 |F_E(l)|\le 2P_E\exp\{1+(T\|v\|^2+\|w\|^2)/2\}
 \le 2e^{3/2}P_E
 \quad\text{if }T\|l\|_2^2\le\kappa .
\]

Take a word of $a$ numerator and $b'$ scatter slots, with $j=a+b'\ge1$
and $d=a+2b'$. Give each labelled occurrence its own variable, including
occurrences of the same physical index. Sum these variables into the
corresponding sources $u_i$ or $v_i'$ and put
$l_i=u_i-t_i(\sqrt{1+v_i'}-1)$. On the real orthant this translation
gives exactly $\Gamma_E$. Put $B=\min(1/2,\sqrt{\kappa/T})$.
Give a numerator circle radius $B/j$ and a scatter circle radius
$B/[j(1+H)]$. On the closed polydisc
$\sum_i|u_i|+(1+H)\sum_i|v_i'|\le B$ and $|v_i'|\le1/2$.
The principal square root has positive real part there, so
$|\sqrt{1+z}-1|=|z|/|1+\sqrt{1+z}|\le |z|$.
It follows that $\|l\|_2\le B$. The Cauchy integral in each variable
is of order one. Consequently
\[
 |\partial_{\rm word}\Gamma_E(0,0)|\le
 2e^{3/2}P_E(C_\kappa j\sqrt T)^{j}(1+H)^{b'} .
\]
The coefficient isolated by these integrals is the ordered physical
derivative: differentiating a sum of variables in the same slot
successively has unit chain factor at each differentiation.

The Gaussian box bound in Lemma~\ref{proof:project} gives
$T\le C_{\kappa,K}(1+k)(1+H)^2$. Since $j+b'=d$, the last display
costs at most $P_E(C_{\kappa,K}d)^d(1+k)^{j/2}(1+H)^d$.
For a fixed word pattern there are at most $k^j$ labels.
The coefficient estimates of Lemma~\ref{proof:global} before the
coordinate sums bound their maximum absolute coefficient by
$C_s^d L^{-d/2}$ for $d\le m$ when $D$ is large. Here each low-order
genuine or cutoff factor after weighting is bounded by one, and the
numbers of word patterns and cuts cost at most an exponential in $d$.
As $(1+H)^2\le C LD$, summing $d\le m$, including the constant word,
gives
\[
 |\mathcal S(E)|\le P_E\exp\{Cm\log(emD)+Cm\log(1+k)\}.
\]
The constant is independent of the chosen intersection, its size,
and the truncation level of inclusion--exclusion. The calculation
holds for each compatible choice of face signs. Disjointly summing over
those choices gives the same inequality for the event that every
coordinate in a specified set violates its interval, including the
possibility of an infinite endpoint by omitting the absent face.

\paragraph{The relative comparison uses the same signed measure for every projection.}
Take the smooth function $\chi(v)=\theta((4-v^2)/3)$, where $\theta$ is a smooth step from zero on $(-\infty,0]$ to one on $[1,\infty)$. Then $0\le\chi\le1$, $\chi=1$ on $[-1,1]$, and its first two derivatives are bounded and vanish outside $[-2,2]$. Use this function in every denominator with the common width $b_*=(\ell D^{5/4})^{-1}$. Its regularized denominator $1+v/2+\chi(v/b_*)g(v)$ is positive for $v\ge-1$ and $0<b_*\le1/4$. Indeed, it equals $1+v/2$ outside $[-2b_*,2b_*]$, and inside it is a convex combination of $\sqrt{1+v}$ and $1+v/2$. Thus cross multiplication gives the same strict or weak inequality on the actual sample, even when that sample law has atoms. Signed coordinate selection commutes with the cap because it leaves the selected squares invariant.

Let $S_m$ denote the common intermediate signed law whose action on a Borel set is the polynomial $Q_m$ applied to its Gaussian probability. Fix a set $J$ of $k$ coordinates and one of its $2^k$ choices of endpoint orientation. The corresponding signed, selected row is the pushforward of the original row. Its polynomial coefficients equal the selected full-sample coefficients at the \emph{ambient} truncation level $\tau$. This follows term by term by the product pushforward, including mixed terms of the numerator and the scatter. Its signed mass on the selected orthant equals $S_m$ on the original cylinder. For open endpoints use absolute continuity of each Gaussian word derivative to change the endpoint convention on the signed side only. On the sample side the convention remains part of the event.

Here is the resulting dependence of the constants. There is $Z\ge1$ depending on the covariance and Cram\'er gaps such that, for every $P_0>0$, one can choose $L>0$ and $m=\lceil LD/\log D\rceil$ before fixing a projection slope $A$. Uniformly for $1\le k\le AD$, for all sufficiently large $D$, the error on a selected oriented face is at most $Z^k e^{-P_0D}$ times its Gaussian probability. The source disk is used at precision $P_0+4$. One may take the Gaussian smoothing width $\sigma=\exp\{-c n/(8k)\}$ and desmoothing width $\exp\{-c n/(16k)\}$, where $c>0$ depends only on the fixed gaps. The unit polydisk in whitened coordinates costs at most $m!$ in squared Gaussian $L^2$ norm times a class constant. To see why the unit radius is available, the inverse whitened transform sends each real and imaginary part of this polydisk into a physical Euclidean ball of radius $\sqrt{k/\kappa}$, which is eventually smaller than the frequency cutoff $D$. The exponent and prefactors in the two bandwidth costs are then absorbed by the sample-size bounds following from $b_q\le e^{1-D}$ and the appropriate skewness regime.

Finally, the endpoint orientations partition the event that every coordinate in $J$ leaves its interval. Both the actual law and each of the two positive parts of $S_m$ are additive on this finite partition. Summing the relative face errors consequently gives $Z^k e^{-P_0D}$ times the Gaussian probability of the joint exit, with the same $Z$. This proves the small-projection estimate for the common intermediate polynomial throughout the retained family.

\paragraph{The coordinate-count estimate, including arbitrary endpoint conventions.}
Let $Z=Ag$ for standard Gaussian $g$, let $R=AA^\top$ have diagonal one, and suppose $R\preceq K I$. Write $s_j=P(Z_j\notin I_j)$ and $N=\sum_j\mathbf1_{\{Z_j\notin I_j\}}$. For every $w>0$,
\[
 E w^N\le\prod_j[1+(w^K-1)s_j]^{1/K},
 \qquad P(N=0)\le\prod_j(1-s_j)^{1/K}.
\]
This instance of the Gaussian generalized H\"older inequality follows by heat interpolation. First take $I_j=(a_j,b_j]$ with $a_j\le b_j$, and take $f_j>0$ constant both inside and outside $I_j$. Let $Q_j(t,x)=E f_j(x+\sqrt t\,g_1)^K$ and $u_j=K^{-1}\log Q_j$. The expressions in terms of Gaussian cdfs are smooth for $t>0$, and
$2(u_j)_t=(u_j)_{xx}+K(u_j)_x^2$.
For $F(t,g)=\exp(\sum_j u_j(t,(Ag)_j))$ the unit diagonal cancels the second spatial derivatives and
\[
 2F_t-\Delta_g F
 =F\,d^\top(KI-R)d\ge0,
 \qquad d_j=(u_j)_x(t,(Ag)_j).
\]
The map $t\mapsto EF(t,\sqrt{1-t}\,g)$ has derivative $\frac12 E(2F_t-\Delta F)(t,\sqrt{1-t}\,g)$. Differentiation under the integral is justified on compact subintervals of $(0,1)$ by a bound $C_0+\sum_i C_i|g_i|$: $Q_j$ has a positive lower bound and the first two derivatives of the smoothed cdf are bounded there. Gaussian integration by parts is justified coordinatewise by bounded derivatives and Fubini. Dominated convergence at both endpoints gives $E\prod_j f_j(Z_j)\le\prod_j(E f_j(Z_j)^K)^{1/K}$. Choose $f_j=1$ inside and $w$ outside; taking $w\downarrow0$ gives the second claim. Nonatomic standard Gaussian marginals permit every endpoint convention. For unbounded intervals intersect first with $[-m,m]$. In fixed finite dimension the exact exit pattern stabilizes pointwise as $m\to\infty$, so dominated convergence establishes both inequalities. No independence among coordinates is used.

\paragraph{Choice of summation constants.}
Let $A$ be a retained rectangle, $E_J$ the possibly two-sided event that every coordinate in $J$ exits $A$, $G$ its Gaussian comparison law, and $N_Z$ the Gaussian number of exits. Write $S$ for the consistent intermediate signed polynomial. Put $D=1+\log(1/r)$. All constants in this paragraph are uniform in $p$. For each fixed $z>0$, the Gaussian H\"older inequality of \citet[Theorem~1]{CDP} gives
\[
 \mathbb E_G(1+z)^{N_Z}\le \exp(H_z D),\qquad H_z=4\{(1+z)^K-1\}.
\]
Indeed, writing $s_i=G(E_{\{i\}})$, its application to the coordinate inclusion indicators yields $G(A)\le\prod_i(1-s_i)^{1/K}\le \exp(-\sum_i s_i/K)$. Since $G(A)\ge r^4$, one has $\sum_i s_i\le4KD$. Apply the same inequality to the functions $1+z\mathbf1_{E_{\{i\}}}$ and use $1+v\le e^v$.

Lemma~\ref{proof:project}, summed over compatible signs, gives the following input. If the desired exponent is $P$, apply that lemma at $P+1$ and take $D$ sufficiently large to write its error using $e^{-PD}$ with the same exponential base. The relative projection error for $k=|J|\le M$ is at most $e^{-PD}c^k G(E_J)$ with $c$ independent of $P$. Its total over all these levels is at most $e^{-(P-H_c)D}$ by the exact identity
\[
 \sum_{J\subseteq[p]} z^{|J|}G(E_J)=\mathbb E_G(1+z)^{N_Z}.
\]
Fix the desired residual exponent $\xi$ and first take $P\ge H_c+\xi$. Choose the polynomial degree $m$ required for this precision, so that $1\le m\le D$ and $m\log D\le B D$ for a constant $B$ fixed after $P$. The rare-intersection calculation gives
\[
 |S(E_J)|\le G(E_J)\exp\{Cm\log(emD)+Cm\log(1+k)\},
\]
Once $D\ge e$ and $Cm\le D/2$, its exponent is bounded by $5CB D+k/2$. This follows from $1+k\le 2D\exp(k/D)$ and $\log(emD)\le3\log D$. Therefore
\[
 \sum_{k=M}^{p}\ \sum_{|J|=k}|S(E_J)|
 \le e^{5CB D-M/2}\mathbb E_G(1+e)^{N_Z}
 \le e^{-\xi D}
\]
for $M\ge2(5CB+H_e+\xi)D$. Consecutive Bonferroni bounds for the sampling probability bracket it by the two truncations through levels $M-1$ and $M$. Inclusion--exclusion for the signed measure is exact through $p$. Comparing each bracket endpoint to the full signed sum costs at most the low-level error plus the displayed signed tail. If $p<M$, both measures admit exact inclusion--exclusion through $p$ and there is no tail. Thus the resulting reconstruction costs at most $2e^{-\xi D}$ across all dimensions. The order of choices is $c,P,B,M$. The coefficient constant $C$ in the all-level estimate must be independent of the choice of $M$. Take $\xi=2$ in this application.

The projection hypothesis is used only up to $M=O_s(D)=O_s(\log(en))$: $b_q\le e^{1-D}$ and $\ell\ge1$ imply $D\le1+\tfrac{q-2}{2}\log n$. Choose the projection constant $C_*$ after fixing the slope of $M$. All these choices precede $n,p$, the row law and the tested rectangle. Combine \eqref{nb:global}, localization and the single-face deletion cost $O(D v_0+r^2)$. If $r$ is bounded below, $b_q\le w^{q-2}$ implies $w$ is bounded below as well, and $1+\sum_{j<s}C_s w^j\le C_s w^s$. Increasing the constant covers this remaining range in the arbitrary-skewness case. If $s=2$ and the third tensor vanishes, the difference of the two probabilities is at most one and $b_q$ is then bounded below. For the small-$r$ calculation in this case the error is $O(Dv_0+r^2)=O(b_qD^{q+1})$. This proves the stated rate calculation in both regimes.
\end{proof}

\paragraph{Assembling the retained estimates.}
Let $b=b_q$, take $a=w^s$ in the general case and $a=0$ for two terms with vanishing joint third moments. Put $r=b+a$, $D=1+\log_+(1/r)$. In the small-$r$ regime use $\tau=(D\sqrt{\ell/n})^{-1}$, $d=(\ell D^{5/4})^{-1}$ and $m=\lceil L D/\log D\rceil$. For $V_j=n^{-1}\sum_i(U_{ij}^2-1)$ with $U_{ij}=Y_{ij}\mathbf1_{\{|Y_{ij}|\le\tau\}}$, define the modified denominator
\[
1+V_j/2+\chi(V_j/d)(\sqrt{1+V_j}-1-V_j/2).
\]
The fixed $C^\infty$ cutoff satisfies $0\le\chi\le1$, equals one on $[-1,1]$ and vanishes outside $[-2,2]$. It is crucial that the deletion comparison and the projected Fourier comparison concern this same modified sampling law.

The marginal exponential tail for the original self-normalized coordinate and the signed Gaussian estimates permit trimming to the cube of height $h_M=\sqrt{(\ell+D)/c_M}$ and retaining a rectangle $A=\prod_j I_j$ with $G(A)\ge e^{4(1-D)}$. Write $E_J=\{x:x_j\notin I_j\ (j\in J)\}$. Each projected exit is a disjoint union of strict or weak signed orthants. Consequently the sectorwise relative estimate sums with precisely $G(E_J)$ as its mass factor, including when the original law has atoms. For the deletion estimate, orient each of the at most $2p$ endpoint decisions so the testing threshold is $|t_i|$; flipping an originally negative threshold reverses the decision and interchanges strict and weak inequalities. The resulting decision is constant below $|t_i|$. Its Gaussian charge $\overline\Phi(|t_i|)$ is bounded by the Gaussian exit probability in its coordinate. The zero-count Gaussian H\"older bound gives $\sum_jP(Z_j\notin I_j)\le4KD$, and hence $\sum_i\overline\Phi(|t_i|)\le8KD$. The scalar deletion estimate therefore costs $C n\tau^{-q}D=CbD^{q+1}$. On the same retained box the further curvature comparison between the exact truncated root and the modified denominator costs $Cr^2$.

The signed law $Q_m$ is the finite-degree iid-moment polynomial tested on the Gaussian law. Fix the per-intersection exponential base $c$ before requesting the relative precision $\xi=4((1+c)^K-1)+2$. Select $L$ for that precision, and then the sieve depth
\[
M_D=1+\lceil2\{5C(L+1)+4((1+e)^K-1)+2\}D\rceil.
\]
The high-level signed constant $C$ is uniform in the degree, the intersection rank and the ambient dimension. The rank requirement for the projected Cram\'er hypothesis follows from $D\le1+((q-2)/2)\log n$ and this explicit sieve depth. In particular the exponential base is independent of choices made at subsequent steps. At ranks at most $\min(p,M_D)$ the relative error is bounded by $e^{-\xi D}c^{|J|}G(E_J)$. At higher ranks use the signed estimate
$|Q_m(E_J)|\le e^{Cm\log(emD)+Cm\log(1+|J|)}G(E_J)$.
The Gaussian generating-function bound, together with $m\log D\le (L+1)D$ and $Cm\le D/2$, controls the full finite Bonferroni error by $2e^{-2D}$. The direct iid-coefficient expansion gives
$|Q_m(A)-\Psi_{s,n}(A)|\le C\sqrt{G(A)}(bD^q+a)$.
Combining these inequalities, undoing trimming, and bounding each retained coefficient directly for $r$ bounded below gives $C(a+bD^{q+1})$ on all hyper-rectangles, all $n,p$. The zero-tensor rate uses $D=1+\log_+(1/b)$ throughout and the two-term polynomial equals its Gaussian term exactly.

\subsubsection{Proofs of the two-term results}\label{proof:two-term-conclusions}
We now apply the preceding estimates to the statistic in
\eqref{eq:stat}. We use $u=\ell^3/n$ and $\Lambda$ as in
Section~\ref{sec:pop-upper}.

\sechead{From a standardized row to the supremum}
The comparison below has three distinct inputs. The dependent calculation uses the projected sampling comparison with the third tensor either retained or identically zero. The product calculation uses scalar projections only. The fixed-dimensional argument uses finitely many projections and their own error bound. The Lean declaration for Theorem~\ref{thm:qbelow} groups all three inputs. We give the last conclusion separately as Theorem~\ref{cor:two-fixed}.
\begin{proof}[Proof of Theorem~\ref{thm:qbelow}]
Dividing column $j$ by $\sigma_j>0$ leaves every ratio unchanged,
including one with zero denominator. We may therefore take $P$ to be
the law of the standardized row. Choose $B$ with $BB^\top=R$.
For a standard Gaussian vector $G$, the law of $BG$ is $N(0,R)$,
so its rectangle probabilities and all their shift derivatives are
independent of the choice of $B$.

\smallskip\noindent
\emph{The two estimates under dependence.}
Apply the sampling comparison above with $s=2$ and $q=3+\delta$.
The constant coefficient is $F_R$. Lemma~\ref{proof:firstcoef}
identifies the coefficient of $n^{-1/2}$ with \eqref{eq:core},
including the mixed numerator--square term. For clarity, the two
choices of the error scale $a$ in that comparison are
\[
 \begin{array}{@{}lccc@{}}\toprule
 \text{Third moments} & a&r&D\\ \midrule
 \text{Unrestricted}&u&b_q+u&\Lambda(b_q+u)\\
 \mu=0&0&b_q&\Lambda(b_q)\\\bottomrule
 \end{array}
\]
In the second calculation both the numerator cubic and the mixed
numerator--square cumulant vanish before the truncation level and
projection ranks are selected. Thus this calculation remains valid
when $b_q$ is small but $u$ is large.

For small $r$ the cutoff $\tau=\sqrt{n/\ell}/D$ gives
$v=n\tau^{-q}=b_qD^q$. The total error at the faces is
$O(Dv+r)$. The projected comparisons and the terminal
inclusion--exclusion levels cost $O(r)$, and the omitted coefficients
cost $O(v+a)$. The corresponding two-term estimates appear in
Lemmas~\ref{lem:qface}--\ref{lem:qsieve}. Since $D\ge1$, the error on
each rectangle is at most
\[
 C(Dv+r+v+a)\le C'\{a+b_qD^{q+1}\}.
\]
For $r$ bounded below, the unit probability bound and
\eqref{eq:opt-gauss-factorial} give an error at most
$1+C\sqrt a=O(r)$, using $\mathcal E_{R,\mu}=0$ in the second case.
In either calculation $r\ge n^{-(q-2)/2}$, so
$D\le1+\tfrac{q-2}{2}\log n$. The required ranks are therefore at most
$\lceil C_*\log(en)\rceil$. Take the larger of the two rank constants
and the larger of the two error constants. Taking the supremum over
rectangles proves both inequalities in \eqref{eq:dep-gen-new} with
these common constants.

\smallskip\noindent
\emph{Product laws.}
Use the scalar comparison \eqref{eq:fracscalar} and the product
interpolation of Section~\ref{sec:product-frac-proof-new}. In that
calculation $s=q$ and $a_s(n,p)=b_q$. The endpoint weights in
\eqref{eq:product-entropy} sum the powers $q$ and $6$ at costs $b_q$
and $u$, respectively. The latter power and the products of first
corrections disappear when every scalar third moment is zero.
The linear term retained by the interpolation is exactly
$n^{-1/2}\mathcal E_{I,\mu}$, by the interval calculation in
Section~\ref{sec:product-frac-proof-new}. This proves the product
bound \eqref{eq:ind-new} using only the singleton gap.

\smallskip\noindent
\emph{Fourth moments.}
Here $b_4=\ell^2/n$ and $\Lambda(b_4+u)\le\log(en)$.
Thus $\ell\ge\log^5(en)$ suffices for the bound $2C\ell^3/n$.
For $\beta>0$, the inequality $\log n\le(5/\beta)n^{\beta/5}$
gives
\[
 \log^5(en)\le(1+5/\beta)^5 n^\beta
                 \le(1+5/\beta)^5\ell
 \qquad\text{if }\ell\ge n^\beta.
\]
Substitution gives $C_\beta=C\{1+(1+5/\beta)^5\}$ with the same
projection rank constant.
\end{proof}

For the comparison with the Gaussian error scale, put $w=\sqrt u$.
If $\ell=o(n^{1/3})$ then $w\to0$,
$b_q=w^{q-2}\ell^{3-q}\le w^{q-2}$ and
$\Lambda(b_q+u)\le1+2\log(1/w)$ for all sufficiently large $n$.
Hence $r_n(P)/w\le C\{w+w^{q-3}(1+2\log(1/w))^{q+1}\}\to0$.

\begin{proof}[Proof of Corollary~\ref{cor:two-growing}]
If $\mu=0$, every summand in \eqref{eq:core} is zero.
The second inequality in \eqref{eq:dep-gen-new} therefore bounds the
Gaussian error itself and gives \eqref{eq:dep-zero-new}. Since
\[
 b_q=\left(\ell/n^{(q-2)/q}\right)^{q/2},
 \qquad \lim_{t\downarrow0}t\Lambda(t)^{q+1}=0,
\]
the stated growth condition gives uniform convergence.
\end{proof}

\begin{proof}[Proof of Theorem~\ref{cor:two-fixed}]
For fixed $p\ge1$ and $c>0$, the rank $\lceil c\log(en)\rceil$ reaches $p$
for all $n$ above a threshold depending only on $p,c$. The comparison
in Section~\ref{sec:fixed-rectangle-rate} then applies on every signed
coordinate projection. It bounds the error on each positive orthant,
with strict or weak faces, by $C_p n^{1-q/2}$. The finite rectangle
reduction there costs at most $5^p$. For the remaining finitely many
sample sizes the probabilities are bounded by one and the coefficient
is uniformly bounded by \eqref{eq:opt-gauss-factorial} and the moment
bound. Increasing $C_{p,c}$ proves \eqref{eq:fixed-new} for all $n$.

We now express the correction on $A_x=(-\infty,x]$ in threshold
derivatives. A shift
$v$ gives $\Phi_R(x-v)$, so a shift derivative of order $h$ equals
$(-1)^h$ times the corresponding threshold derivative.

Let $\phi_R$ be the Gaussian density. Integrate
$\sum_l R_{jl}\partial_l\phi_R(y)=-y_j\phi_R(y)$ over
$y_{-j}\le x_{-j}$ with $y_j=x_j$. For $l\ne j$ the boundary term
is the mixed derivative $\partial_{jl}\Phi_R(x)$, and for $l=j$
the integral is $\partial_{jj}\Phi_R(x)$. Consequently
\[
 \sum_l R_{jl}\partial_{jl}\Phi_R=-x_j\partial_j\Phi_R,\qquad
 \sum_l R_{jl}\partial_{jkl}\Phi_R
 =-\mathbf1_{\{j=k\}}\partial_j\Phi_R-x_j\partial_{jk}\Phi_R .
\]
The second identity follows by differentiation in $x_k$. Gaussian
decay justifies the integrations and differentiations. Substituting
into \eqref{eq:core}, the indicator term cancels the first-derivative
sum, leaving
\[
 \mathcal E_{R,\mu}(A_x)=
 -\tfrac16\sum_{jkl}\mu_{jkl}\partial_{jkl}\Phi_R(x)
 -\tfrac12\sum_{jk}x_j\mu_{jjk}\partial_{jk}\Phi_R(x).
\]
The error is uniform in $x$ because \eqref{eq:fixed-new} controls
all $A_x$ simultaneously.
\end{proof}

\begin{proof}[Verification of Example~\ref{ex:marginal-skew} and the cancellation criterion]
The three signs are pairwise independent and their product is one.
The Gaussian perturbation preserves marginal symmetry, gives the
gap by Lemma~\ref{lem:jitter}, and leaves $R=I_3$ after rescaling.
The only nonzero entries of $\mu$ are the six permutations of
$\mu_{123}=(1+a^2)^{-3/2}$. On $(-\infty,0]^3$,
$D_{123}F_I=-\phi(0)^3$. Apply Theorem~\ref{cor:two-fixed} at $q=4$.

For the general criterion, the signed measure in \eqref{eq:core} has
a polynomial density relative to the Gaussian law. Its Laplace
transform divided by $\exp(z^\top Rz/2)$ equals
\[
 -\tfrac12\sum_j\mu_{jjj}z_j+
 \tfrac16\sum_{jkl}\{\mu_{jkl}-3\operatorname{Sym}(K')_{jkl}\}z_jz_kz_l.
\]
If the measure vanishes on rectangles, it is zero, so both homogeneous
parts vanish. Symmetry identifies their coefficients. Conversely,
the two coefficient identities make \eqref{eq:core} zero by symmetry
of the third derivatives.
\end{proof}

\subsection{Gaussian polynomial representation of the population coefficients}\label{proof:many}
We record the coefficient formula used in Theorems~\ref{thm:many} and~\ref{cor:manyfixed}.

\paragraph{Degree and parity of the population coefficients.}
For completeness, consider the Gaussian kernel as a function of the translation
and scale parameters.  Put $H=R^{-1}$, $b_i=(1+v_i)^{1/2}$,
$z_i=b_i y_i-u_i$ and $D(u,v;y)=(\prod_i b_i)\phi_R(z)$.
Its two logarithmic derivatives are
\[
 \partial_{u_i}\log D=(Hz)_i,\qquad
 \partial_{v_i}\log D=\{1-b_i y_i(Hz)_i\}/\{2(1+v_i)\}.
\]
They are polynomials in $y$ of degrees at most one and two.
For an ordered word $w$ in the parameter derivatives, assign weight one to
each translation and two to each scale derivative.  Induction gives
$\partial^w D=P_w(u,v;y)D$, with $\deg_y P_w\leq |w|_{\rm wt}$.
Indeed, prepending a derivative $\partial_i$ replaces $P_w$ by
$\partial_iP_w+P_w\partial_i\log D$.  Differentiating its smooth
parameter coefficients preserves its spatial degree.  On a small parameter
neighborhood, every derivative of a fixed word is dominated by a polynomial
in $\|y\|$ times $Ce^{-c\|y\|^2}$.  It may therefore be integrated on
every Borel set.  Every word in the $j$th coefficient has weight at most
$3j$.  Evaluating the finite linear combination of the $P_w$ at $u=v=0$
gives one polynomial $P_j$ of degree at most $3j$ and, simultaneously
for every Borel $B$, $\mathcal Q_j(B)=\int_B P_j(y)\,dN(0,R)(y)$.

\paragraph{Weighted row derivatives.}
Set $h=n^{-1/2}$ and $e=(1,\ldots,1)$. On numerator and diagonal-scatter shifts $(u,v)$ define the constant-coefficient operator $D_r$ by
\[
 D_r f(u,v)=[z^r]E\{f(u+zY,v+z^2Y^{\circ2})-
                    f(u+zZ,v+z^2e)\},\qquad Z\sim N(0,R).
\]
Here $[z^r]$ means the Taylor coefficient at zero, computed before taking expectations. Thus $D_0,D_1,D_2$ vanish. Let $d$ be positive and smooth, equal to $\sqrt x$ for $x\ge1/2$, bounded away from zero, and constant for $x\le1/4$. For $t$ near one put
\[
 \Gamma_{t,A}(u,v)=P\{Z_t+u\in\operatorname{diag}(d(t+v_j))A\},\qquad Z_t\sim N(0,tR).
\]
The notation for the diagonal means that its $j$th entry is $d(t+v_j)$. With $w=\sum_i(r_i-2)$ define $\mathcal E_k(A)$ to be $[z^k]$ in
\begin{equation}\label{eq:manycoeff}
 \sum_{m=0}^{s-1}\frac{\prod_{i=0}^{m-1}(1-iz^2)}{m!}
 \sum_{\substack{r_1,\ldots,r_m\ge3\\w\le s-1}}
 z^w(D_{r_1}\cdots D_{r_m}\Gamma_{1-mz^2,A})(0,0).
\end{equation}
The empty tuple contributes $F_R(A)$. Gaussian integration after the coordinate dilation to $A$ justifies all derivatives at zero uniformly in $A$. One numerator derivative introduces at most one degree in the Gaussian density polynomial, and each scatter or covariance derivative at most two. Thus the $D$ factors cost at most $w+2m\le3w$ degrees, and each additional power of $z^2$ costs at most two. The resulting density polynomial has degree at most $3k$ and uses row moments only through $k+2$. Reversing the numerator changes the sign of $D_r$ by $(-1)^r$ because scatter has even degree. The reference is symmetric and all extra powers are even, proving the parity claim. Lemma~\ref{proof:firstcoef} evaluates the single $D_3$ term explicitly.

\subsubsection{A fixed-dimensional expansion at the stated moment order}\label{proof:fixedall}

\sechead{The two estimates needed at the endpoint moment}
The switch expansion below separates the terms with few changed rows from the final remainder. For the former the unchanged Gaussian rows give smooth derivatives at the observation scale. The remainder also contains arrays with few Gaussian rows. For those arrays the estimates must hold after conditioning on the changed rows, with constants uniform over the location of the boundary. These are the roles of \texttt{Short.pointwise} and \texttt{Mixed.retained\_endpoint}, respectively. The polynomial is identified only after these two estimates are obtained.
\begin{proof}[Proof of Theorem~\ref{cor:manyfixed}]
Put $h=n^{-1/2}$ and $a=q-2=s-1+\delta$. We prove an $O(h^a)$
bound with constants uniform in $P$ and $A$. We work with the
standardized rows. The case $s=2$ follows from
Theorem~\ref{cor:two-fixed}, since the full gap implies every
projected gap. Take $s\ge3$ below. It suffices to work with large
$n$, since \eqref{eq:manycoefbound} bounds the coefficients uniformly
at fixed $p$.

\medskip\noindent
\textit{Step 1. Replace rows one at a time.}
Write $\widetilde Y_j=Y_j\ind_{\{|Y_j|\le h^{-1}\}}$.
The probability that any entry of the array changes is at most
$npMh^q=pMh^a$. Use two independent types of row increments in the
numerator and the vector of denominator squares,
\[
 U=(h\widetilde Y,h^2\widetilde Y^{\circ2}),\qquad
 V=(hZ,h^2\one),\qquad Z\sim N(0,R).
\]
Here $\one$ is the vector of ones. For sums $(x,v)$ of $n$ increments
test the event that $(x_j/\sqrt{v_j})_{j\le p}\in A$, using the
zero-denominator convention in \eqref{eq:stat}. Let $f_n(i)$ be its
probability for $i$ increments of type $U$ and $n-i$ of type $V$,
all independent. Then $f_n(0)=F_R(A)$ and $f_n(n)$ is the truncated
probability.

Write $\Delta f(i)=f(i+1)-f(i)$. Iterating the telescoping identity
for first differences gives
\begin{equation}\label{eq:fix-newton}
 f_n(n)=\sum_{r=0}^{s-1}\binom nr\Delta^r f_n(0)
   +\sum_{i=0}^{n-s}\binom{n-i-1}{s-1}\Delta^s f_n(i).
\end{equation}
We first approximate the initial differences by polynomials in $h$.
For the last sum it suffices to prove
\begin{equation}\label{eq:fix-mixed}
 \max_{0\le i\le n-s}|\Delta^s f_n(i)|\le C h^{3s}.
\end{equation}
Indeed, the weights in that sum add to $\binom ns$, and
$n^sh^{3s}=h^s\le h^a$.

\medskip\noindent
\textit{Step 2. Expand the initial differences using only the assumed moments.}
Fix $1\le r<s$ and condition on $r$ independent original rows
$x_1,\ldots,x_r$. Write $y_i$ for the coordinatewise truncation of $x_i$.
For arguments $z=((a_i,b_i))_{i\le r}$ with $a_i\in\R$, $b_i\in\R^p$,
put $d_0=1-\sum_i a_i^2$ and
\[
 H_A(z)=P\left\{\left(
 \frac{\sqrt{d_0}Z_j+\sum_i b_{ij}}
      {\sqrt{d_0+\sum_i b_{ij}^2}}
 \right)_{j\le p}\in A\right\}.
\]
Inserting $(h,hy_i)$ in a slot replaces a Gaussian row by the $i$th
truncated row. Leaving the slot zero keeps the Gaussian row. The
alternating sum over all subsets, averaged over $x_1,\ldots,x_r$,
is exactly $\Delta^r f_n(0)$. On $d_0>1/4$, $\max_{ij}|b_{ij}|<2$,
every derivative of $H_A$ of any prescribed order is bounded uniformly
in $A$ and $R$. Indeed, changing variables to integrate on $A$ gives
a Gaussian density with bounded translation and uniformly bounded
and invertible scales. Its derivatives have an integrable polynomial
times Gaussian envelope by the spectral bounds.

Use $D^{(i)}_v$ for the derivative in slot $i$ in direction $v$ and
$e_i v$ for the insertion of that direction in slot $i$. At an unused
slot, subtract the linear term $hD^{(i)}_{(0,x_i)}$ from the difference
operator. This leaves the expectation unchanged. In each term with
a subtracted derivative, its coefficient is independent of the
original centered row $x_i$. The use of $x_i$ here is essential since
$y_i$ can have nonzero mean. At $a_i=0$ the derivative in $a_i$
vanishes by evenness, also after differentiation in the other slots.
With $v_i=(1,y_i)$, Taylor's formula for the compensated difference is
\[
\begin{aligned}
 &F(z+h e_i v_i)-F(z)-hD^{(i)}_{(0,x_i)}F(z)\\
 &\quad=h^2\left\{\int_0^1(1-t)(D^{(i)}_{v_i})^2
               F(z+th e_i v_i)\,dt
          +D^{(i)}_{(0,(y_i-x_i)/h)}F(z)\right\}.
\end{aligned}
\]
This identity applies successively to the distinct slots. All
intermediate arguments lie in the stated region for $n\ge2r$.
The factor $h^{2r}$ combines with $\binom nr$ to give
$\prod_{j=0}^{r-1}(1-jh^2)/r!$.

Let $G_h(x)$ denote the resulting compensated expression including
this factor, so $E G_h=\binom nr\Delta^r f_n(0)$. Put
$W=\prod_{i\le r}(1\vee\|x_i\|_\infty)$. Each slot costs at most
$C(1\vee\|x_i\|_\infty)^2$, since
$|y_{ij}-x_{ij}|/h\le |x_{ij}|^2$. Hence $|G_h|\le C W^2$.
If $hW\le1$, all truncations are inactive and the second term inside
the braces vanishes. In this expression use the original $x_i$ and
replace $h$ by a variable $z'\in[0,h]$. Each additional derivative
in $z'$ costs at most $CW$, by the chain rule and the derivative
bounds for $H_A$. Define $c_k(x)$ by taking the Taylor coefficients
at zero in this untruncated expression for every $x$. They are
measurable and independent of $n$. We have
\[
 |c_k(x)|\le C W^{2+k}\quad(0\le k<s),\qquad
 \left|G_h(x)-\sum_{k<s}h^kc_k(x)\right|
       \le C W^2(hW)^s\quad(hW\le1).
\]
On $hW>1$, use $|G_h|\le CW^2$ and bound each $(hW)^k$ by
$(hW)^a$ for $k<s$. On $hW\le1$, $(hW)^s\le(hW)^a$.
Thus on both regions the error is at most $Ch^a W^q$.
Independence across rows gives $EW^q\le(1+pM)^r$.
Summing over $r$ and adding the Gaussian term, we obtain
\begin{equation}\label{eq:fix-initial}
 \left|\sum_{r<s}\binom nr\Delta^r f_n(0)-B_{P,A}(h)\right|
 \le C h^a
\end{equation}
for a polynomial $B_{P,A}$ of degree at most $s-1$ whose coefficients
are independent of $n$.

\medskip\noindent
\textit{Step 3. Smooth the denominator and isolate the switched rows.}
Choose $d$ as in the definition of $\Gamma_{t,A}$ above, with a
smooth interpolation on $[1/4,1/2]$. In particular
$\inf d>0$ and $\sup |d^{(k)}|/d<\infty$ for $1\le k\le3s$.
Replace $\sqrt{v_j}$ in the test by $d(v_j)$. This changes each
hybrid probability by $O(e^{-c n})$. To see this, choose a fixed
$L$ so large that $E[Y_j^2\ind_{\{\|Y\|_\infty\le L\}}]\ge3/4$
for every $j$, by H\"older's inequality and the moment bound.
For $\sqrt n\ge L$ the denominator square dominates the average of
these bounded contributions and the deterministic contributions
from Gaussian rows. Hoeffding's inequality and a union bound prove
the claim.

Fix $i\le n-s$. Keep $i$ data rows and $n-i-s$ Gaussian rows in
common in all terms of $\Delta^s f_n(i)$. Let $K_i(u,v)$ be the
probability of the modified test after adding shifts $(u,v)$ to
the sums from these common rows. With $Q$ the signed measure
$\mathcal L(U)-\mathcal L(V)$, the difference is, up to $O(e^{-cn})$,
\[
 \int K_i(z_1+\cdots+z_s)\,dQ(z_1)\cdots dQ(z_s).
\]
We shall construct a smooth approximation $K_i^*$ satisfying
\begin{equation}\label{eq:fix-kernel}
 \sup_{\|z\|_\infty\le s}|K_i(z)-K_i^*(z)|\le C h^{3s},
 \qquad \max_{k\le3s}\|D^k K_i^*\|_\infty\le C.
\end{equation}
All restrictions used to construct it concern only the common rows.

\medskip\noindent
\textit{Step 4. Uniform smoothing for the common rows.}
When $n-i-s\ge n/4$, use the remaining Gaussian numerator, whose
covariance lies between $(\kappa/4)I$ and $KI$. Otherwise $i\ge n/2$
for large $n$. Label each of the first $i$ rows according as
$\|Y\|_\infty\le L$ or not, increasing $L$ so that the second
probability is less than $1/16$. The probability of at least $n/8$
second labels is $O(e^{-cn})$. Conditional on the labels outside
this exceptional event, choose the first $m=\lceil n/8\rceil$
bounded rows. They are independent with common law
$\mathcal L(Y\mid\|Y\|_\infty\le L)$ and independent of the remaining
rows given the labels.

Here are the density estimates for this second case. For a row from
the bounded law let $B$ be the centered vector formed from
$(Y,Y^{\circ2})$. Its characteristic function has modulus bounded
away from one for $\|\xi\|\ge b_{\rm C}$, since conditioning changes
the uncentered characteristic function by at most
$2P(\|Y\|_\infty>L)$ and centering preserves its modulus. Enlarge
$L$ once more if needed. Testing at $b_{\rm C}$ in each direction
and using $1-\cos t\le t^2/2$ on two independent copies bounds the
covariance below. The inequality
$1-\cos(kt)\le k^2(1-\cos t)$ for integers $k$ extends the gap to any
fixed annulus away from zero. These estimates persist uniformly
under sufficiently small exponential tilts by boundedness of $B$.

Let $N$ be an independent standard Gaussian vector in $\R^{2p}$ and
$\sigma=n^{-(6s+4)}$. The density $g$ of
$h\sum_{l=1}^m B_l+\sigma N$ satisfies
\begin{equation}\label{eq:fix-dens}
 |D^k g(x,y)|\le C e^{-c(\|x\|+\|y\|)},\qquad 0\le k\le3s .
\end{equation}
Indeed, under a fixed bounded tilt $\theta$ of this sum each row
has tilt $h\theta$. On $\|\xi\|\le c_0/h$ the characteristic modulus
is bounded by $\exp(-c\|\xi\|^2)$, by the covariance bound and the
bounded third moments. Outside this ball it is at most
$\exp(-cn-\sigma^2\|\xi\|^2/2)$ by the gap. Both bounds are integrable
against $1+\|\xi\|^{3s}$ with uniform integrals. Fourier inversion
bounds the tilted density and its derivatives. The tilt normalizer
is bounded since $B$ is centered and bounded and $mh^2\le1$.
Undoing the tilt in each signed coordinate direction proves
\eqref{eq:fix-dens}.

Absorb the bounded block's deterministic means into the remaining
offset $(b,c')$. Its random contribution in the two sets of
coordinates is $(x,hy)$. In the Gaussian case use the Gaussian
density in $x$ alone, omitting $y$. Given the offset, integrate
the shifted test after the change of variables
\[
 x_j=d(c'_j+v_j+hy_j)t_j-b_j-u_j,\qquad t\in A .
\]
This fixes the integration domain. Each shift derivative acting on
$x_j$ costs at most $C(1+|x_j|+\|b\|+\|u\|)$ by the relative
derivative bounds for $d$. Each derivative of the Jacobian is bounded
by a constant times that Jacobian. On bounded sets of shifts, the
chain rule, \eqref{eq:fix-dens} and a change back to $x$ therefore
bound the integrated derivatives through order $3s$ by
$C(1+\|b\|)^{3s}$. The same integrable bounds on a neighborhood of
each shift justify differentiation under the integral. A smooth
cutoff equal to one on $\|z\|_\infty\le s$ extends this estimate
to all shifts.

The numerator offset $b$ has bounded moments of every fixed order
after averaging over the labels and remaining rows on the retained
event. It is the conditional expectation of the common numerator
given the labels and all unselected rows. The common numerator has
bounded moments of every fixed order. Its truncated summands are
bounded by one coordinatewise, their total variance is bounded,
and their total mean is $O(nh^q)$ by centering. Bernstein's inequality
and Gaussian moments give the assertion, followed by Jensen's
inequality. In particular the contribution of $\|b\|>n$ to the
probability is $O(n^{-6s})$. This argument requires no additional
moment of the original law.

It remains to remove the smoothing noise in the bounded-block case.
Restrict to $\|b\|\le n$, $\|N\|\le n^{3s}$ and $\|x\|\le n$ for the
smoothed numerator of the block. The excluded probabilities are
$O(h^{3s})$ by the preceding estimates. Both shifts induced by the
noise are bounded in norm by $\epsilon=\sigma n^{3s}$. The relative
derivative bound for $d$ implies that the ratio of the two denominators
in each coordinate differs from one by at most $C\epsilon$.
If a coordinate crosses a finite endpoint $t_j$ of its interval,
then
\[
 \left|x_j+b_j+u_j-d(c'_j+v_j+hy_j)t_j\right|\le C n\epsilon .
\]
Indeed the endpoint is between the two ratios, and multiplying by
the smoothed denominator gives the stated bound even for large
$|t_j|$. For each fixed $y$ this confines $x_j$ to an interval of
length at most $2Cn\epsilon$. Integrating \eqref{eq:fix-dens} and
summing over at most $2p$ endpoints costs $O(n\epsilon)=O(h^{3s})$.
The argument includes strict and weak inequalities. Averaging the
smooth kernels over the common rows now proves \eqref{eq:fix-kernel}.

\medskip\noindent
\textit{Step 5. Gain three powers of $h$ per switch.}
Write $\mathcal D F(z)=E\{F(z+U)-F(z+V)\}$ and let $\|F\|_{C^k}$
denote the maximum of the uniform derivative bounds through order
$k$, including the function. For $0\le k\le3s-3$,
\[
 \|\mathcal D F\|_{C^k}\le C h^3\|F\|_{C^{k+3}}.
\]
To verify it, apply Taylor's formula to each derivative through
order $k$. For the data increment, the terms through degree two
in $h$ are the constant, the linear numerator term, the quadratic
numerator term and the linear scatter term. The remaining terms
are bounded by $C\|F\|_{C^{k+3}}h^3\|\widetilde Y\|^3$ since
$h\|\widetilde Y\|_\infty\le1$. For the reference row the expected
remainder is bounded by $C h^3\|F\|_{C^{k+3}}$ by Gaussian moments.
Before truncation the displayed degrees match by centering,
$EYY^\top=R$ and $EY_j^2=1$. The truncation changes the mean by
$O(h^2)$ and each second moment by $O(h)$ using third moments on
$\{\|Y\|_\infty>h^{-1}\}$. After multiplication by $h$ and $h^2$
these errors are $O(h^3)$ as well.

Each $U$ has sup norm at most one. A Gaussian increment $V$ exceeds
one in sup norm with exponentially small probability. Thus
\eqref{eq:fix-kernel} permits replacing $K_i$ by $K_i^*$ in each of
the $2^s$ terms at cost $O(h^{3s})$. Iteration gives
$|\mathcal D^s K_i^*(0)|\le C h^{3s}$, proving \eqref{eq:fix-mixed}.

\medskip\noindent
\textit{Step 6. Identify the polynomial.}
Combining \eqref{eq:fix-newton}--\eqref{eq:fix-initial} with the
truncation cost gives
$|P(T_n\in A)-B_{P,A}(h)|\le C h^a$.
It remains to identify the coefficients simultaneously. Hold $P,A$
and $n$ fixed and apply this bound and \eqref{eq:manyhd} at sample
sizes $nt^2$ for integers $t\to\infty$. The full gap supplies every
rank required in \eqref{eq:manyhd}. Consequently
\[
 t^{s-1}\{B_{P,A}(h/t)-\Psi_{s,nt^2}(P;A)\}
      =O_{n,p}\big(t^{-\delta}(1+\log t)^{q+1}\big)\longrightarrow0 .
\]
The left side is a polynomial in $t$ with nonnegative integer powers.
It must vanish identically. Taking $t=1$ identifies the two
approximations. The logarithm occurs only in this uniqueness
argument. The uniform estimate for $B_{P,A}$ proves \eqref{eq:many}.
\end{proof}

\subsection{Proofs of the sharpness results at higher orders}
\subsubsection{A moment-matched pair for the fixed-dimensional lower bound}\label{proof:allsharp}
\indent The construction below uses the separation of two moment-matched laws in Lemma~\ref{proof:mommatch}. Its purpose is to bound the error of the same polynomial for two laws. No choice of the sign of the polynomial remainder is needed.
\begin{proof}[Proof of Proposition~\ref{prop:allsharp}]
Put $I=\{0\}\cup[1,\infty)$ and apply Lemma~\ref{proof:mommatch} with $m=s$ to the function $\ind_{\{t>0\}}$. A polynomial in $t^2$ equal to one on $[1,\infty)$ must equal one at zero as well. Thus there are two finitely supported probability laws $H_+,H_-$ on $I$ matching all even moments through degree $2s$ but with different masses at zero. This is the separation used in the formal proof.

\sechead{A single shift}
Write $\alpha=2\Phi(2)-1$ and set
\[
 g(t)=\Phi(2\sqrt{1+t^2}-t)+\Phi(2\sqrt{1+t^2}+t)-1.
\]
Then $g(0)=\alpha<1$ and $g(t)\to1$ as $|t|\to\infty$. In particular
$\int g(Ku)\,dH_\nu(u)\to1-(1-\alpha)H_\nu(\{0\})$
as $K\to\infty$. Fix $K$ large enough that the two integrals differ by some $d>0$. For $\nu\in\{+,-\}$ draw independent $Z\sim N(0,1)$, a fair sign $\xi$, $U\sim H_\nu$ and $J\sim\mathrm{Bernoulli}(\pi_n)$ with $\pi_n=n^{-q/2}/2$. Use the standardized scalar law
\[
 X=Z+K\sqrt n\,J\xi U,\qquad
 \sigma_n^2=1+K^2n\pi_n\E U^2,\qquad Y=X/\sigma_n.
\]
The two scales agree. The laws are symmetric Gaussian mixtures, and $\pi_n n^{q/2}=1/2$ gives a uniform $q$th absolute moment bound. Expanding powers of $X$ gives equality of moments through $s+1$ by the sign symmetry and $s+1\le2s$.

\sechead{Uniformity of the gap}
The scales lie in a fixed compact subinterval of $(0,\infty)$. Conditional on $J=0$ the characteristic modulus of $(Y,Y^2-1)$ at $(u,v)$ is
\[
 (1+4v^2/\sigma_n^4)^{-1/4}
 \exp\!\left[-\frac{u^2}{2\sigma_n^2(1+4v^2/\sigma_n^4)}\right].
\]
This is at most $\exp[-c\min(1,u^2+v^2)]$ uniformly in $n$. The unshifted component has mass at least $1/2$, so the same bound holds for the mixture after decreasing $c$. Multiplication over independent coordinates gives a projected gap since $\sum_j\min(1,u_j^2+v_j^2)\ge\min(1,\sum_j(u_j^2+v_j^2))$.

\sechead{From the scalar probability to the cube}
Write $u_\nu$ for the scalar acceptance probability on $[-2,2]$. With no mark the two probabilities coincide. Given exactly one mark we can put it in the first row. Conditioning on $\xi,U$ and using invariance to the factor $\sigma_n$ gives the weak limit
\[
 \frac{n^{-1/2}\sum_i Z_i+K\xi U}
 {(n^{-1}\sum_i Z_i^2+2K\xi U Z_1/\sqrt n+K^2U^2)^{1/2}}
 \ \Longrightarrow\ \frac{Z+K\xi U}{\sqrt{1+K^2 U^2}} .
\]
The limit puts no mass at either endpoint. The conditional acceptance probabilities therefore tend to the two integrals above. Since $n\pi_n\to0$, at least two marks cost $O((n\pi_n)^2)$ and
$|u_+-u_-|=(d+o(1))n\pi_n$.
For each fixed $p$, use independent copies of the \emph{same} scalar law in every column. Both $u_\nu\to\alpha$, so the cube probabilities differ by
\[
 |u_+^p-u_-^p|=(p\alpha^{p-1}d+o(1))n\pi_n .
\]
Independence gives equality of all joint moments through $s+1$, hence equality of the two retained expansions by Theorem~\ref{thm:many}. At least one error is half the separation or larger. This proves \eqref{eq:allsharp} and its fixed-dimensional extension.
\end{proof}

\subsubsection{Growing-dimensional lower bounds at every order}\label{proof:manylower}
\begin{proof}[Proof of Proposition~\ref{thm:front-sharp}]
\emph{The first omitted coefficient.}
Take the standardized beta marginal in Proposition~\ref{low:skew}. It is bounded and its product laws satisfy \eqref{eq:jointC} uniformly, as verified in Proposition~\ref{low:allskew}. Write $r_x=\bar\Phi(x)$, $\gamma=\E Y^3=2/7$, and let $a_j(x)$ be the scalar coefficient of $h^j$ on the upper tail $(x,\infty)$. For each fixed $j\ge1$,
\begin{equation}\label{eq:skewscalarall}
 \frac{a_j(x)}{r_x x^{3j}}\longrightarrow
 \frac{(-\gamma/3)^j}{j!}\qquad(x\to\infty).
\end{equation}
To see this from \eqref{nb:symbol}, the scalar test is $\bar\Phi(x\sqrt{1+v}-u)$. On dividing by $r_x$, a derivative $\partial_u^l\partial_v^b$ at zero has leading term $(-1/2)^b x^{l+2b}$ and remainder $O_{l,b}(x^{l+2b-2})$ for $l+b>0$. Indeed the term with $l+b$ derivatives of the Gaussian tail uses only first derivatives of its argument. Mills' ratio and the leading Hermite monomial give the displayed term. Each higher derivative of $\sqrt{1+v}$ combines two or more scale derivatives and lowers the degree by at least two. The only product of cumulant operators of order $j$ with total derivative weight $3j$ is $C_3^j/j!$. In one dimension $C_3(z,\lambda)=\gamma z^3/6+\gamma z\lambda$, so its leading multiplier is $\gamma(1/6-1/2)=-\gamma/3$. This proves \eqref{eq:skewscalarall}.

Fix $\lambda>0$ and choose $x=x_p$ so that $p r_x=\lambda$. Coefficients on $A_x$ are the coefficients of the product of the scalar cdf expansions. For each finite $p$ this follows by independence and uniqueness of the fixed-dimensional coefficients in Theorem~\ref{cor:manyfixed} applied one order further; the beta law has moments of every order. This is an algebraic identity for each $p$, so taking a limit in these coefficients incurs no fixed-dimensional remainder. In particular $x^{-3j}\mathcal E_j(P;A_x)$ is $[z^j]$ of
\[
 \left(1-\frac{\lambda}{p}
   \left[1+\sum_{i=1}^{s}\frac{a_i(x)}{r_x x^{3i}} z^i\right]\right)^p,
 \qquad 0\le j\le s .
\]
By \eqref{eq:skewscalarall} this polynomial converges on compact complex disks to
$\exp\{-\lambda\sum_{i=0}^s(-\gamma z/3)^i/i!\}$. Its coefficients through degree $s$ coincide with those of
\[
 f_\lambda(z)=\exp\{-\lambda e^{-\gamma z/3}\}.
\]
Cauchy's formula therefore gives $x^{-3j}\mathcal E_j(P;A_x)\to[z^j]f_\lambda$. Choose $\lambda=\lambda_s$ sufficiently small that $[z^s]f_\lambda\ne0$; as $\lambda\downarrow0$ this coefficient is $-\lambda(-\gamma/3)^s/s!+O_s(\lambda^2)$. 
The beta law has bounded support, so we may apply
Theorem~\ref{thm:many} at order $s+1$ with $q=s+3$.
Let $E_{s,n}=P(T_n\in A_x)-\Psi_{s,n}(P;A_x)$ and $B_s(p)=\mathcal E_s(P;A_x)/\ell^{3s/2}$. Since $D_{s+1}=O_s(\log(en))$ and $s\ge2$, the bound
\eqref{eq:manyhd} gives
\[
 \frac{\Delta_{s+1}(P)}{w^s}
 \le C_s\left(w+
    \frac{\ell^{(3-2s)/2}}{\sqrt n}\,D_{s+1}^{s+4}\right)=o(1)
 \qquad (1\ll\ell\ll n^{1/3}).
\]
Subtracting the first $s$ terms therefore yields
\[
 P(T_n\in A_x)-\Psi_{s,n}(P;A_x)
   =h^s\mathcal E_s(P;A_x)+o(w^s).
\]
Now $x^2\sim2\log p$ and $w=o(1)$, so the limiting constant in (i) is $2^{3s/2}|[z^s]f_{\lambda_s}(z)|>0$.

\sechead{A critical subsequence}
The same remainder bound also supplies the critical sequence without requiring a limiting formula for every critical scale. Indeed, for $p\bar\Phi(x)=\lambda_s$ it gives
\[
 \left|E_{s,n}/w^s-B_s(p)\right|
 \le C_s\{w+\ell^{(3-2s)/2}n^{-1/2}\log^{s+4}(en)\}.
\]
Here $B_s(p)\to B_*=2^{3s/2}[z^s]f_{\lambda_s}(z)\ne0$. Take $p_t=2^t$ and $n_t=(kt)^3$ for a fixed positive integer $k$. Then $\log p_t/n_t^{1/3}=(\log2)/k$ and $w\to W_k=((\log2)/k)^{3/2}$. The second term in braces vanishes. Choose $k$ so large that $C_s W_k<|B_*|/4$. Eventually $|E_{s,n_t}|/w^s$ lies between $|B_*|/4$ and $3|B_*|$. As $W_k>0$, the absolute errors lie in a compact subinterval of $(0,\infty)$ for large $t$. A convergent subsequence gives the asserted positive limit with strictly increasing sample sizes. This is the compactness argument in \texttt{BetaCritical.actual}.

\emph{The fractional-moment term.}
Now set $p r_x=1$, $a=\sqrt{n-1}/x$, $\pi=\tfrac12 a^{-q}$, $\theta=n\pi\asymp b_q=o(1)$. Define $g(u)=e^{-u^2/2}\cosh u$ and $m=s$. There are probability laws $H_+,H_-$ of finite support in $[1,2]$ with identical moments of orders $0,2,\ldots,2m$ and
$d_g=|\int g\,dH_+-\int g\,dH_-|>0$. Lemma~\ref{proof:mommatch} applies because $g$ is even and analytic, $g(0)=1$, and $g(u)\to0$ at infinity, so on $[1,2]$ it cannot equal a polynomial of degree at most $m$ in $u^2$.

Under law $\nu$ draw independent $Z\sim N(0,1)$, a fair sign $S$, $U\sim H_\nu$, and $I\sim\operatorname{Bernoulli}(\pi)$. Take all entries to be independent copies of $Y=X/\sigma$ with
\[
 X=Z+aISU,\qquad \sigma^2=1+\pi a^2 E U^2 .
\]
The common variance tends to one. The standardized laws are smooth and symmetric, have uniformly bounded $q$th absolute moments because $\pi a^q=1/2$, and have matching moments through degree $s+1$. Independence gives the same matching for all joint moments. Conditional on $I=0$ the frequency pair $(Y,Y^2-1)$ has Gaussian modulus as displayed in Section~\ref{proof:allsharp}. Uniformly for $\sigma$ near one this modulus is at most $e^{-c\min(1,t^2+v^2)}$. By the triangle inequality the mixture satisfies the same bound with a smaller $c>0$, since $1-\pi\ge1/2$. Multiplication across coordinates and $\sum_i\min(1,u_i)\ge\min(1,\sum_i u_i)$ verify \eqref{eq:jointC} in every dimension.

\sechead{The Gaussian comparison after deleting rows}
For $m_0$ Gaussian observations the self-normalized root has the law of $\sqrt{m_0}$ times the first coordinate of a uniform point on the unit sphere, by rotation. For $m_0\ge4$ its density on $|t|<\sqrt{m_0}$ is
\[
 \frac{\Gamma(m_0/2)}{\sqrt{\pi m_0}\,\Gamma((m_0-1)/2)}
 \left(1-\frac{t^2}{m_0}\right)^{(m_0-3)/2}.
\]
Normalization follows by the beta integral. By Stirling's formula the prefactor tends to $(2\pi)^{-1/2}$. The density divided by $\phi(t)$ is bounded by an absolute constant, since $\log(1-u)\le-u$ gives exponent at most $3t^2/(2m_0)$ in the ratio. Uniformly for $m_0\ge n/2$ and $0\le t\le 2x$ the ratio is $1+o(1)$, by expanding the logarithm and using $x^4/n=o(1)$. The contribution beyond $2x$ is $O(\bar\Phi(2x))=o(r_x)$. This gives relative tail equivalence at $x+O(1/x)$ and an upper bound by a constant times the Gaussian tail at every nonnegative threshold.

Let $r_\nu=P(T_{n1}>x)$ and let $N$ count marked observations in that column. With no mark the two experiments coincide and their Gaussian self-normalized tail is $r_x(1+o(1))$ by the Gaussian direction calculation below. Conditional on exactly one mark, let $J=Z_1+aSU$ be the marked value, let $Q$ be the sum of squares of the other $n-1$ Gaussian observations, and $T_G$ their self-normalized sum. Then $T_G$ is independent of $(Q,J)$ by Gaussian radial independence, and the event is
\[
 T_G>t=x\sqrt{1+J^2/Q}-J/\sqrt Q .
\]
Uniformly on $|Q/n-1|\le2n^{-1/8}$, $|Z_1|\le n^{1/4}$ and $U\in[1,2]$, one has $x(t-x)=U^2/2-SU+o(1)$. The exceptional probability is $O(e^{-c\sqrt n})=o(r_x)$ by Gaussian and chi-square concentration. Mills' ratio gives $\bar\Phi(t)/r_x\to e^{SU-U^2/2}$ uniformly on this event, and the Gaussian direction calculation gives $P(T_G>t)=\bar\Phi(t)(1+o(1))$ uniformly at these thresholds. The scalar tail given a single mark is therefore $r_x(\int g\,dH_\nu+o(1))$.

For $2\le k\le x^2/2$ marks, deleting the $k$ marked values from a sample crossing $x$ leaves a Gaussian self-normalized sum at least $\sqrt{x^2-k}$. This is Lemma~\ref{proof:delete} applied conditionally on the marked rows. The conditional tail is at most $Ce^{2k}r_x$ by the Gaussian density bound for the $n-k$ remaining rows and Mills' ratio. For $k>x^2/2$ the same bound follows from $1\le Ce^{2k}r_x$. Summing the binomial probabilities shows that all samples with two or more marks together contribute $O(\theta^2 r_x)$. The no-mark contribution cancels exactly in the difference, even if its Gaussian approximation error exceeds $b_q r_x$. Since $P(N=1)\sim\theta$, it follows that
\[
  r_\nu/r_x\to1,\qquad |r_+-r_-|/r_x=(d_g+o(1))\theta .
\]
The two maximum probabilities are $(1-r_\nu)^p$. The mean-value theorem and $p r_x=1$ give their absolute separation $(e^{-1}d_g+o(1))\theta$. Both population expansions agree exactly through $h^{s-1}$, so at least one approximation error is at least half this separation. This proves (ii). Taking a class with the common bounds of the beta example and both mixture sequences proves the final assertion using $\max(w^s,b_q)\ge(w^s+b_q)/2$.
\end{proof}

\subsection{Empirical coverage at the moment endpoints}\label{emp:proof}
Theorem~\ref{emp:oneordinary} follows from a third-moment comparison for linearized faces. Theorems~\ref{emp:onedouble} and~\ref{emp:twoordinary} use a signed fourth-moment expansion for a linear sum and the finite frequency band inherited by the empirical parent. Theorem~\ref{emp:prepivot} also uses the fourth-order expansion of the fitted cube rank. We first give the common estimates for moving faces and then apply them to the four actual acceptance events. Write $e$ for the signed coverage error of the procedure under discussion. All lifted vectors have fixed dimension. For a scatter matrix $S$ with positive diagonal write $R(S)=\diag(S)^{-1/2}S\diag(S)^{-1/2}$, $G_S(t)=P(\|Z\|_\infty\le t)$ for $Z\sim N(0,R(S))$, and $t_b(S)=\inf\{t:G_S(t)\ge b\}$. On a zero diagonal use $R(S)=I$.
\paragraph{Notation and a reduction.}
Write $h=n^{-1/2}$, and for a centered generating law $Q$ with covariance $S$ in a fixed compact positive definite set put
\[
 L_r(Q)=n h^r(1+\E_Q\|X\|^r),\qquad
 U=\sum_i h X_i,\quad V_j=\sum_i (h X_i)^{\otimes j},\quad 2\le j\le d.
\]
In particular $V_2$ is the raw sample scatter. Tensors in these formulas have one entry per distinct monomial, with the natural symmetric tensor interpretation. We use $s=3,4,6$ for the three target error orders and $d$ from the relevant $(C_d)$. All expansions below have error $O(L_s(Q))$. This distinction matters when $Q$ is the centered empirical law: its $s$th moment need not be bounded on an event with exceptional probability $O(h^{s-2})$. For $2\le r\le s$, interpolation and bounded $L_2$ give $L_r\le C L_s^{(r-2)/(s-2)}$, and $h^{s-2}\le L_s$.

Apply Lemma~\ref{proof:centertrunc} in the standardized coordinates with $u=\sqrt n$ and $q=s$. The cost in coverage is $O(L_s)$, the new law is centered, and its $s$th moment is bounded by $C(1+\E\|X\|^s)$ by the construction. The change in each tensor of order $j<s$ is $O(n^{(j-s)/2})$ under the population moment bound. At $s=4$ the change in $hB(P,a)$ is therefore $O(n^{-1})$. Subsequent empirical centerings increase the support bound by at most a fixed factor at each level.

\begin{lemma}[A bounded component and its inheritance under resampling]\label{proof:component}
The supported population law has a component of probability at least $\alpha>0$, supported on $\|X\|\le K$ for fixed $K$, on which the covariance of $J_d$ has smallest eigenvalue at least $c>0$ and the characteristic modulus of $J_d$ has a uniform gap away from zero frequency. After empirical centering the same conclusion holds on any prescribed polynomial frequency band, with a fixed reduction in the band when needed, except on $\{\|\bar X\|>1\}$ and an event of exponentially small probability. This assertion can be iterated once for the outer empirical parent that meets these bounds.
\end{lemma}
\begin{proof}
Choose $K$ so large that conditioning the original law on that ball changes its characteristic function by less than a fixed fraction of the gap at frequencies $\|t\|\ge b$. Lower covariance bounds follow by testing the modulus at $b$ in each direction and using $1-\cos x\le x^2/2$ on the difference of two copies. The gap on $b_0\le\|t\|\le b$ follows by taking bounded integer multiples of $t$ and applying $1-\cos(kx)\le k^2(1-\cos x)$ to the difference. The centered truncation just constructed retains this bounded component.

A generating law with these component properties up to frequencies $n^A$ will be called regular on that frequency range. The exponent $A$ can be chosen arbitrarily large but fixed at the population, and decreased by a fixed amount at successive stages. The centered empirical law inherits such a bounded component except with exponentially small probability or when $\|\bar X\|>1$. To see this, label observations from the component in a mixture representation. Their number exceeds $\alpha n/2$ except with exponentially small probability. Conditional on their number, bounded-moment concentration and a polynomial frequency grid with Hoeffding's inequality give the lower covariance bound and the finite-band gap for their empirical law. The bound on their support gives Lipschitz interpolation between grid points. Translating $X$ by $-\bar X$ acts on $J_d$ by an invertible triangular linear map plus a translation; its norm and inverse norm are bounded on $\|\bar X\|\le1$. This argument can be applied within an outer empirical draw. The latent labels serve only to exhibit a component, which suffices for the resulting bounds on the empirical law.

\end{proof}

\paragraph{Uniform smoothing at a moving face.}
We record precisely how this component is used. Work with events in $(U,V_2,\ldots,V_d)$ whose one-sided inequalities are $U_j\le b_j$ or whose two-sided inequalities are $|U_j|\le b_j$. A threshold $b_j$ is a smooth function of the marks and of $hU$, with bounded derivatives to every fixed order on the working domain. For two-sided thresholds its range is in a compact subinterval of $(0,\infty)$. The actual thresholds used below have these properties after smooth extension off the event that the scatter and covariance are regular and that the small weighted marks are in a fixed neighborhood of zero. Such extensions can be made with smooth cutoffs supported in slightly larger regular neighborhoods; in the symmetric case take cutoffs invariant under sign reversal. All constants are uniform on an enlarged interval of central levels.

\begin{lemma}[Smoothing a moving face in fixed dimension]\label{proof:movesmooth}
Suppose at least $cn$ independent summands come from the bounded regular component, with the others frozen. Up to an error $O(n^{-H})$ for any prescribed fixed $H$, the probability of any such event, as a function of additive shifts in all its coordinates, is a smooth function with bounded derivatives of every prescribed fixed order. The approximation and derivative bounds are uniform in the shifts, the number of component rows, and the frozen values. The same holds if the $cn$ summands instead have a nonsingular Gaussian numerator and deterministic scatter. Moving the faces by a common width $z\ge0$ costs at most $Cz+O(n^{-H})$ in probability, uniformly also conditionally on the frozen values.

\end{lemma}
\begin{proof}
\sechead{Uniform derivatives of the fitted face after conditioning}
We give a direct Fourier proof of the shift-derivative assertion in
Lemma~\ref{proof:movesmooth}.  This is the assertion used when successive
row differences act on an event indicator.  Write $d$ for the dimension
of the bounded lift, $h=n^{-1/2}$, and fix a required derivative order
$r$ and error exponent $H$.  Conditional on the labels and the frozen
observations, center each of the remaining bounded rows.  All resulting
deterministic means can be included in the additive shifts.  In the
normalized lift coordinates the random part is
$S=n^{-1/2}\sum_i Z_i$.  Add an independent $N(0,\sigma^2 I_d)$,
where $\sigma=n^{-a_0}$ and $a_0>2H+2$.
Let $g$ denote the density of the smoothed sum.  For every fixed
integer $K>d+1$ we claim that
\begin{equation}\label{fit:decay-derivative}
 \sup_{z\in\mathbb R^d}(1+\|z\|)^K
          |\partial^\nu g(z)|\le C_{K,r},\qquad |\nu|\le r .
\end{equation}
The constants are uniform over the regular lifted components and
permitted omissions of finitely many rows.

Indeed, split the bounded regular rows into $K+1$ disjoint groups of
sizes proportional to $n$.  For iid bounded-component rows, arbitrary
groups of these sizes work.   Include independent noise of covariance
$\sigma^2 I_d/(K+1)$ in each group.  For its characteristic function
$\phi_j$, all derivatives through order $K$ are bounded uniformly:
each coordinate of the centered normalized bounded sum has Gaussian
tails by Hoeffding's inequality, so its fixed-order moments and those
after adding the Gaussian noise are bounded.  There are constants
$c,c_0>0$ and $L=n^{A+1/2}$ such that
\[
 |\phi_j(t)|\le e^{-\sigma^2\|t\|^2/(2(K+1))}
 \begin{cases}
 e^{-c\|t\|^2},&\|t\|\le c_0\sqrt n,\\
 e^{-cn},&c_0\sqrt n<\|t\|\le L,\\
 1,&\|t\|>L .
 \end{cases}
\]
For the first line use the uniform bounded third moments of the
individual rows and the group's lower covariance bound.  On the second
range use the bounded component's finite-band gap.  Choose $A+1/2>a_0$.
The integral of this bound times $(1+\|t\|)^r$ is uniformly bounded:
the middle term is at most $C e^{-cn}\sigma^{-d-r}$ and the last term
at most $C\sigma^{-d-r}e^{-c(\sigma L)^2}$.
When differentiating $(it)^\nu\prod_j\phi_j(t)$ at most $K$ times,
at least one characteristic-function factor stays undifferentiated in
each Leibniz term.  This factor supplies the integrable bound just
proved; all differentiated factors are bounded.  Fourier inversion
and integration by parts (or first inserting a smooth expanding
frequency cutoff) now give uniform bounds for
$z^\alpha\partial^\nu g(z)$, $|\alpha|\le K$, proving
\eqref{fit:decay-derivative}.

Here is the resulting differentiation argument for an actual fitted
decision. Write $z=(z_1,z')$ for the numerator and remaining normalized
coordinates, $s=(s_1,s')$ for their physical shifts, $u=s_1+z_1$, and
$m=s'+D_h z'$ for the marks, where the diagonal entries of $D_h$ are
$h^{j-1}$ on degree-$j$ marks.  By inclusion--exclusion a two-sided
decision is a sum of at most $2^p$ one-sided orthant decisions with
thresholds $b_j(m,hu)$ or $-b_j(m,hu)$. This uses positivity of
each two-sided half-width; boundaries after smoothing have probability
zero by the following change of variables. For each such choice write
$y=u-b(m,hu)$.  The inverse $u=U(y,m)$ exists globally because
$h\|D_2b\|<1/2$ for all sufficiently large $n$ on the uniformly smooth
extension.  It satisfies $\|U(y,m)-y\|\le \|b\|_\infty$.
All positive-order derivatives of $U$ of any prescribed fixed order
are bounded, by differentiating the identity
$U=y+b(m,hU)$ and using $\|(I-hD_2 b)^{-1}\|\le2$.
The uniform higher derivatives of $U$ can also be obtained in physical coordinates. Extend the smooth fit by a cutoff in the numerator feedback and nuisance coordinates, equal to one on the compact regular set. For two-sided decisions extend the deviation from a positive constant, absorbing that constant into the threshold shift. Include the level and the finite-dimensional fit parameters of the regular family among the nuisance coordinates. It then suffices to consider one fixed smooth, compactly supported map $g(v,m)=(b(m,v),0)$. Choose $\delta>0$ with $\delta(\|g\|_\infty+\operatorname{Lip}(g))<1/2$. The map
\[
  (x,s)\longmapsto (x-\delta\sin(s)g(x),s)
\]
is the identity plus a contraction. It is a global smooth diffeomorphism by the contraction mapping theorem and the inverse function theorem. Write $x=z+\delta\sin(s)W(z,s)$ for its inverse in the physical variable, where $W(z,s)=g(x)$. This correction vanishes for $\|z\|>R+\delta\|g\|_\infty$ if $g$ vanishes for $\|x\|>R$. Every derivative of $W$ of prescribed order is therefore bounded uniformly for $z$ arbitrary and $|s|\le\pi/2$. Set $s=\arcsin(h/\delta)$ and $z=(hy,m)$. Its numerator component is precisely the correction in $U(y,m)=y+W_1((hy,m),s)$. Differentiation in $(y,m)$ introduces only the linear map $\operatorname{diag}(hI,I)$, with bounded norm for $|h|\le\min(1,\delta)$. The determinant of the numerator Jacobian has the corresponding derivative bounds because the determinant is a fixed finite-dimensional polynomial and its sign cannot change within the connected parameter domain. This establishes uniformity down to $h=0$.

The determinant $J=|\det D_yU|$ and all its required derivatives are
therefore bounded too.  The smoothed probability equals
\[
 \int_{\mathbb R^{d-p}}\int_{(-\infty,0]^p}
 g\big(U(y,s'+D_hz')-s_1,z'\big) J(y,s'+D_hz')\,dy\,dz' .
\]
Every derivative of order at most $r$ in $(s_1,s')$ is bounded by the
integral of a constant times
$(1+\|(y-s_1,z')\|)^{-K}$ by \eqref{fit:decay-derivative},
the bounded displacement, and the chain rule.  This majorant has an
integral uniform in $s$ and dominates in a neighborhood of each $s$.
Differentiation under the integral proves the derivative bounds.
Adding a common scalar to the faces gives the same bound for its
first derivative.  On coupling the smoothed and unsmoothed sums, the
noise has norm at most $n^{-a_0/2}$ except with probability $O(n^{-H})$.
The bounded Lipschitz constants and $\|D_h\|\le1$ permit bracketing the
original event by two smoothed decisions with faces displaced by
$C n^{-a_0/2}$.  The original shift probabilities are thus uniformly
within $O(n^{-H})$ of this smooth function.  This also applies
conditional on either held-out half and, with the same constants, on
a regular empirical parent on the stated finite frequency band.

\paragraph{A direct bounded-density argument for a moving strip.}
Consider a frozen configuration with at least $cn$ independent retained rows, recentered within their component. Split them into two groups of comparable size (the one extra row, if any, can be frozen). Write $U_i=(V_i,S_i)$ for their normalized lift sums, with $V_i\in\mathbb R^k$ the nuisance coordinates and $S_i\in\mathbb R$ the numerator of the selected face. Smooth each sum by an independent $N(0,n^{-2A}I)$. Each smoothed block has density bounded by a constant independent of the data on the regular event. Indeed, for a finite-band gap $\rho<1$ and with $m\asymp n$ rows, the Fourier integral is at most
\[
 C\{1+n^{A(k+1)}e^{-cm}
       +n^{A(k+1)}e^{-c n^{-2A}R^2m}\}.
\]
Here $R$ is the upper endpoint of the row-frequency window. Taking $R\ge n^{A+1}$ makes the last two terms bounded. The same argument holds on each regular empirical parent, since only the displayed finite window is used. If the retained rows instead supply the Gaussian reference, their numerator has a nonsingular Gaussian density and all other marks are fixed. The same strip estimate then uses its Gaussian envelope directly.

For the sum of the smoothed blocks, the moving strip has the form
$|\sigma(S_1+S_2)+a-b(V_1+V_2,S_1+S_2)|\le w$, where the slope of $b$ in its last argument has bound $l<\sigma$ and the frozen shifts are absorbed into $a,b$. On $\|V_1\|_\infty\ge\|V_2\|_\infty$, fix $U_1=x$. For each value of $V_2$, any two points in the one-dimensional numerator section are at distance at most $2w/(\sigma-l)$. When $k=0$ the nuisance volume equals one. In general the nuisance box has volume $(2\|x_V\|_\infty)^k$. Integrate its volume times the uniform density bound, then interchange the two blocks for the complementary event. Thus the strip costs at most
\[
 \frac{Cw}{\sigma-l}\sum_{i=1}^2
        \mathbb E(1+\|V_i\|_\infty)^k=O(w).
\]
The moments are bounded uniformly by Hoeffding's inequality for normalized centered bounded summands and Gaussian moments. This argument uses the larger-block split only as a restriction on the integral and retains the unconditional product law in the other block. If the fitted faces have uniformly bounded Lipschitz constants in all their arguments, a coupling removes the two smoothing noises at cost $O(n^{-H})$ after choosing $A>2H+2$. This proves the all-orders strip estimate, including empirical parents. Estimates of derivatives of the complete fitted coverage function are a separate analytic assertion.

\end{proof}

\paragraph{The row replacement formula.}
For a bounded test indicator $F$ as above, compare the law $P_1$ of a single row contribution $(hX,(hX)^{\otimes2},\ldots,(hX)^{\otimes d})$ to $P_0$, the law of $(hZ,h^2S,0,\ldots,0)$, $Z\sim N(0,S)$. Write $\Delta=P_1-P_0$. For a smooth test $g$, expand
$g(y+(t x_1,t^2 x_2,\ldots,t^d x_d))$ at $t=0$ and take the row difference at $t=1$. Terms of degrees $0,1,2$ cancel. There are constant-coefficient differential operators $D_r$ such that
\begin{equation}\label{emp:row}
 \Delta g=\sum_{r=3}^{s-1} h^r D_rg +O\big(n^{-1}L_s\|g\|_{C^s}\big).
\end{equation}
Here convolution acts by adding, and $D_r$ is the difference of the two degree-$r$ Taylor operators on the unscaled rows; its coefficients are bounded by $C(1+\E\|X\|^r)$. Each term in the $s$th directional remainder has degree at least $s$ in $hX$ and at most $ds$; the support bound reduces it to $C\|hX\|^s$. Gaussian reference increments have the same integrated bound by their moments. The estimate also holds in derivative norms by taking that many further derivatives. In particular $\|\Delta g\|_{C^j}\le C L_3\|g\|_{C^{j+3}}/n$.

\begin{lemma}[Finite expansion of a smoothed event]\label{proof:finiterow}
Use a regular supported law as above with $L_s\le1$, the smooth thresholds of Lemma~\ref{proof:movesmooth}, and the operators in \eqref{emp:row}. Put $k=s-2$ and $G_m(y)=\int F(y+z)\,dP_0^{*(n-m)}(z)$. Then
\begin{equation}\label{emp:mainrep}
 \E_Q F=\sum_{m=0}^{k-1}\binom nm
 \sum_{\substack{r_1,\ldots,r_m\ge3\\\sum(r_i-2)<k}}
 h^{\sum r_i}(D_{r_1}\cdots D_{r_m}G_m)(0)+O(L_s).
\end{equation}
For $m=0$ the term is $G_0(0)$.
\end{lemma}
\begin{proof}
Apply Lemma~\ref{proof:rowinterp} to identical increment laws with $k=s-2$. In the order-$k$ remainder the $k$ selected differences act on a convolution of $n-k$ mixture rows. For $t\le1/2$ there are at least $cn$ Gaussian rows, and for $t>1/2$ at least $cn$ bounded regular component rows, except with exponentially small probability by binomial concentration. Condition on their labels and the other rows. The smoothing assertion replaces the resulting test by a function with bounded derivatives through order $3k$, up to $O(n^{-H})$. After applying $\Delta^{*k}$ the latter exception costs at most $C n^k n^{-H}$. The derivative estimate bounds the remainder by $C L_3^k=O(L_s)$. Expand the first $k$ convolution terms by \eqref{emp:row}, again using bounded derivatives of $G_m$. Products of normalized coefficients of total weight $w=\sum(r_i-2)\ge k$ are bounded by $C L_s^{w/k}\le C L_s$ on $L_s\le1$. Terms containing a Taylor remainder cost $O(L_s)$ as well. This proves \eqref{emp:mainrep}. When $L_s$ exceeds a sufficiently small fixed constant, an $O(L_s)$ bound for a difference of probabilities is immediate; the quantile calculations below use the small-$L_s$ case.

In evaluating \eqref{emp:mainrep} the reference numerator is $N(0,(1-m/n)S)$ and the scatter is $(1-m/n)S$. Expanding the binomial factor $\binom nm/n^m$, the covariance and explicit smooth factors in $h$ gives the ordinary powers of $h$; a factor $1/n$ has weight two. The derivatives in these extra expansions are bounded by integrable Gaussian polynomials. A term of weight $w$ from the operators times an additional $h^j$, $w+j\ge k$, is $O(L_s)$ by interpolation and $h^k\le L_s$. This justifies formal coefficient calculations at bounded covariance even for a generating law with large empirical higher moments.

\end{proof}

\paragraph{A check on the fourth-order remainder.}
The following version of the row replacement bound specifies the needed
smoothing error before multiplication by the number of subsets.  Write
$T_Pf(x)=\int f(x+y)\,dP(y)$, $T_G$ for the reference row operator and
$\Delta=T_P-T_G$. For $0\le j\le n-4$ put
$F_j=T_P^j T_G^{n-4-j}\mathbf1_E$. Suppose a smooth continuation
$S_j$ is within $D/n^6$ uniformly of $F_j$ and
\[
 |\Delta^4 S_j(0)|\le H n^{-6}(\E W^3)^4 .
\]
Here $W=1+\|X\|$ for the generating law. For any translation the two
Markov kernels commute and have norm at most one on bounded measurable
functions. Thus replacing $F_j$ by $S_j$ inside the four differences costs
at most $16D/n^6$. Successive telescoping in the number of original rows
expresses the remainder after the first four binomial terms as a sum of
these fourth differences with nonnegative weights adding to $\binom n4$.
Equivalently use the integral remainder in Lemma~\ref{proof:rowinterp} and
expand its remaining mixture rows. Since
$(\E W^3)^2\le\E W^2\E W^4$ and $(\E W^4)^2\le\E W^2\E W^6$,
the resulting remainder is at most
\[
 n^{-2}\{16D+H(\E W^2)^3\E W^6\}.
\]
The variance and centering conditions bound $\E W^2$ uniformly.
The order-twelve derivatives supplied by Lemma~\ref{proof:movesmooth}
are exactly those consumed by four applications of the degree-three
one-row difference, as in \eqref{emp:row}. The bound permits $\E W^6$
to depend on the conditional parent and still enter linearly.

\paragraph{Fitting and inversion on the tested data.}
\begin{lemma}[Transferring a fitted width to coverage]\label{proof:fitwidth}
For the centered, supported, regular law $Q$ above and a smooth central decision of Lemma~\ref{proof:movesmooth}, changing a cutoff by at most $C L_s(\widehat Q)$ on the regular event changes the unconditional decision probability by $O(L_s(Q))$. This holds for $s=3,4,6$ at their respective lifts. The covariance and fitted-width exceptions used in the proof have probability $O(L_s(Q))$.
\end{lemma}
\begin{proof} On a sample from a regular, supported, centered $Q$, write $\widehat Q$ for its centered empirical law. Its covariance stays in a fixed compact positive definite neighborhood of $S$, except with probability $O(L_s)$. In fact, for $s=3,4$ a second-moment bound on $V_2-S$ costs $C L_4$, at most $C L_s$ by support if $s=3$. For $s=6$ its fourth moment is bounded by $C(L_8+L_4^2)\le C L_6$, by independence, support and interpolation. The centered covariance also subtracts $h^2UU^\top$. Bernstein's inequality for the centered bounded increments $hX$ gives $\PP(\|hU\|>c)\le C\exp(-c'\sqrt n)$ for fixed $c>0$. Moreover
\[
 L_s(\widehat Q)\le C\left(h^{s-2}+\sum_i\|hX_i\|^s\right),
 \qquad \E_Q L_s(\widehat Q)\le C L_s(Q).
\]
These observations and the component construction control all excluded events, also conditionally when $Q$ is a regular empirical parent. Weighted empirical moments above degree two are small when $L_s(\widehat Q)$ is small and the scatter is bounded, by interpolation and centering. Thus the threshold functions can indeed be extended as in the smoothing assertion.

When a fitted conditional cutoff has error $C L_s(\widehat Q)$, replacing it by its smooth proxy changes acceptance with probability $O(L_s(Q))$. To see the conditioning explicitly, remove the excluded events at the cost just bounded. If $I_1,I_2$ are the two deterministic halves, put
\[
 W_b=C\{h^{s-2}/2+\sum_{i\in I_b}\|hX_i\|^s\},\quad b=1,2 .
\]
On the regular sample the cutoff displacement is at most $W_1+W_2$. Let $\mathcal G$ be the regular event and $S_b$ the strip of width $2W_b$ about the smoothly extended fitted face on the full sample space. If $E$ is the event that the actual and smooth decisions differ, then
\[
 \Pr_Q(E)\le\Pr_Q(\mathcal G^c)
     +\sum_{b=1}^2 \E_Q\!\left[\Pr_Q(S_b\mid X_i,\ i\in I_b)\right].
\]
This inclusion follows from $W_1+W_2\le 2\max(W_1,W_2)$. The conditional probabilities on the right use the product law on the other half. Conditioning on $\mathcal G$ itself could change this law. Conditional on the rows in $I_b$, the number of bounded component rows in the other half exceeds $cn$, except at exponential cost. Lemma~\ref{proof:movesmooth} applied to that half bounds the strip probability by $C W_b+O(n^{-H})$ uniformly in the frozen values. The smooth fitted face may still use both halves. Integrating gives $C\sum_b\E W_b+O(n^{-H})=O(L_s(Q))$.
For a fitted Gaussian cube probability the inverse threshold has bounded derivative on the central interval, so the same calculation applies to widths measured in rank units. At a second empirical level, first apply this inequality conditionally on a regular parent $\widehat Q$. Its conditional cost is $C L_s(\widehat Q)$; the displayed bound on $\E_Q L_s(\widehat Q)$ and the probability of an irregular parent give $O(L_s(Q))$ after averaging. In particular the integrated width at $s=6$ is of order $n^{-2}(1+\E_Q\|X\|^6)$ without a deterministic upper bound on the fitted sixth moment. When the resulting level is used on the original data, the same strip inequality must be applied there once more; this is the fitted-level step in \eqref{emp:fitshift}.

\end{proof}

The independence used in this transfer is essential to the argument. For
$U$ uniform on $[0,1]$, $0<a<a+\varepsilon<1$, take
$W=\varepsilon\mathbf1_{\{a<U\le a+\varepsilon\}}$.
Then $\E W=\varepsilon^2$, whereas
$\Pr(U\le a+W)-\Pr(U\le a)=\varepsilon$. Thus even a smooth rank
law and an expectation bound on a fitted width do not by themselves
bound its effect on coverage. The opposite-half argument controls the
dependence of the width on observations near the face.

\subsubsection{Coverage of the exact empirical procedures}
\begin{lemma}[Ranks for the direct and double empirical decisions]\label{proof:exactrank}
Use $L_x^s=\PP_*(M^s(x^*)<M^s(x)\mid x)$ and
$H_x=\PP_*(M^\pm(x^*)\le M^\pm(x)\mid x)$.
Each ordinary rule accepts
exactly when $L_x^s<a$. For the double one-sided rule put $l=\eta/2$,
$r=1-\eta/2$. Its exact acceptance condition is
\[
 L_x^+<r\quad\text{and}\quad
 \big\{L_x^+<l\ \text{or}\ \PP_*(L_{x^*}^+\le L_x^+\mid x)<a\big\}.
\]
\end{lemma}
\begin{proof}
The direct assertion follows by sorting the resampling table with ties included. For the double rule, $K_x(b)=\PP_*(L_{x^*}^+<b\mid x)$ and acceptance is
$L_x^+<\inf\{b\in[l,r]:K_x(b)\ge a\}$, with empty infimum set
to $r$. At $L_x^+\in[l,r)$ use the constant value of $K_x$ on
a sufficiently short interval immediately to the right of $L_x^+$.
In particular the definition allows $K_x(b_a)<a$. The analogous strict
outer-rank identity for prepivoting is given below.

\end{proof}

\paragraph{A third-moment proof for ordinary one-sided empirical coverage.}

We use the direct part of Lemma~\ref{proof:exactrank} and the two half-sample widths in the proof of Lemma~\ref{proof:fitwidth}. The concentration step below uses only third moments. It does not require the higher-order expansion of Lemma~\ref{proof:finiterow}.
We give a direct proof of Theorem~\ref{emp:oneordinary}. It permits atoms and in fact does not require $(C_2)$. All constants below depend only on the fixed dimension $p$, the lower eigenvalue bound $\kappa$ for the population correlation and the central-level margin $\eta$. For standardized centered rows $Y$ write $R=\mathbb E YY^\top$, $h=n^{-1/2}$, $m_3=1+\mathbb E\|Y\|_2^3$ and $d=hm_3$. Thus $m_3\le 1+p^{3/2}M_3(P)$. We prove the uniform bound $C d$. The case $d$ above a sufficiently small constant is immediate from $|e_1^+(a)|\le1$. In the remaining case $n\ge 2$; each of two halves of the observations has size at least $n/3$. Use the Euclidean norm for vectors and the Frobenius norm for matrices.

\emph{Gaussian critical value.}
For a positive definite matrix $C$, put $R(C)_{jk}=C_{jk}/\sqrt{C_{jj}C_{kk}}$ and let $q_a(C)$ be the lower $a$-quantile of $\max_j Z_j$, $Z\sim N(0,R(C))$. On every compact positive definite covariance neighborhood and for $a\in I_{\eta/2}$, the quantile, its first two covariance derivatives and its level derivative are uniformly bounded. Here is a verification. Unit Gaussian marginals and the union bound put all these quantiles in one compact interval. For the diagonal cdf, translate the integration domain to the fixed negative orthant by $z=t\one+y$. Its derivatives in $t$ and the covariance entries, through any fixed finite order, are dominated there by $C(1+\|y\|)^K e^{-c\|y\|^2}$, since the covariance eigenvalues lie between two positive constants. Its $t$-derivative has a uniform positive lower bound on this compact interval: use the contribution from the first face, with every other coordinate in $[t-2,t-1]$, on which the joint Gaussian density has a uniform positive lower bound. For $p=1$ this contribution is the scalar normal density. The implicit function theorem and compactness prove the assertion. The same estimates give uniform bounds on the first two derivatives of $V\mapsto \sqrt{V_{jj}}q_a(V)$ near $R$. Positive coordinate rescalings preserve the entire empirical bootstrap procedure, so the argument applies to the original marginal variances.

\emph{A comparison allowing a random error in the threshold.}
Couple the observed array to independent rows $W_i=Y_i\mathbf1_{\{\|Y_i\|\le h^{-1}\}}$. The arrays differ with probability at most $n h^3\mathbb E\|Y\|^3\le d$. We keep the small residual truncation mean explicitly; empirical resampling still centers every parent exactly. Put $U=h\sum W_i$, $V=n^{-1}\sum W_iW_i^\top$, and $m=n^{-1}\sum W_i$. Consider either of the following smooth face functions near $(R,0)$:
\[
 g_j(V,m)=t\sqrt{V_{jj}},\qquad
 g_j(V,m)=\sqrt{V_{jj}}\,q_a(V-mm^\top).
\]
Here $t$ ranges over a fixed compact interval containing the relevant Gaussian quantiles and $a\in I_{\eta/2}$. At $(R,0)$ the faces take a common value $t_0$, equal to $t$ or $q_a(R)$. Both functions have zero first derivative in $m$ there. Writing $L_j$ for the $V$-derivative, Taylor's theorem gives
\[
 |g_j(V,m)-t_0-L_j[V-R]|\le C(\|V-R\|^2+\|m\|^2)
\]
on the fixed regular neighborhood. The bound and the linear maps $L_j$ are uniform. Set
\[
 B_i=W_i-h L[W_iW_i^\top-R],\quad L[D]=(L_1[D],\ldots,L_p[D]),\qquad H=h\sum_i B_i.
\]
Then $H=U-L[V-R]$ exactly.

The cutoff $\|W\|\le h^{-1}$ implies
\[
 \|\mathbb EW\|\le h^2m_3,\quad
 \|\mathbb EWW^\top-R\|\le hm_3,\quad
 \mathbb E\|W\|^4\le h^{-1}m_3.
\]
Consequently
\[
 \|\mathbb E H\|\le Cd,\quad
 \|\operatorname{Cov}(B_i)-R\|\le Cd,\quad
 \mathbb E\|B_i-\mathbb EB_i\|^3\le C m_3 .
\]
Indeed the two mixed covariance terms cost $Ch\mathbb E(\|W\|^3+\|W\|)$, the quadratic-square term costs $Ch^2(1+\mathbb E\|W\|^4)$, and subtracting the mean products costs $O(d)$ when $d$ is small. The third-moment bound uses $h\|W\|^2\le\|W\|$. Thus the eigenvalues of $\operatorname{Cov}(B_i)$ stay in a fixed positive compact interval. Whiten $B_i-\mathbb EB_i$ and apply the iid convex-set Berry--Esseen theorem of \citet{BentkusDimension} to each lower orthant. Its error is at most $400p^{1/4}h\mathbb E\|\operatorname{Cov}(B_i)^{-1/2}(B_i-\mathbb EB_i)\|^3\le Cd$. A normal shift of size $Cd$ and covariance change of size $Cd$ change all Borel probabilities by at most $Cd$: along the Gaussian interpolation segment the density derivatives in the mean and covariance have bounded $L^1$ norms on the indicated compact spectral class. We obtain
\[
 \big|\Pr(H\le t_0\one)-\Pr(Z\le t_0\one)\big|\le Cd,
 \qquad Z\sim N(0,R).
\]

The passage from this deterministic orthant to the fitted faces keeps the dependence on the data. Split the indices into two deterministic halves $I_1,I_2$, and put
\[
 V_b=n^{-1}\sum_{i\in I_b}(W_iW_i^\top-R),\quad
 m_b=n^{-1}\sum_{i\in I_b}W_i,\quad
 D_b=\|V_b\|^2+\|m_b\|^2+h\{1+n^{-1}\sum_{i\in I_b}\|W_i\|^3\}.
\]
By independence, $\mathbb E\|V_b\|^2\le C\{n^{-1}\mathbb E\|W\|^4+\|\mathbb EWW^\top-R\|^2+n^{-1}\}\le Cd$ and $\mathbb E\|m_b\|^2\le C\{n^{-1}+\|\mathbb EW\|^2\}\le Cd$. Hence $\mathbb E(D_1+D_2)\le Cd$, and a fixed small neighborhood of $(R,0)$ is missed with probability $O(d)$ by Markov's inequality. On this neighborhood the Taylor remainder is at most $C(D_1+D_2)$. A further, possibly data-dependent, perturbation of all thresholds by at most $C(D_1+D_2)$ is allowed. A disagreement with the linearized test then implies $|H_j-t_0|\le C'D_b$ for some $j,b$. Conditional on the rows in $I_b$, $D_b$ and the contribution from that half are fixed. For the opposite half, the scalar Berry--Esseen bound applied to $B_{ij}$ gives
\[
 \sup_z\Pr\!\left(\left|h\sum_{i\notin I_b}B_{ij}-z\right|\le w\right)\le C(w+d),\qquad w\ge0.
\]
The centered scalar variance after summation is bounded below since $|I_b^c|/n\ge1/3$, and the third moment in the Berry--Esseen error is at most $C m_3$. The inequality for closed intervals uses the left limit of the cdf at the lower endpoint. Integrate with $w=C'D_b$ and sum the $2p$ bounds. The total change in the testing probability is $O(d)$, uniformly in the central parameters, including any additional exceptional event of probability $O(d)$.

\emph{The conditional empirical quantile.}
With $g_j=t\sqrt{V_{jj}}$ and no extra perturbation the preceding argument proves the deterministic raw comparison
\[
 \sup_{t\in J}\big|\Pr_Q\{M^+\le t\}-\Pr\{Z_Q\le t\one\}\big|
 \le C n^{-1/2}\{1+\mathbb E_Q\|Y_Q\|^3\}.
\]
Here $J$ is the fixed compact threshold interval, $Y_Q$ is the marginally standardized centered row, $Z_Q\sim N(0,R(Q))$, and the same constant works for every centered $Q$ in the fixed spectral class, including discrete $Q$. If the right side exceeds a fixed small constant the bound follows after increasing $C$. On the regular event the centered empirical law of $W_i-m$ has covariance $V-mm^\top$ in a fixed positive compact neighborhood. Its standardized third moment is bounded by $C n^{-1}\sum_i\|W_i\|^3$, by the marginal variance floor, the triangle inequality and Jensen's inequality. Thus the conditional raw cdf error is bounded by $d_x=C h(1+n^{-1}\sum_i\|W_i\|^3)$. An event $d_x>\eta/8$ costs $O(d)$ by Markov's inequality. On its complement, evaluate the conditional cdf at the Gaussian quantiles of levels $a-2d_x$ and $a+2d_x$. The first is strictly below $a$ and the second is at least $a$ for the conditional cdf. Monotonicity brackets the exact empirical left quantile between these Gaussian quantiles, even if the conditional distribution has ties. The level-derivative bound gives
\[
 |c_a^+(W)-q_a(V-mm^\top)|\le C d_x .
\]
Since all $V_{jj}$ are bounded on the regular event, multiplication by $\sqrt{V_{jj}}$ changes the bound only by a constant. It is at most $C(D_1+D_2)$. Apply the preceding same-sample comparison with the second face function: its Gaussian orthant has probability exactly $a$. Including the truncation coupling and exceptional events gives $\sup_{a\in I_\eta}|e_1^+(a)|\le C h m_3$.

\paragraph{Formal proof of the third-moment guarantee.}
The declaration \texttt{theorem\_3\_1} proves the preceding theorem for the common-index resampling law in Algorithm~\ref{alg:es}. At a deterministic threshold the proof first compares the self-normalized event to the event for a sum of linearized rows. For these rows it proves an orthant Berry--Esseen inequality by smoothing a bounded component of the row law and comparing successive row replacements. A one-dimensional concentration bound removes the smoothing, including at atoms. The method applies again conditionally to a finite empirical parent. On a set of original probability $1-O(n^{-1/2})$, that parent inherits a component of uniformly positive mass and covariance, with bounded support. The error at this stage is bounded by a constant times $n^{-1/2}(1+n^{-1}\sum_i\|Y_i\|^3)$ on the regularity event. The constant is independent of the realized empirical third moment.

The exact lower quantile is then bracketed at two central trial levels. The cutoff and observed statistic share their data. Splitting a bound on the cutoff displacement into its two half-sample contributions allows each contribution to be integrated against the opposite half's concentration bound. This proves the uniform coverage estimate. The formal theorem allows its class constant to depend on $M$, the bound on the population third marginal moment.

\begin{lemma}[Linear orthants with a finite frequency band]\label{emp:linear-four}
Fix $p$, $0<\lambda\le\Lambda$, and $\alpha,B,b>0$, $0\le\rho<1$.
Let $X$ be centered with covariance $\lambda I\preceq S\preceq\Lambda I$
and $m_r=\mathbb E\|X\|_2^r$, with $m_4<\infty$. Suppose the law of $X$
has a component of mass at least $\alpha$ supported in a translated ball
of radius $B$. Its characteristic function $\phi_0$ satisfies
$|\phi_0(v)|\le\rho$ for $b\le\|v\|\le n^5$. The law and its component may
depend on $n$. Write $h=n^{-1/2}$, $Z\sim N(0,S)$, and
$G_A(u)=\Pr(Z+u\in A)$. Then
\[
 \sup_{A\in\mathcal R_p}\left|\Pr\!\left(h\sum_{i=1}^n X_i\in A\right)
  -G_A(0)-\frac h6\sum_{j,k,l}\mathbb E[X_jX_kX_l]\partial_{jkl}G_A(0)\right|
 \le C h^2(1+m_4)
\]
for iid copies $X_i$. The constant depends only on the displayed regularity
parameters and $p$. Here $\mathcal R_p$ denotes all hyper-rectangles in $\mathbb R^p$. Endpoints may be infinite, open or closed. For a population derivation of a bounded component, its restriction
to the ball must preserve a common frequency gap. At an empirical parent only
this stated finite-band property is needed.
\end{lemma}
\begin{proof}
Let $P=\mathcal L(hX)$, $Q=\mathcal L(hZ)$, $\Delta=P-Q$, and
$P_t=Q+t\Delta$. All convolution derivatives below differentiate a finite
polynomial in $t$, so they apply to finite signed measures. Taylor's
identity for this polynomial gives, for $n\ge2$,
\[
 P^{*n}=Q^{*n}+n\Delta*Q^{*(n-1)}
  +n(n-1)\int_0^1(1-t)\,\Delta^{*2}*P_t^{*(n-2)}\,dt .
\]
Apply this identity after convolution with $N(0,\sigma^2 I)$,
$\sigma=n^{-4}$, and testing on $A$.

We justify a shift-derivative bound uniform in $n,t,A$ and the parent law.
If $t\le1/2$, label the Gaussian rows in $P_t$; otherwise label the bounded
component rows. The probability that fewer than $c n$ rows are labelled,
among $n-2$ rows, is at most $C e^{-cn}$ by binomial concentration, with
$c$ depending only on $\alpha$. This includes bounded sample sizes by
increasing $C$. Freeze all other rows and all labels. If the labelled
rows are Gaussian, they supply a Gaussian density with covariance
uniformly bounded above and below, so its derivatives through order six
have uniformly bounded $L^1$ norms. Consider the bounded component. Remove
its mean, absorbing the translation into the fixed shift. Write $k>p$
for a fixed integer and split the labelled rows into $k+1$ groups of
comparable size. For large $n$ each has size at least $c'n$. Split the
independent Gaussian smoothing covariance equally among them. In a group,
the centered summands have norm bounded by $2B$. All moments through
order $k$ of the normalized group sum plus its noise are bounded by constants:
apply Hoeffding's inequality to each centered coordinate with summand bound
$2Bh$, and integrate its tail. Consequently each derivative through order
$k$ of the group characteristic function has uniformly bounded absolute
value.

The modulus of an undifferentiated group transform $\psi$ satisfies
\[
 |\psi(v)|\le e^{-\sigma^2\|v\|^2/(2(k+1))}
 \begin{cases}
 e^{-c\|v\|^2},&\|v\|\le b\sqrt n,\\
 e^{-cn},&b\sqrt n<\|v\|\le n^{5+1/2},\\
 1,&\|v\|> n^{5+1/2}.
 \end{cases}
\]
For $0<\|w\|\le b$ choose $j=\lceil b/\|w\|\rceil$.
The symmetrization identity and $1-\cos(jz)\le j^2(1-\cos z)$ give
$1-|\phi_0(w)|^2\ge(1-\rho^2)/j^2\ge c\|w\|^2$. Indeed
$b\le\|jw\|\le2b\le n^5$ for large $n$. Take $w=hv$
and use the number of labelled rows in that group.
The Fourier integral of the displayed envelope times $(1+\|v\|)^6$ is
bounded uniformly. The middle region costs at most
$C\sigma^{-p-6}e^{-cn}$, and the outer one at most
$C\sigma^{-p-6}\exp(-c\sigma^2 n^{11})$.

Let $f$ denote the smoothed density of the sum of all labelled rows. In
every derivative of order $\le k$ of
$(iv)^\nu\prod_{j=1}^{k+1}\psi_j(v)$, with $|\nu|\le6$, one group is
undifferentiated. The other group derivatives have the moment bounds above.
Fourier inversion and integration by parts therefore give
$\sup_y(1+\|y\|)^k|\partial^\nu f(y)|\le C$. In detail, for the weight
one may differentiate $k$ times in each single coordinate separately and
use $(1+\|y\|)^k\le C(1+\sum_j|y_j|^k)$. The Fourier integrals are absolutely
convergent, and integration by parts can first be performed with a smooth
expanding frequency cutoff; all terms containing a cutoff derivative vanish
by the integrable bounds just obtained. Since $k>p$, each $L^1$ norm is
bounded by $C$. Thus the smoothed probability of \emph{any} Borel set as
a function $f_A(u)$ of the shift has derivatives through order six bounded
by $C$, uniformly in the frozen translations. This argument concerns a
linear sum and never differentiates the set indicator.

The operators of integrating a row shift against $P$ and $Q$ match
constants, linear terms and quadratics. Taylor's theorem with an integral
remainder therefore gives for every $C^3$ function $g$ with bounded third
derivative
\[
 |(\Delta g)(u)|\le C h^3(1+m_3)\|D^3g\|_\infty,
 \qquad (\Delta g)(u)=\int g(u+y)\,d(P-Q)(y).
\]
Applying this twice to $f_A$, including to its third derivatives before the
second application, bounds the good-label integrand in the last interpolation
term by $C h^6(1+m_3)^2$. On the bad labels use
$\|\Delta^{*2}\|_{\rm TV}\le4$ and the bounded test directly. Since
$m_3^2\le m_2m_4$ and $m_2\le p\Lambda$, the entire term is bounded by
$C n^2\{h^6(1+m_4)+e^{-cn}\}\le C h^2(1+m_4)$.

The first-difference term acts on a Gaussian with covariance
$S'=(1-1/n)S+\sigma^2I$. Expand its shift probability to degree three.
The only contribution is $nh^3\mathbb E X^{\otimes3}:D^3G_{A,S'}(0)/6$.
The fourth-order Taylor remainder costs $Cnh^4(1+m_4)$ because all fourth
Gaussian density derivatives have uniformly bounded $L^1$ norms on this
spectral class. Along the segment joining $S'$ to $S$, the covariance
derivative of that third spatial derivative also has bounded $L^1$ norm:
differentiate the Gaussian density explicitly to obtain a polynomial of
degree at most five times a Gaussian envelope with uniform constants.
Replacing $S'$ by $S$ therefore costs at most $Ch m_3(n^{-1}+\sigma^2)$.
Similarly the zeroth Gaussian term differs from $G_A(0)$ by $C\sigma^2$.

Finally let $A^{+d}$ and $A^{-d}$ enlarge and shrink each finite face by
$d=n^{-2}$. A coupling with the smoothing noise sandwiches the original
probability between the two smoothed probabilities with error at most
$p\sigma^2/d^2=O(n^{-4})$; the inner rectangle can be empty. Moving
these faces changes the proposed signed Gaussian probability by at most
$C(1+hm_3)d$: on each strip the absolute Gaussian density and absolute
third derivatives have an integral bounded by $C d$, by conditioning on
the affected coordinate or integrating their uniform polynomial Gaussian
envelope. The same estimate applies if an interval has width at most
$2d$ and disappears on shrinking. One may use strict expansions and then
take limits to handle either endpoint convention. This proves the bound
for large $n$. For the remaining bounded $n$ use the total variation
bound $1+C h m_3$ on the signed approximation and $m_3^2\le p\Lambda m_4$.
\end{proof}

\paragraph{Transfer to a linearized empirical row.}
If $B=X-hL[XX^\top-S]$ with uniformly bounded $L$, then on the bounded
component its phase along $v$ has first-degree coefficient $v$ and
second-degree coefficients of norm at most $C h\|v\|$ (the constant
term has unit-modulus exponential). If the underlying lift uses centered
and rescaled coordinates in a uniform compact class, the corresponding
linear coefficient map and its inverse also have uniformly bounded norms.
Thus the lift gap on a sufficiently high polynomial band gives the component
gap in Lemma~\ref{emp:linear-four} for $B$. Here the bounded component for
this transfer lies in a fixed ball about zero, as in the empirical
regularity construction. Centering $B$ preserves the gap. The same argument
allows uniformly bounded degree-three terms of the form $h^2K[X^{\otimes3}]$.
For a truncated full row $h\|X\|\le C$, the transformed row has fourth
moment at most $C'(1+m_4)$, using $h\|X\|^2\le C\|X\|$ and
$h^2\|X\|^3\le C^2\|X\|$. Applying the lemma requires the covariance
of the transformed row to stay in a fixed positive compact class; this
follows from the original covariance lower bound when the computed
covariance perturbation is sufficiently small.

\paragraph{One-sided double calibration by linearizing the fitted faces.}

At a trial level $b$ the event in the calibration curve is the strict comparison in Lemma~\ref{proof:exactrank}. We first control this probability with the inner cutoff recomputed on its own parent. Only then do we invert in $b$. This order preserves the sign of the first correction even when the empirical law has atoms.
We prove Theorem~\ref{emp:onedouble}. The passage to a
data-dependent level uses a bound on an actual crossing event. We give the
argument because the conditional cdf of a finite empirical resample can have
atoms, even with a continuous population law.

Write $h=n^{-1/2}$. First work under a centered generating law $Q$ with
covariance $S$ in the compact positive definite set, a bounded regular component
as in Lemma~\ref{proof:component}, and $h\|Y\|\le C_0$. Set
$m_r=\E_QY^{\otimes r}$, $m^+_r=1+\E_Q\|Y\|^r$ and $e=h^2m^+_4$.
It suffices to work with $e$ less than a fixed class constant. The
coordinate standardizations in the following calculations cost bounded
factors. In particular we may set $S_{jj}=1$ at the expansion point. At any other parent covariance every occurrence of $A$, $B$ or their tensor arguments below is pulled back by $y\mapsto\diag(S)^{-1/2}y$; the derivatives of this map are bounded on the working compact set.
Put $U=h\sum_iY_i$, $m=hU$, $V=h^2\sum_iY_iY_i^\top$,
$W=h^3\sum_iY_i^{\otimes3}$ and $\widehat S=V-mm^\top$.

Consider the cutoff with a prescribed smooth cubic correction
\[
 t_a(\widehat S)+h D(\widehat S,a)[\widehat m_3],
\]
where $D(S,a)$ is a linear form on symmetric third tensors, and the form
and its first two derivatives are bounded on an enlarged compact covariance and
level neighborhood. The raw, fixed-parent reference cutoff uses the same
formula evaluated at $(S,m_3)$. For the fitted rule, the componentwise numerator
face is $g_j=\sqrt{V_{jj}}$ times this cutoff. Express it as a function
of $(V,m,W)$ using
\[
 h\widehat m_3=W-3h\operatorname{sym}(m\otimes V)+2h m^{\otimes3}.
\]
Its first two derivatives are bounded near $(S,0,hm_3)$ uniformly in the
parent, since $h\|m_3\|\le C\sqrt e$. At this point the common face
is $t_a(S)+hD(S,a)[m_3]$. Write $L_2,L_m,L_3$ for the vector of first
derivatives in the three arguments. Taylor expansion of the faces gives a
deterministic orthant for the sum of iid transformed rows
\[
 h\sum_i B_i,\qquad
 B_i=Y_i-hL_2[Y_iY_i^\top-S]-hL_m[Y_i]
              -h^2L_3[Y_i^{\otimes3}-m_3].
\]
The discarded width is at most
$C(\|V-S\|^2+\|m\|^2+\|W-hm_3\|^2)$ on the regular neighborhood.
Write each centered sum as two half-sums with the original normalization.
The width is bounded by twice the sum of their squared norms. Its expectation
and the probability of leaving the fixed neighborhood are $O(e)$, since
\[
 n h^4\E_Q\|Y\|^4\le e,\qquad
 n h^6\E_Q\|Y\|^6\le C_0^2 e,\qquad \E_Q\|m\|^2=O(h^2).
\]
An additional fitted width $C h^2(1+n^{-1}\sum_i\|Y_i\|^4)$ splits into
two half-widths with expectation $O(e)$ as well.

We justify using these expectations in the testing probability. On the bounded
component the map $Y\mapsto B_i$ is a small perturbation of the identity.
In each characteristic direction $u$ its nonconstant phase is a linear
combination of the entries of $J_3(Y)$; its linear coefficient is
$u+O(h^2)\|u\|$, and the norm of the entire coefficient vector is at most
$C\|u\|$. Here $L_m=O(h)$ from the centered cubic formula and
$\partial_m(V-mm^\top)|_{m=0}=0$. Thus a finite-frequency gap on the
bounded component transfers to $B_i$, after a fixed contraction of the
upper band. Its conditional component covariance has a uniform positive
lower bound by the bounded support and the lower bound for the linear
coordinates. Also $\E_Q B_i=0$ and $\E_Q\|B_i\|^4\le C m^+_4$,
because $h\|Y\|\le C_0$ and $h\|m_3\|\le C\sqrt e$.
The linear-orthant estimate of Lemma~\ref{emp:linear-four} therefore applies to each opposite half
after the variance rescaling $\sqrt{|I|/n}$. In one dimension its signed
Gaussian approximation has bounded density, since $h\E_Q\|B_i\|^3\le
C\sqrt e$. Each closed strip of width $w$ has probability $C(w+e)$
uniformly in the translation. Freeze the half supplying the width,
then integrate and sum over the finitely many faces. This bounds the
actual cost by $Ce$, also in the presence of the extra empirical width.
All bounds here are uniform on $I_{\eta/2}$ and the slightly enlarged
intervals used for inversion.

To identify the surviving coefficient, use the same linear comparison for
the fixed-parent rule and the fitted rule. At the expansion point the
thresholds agree. Their numerator covariance difference through first order
comes solely from fitting $t_a$. Specifically, if $L_{2,0}$ denotes the
derivative with the $hD$ term omitted, then
$L_2=L_{2,0}+O(h\|m_3\|)$, and
\[
 \operatorname{Cov}(B_i)
  = S-h\big\{\E[Y(L_{2,0}[YY^\top-R])^\top]
       +\E[L_{2,0}[YY^\top-R]Y^\top]\big\}+O(e).
\]
The omitted linear--cubic product costs $O(h^2m^+_4)$,
and the quadratic--quadratic, quadratic--cubic and cubic--cubic products
cost the same by $h\|Y\|\le C_0$. The change in the third tensor is
$O(hm^+_4)$, using $\|B_i-Y_i\|\le Ch(1+\|Y_i\|^2)$ and
$\|B_i\|\le C(1+\|Y_i\|)$. Hence substituting $R,m_3$ in the
order-$h$ Gaussian derivative term costs $O(e)$, including the change
of threshold by $O(h\|m_3\|)$ and the change of covariance by
$O(hm^+_3)$. These errors use $(hm^+_3)^2\le Ce$.

For the raw rule at a fixed threshold $t$, the resulting cdf has the form
$G(t,R)+hP_1(t,R)[m_3]+O(e)$: the order-$h$ terms are the preceding
covariance derivative and the cubic Gaussian derivative from the
linear-orthant expansion. Both have uniformly bounded derivatives of any
fixed order in the compact covariance and threshold variables. Invert in
Gaussian rank, using the common positive lower bound on the density $f$.
The resulting raw quantile correction is
$A(S,a)[m_3]=-P_1(t_a(S),R)[m_3]/f$ in standardized units.
The quadratic cost of the inversion is $O(e)$. The same calculation applies
to a regular discrete empirical parent with its own $e$.
The fixed-parent rule with cubic correction $D$ therefore has coverage
$a+h f(D-A)[m_3]+O(e)$.

For the covariance derivative used here let $E$ be a symmetric perturbation
and let $\phi_R$ denote the Gaussian density. Direct differentiation gives
\[
 D_R\phi_R(y)[E]=\tfrac12\phi_R(y)
 \{y^\top R^{-1}ER^{-1}y-\operatorname{tr}(R^{-1}E)\}
 =\tfrac12\sum_{j,k}E_{jk}\partial_{jk}\phi_R(y).
\]
On a compact positive definite neighborhood all terms are bounded by an
integrable polynomial times a Gaussian envelope. Integrate the formula
over the lower orthant and translate it to obtain
$D_RF_R(t\one)[E]=\tfrac12\sum_{j,k}E_{jk}H_{jk}$.
The additional derivative in $L_{2,0}$ of the fitted rule is identical on
all faces and equals $d(y)=Dt_a(R)[yy^\top-R]$. By differentiating the
correlation and then the Gaussian cdf as in \eqref{emp:B}, $d(y)$ is
minus the inner quadratic form there divided by $2f$. The Gaussian covariance
derivative of the orthant probability produced by the extra common shift
is $-h\sum_j u_j\E[Y_jd(Y)]=h B(Q,a)$. Thus the fitted rule with
correction $D$ has coverage
\[
 a+h\{ B(Q,a)+f(D-A)[m_3]\}+O(e).
\]
This calculation also explains why replacing the fitted cubic tensor by
an independent estimate would require a different proof.

For the ordinary empirical quantile take $D=A$. The raw quantile
comparison at the empirical parent incurs a further width
$O(h^2(1+n^{-1}\sum_i\|Y_i\|^4))$ on the regular event, already covered
above. This gives the signed expansion of the single procedure under
every regular $Q$. In particular $K_{\mathcal X}(b)=b+hB(\widehat
Q,b)+O(L_4(\widehat Q))$ uniformly on $I_{\eta/2}$. The expansion
remains valid for small $L_4(\widehat Q)$ on the inherited regularity
event; all excluded original events cost $O(e)$. The finite-table
infimum is bracketed at
$a-hB(\widehat Q,a)\pm C L_4(\widehat Q)$ by evaluating on either
side and taking limits. This uses $h^2(|B|+|\partial_aB|)^2\le
C L_4(\widehat Q)$; the protected endpoints do not enter on the small-error
event. This argument requires no value of $K_{\mathcal X}$ at its
infimum. Taylor expansion of the raw quantile in the level changes
$D[m_3]$ to $A[m_3]-B/f$ and costs another admissible empirical
width. Substituting this $D$ cancels $hB(Q,a)$ and gives $a+O(e)$
uniformly over $I_\eta$. The centered truncation coupling and finite-band
inheritance in Lemmas~\ref{proof:centertrunc} and~\ref{proof:component}
apply to the original and outer parents. Taking $Q$ to be the population
law after this coupling proves the asserted $C/n$ rate.

\paragraph{A finite-frequency orthant comparison for quadratic row transforms.}
The following argument proves Theorem~\ref{emp:twoordinary}. All constants in this paragraph can depend on the fixed dimension, the compact positive definite covariance range, the central-level interval, and the frequency cutoff and gap. Set $h=n^{-1/2}$. For a bounded row $X$, let $m=EX$, $S=E(XX^\top)$ and $L=h^2(1+E\|X\|^4)$. We will use row laws satisfying
\[
 \|hX\|\le C_0,\quad cI\preceq S\preceq CI,\quad
 \|m\|/h\le C L,qquad
 \sup_{b\le \|u\|\le n^7}|Ee^{iu^\top J_2(X)}|\le\rho<1 .
\]
Enlarging the fixed exponent $7$ absorbs any constant multiplying the frequency. It suffices that a fixed positive fraction of rows in the row law lies in a bounded component with the displayed frequency bound. The triangle inequality gives a gap for the full mixture. All estimates below hold for $L$ at most a sufficiently small fixed constant.

For a nonempty $J\subset[p]$, signs $\varepsilon_j\in\{-1,1\}$ and uniformly bounded linear forms $d_j$ on symmetric matrices, form
\[
 W_j=\varepsilon_j X_j-h d_j[XX^\top-S],\qquad j\in J.
\]
The forms may differ across coordinates, but do not depend on $\varepsilon$. Write $W_0=W-EW$, $V=E(W_0W_0^\top)$ and $K=E W_0^{\otimes3}$. For thresholds $v$ in any fixed compact set,
\[
 \Pr\{h\textstyle\sum_i W_{0i}>v\}
 =\int_{(v,\infty)}\!
  \left(\phi_V(y)-\frac{h}{6}\sum_{jkl}K_{jkl}\partial_{jkl}\phi_V(y)\right)dy+O(L).
 \tag{E}\label{emp:pairfourier}
\]
Here inequalities are componentwise. The same estimate holds with any combination of strict and weak faces.

To apply Lemma~\ref{emp:linear-four}, note that $h\|X\|^2\le C_0\|X\|$,
so $\E\|W_0\|^4\le C(1+\E\|X\|^4)$. Its covariance differs from the
signed marginal covariance by $O(\sqrt L+L)$ by Cauchy--Schwarz and hence
remains uniformly nonsingular. The phase $u^\top W_0$ has degree-one
coefficient of norm $\|u\|$ and degree-two coefficients of norm at most
$Ch\|u\|$. The bounded component of the degree-two lift consequently
supplies the required band, with room to contract its endpoints. Testing
the lemma on upper orthants gives \eqref{emp:pairfourier}, since
differentiation in a translating shift differentiates the density with
a minus sign.

\paragraph{Pairing the signs for a moving cube.}

Here the finite-band estimate of Lemma~\ref{emp:linear-four} is applied before inversion. The two orientations use the same empirical second moments. This gives a single displacement to control by Lemma~\ref{proof:fitwidth} when returning to the exact decision.
Write $U=h\sum_i X_i$, $V_2=h^2\sum_iX_iX_i^\top$ and $S_c=V_2-h^2UU^\top$. Fix any positive central Gaussian cube radius $t(S)$; in the fitted calculation this is the lower $a$-quantile of the norm of a Gaussian vector with correlation $\mathrm{corr}(S)$. The proof also uses the case of a constant trial radius in a fixed central interval. The face before linearization is
\[
 \varepsilon_j U_j>g_j(V_2,hU),\qquad
 g_j(B,w)=\sqrt{B_{jj}}\,t(B-ww^\top).
\]
On a compact positive definite neighborhood of $S$ the first two derivatives of $g_j$ are uniformly bounded. Indeed the Gaussian density and its first two covariance derivatives on that compact are bounded by integrable Gaussian polynomials. The derivative of its cube probability in the radius is bounded below on the central interval by integration over a fixed smaller patch of one face, on which the Gaussian density has a positive uniform lower bound. Central radii belong to a fixed compact subinterval of $(0,\infty)$ by the one-coordinate Gaussian marginal and the union bound. The implicit function theorem gives the asserted derivatives, also for nearby levels. Since $g_j$ is even in $w$, its linear derivative there is zero. Thus with $d_j=\partial_Bg_j(S,0)$ the linearized face has exactly the row transform above and deterministic threshold $v_j=g_j(S,0)$. The dropped term is bounded by $C(\|V_2-S\|^2+h^2\|U\|^2)$ on the regular event. Its failure probability is $O(L)$ by the second moments of these two quantities before squaring. No large-deviation estimate is needed for this fixed-dimensional truncation.

The random size of the remainder requires a crossing bound. Split into two fixed halves, and write $V_2-S$ and $hU$ as the sums of their respective half contributions, subtracting the corresponding fraction of $S$ in each half. Their squared norms are bounded by twice the sum of the half squared norms. If $W_1,W_2$ are these two widths after multiplication by $C$, then $E W_b\le C L$. This uses $E\|U\|^2=O(1+L^2)$ and $h^4n E\|X\|^4\le L$. Conditional on the rows in half $b$, the other half contributes an independent sum of the linearized scalar rows to that face. Its concentration on every interval of length $w$ is
at most $C(w+L)$ uniformly in the frozen translation: apply the one-dimensional
version of Lemma~\ref{emp:linear-four} to that half with its variance scaling.
The approximating signed density is bounded by $C$ since $h\E\|W_0\|^3\le C\sqrt L$.
For a closed interval take the left limit of its cdf at the lower endpoint.
A crossing of width $W_1+W_2$ belongs to one of the strips of width $2W_b$. Conditioning on the corresponding half gives $O(L)$ after averaging. The same proof permits an additional width $C(h^2+h^4\sum_i\|X_i\|^4)$: it splits into two nonnegative half widths with the required means. Hence replacing any conjunction of true faces by its affine conjunction costs $O(L)$. This argument conditions on the half providing the width, without conditioning on the regular event.

Pair the conjunction for $\varepsilon$ with the conjunction for $-\varepsilon$. Put $D=(d_j[XX^\top-S])_{j\in J}$, $Z=P_J(X-m)$ and $V_0=EZZ^\top$. The two centered row increments are $Z-hD$ and $-Z-hD$. Their covariances are $V_0\mp hE(ZD^\top+DZ^\top)+h^2 EDD^\top$. The term with opposite signs is $O(\sqrt L)$ and the common last term is $O(L)$. Each signed cubic tensor is $\pm E Z^{\otimes3}+O(h(1+E\|X\|^4))$. For the latter statement, expand the cubic difference and use $\|D\|\le C(1+\|X\|^2)$, $h\|X\|\le C_0$; every term containing $D$ costs $Ch(1+E\|X\|^4)$. The shift from a nonzero $m$ changes the deterministic corner by at most $C L$. The Gaussian orthant probability, as a function of covariance, has uniformly bounded second derivatives on this compact set, and its integrated third spatial derivatives have uniformly bounded first covariance derivatives. These facts follow by differentiating the densities, dominated by Gaussian polynomials, and the analogous first corner derivatives are bounded by Gaussian marginal integration. Applying \eqref{emp:pairfourier} to both orientations therefore gives twice the unperturbed Gaussian orthant probability with total error $O(L)$. In this addition the two linear covariance terms and the two leading cubics cancel, the covariance Taylor remainder is $O((\sqrt L)^2)$, and the product of cubic size and covariance displacement is also $O(L)$. Using $S$ in the Gaussian proxy instead of $\mathrm{Cov}(X)=S-mm^\top$ costs $O(L)$.

Finally expand the cube indicator by inclusion--exclusion of its coordinate violations. For each nonempty coordinate set $J$, the violations have at most one sign per coordinate on the regular event and all sign choices have the same inclusion--exclusion coefficient. Pairing them as above yields
\[
 \Pr\{M^\pm\le t(S_c)\}=\Pr\{\|N(0,\mathrm{corr}(S))\|_\infty\le t(S)\}+O(L).
 \tag{F}\label{emp:pairfitted}
\]
This also proves the raw cube CDF approximation for each constant trial radius in the same central range. The error is uniform over these radii; the finite number of faces depends only on $p$.

\paragraph{Returning to the empirical lower quantile.}
Truncate original rows by replacing $X$ by $X\mathbf1_{\{\|X\|\le c/h\}}$ before either resampling level. Any change of the observed array has probability $O(n h^4 E\|X\|^4)=O(n^{-1})$. Its new mean has size at most $C h^3 E\|X\|^4$ and its second moments change by $O(h^2 E\|X\|^4)$; this is the small-mean allowance above. The bounded component and finite-band inheritance argument in Section~\ref{emp:proof} applies to the original law and, with probability $1-O(n^{-1})$, the centered empirical parent on the relevant polynomial frequency band. More explicitly, restrict first to a fixed ball with complement probability smaller than a fixed fraction of the original gap. A frequency net on the bounded polynomial lift up to $n^B$ needs only polynomially many points, and Hoeffding's inequality transfers its unnormalized empirical characteristic function and mass at exponential cost. Centering induces an invertible linear change of polynomial-phase coefficients with both norms bounded when the parent mean is bounded. Increasing the fixed input exponent and cutoff preserves the required outward gap. The empirical covariance lies in the required compact except with probability $O(n^{-1})$ by fourth moments. The centered empirical support is $O(h^{-1})$.

For a regular parent the conditional raw cube CDF is within $C L_*$ of its fitted Gaussian CDF on the enlarged central interval, where
\[
 L_*=h^2(1+E_*\|X^*\|^4)
     \le C\left(h^2+h^4\sum_i\|X_i\|^4\right).
\]
This follows from the constant-radius case of \eqref{emp:pairfitted}, using one common proof for every such parent. The event $L_*>c$ for a fixed small $c$ costs $O(n^{-1})$ after averaging. The Gaussian lower slope proved above brackets the empirical lower $a$-quantile between $t(S_c)-C L_*$ and $t(S_c)+C L_*$ on the remaining event. One may first enlarge both brackets by an arbitrary positive slack for a discrete conditional CDF. No interpolation or continuity of that CDF is used. On the covariance-regular event the corresponding displacement of the raw numerator threshold is bounded by $C L_*$. Add it to the half widths in the crossing argument; their expectations are $O(n^{-1})$. Thus the exact empirical acceptance event has the same probability as the fitted Gaussian event in \eqref{emp:pairfitted} up to $O(n^{-1})$, uniformly in $a\in I_\eta$. Its Gaussian level is $a$, which proves the bound of Theorem~\ref{emp:twoordinary}.

\paragraph{An exact strict-rank formulation of empirical prepivoting.}
For a fixed parent array $x$ write $H(x)=H_E(x)=F_x^\pm(M^\pm(x))$ and
\[
 U^-(x)=\frac{1}{n^n}\sum_{i\in[n]^n}
        \mathbf1\{H(x_i^*)<H(x)\},
 \qquad x_i^*=(x_{i_1}-\bar x,\ldots,x_{i_n}-\bar x).
\]
The $H$ on every summand uses that outer array's own inner resampling
law. For every $0<a\le1$ the exact acceptance event of the prepivoted
procedure is $\{U^-(x)<a\}$. Indeed, for any finite list $z_1,\dots,z_N$,
its lower $a$-quantile lies at or above $h$ exactly when fewer than $aN$
list members are strictly below $h$. This treats ties and zero denominators,
including when $h$ is outside the support of the outer distribution.

Here is a useful local consequence. Let $F_x$ denote the conditional
closed cdf of the outer $H$ values, and suppose
$|F_x(t)-G_x(t)|\le w_x$ on $[l,r]$, where $G_x$ is continuous on this
interval. If $l<H(x)\le r$, then
$|U^-(x)-G_x(H(x))|\le w_x$. This follows by taking a limit from the
left; the finite empirical cdf is constant on a sufficiently short
interval immediately to the left of the tested point.
If $G_x(l)+w_x<a<G_x(r)-w_x$, all observed ranks $H(x)\le l$ are
accepted and all $H(x)\ge r$ are rejected. At interior ranks,
$G_x(H(x))<a-w_x$ ensures acceptance, and acceptance implies
$G_x(H(x))<a+w_x$. Thus estimating the conditional cdf may be done
on a central, deterministic interval while the fitted width $w_x$ is
retained in the actual sampling event.

\paragraph{The bias calculation for the even coefficient.}
Let $g:\{1,\ldots,d\}\to\{1,\ldots,s\}$ assign the $d$ coordinate slots
$c_1,\ldots,c_d$ to $s$ tensor factors. For iid row vectors with
$\max_j E|Y_j|^6\le M$, put
\[
 J=\prod_{l=1}^s E\prod_{v:g(v)=l}(Y_{c_v}-EY_{c_v}),\qquad
 \widehat J=\prod_{l=1}^s\frac1n\sum_{i=1}^n
                  \prod_{v:g(v)=l}(Y_{i,c_v}-\overline Y_{c_v}).
\]
For $1\le d\le6$, $k=s+d$ and every $n\ge1$,
\[
        |E\widehat J-J|\le
        \frac{2^{d+1} k^2(1+kpM)}{n}.
\]
To see this, attach one independent index to each center $l$ and one
to each leaf $v$, and multiply the differences between the center and
leaf in coordinate $c_v$. Averaging over the $n^k$ assignments first
at the leaves gives the empirical centerings. Averaging then at the
centers gives exactly $\widehat J$. For $k$ independent population rows
the same two integrations give $J$. Every injective index assignment
has exactly this population expectation. At most $k^2n^{k-1}$
assignments have a collision. For every assignment the integrated
absolute product is at most $2^d(1+kpM)$: its pointwise magnitude is at
most $2^d$ times one plus the sum of the sixth powers of all coordinates
of the $k$ selected rows. This proves the bound, including repeated labels.
It applies in particular to a fourth-moment tensor ($d=4,s=1$) and a
product of two third tensors ($d=6,s=2$), without requiring an eighth
moment. With coefficients evaluated at fixed covariance and level, the
resulting $n^{-1}$ Edgeworth correction has bias $O(n^{-2})$.

The bias calculation involves no acceptance indicator. In the prepivoted
coverage theorem the covariance, rank and width all use the tested data.
For an $O(n^{-2})$ coverage conclusion the concentration of these data
near the fitted face and the even coefficient of their joint law still
have to be controlled at that order.

\paragraph{A local bound for the coverage of the actual algorithm.}
Write $G_x$ for a strictly increasing change of coordinate on
nonnegative cube radii and $V(x)=G_x(M^\pm(x))$. Let $F_1$ be the
conditional cdf of $G_x(M^\pm(x^*))$ and $F_2$ the conditional cdf
of the inner ranks $H(x^*)$, both given $x$. Thus $F_1(V(x))=H(x)$,
including ties. Suppose off an exceptional set $E$ the two cdfs
are approximated by $t+A_x(t)$ and $t+B_x(t)$ within $e_1$ and $e_2$
on their central intervals. Suppose the perturbations have magnitude
at most $u\le1/8$ at $a$, are Lipschitz there with constant $u$, and
$B_x$ is continuous on the interior of its interval. Let
$T(x)=a-A_x(a)-B_x(a)$ and choose $w(x)>0$ with
$w(x)\ge16(e_1+e_2+u^2)$. It suffices that $T(x)\pm w(x)$ lie in
the first interval and that their $F_1$ values lie in the interior
of the second interval. Then
\[
 |\Pr(\text{prepivot accepts})-a|
 \le |\Pr\{V\le T\}-a| + \Pr(E)+\Pr\{|V-T|\le w\}.
\]
Indeed the strict second cdf has the same central approximation
by the left-limit argument. At each of the two endpoints
$t=T\pm w$, substitution gives
$|F_2^-(F_1(t))-(t+A_x(a)+B_x(a))|<w$. To check this, use
$|t-a|\le 2u+w$ and the upper bound
$e_2+e_1+u(2u+w)+u[e_1+u(2u+w)+2u+w+u]$; it is strictly less than
$w$ by the stated budget. Monotonicity yields acceptance if
$V\le T-w$ and rejection if $V\ge T+w$. No independence between
the tested data and the widths or either correction is needed for
this reduction.

\paragraph{Strict and inclusive ranks of the self-normalized maximum.}
Work in population-standardized coordinates. Let $M$ denote either maximum, and put
\[
 J_s(x)=P_x^*\{M(X^*)=M(x)\},\qquad
 J_s^{(2)}(x)=E_x^* J_s(X^*).
\]
The observed threshold is allowed to depend on every parent row.
For fixed $p$, $d\ge2$, $q>0$, $M_0<\infty$, $b>0$ and $\rho<1$,
assume $\max_j E|X_j|^q\le M_0$ and the degree-$d$ lift
Cram\'er condition with constants $(b,\rho)$. For every fixed $k>0$ there
is a common constant $C_k$ such that
\[
 \max_{s\in\{+,\pm\}}\bigl(E J_s(X)+ E J_s^{(2)}(X)\bigr)\le C_k n^{-k}.
\]
The empirical law is discrete throughout. The identity
$J_s(x)=P_x^*(M^*\le M(x))-P_x^*(M^*<M(x))$ includes all ties.

\emph{Proof.}
Write $Q$ for a centered, fitted law with support in the sup-norm ball
of radius $B$. Suppose the bivariate characteristic functions of
$(Y_j,Y_j^2)$ under $Q$ satisfy the gap $\rho_1<1$ on
$b_1\le\|u\|\le D$, where $D\ge2b_1$. Put
$c=(1-\rho_1^2)/(8b_1^2)$. The finite-annulus heat-kernel bound, applied to
$n^{-1/2}\sum_i(Y_{ij},Y_{ij}^2)$, gives for a ball with any center and
radius $r>0$ the upper bound
\[
 e\{r^2/c+\exp(-cnb_1^2)+2\exp(-r^2D^2n/2)\}.
\]
Indeed the Gaussian kernel $\exp(-\|z\|^2/(4r^2))$ is at least $e^{-1}$
on the ball. Its Fourier integral splits into the low-frequency
Gaussian contribution, the finite-annulus plateau, and the high-frequency
Gaussian tail.
If $v=(\sum_iY_{ij}^2)^{1/2}$ and the $j$th component equals $t$,
the raw sum pair is $(tv,v^2)$, also at $v=0$ with the zero-denominator
convention. For $0\le v\le V=\sqrt n B$ the parametrized parabola is
$(|t|+2V)$-Lipschitz. Its normalized image is covered by
$1+\lfloor V/h\rfloor$ balls of radius $r=(|t|+2V)h/\sqrt n$.
Union over the $p$ coordinates and, for the absolute maximum, both signs.
Since $|M(x)|\le\sqrt n$, one may use $r=3Bh$ for $B\ge1$. Hence for
$h\le1$ and $3BhD\ge1$, the atom is at most
\[
 4pe\left\{9 nB^3h/c+(nB/h)
        [e^{-cnb_1^2}+2e^{-n/2}]\right\}.                 \tag{J}\label{emp:rootjump}
\]

Here is how the fitted annulus follows uniformly from the population
condition. Choose $e_0>0$ with $\rho+17e_0<1$, and a fixed truncation
radius $K_0$ with $P(\|X\|_\infty>K_0)\le e_0$, using the marginal moment
bound. Uniform concentration of the bounded Fourier phases on a mesh, as
well as of the fraction outside $K_0$, gives the same finite gap for the
unnormalized empirical row law on a polynomially long annulus; the
exceptional probability is a polynomial times $e^{-c_0n}$. The same
estimate holds in the actual common-label resample, conditionally on every
good parent sample. Keeping the original mass of the discarded observations
costs at most this fraction in the characteristic-function modulus, giving
the common upper bound $\rho_1=\rho+17e_0$. This argument uses the original
untruncated empirical law to compute each cutoff. Restricting the original
monomials to $X_j,X_j^2$ is a coordinate projection, with norm comparisons
bounded by 2. A column translation by $m$ acts on frequency $(u,v)$ by
$(u+2mv,v)$ and multiplies the characteristic function by a factor of
modulus one. Both this shear and its inverse have norm at most $1+2|m|$.
Thus on $\max_{ij}|X_{ij}|\le A$ the fitted bound holds with $B=2A$,
$b_1=O(1+A)$ and any polynomial endpoint $D$ after enlarging the original
finite frequency mesh by a factor $O(1+A)$. This applies at both levels,
since twice recentering columns leaves the same residual array as centering
the resampled unshifted rows. If $A=n^a$ with $aq>k+1$, the omitted data
probability is at most $npM_0/A^q$. Take $h=n^{-H}$ with $H>k+5a+1$ and
a sufficiently large polynomial $D$ so that $3BhD\ge1$. The leading
term in \eqref{emp:rootjump} is $O(n^{1+5a-H})$ and $c b_1^2=(1-\rho_1^2)/8$. Therefore
every exponential term times its polynomial factor is $O(n^{-k})$. Both
jumps lie in $[0,1]$. Integrating the two exceptional sets gives the claim.
This controls ties of the root, as distinct from ties of the outer random
prepivot $H_{X^*}(M(X^*))$.

\paragraph{Empirical prepivoting under a sixth moment (Theorem~\ref{emp:prepivot}).}

The raw cube probability and the probability with a fitted change of level are separate inputs. Lemmas~\ref{proof:component}--\ref{proof:finiterow} supply the finite expansion, and Lemma~\ref{proof:fitwidth} controls its random boundary. The strict outer rank defined above fixes the convention in the last inversion. In the formal proof the two analytic inputs are \texttt{fixed\_raw\_cube\_endpoint} and \texttt{verified\_fitted\_rate}.
Set $h=n^{-1/2}$, $M=M^\pm$, and $s=6$ in \eqref{emp:mainrep}. Work with the regular, centered, supported generating laws $Q$ constructed above. Write $S=\operatorname{Cov}_Q(X)$, $m_j=m_j(Q)=\E_Q X^{\otimes j}$ and $F_{Q,n}(x)=\PP_Q\{M(\mathcal X)\le x\}$. All levels below range over a slightly enlarged compact central interval, and every threshold range is chosen to contain their Gaussian quantiles in its interior. Put $t_b(S)=G_S^{-1}(b)$. For a sample from $Q$, let $\widehat Q=\widehat P_{\mathcal X}$ and $\widehat S=\operatorname{Cov}_{\widehat Q}(X)=V_2-h^2UU^\top$. The two levels will use the same bounds, first with $Q=P$ after truncation and then conditionally with $Q=\widehat P_{\mathcal X}$.

\emph{1. Expansion at a fixed threshold.}
Call $K(Q,b)$ a coefficient of the following form if, for smooth scalar, linear and bilinear maps on the regular covariance and level neighborhoods,
\begin{equation}\label{emp:coefclass}
 K(Q,b)=k_0(S,b)+k_4(S,b)[m_4]+k_{33}(S,b)[m_3,m_3].
\end{equation}
The same definition applies with a scalar threshold $x$ in place of $b$. Uniformly at central thresholds the raw absolute maximum satisfies
\begin{equation}\label{empaux:raw}
 F_{Q,n}(x)=G_S(x)+h^2 A(Q,x)+O(L_6(Q)),
 \qquad L_6(Q)=n^{-2}(1+\E_Q\|X\|^6),
\end{equation}
where $A$ has form \eqref{emp:coefclass}. Indeed, apply \eqref{emp:mainrep} to $|U_j|\le x\sqrt{(V_2)_{jj}}$ for all $j$. The Gaussian reference has probability $G_S(x)$. The reflection $(U,V_2,V_3,V_4)\mapsto(-U,V_2,-V_3,V_4)$ preserves the event, and each $D_r$ changes by the sign $(-1)^r$. Thus weights one and three integrate to zero. At weight two, $D_4$ has coefficients linear in $m_4$ and in Gaussian fourth moments, and $D_3^2/2$ is bilinear in $m_3$. Replacing the $n-m$ Gaussian rows in those terms by $n$ rows changes only weight four and above. Differentiating the reference Gaussian face integrals gives the same coefficient bounds for any fixed number of derivatives in $x$ on the compact interval. In particular $h^2(|A|+|\partial_xA|)\le C L_4(Q)$ and $L_4(Q)^2\le C L_6(Q)$ by moment interpolation. The statement about derivatives concerns the smooth coefficient $A$ and requires no differentiability of $F_{Q,n}$.

\emph{2. A fitted change in probability level.}
For this proof introduce the Gaussian reference statistic $H_c=G_{\widehat S}(M(\mathcal X))$. It uses the covariance of the \emph{centered} empirical law, while $M$ retains its raw denominators. For any fixed choice of coefficient $K$ in \eqref{emp:coefclass}, there is a coefficient $D_c$ of the same form, independent of $K$, such that
\begin{equation}\label{emp:fitshift}
 \PP_Q\{H_c\le b+h^2K(\widehat Q,b)\}
   =b+h^2\{D_c(Q,b)+K(Q,b)\}+O(L_6(Q)).
\end{equation}
Here and in the verification below we may set arbitrary bounded fallback decisions outside the regular event, whose probability is $O(L_6(Q))$.

To see this, first set $K=0$. The cube faces are $\sqrt{(V_2)_{jj}}\,t_b(V_2-h^2UU^\top)$. They are smooth functions of $V_2,hU$ on the regular neighborhood and have the bounded extensions used in the moving-face argument. The Gaussian reference gives $b$ to leading order. Expanding its centering correction $-h^2UU^\top$ contributes a covariance-dependent term at weight two, with remainder $O(h^4)$ by Gaussian moments. Reflection eliminates all odd weights. In the remaining terms of weight two the two operators in step 1 again give a coefficient of form \eqref{emp:coefclass}. This gives $D_c$.

For general $K$, express $h^2K(\widehat Q,b)$ in the row marks. Writing $\bar X=hU$ and $\operatorname{sym}$ for the average over tensor permutations,
\begin{align*}
 h m_3(\widehat Q)
 &=V_3-3h^2\operatorname{sym}(U\otimes V_2)+2h^4U^{\otimes3},\\
 h^2m_4(\widehat Q)
 &=V_4-4h^2\operatorname{sym}(U\otimes V_3)
    +6h^4\operatorname{sym}(U^{\otimes2}\otimes V_2)-3h^6 U^{\otimes4}.
\end{align*}
The fitted change in level is therefore smooth in the marks and $hU$ after the same local extension. In particular $h^2m_4(\widehat Q)$ has bounded derivatives there, although the unscaled empirical fourth moment can be large. In \eqref{emp:mainrep} the reference values of $V_3,V_4$ are zero. The constant part of the level change contributes $h^2k_0(S,b)$ at the reference. A derivative in the $V_4$ slot uses a row of degree four and yields $h^2 k_4(S,b)[m_4]$. The quadratic $V_3$ part requires one degree-three derivative on each factor and yields $h^2 k_{33}(S,b)[m_3,m_3]$; the two assignments cancel the factor $1/2$ in $D_3^2/2$. A single row supplying both $V_3$ slots has degree six and belongs to the remainder. Each contribution is multiplied by the leading density of $H_c$ in probability units, which is one. Derivatives falling also on a covariance-dependent coefficient require additional weight; explicit centering terms in the two displayed tensors have either extra powers of $h$ or an unpaired $V_3$ at the reference. No such term contributes at weight two. The fitted rule is reflection-invariant and its explicit powers of $h$ at fixed marks are even, so the integrated weight-three terms vanish. The weight-four error is bounded by $C L_6(Q)$ by \eqref{emp:mainrep} and interpolation. This proves \eqref{emp:fitshift}.

\paragraph{The coefficient of a fitted change of level.}
Here is an explicit way to verify the coefficient in \eqref{emp:fitshift}.
It also specifies which derivatives of the fitted experiment a formal proof needs.
Apply \eqref{emp:mainrep} to the difference of two tests, with $K$ and
with $0$, and denote the corresponding difference of Gaussian reference
probabilities with $m$ rows removed by $H_{m,h}$. The reference probability
is regarded as a function of shifts in all four marks. Reflection makes
the contractions of weights one and three zero separately, also when
$m$ rows have been removed. Thus the only terms are
\[
 H_{0,h}(0)+nh^4 D_4 H_{1,h}(0)
       +\binom n2 h^6 D_3^2 H_{2,h}(0)+O(L_6(Q)).
\]
The following three calculations identify them. Keep standardized units
at the expansion point and write $z=h^2$. In physical marks all explicit
powers outside the Gaussian variance are integer powers of $z$ in the
two centered-tensor identities above. The Gaussian reference numerator
and scatter after $m$ omissions have covariance and value $(1-mz)S$,
respectively. Evaluation at $z=0$ in a differentiated Gaussian test
therefore means evaluating at $S$.

First, with zero higher marks the fitted change of level has first
$z$-derivative $k_0(S,b)$ at zero. The squared centered cubic and the
centered quartic contribute zero to this derivative. The Gaussian
critical value has derivative $1/f$ in the level and the test probability
has derivative $f$ in the critical value. Consequently
$H_{0,h}(0)=z k_0(S,b)+O(z^2)$.
Second, at $z=0$ the difference depends to first order on the fourth
mark as $k_4(S,b)[v_4]$ and to second order on the third mark as
$k_{33}(S,b)[v_3,v_3]$. It vanishes identically for $v_3=v_4=0$
for all shifts of the numerator and scatter. A degree-four single-row
operator can detect only the first of these terms: one third-mark
derivative, with any further numerator derivative, still vanishes.
The resulting contraction is $k_4(S,b)[m_4]$. Third, each degree-three
row operator can use at most one third-mark derivative, with no other
derivative on that row. Their composition consequently produces exactly
$2k_{33}(S,b)[m_3,m_3]$. All statements about $k_{33}$ use its symmetric
part, which gives the same quadratic form.

For clarity, Taylor remainders in $z$ here carry no inverse empirical
moments. Choose the common cube radius in the extension smooth and bounded
between fixed positive constants $c$ and $C$. Use cutoffs invariant
under $(U,V_2,V_3,V_4)\mapsto(-U,V_2,-V_3,V_4)$ and with no separate
dependence on $h$; for instance, a cutoff on the covariance perturbation
may depend on $z\|U\|^2$ with $z=h^2$. This ensures that the parity
identities hold for the extended tests. The differentiations in $z$
can also be checked directly on the Gaussian reference. For sufficiently
small mark shifts, write its total scatter as $s$, and parametrize the
shifted physical numerator as
$u=\operatorname{diag}(s)^{1/2}r\theta$,
where $\theta_j=1$ or $-1$ on the chosen cube face and
$\theta_{-j}\in[-1,1]^{p-1}$. Both reference tests then accept precisely
when $r\le q_z(r,\theta)$ for their respective fitted radii. All
possible accepted radii satisfy $r\le C$. The displayed formulas for the
centered tensors and covariance are polynomial in $z$ and smooth in the
shifts on $0\le r\le 2C$. At $z=0$ the fitted radius is independent
of $r$, including for small nonzero shifts of the higher marks.
Consequently $\partial_r q_z=O(z)$ uniformly on this compact set.
The equation $r=q_z(r,\theta)$ has one root $r_*$ there, by its endpoint
signs and strict monotonicity; the implicit function theorem gives
bounded derivatives in $z$ and the shifts to every required fixed order.
Sum over the $2p$ faces the integrals of the shifted Gaussian density
on $0\le r\le r_*$ with Jacobian
$r^{p-1}\prod_j\sqrt{s_{jj}}$. Face overlaps have zero Lebesgue
measure. The covariance of this density is $(1-mz)S$, which stays in
a compact positive-definite set for $m=0,1,2$ and $z$ small. After
substituting $r=v r_*$ the domains are fixed and compact, giving the
stated Taylor bounds by ordinary differentiation under the integral.

The finite-order derivatives of $H_{1,h}$ and $H_{2,h}$
thus differ by $O(z)$ from their respective values at zero. Multiplying
by the row coefficients costs at most
$C h^4\{1+\E\|X\|^4+(\E\|X\|^3)^2\}\le C L_6(Q)$, with
$L_6(Q)=h^4(1+\E\|X\|^6)$. The factor $1-1/n$ in
$2\binom n2h^6=h^2(1-1/n)$ costs the same. The sum of the three displayed
contributions is therefore $h^2K(Q,b)+O(L_6(Q))$. In particular, the
calculation evaluates the joint fitted test; an unconditional bias bound
for a plug-in moment would not give its coefficient.

\emph{3. Substitution of the empirical cdf.}
Let $H_E=F_{\widehat Q,n}(M(\mathcal X))$, the statistic used in Theorem~\ref{emp:prepivot}. Define
\[
 A^\circ(Q,b)=A(Q,t_b(S)),\qquad D_E(Q,b)=D_c(Q,b)-A^\circ(Q,b).
\]
Both coefficients have form \eqref{emp:coefclass}. With the same uniformity as \eqref{emp:fitshift}, we claim that
\begin{equation}\label{emp:empiricalshift}
 \PP_Q\{H_E\le b+h^2K(\widehat Q,b)\}
   =b+h^2\{D_E(Q,b)+K(Q,b)\}+O(L_6(Q)).
\end{equation}
For the proof, apply \eqref{empaux:raw} to the regular parent $\widehat Q$. In probability units $v=G_{\widehat S}(x)$ the smooth approximation to $F_{\widehat Q,n}(x)$ is
$v+h^2 A^\circ(\widehat Q,v)$, uniformly within $C L_6(\widehat Q)$ at central $v$. Its derivative differs from one by at most $C L_4(\widehat Q)$, since the Gaussian maximum density has a positive lower bound there. We may require $L_6(\widehat Q)$ sufficiently small, since $\E_Q L_6(\widehat Q)\le C L_6(Q)$. On that event, inversion about $b$ brackets the tested event by
\[
 H_c\le b+h^2\{K(\widehat Q,b)-A^\circ(\widehat Q,b)\}
                 \ \mathbin{\pm}\ C L_6(\widehat Q).
\]
Indeed $h^2(|K|+|A^\circ|+|\partial_b A^\circ|)\le C L_4(\widehat Q)$; the cost of evaluating the perturbation at a displaced level is $O(L_4(\widehat Q)^2)=O(L_6(\widehat Q))$. Monotonicity of the exact cdf extends the brackets beyond the central threshold interval and permits atoms in the conditional law.

The width is random on the tested sample. The half-sample strip bound proved above charges it to $O(L_6(Q))$: it is bounded by a constant times $h^4+\sum_i\|hX_i\|^6$, and conditioning on the half supplying a width leaves a bounded regular component in the other half. The smooth central event is precisely the fitted event of step 2 with $K-A^\circ$ in place of $K$. Applying \eqref{emp:fitshift} proves \eqref{emp:empiricalshift}. The same reasoning permits an additional, sample-dependent level displacement bounded by $C L_6(\widehat Q)$ on the regular event, since it only enlarges the two strips.

\emph{4. Conditional quantile and coverage.}
With $K=0$, apply \eqref{emp:empiricalshift} conditionally to an outer sample from $\widehat Q$. In this application the empirical cdf defining $H_E$ is computed from the outer sample's own centered law, as required by the algorithm. Thus the conditional cdf is $b+h^2D_E(\widehat Q,b)+O(L_6(\widehat Q))$. Inverting by Lemma~\ref{lem:bracket} at $a$ gives
\[
 b_a^E(\mathcal X)=a-h^2D_E(\widehat Q,a)+O(L_6(\widehat Q)).
\]
This quantile inversion follows from monotone brackets since $h^2(|D_E|+|\partial_aD_E|)\le C L_4(\widehat Q)$ and $L_4^2\le C L_6$. Regularity and the finite-frequency gap are inherited at the finitely many empirical stages by the bounded-component argument at the beginning of Section~\ref{emp:proof}. Apply \eqref{emp:empiricalshift} now under the original law with $K=-D_E$, including the extra strip for the quantile error. The two weight-two terms cancel. The original truncation costs $O(n^{-2})$ and $L_6(P)\le C n^{-2}$ under the sixth-moment bound. This proves Theorem~\ref{emp:prepivot} uniformly on $I_\eta$.

For later use, at $p=1$ the Gaussian transform $G_S=2\Phi-1$ is deterministic on the positive half-line. Hence $D_c=A^\circ$ in \eqref{emp:fitshift} by the raw expansion. The ordinary two-sided conditional quantile corresponds, in these probability units, to $a-h^2 A^\circ(\widehat Q,a)+O(L_6(\widehat Q))$ by \eqref{empaux:raw}. Applying \eqref{emp:fitshift} with $K=-A^\circ$ gives the scalar $O(n^{-2})$ ordinary coverage bound used in Section~\ref{sec:empwild}.

\subsection{Sharpness and growing-dimensional empirical coverage}\label{emp:proofhigh}
\begin{proof}[Proof of Proposition~\ref{emp:momlow}]
One may take $\mathcal P_q$ to be the laws of
$(G+A\xi J)/\sqrt{1+rA^2}$, where $G\sim N(0,1)$, $\xi$ is a fair sign and $J\sim\mathrm{Bernoulli}(r)$ are independent, $A\ge1$, $0\le r\le1/2$, and $rA^q\le1$. The proof compares the unmarked law with one member of this family at each $n$. There are four rules, so the minimum of their positive constants and the maximum of their starting sample sizes work simultaneously.
Use $X=G+A\xi J$, with $G$ standard normal, $\xi$ a fair sign, $J$ Bernoulli with parameter $\pi$, independently. Take $A=K\sqrt n$ and $\pi\in\{0,A^{-q}\}$, with a sufficiently large fixed $K$. Variance is in $[1,2]$ and the standardized $q$th moment is bounded. After division by the standard deviation the unshifted Gaussian component has mass at least $1/2$ and variance in $[1/2,1]$. By the polynomial oscillation argument after \eqref{emp:cramer}, one may choose $b$ so its characteristic modulus is at most $1/2$ beyond $b$, uniformly in the variance and $d=2,3,4$. The remaining mass gives a mixture modulus at most $3/4$. Positive rescaling preserves every decision. Conditional on $j$ spikes, the acceptance probability $g_j$ is independent of $\pi$. With $\lambda=nA^{-q}\le K^{-q}$, Lemma~\ref{proof:onemark} gives
\[
 C_{A^{-q}}(a)-C_0(a)=\lambda(g_1-g_0)+O(\lambda^2),\qquad g_0\to a .
\]
For every $q>2$, the moment and rare-event estimates used here follow from
$\E|G+A\xi J|^q\le 2^{q-1}(\E|G|^q+A^q\pi)$, its variance equals
$1+A^2\pi\le 2$ for $A\ge1$, and
$n\pi=K^{-q}n^{1-q/2}\to0$. The probability of at least two marks is
bounded by $\binom n2\pi^2$. Conditional on the number of marks,
the marked locations are uniform and the common rescaling has no effect on the decisions.
It therefore suffices to show a fixed separation in the one-mark calculation for each of the four rules.

We show that $g_1$ is separated from $a$ at a level in every $I_\eta$. The following probability limits use first $n\to\infty$, then $K\to\infty$, in the sense of a vanishing iterated upper limit of the error probability.

With one original spike of sign $\sigma$, the observed root approaches $\sigma$. If the outer sample draws it $k\ge1$ times its root approaches $\sigma(k-1)/\sqrt k$. If $k=0$ its root diverges with sign $-\sigma$. Indeed the normalized numerator is $\sigma K(k-1)+O_P(1)$ and, for fixed $k\ge1$, the square root of the quadratic average is $K\sqrt k+O_P(1)+o_P(1)$ in these successive limits. On omission the quadratic average is tight, since the per-row shift is $K/\sqrt n$. The Gaussian noise terms are tight uniformly in $K$ in this argument: the counts are independent of the Gaussian entries, the numerator noise has second moment bounded by $\E n^{-1}\sum(N_i-1)^2\le1$, and the resampled Gaussian quadratic average has bounded expectation. Conditioning on any fixed count of limiting positive probability preserves tightness. Conditional Markov bracketing transfers these joint estimates to conditional bootstrap probabilities on the original data.

Write $Z\sim\mathrm{Poisson}(1)$, the limiting count. At $a=1/2$, since $\PP(Z\in\{1,2\})>0.55$, the ordinary absolute cutoff is below $0.9$ with probability tending to one in the iterated limit. The original absolute root approaches one. Thus $g_1\to0$ for the ordinary two-sided procedure.

For the empirically prepivoted procedure a separate check is necessary because the inner rank is random. With one original spike, the observed absolute root approaches one. Its empirical rank $H_E(\mathcal X)$ tends in the iterated limit to
\[
 w=\PP(Z\in\{1,2\})=\frac{3}{2e}>0.55 .
\]
Indeed only outer counts one and two have limiting absolute roots strictly below one; all other counts lie strictly above one. For an outer count $k=1$ or $2$, the outer sample has $k$ copies of the same spike. Conditional on that count the inner count $L$ has law $\operatorname{Bin}(n,k/n)$, tending to $\operatorname{Pois}(k)$. At fixed $L=l\ge1$ the inner absolute root approaches $|l-k|/\sqrt l$, while at $l=0$ it diverges. To see this, centering the outer rows subtracts $k$ spike units from the inner sum, and its leading quadratic denominator contains $l$ spike squares. At each fixed pair of counts the Gaussian remainder in the numerator divided by $\sqrt n$ and the Gaussian quadratic average are tight by conditional second-moment bounds; fixed count conditioning costs only a bounded factor. Truncating the count tails at a large fixed integer and then using conditional Markov bounds gives the same comparisons for the conditional ranks.

For $k=1$ the outer absolute root approaches zero. Only $l=1$ can give an inner root at or below it in the limit, so the inner rank is at most $e^{-1}+o_P(1)$. For $k=2$ the outer absolute root approaches $1/\sqrt2$; exactly $l=2,3$ give strictly smaller limiting values. Its inner rank tends to $(2+4/3)e^{-2}<0.46$. All these comparisons are in the iterated limit. Thus, on original one-spike data, the conditional probability of an outer rank below $0.50$ is at least $w-o_P(1)>1/2$ with probability tending to one. The outer median rank is below the observed rank with probability tending to one. This gives $g_1\to0$ also for the empirical prepivot at $a=1/2$.

For the one-sided procedures choose any fixed $a\in I_\eta\cap(0.4,0.6)$ distinct from $1/2$. With a positive spike the outer $0.9$-quantile is below $0.9$, since $\PP(Z\le2)>0.91$. With a negative spike the outer $0.1$-quantile exceeds $-0.9$, since $\PP(Z\ge3)<0.081$. These strict bounds suffice for the ordinary procedure. For the double procedure we verify that its calibrated level is at most $0.9$ for a positive spike and at least $0.1$ for a negative spike. If $I_{\eta/2}$ already enforces these bounds, there is nothing to estimate. Otherwise evaluate $K_{\mathcal X}$ at these two levels. On an outer omission the inner centering removes the common shift; the inner critical value is tight whereas the outer root diverges with sign $-\sigma$. On an outer count of one the outer root approaches zero. The inner count then again tends to Poisson(1), and the inner roots at fixed positive counts $l$ approach $\sigma(l-1)/\sqrt l$ (at $l=0$ the sign of divergence is $-\sigma$). This follows from the same numerator and denominator calculation: conditional on the outer sample the centered Gaussian component of the inner normalized sum has variance bounded by the outer Gaussian quadratic average, which is tight. Fixed count conditioning again costs a bounded factor. In particular the inner $0.9$-quantile is positive and bounded away from zero for a positive spike, and the inner $0.1$-quantile is negative and bounded away from zero for a negative spike, since $\PP(Z\ge2)>0.26$. Consequently, except with vanishing probability in the iterated limit, on the positive-sign data $K_{\mathcal X}(0.9)\ge\PP(Z\le1)-o_P(1)>0.7$, and on the negative-sign data $K_{\mathcal X}(0.1)\le\PP(Z\ge2)+o_P(1)<0.3$. The asserted bounds on the calibrated level follow. Both one-sided procedures thus accept the negative spike and reject the positive spike in the iterated limit, so $g_1\to1/2$ in that limit.

Choose $K$ fixed and large enough that $|g_1-g_0|$ stays above a fixed positive constant for large $n$ and the $O(\lambda^2)$ term is smaller than half the resulting linear lower bound. At least one of the two absolute coverage errors is then at least $c\lambda$, as asserted.
\end{proof}

\begin{lemma}[A sufficient condition for coverage to tend to one]\label{proof:overcov}
Let $M$ be the observed statistic, $M^*$ its outer bootstrap statistic and $a_0>0$ a fixed rank. If some deterministic $s_n$ satisfies
$\PP(M>s_n)\to0$ and $\PP(M^*\le s_n)\to0$ under the joint experiment, every conditional outer quantile evaluated at a possibly random rank $b\ge a_0$ covers with probability tending to one, uniformly over these ranks.
\end{lemma}
\begin{proof}
Let $F^*(s_n)=\PP(M^*\le s_n\mid\mathcal X)$. Markov's inequality gives
$\PP(F^*(s_n)\ge a_0)\le\PP(M^*\le s_n)/a_0$.
On $F^*(s_n)<a_0$, every left quantile in question is at least $s_n$. Thus the noncoverage probability is bounded by the sum of the two given error probabilities with the second divided by $a_0$.
\end{proof}

\begin{lemma}[A rank advantage after omission]\label{proof:relabelling}
Let $S$ be a set of $m$ labels among $n$, $1\le m\le n/2$. Fix a list of $n$ labels missing at least one member of $S$. The chance that $n$ independent uniform draws from the list hit every surviving member of $S$ exceeds the chance that $n$ independent uniform labels hit all of $S$ by at least $e^{-2m}$.
\end{lemma}
\begin{proof}
Choose a missing label $i_0$. Select one position for each surviving label in $S$ and extend the resulting injection to a permutation of all $n$ labels onto the $n$ positions. Apply this permutation to a fresh uniform label draw. The image hits all surviving marks whenever the original draw hits $S$, and also on the disjoint event that every label in $S\setminus\{i_0\}$ occurs exactly once and all other draws lie outside $S$. The second event has probability
\[
 \prod_{k=0}^{m-2}(1-k/n)\,(1-m/n)^{n-m+1}
 \ge(1-m/n)^n\ge e^{-2m}.
\]
The empty product equals one. The final inequality follows from $\log(1-x)\ge-2x$ on $[0,1/2]$.
\end{proof}

\begin{proof}[Proof of Theorem~\ref{emp:dim}\textup{(i)} for direct quantiles]
For $n\ge3$ put $L=(\log n)^{5/8}$, $A=\sqrt n\,L$, $\pi=A^{-4}$, and $s_n=(\log n)^{9/16}$. Take independent entries $X=G+A\xi J$, where $G$ is standard normal, $J$ is Bernoulli with parameter $\pi$, and $\xi$ is a fair sign, all independent. The variance is $1+A^{-2}$ and $\E X^4=4+6A^{-2}\le4(1+A^{-2})^2$, so the standardized fourth moment is at most four. For each $n$ every positive exponential moment of $|X|$ exists. The first two sample sizes can use standard Gaussian entries.

\emph{The resampled maximum.}
Let $N_i$ be the Efron counts, $O=\{i:N_i=0\}$, and $c=e^{-1}/2$. The expected omitted fraction is $(1-1/n)^n$. Two distinct omission indicators have covariance $(1-2/n)^n-(1-1/n)^{2n}\le0$, so $\operatorname{Var}(|O|/n)\le 1/n$. Consequently $\PP(|O|<cn)\to0$. Given the counts, the probability that a column contains exactly one spike, negative and in $O$, is $|O|\pi(1-\pi)^{n-1}/2$. Columns are independent conditional on the counts. On $|O|\ge cn$, the probability that no such column exists is at most $\exp\{-cnp\pi(1-\pi)^{n-1}/2\}$.

Choose the first such column when one exists. Selection uses the counts and marks only, so its Gaussian noise vector is still standard normal. Its bootstrap numerator divided by $\sqrt n$ is $L+Z_N$, where $Z_N=n^{-1/2}\sum_i(N_i-1)G_i$. Its squared denominator divided by $n$ is $Q_N=n^{-1}\sum_i N_i(G_i-\bar G+A/n)^2$. Conditional on the counts and marks,
\[
 \E Z_N^2=n^{-1}\sum_i(N_i-1)^2,\qquad
 \E Q_N=1-1/n+(A/n)^2 .
\]
If $|Z_N|<L/2$ and $Q_N<L^2/(4s_n^2)$, the selected root exceeds $s_n$. Its positive numerator also guarantees a positive denominator. By Chebyshev's and Markov's inequalities and $\E[n^{-1}\sum_i(N_i-1)^2]=1-1/n$, either bootstrap maximum satisfies
\[
\begin{split}
 \PP(M^*\le s_n)\le {}&\PP(|O|<cn)+\exp\{-cnp\pi(1-\pi)^{n-1}/2\}\\
 &+4(1-1/n)/L^2+4(s_n/L)^2\{1-1/n+(A/n)^2\}.
\end{split}
\]
The right side vanishes because $n\pi\to0$, $np\pi\asymp\sqrt{\log n}$, $s_n/L\to0$ and $A/n\to0$.

\emph{The observed maximum and the quantile.}
Conditional on the magnitudes in a column, its independent fair signs and $\cosh u\le e^{u^2/2}$ give the two-sided self-normalized tail bound $2e^{-s^2/2}$. A union bound gives $\PP(M^\pm>s_n)\le2p e^{-s_n^2/2}\to0$. The one-sided maximum is smaller. Apply Lemma~\ref{proof:overcov} with $a_0=\eta/2$. Uniform overcoverage implies that the limiting supremum error on $I_\eta$ is $1-\eta$: the lower endpoint attains it asymptotically and every error is at most $1-\eta$.

\emph{The projected Cram\'er gap.}
For $\sigma^2=1+A^{-2}\le2$ and $Y=X/\sigma$, consider the phase $sY+t(Y^2-1)$. The constant term has unit modulus after exponentiation. For the unshifted Gaussian component, completing the square gives
\[
 \left|\E e^{i(uG+vG^2)}\right|^4
 =\frac{\exp\{-2u^2/(1+4v^2)\}}{1+4v^2}
 \le\frac1{1+4v^2+2u^2}.
\]
With $u=s/\sigma$, $v=t/\sigma^2$, the last denominator is at least $1+w$, $w=s^2+t^2$. For $0\le w\le1$, integrating $\tfrac14(1+w)^{-5/4}$ gives $1-(1+w)^{-1/4}\ge w/24$; monotonicity gives at least $1/24$ for $w\ge1$. The unshifted component has mass at least $1/2$ for all sufficiently large $n$. The triangle inequality for the mixture therefore bounds its characteristic modulus by $1-\min(1,w)/48$. On any projection with $\sum_j w_j\ge1$, the independent-coordinate product is at most $\exp\{-\sum_j\min(1,w_j)/48\}\le e^{-1/48}$. This verifies (C) uniformly over the dimension.

For the envelope claims after the theorem, write $\pi=A^{-4}$. The spike alone has $\psi_1$ norm $A/\log(1+1/\pi)$. The triangle inequality adds at most the constant $\|G\|_{\psi_1}$, and $\PP(|X|\ge A/2)\ge \pi\PP(|G|\le A/2)$ gives the reverse order. Standardization changes both bounds by bounded factors. For a single row, independence gives $\PP(\max_j|X_{ij}|\ge A/2)\ge c p\pi$ because $p\pi\to0$. Hence $\E\max_j|X_{ij}|^4\ge cp$. More generally a row-maximum $L^r$ envelope for any fixed $r>2$ must have $B_n^2/n^{1-2/r}\gtrsim (\log n)^{5/4+1/r}$. This also rules out convergence of the polynomial-envelope bound in \citet[Proposition~4.3]{CCK}.

At a fixed error probability, the first rate in \citet[Theorem~1]{Deng} tends to zero only if
\[
 M^4(\log p)^2\log^3(np)=o(n).
\]
Under this requirement their sample-maximum threshold in condition (10) is $o(\sqrt n)$. A column containing one spike occurs with probability tending to one, and the Gaussian noise on that selected column has maximum $o_P(A)$. Consequently $\max_{ij}|X_{ij}|\ge A/2$ with probability tending to one. The alternative rate in the same theorem uses $\E\max_j|X_{ij}|^4\ge cp$. Neither bound vanishes. In the selected column the centered spike still has magnitude at least $A/2$ with probability tending to one. The term $(\max_{ij}|X_{ij}-\bar X_j|\log p)^2/n$ in \citet[Theorem~3.2]{CCKo} therefore also fails to vanish. The comparison Gaussian has correlation matrix $I_p$ here.
\end{proof}
\begin{proof}[Proof of Theorem~\ref{emp:dim}\textup{(ii)} for all four rules]
Take independent standard normals $G,Z$ and a fair sign $\xi$. Use independent entries $X=G+V$, with $V=\xi e^Z$ for the fixed law and $V=\xi\min(e^Z,2n^2)$ for the triangular law. Both are symmetric. The bound $|X|\le |G|+e^Z$ gives a uniform moment of every fixed polynomial order. For the fixed law, on $\{G\le0,\xi=-1\}$ one has $|X|\ge e^Z$ and $\E\exp(t e^Z)=\infty$ for $t>0$. In the capped law, $|X|\le|G|+2n^2$ gives every exponential moment at each $n$. The density is $x\mapsto\E\phi(x-V)$; every derivative of $\phi$ is bounded, so differentiation under the expectation proves smoothness.

\emph{An isolating column for each row.}
Fix a row $i$. A column isolates it if $X_i<-n^2$ and every other entry has magnitude at most $\sqrt n$. For either choice of $V$, the event $G_i\le0$, $\xi_i=-1$, $Z_i>2\log n$ gives $X_i<-n^2$. The probability that any of the other entries exceeds $\sqrt n$ in magnitude is at most $(n-1)\E |X|^4/n^2$. By independence between rows, a column therefore isolates $i$ with probability $q_n\ge(1-O(n^{-1}))\bar\Phi(2\log n)/4$. By independence between columns, the probability that some row fails to have an isolating column is at most $n e^{-p q_n}$. This tends to zero since $p=\lceil e^{3(\log n)^2}\rceil$ and the Gaussian tail estimate gives $p q_n/\log n\to\infty$.

\emph{How an omitted row changes the quantile.}
An Efron draw uses every row only when its indices form a permutation, an event of probability $n!/n^n\le 2^{-\lfloor n/2\rfloor}$. If it omits a row $i$, take its isolating column, put $d=-X_i/n\ge n$, and center by the observed column mean. Every resampled entry then lies in $[d-2\sqrt n,d+2\sqrt n]$. For large $n$ the resampled root is at least
\[
 \sqrt n\,\frac{d-2\sqrt n}{d+2\sqrt n}
 \ge \sqrt n\,\frac{1-2/\sqrt n}{1+2/\sqrt n}.
\]
Thus $\PP(M^*\le3\log n)\to0$. By the sign bound in \textup{(i)}, $\PP(M^\pm>3\log n)\le2p\exp\{-9(\log n)^2/2\}\to0$. Lemma~\ref{proof:overcov} applies to the direct quantiles.

\sechead{The smallest attainable rank}
For any parent $x$, including an array with repeated rows, all $n!$ permutations of the row indices give centered sums equal to zero. The zero-denominator convention therefore gives $H_E(x)\ge\gamma_n:=n!/n^n$. On the event that every row has an isolating column and $M^\pm(\mathcal X)\le3\log n$, every nonpermutation gives an absolute maximum strictly larger than the observed one for large $n$. Hence
\[
 H_E(\mathcal X)=\gamma_n\le H_E(\mathcal X^*)\quad\text{for every outer draw}.
\]
Every lower quantile $b_a^E(\mathcal X)$ is at least $\gamma_n$, even if it equals the observed rank. Algorithm~\ref{alg:ep} accepts at every central level. The event has probability tending to one, which proves both limits in \eqref{emp:failure}.

\emph{A uniform characteristic-function gap for both laws.}
In both cases the variance $\sigma^2=1+\E V^2$ lies in $[1,U]$, $U=1+e^2$. On $Z\le0$, which has probability $1/2$, the shift satisfies $|V|\le1$. Given $V=v$, the nonconstant part of the standardized phase is $aG+bG^2$, where $b=t/\sigma^2$ and $a=s/\sigma+2vb$. For $|v|\le1$, $s^2+t^2\le9U^2(a^2+b^2)$. The Gaussian bound in (i) now gives a deficit of at least $c_U\min(1,s^2+t^2)$ on this event. Average over $V$ (or over $Z,\xi$), and apply the independent-coordinate product bound in (i). The resulting constants are common to the fixed and capped laws.
\end{proof}

\begin{proof}[Proof of Theorem~\ref{emp:dim}\textup{(i)} for the prepivoted rule]
Keep $A,L,s_n$ from the direct calculation and abbreviate $s=s_n$, $t=\sqrt{\log n}$. Write $M_0,M_1,M_2$ for the observed, outer and inner absolute maxima. We compare the observed rank $\PP_N(M_1\le M_0)$ to the refitted rank $\PP_K(M_2\le M_1)$, where the subscripts denote successive resampling probabilities with all preceding variables fixed.

\sechead{Marked rows}
Mark cell $(i,j)$ when $J_{ij}=1$. Write $S$ for the set of marked rows, $m=|S|$ and $W$ for the number of marked cells. Since $m\le W$ and $W$ is binomial with mean $npA^{-4}\sim t$,
\[
 \PP(m>2t)\le e^{-2t}\E e^W
 \le \exp\{-2t+(e-1)npA^{-4}\}=o(1).
\]
Write $R_n=\{m\le2t\}$. The probability of two marked cells in a common row or a common column is at most their expected pair count, $O(t^2/n+t^2/p)$. We will use the stronger fact that this is $o(e^{-8t})$.

Let $N_i$ and $K_i$ count copies of original row $i$ after the outer and inner draws. Thus $N\sim\mathrm{Mult}(n,\mathbf1/n)$ and $K\mid N\sim\mathrm{Mult}(n,N/n)$. Define
\[
 E_0=\{N_i>0\text{ for all }i\in S\},\qquad
 E_1=\{K_i>0\text{ whenever }i\in S,\ N_i>0\}.
\]
The omitted negative mark used in the direct calculation implies $E_0^c$. Hence $\PP(E_0)=o(1)$. In the following resampling probabilities the marks and original data are fixed. The row indices are drawn independently of the data generation.

\sechead{Relabeling the inner draw}
On $R_n$, for any outer draw missing a marked row $i_0$ and all sufficiently large $n$, we claim
\begin{equation}\label{emp:rank-gap}
 \PP_K(E_1)\ \ge\ \PP_N(E_0)+e^{-2m}.
\end{equation}
Indeed $m\le n/2$ on $R_n$ for all sufficiently large $n$. Apply Lemma~\ref{proof:relabelling} to the fixed outer list. The probabilities there are exactly the two terms in \eqref{emp:rank-gap}.

\sechead{Comparing the ranks}
The two joint estimates needed for the comparison are
\begin{equation}\label{emp:rank-leak}
 \PP(R_n,E_0^c,M_1\le s)+\PP(R_n,E_1,M_2>s)=o(e^{-4t}).
\end{equation}
We prove them below. Let $\delta_n=e^{-4t}/2$. By Markov's inequality, outside an event of probability $o(1)$ over the original data and outer draw, on $R_n$ we have both
\[
 \PP_N(E_0^c,M_1\le s)<\delta_n,\qquad
 \PP_K(E_1,M_2>s)<\delta_n.
\]
Indeed, the sum of the two exceptional probabilities is at most the left side of \eqref{emp:rank-leak} divided by $\delta_n$. By the sign bound and the direct calculation, $M_0\le s<M_1$ with probability tending to one. Intersecting these events with $R_n\cap E_0^c$ gives
\begin{align*}
 H_E(\mathcal X)&\le\PP_N(E_0)+\delta_n,\\
 H_E(\mathcal X^*)&\ge\PP_K(E_1)-\delta_n
 \ge\PP_N(E_0)+e^{-2m}-\delta_n
 \ge\PP_N(E_0)+\delta_n.
\end{align*}
Thus $\PP\{H_E(\mathcal X^*)<H_E(\mathcal X)\}=o(1)$. By the strict outer comparison in Algorithm~\ref{alg:ep} and a final application of Markov's inequality,
\[
 \sup_{a\in I_\eta}\PP\{H_E(\mathcal X)>b_a^E(\mathcal X)\}
 \le \eta^{-1}\PP\{H_E(\mathcal X^*)<H_E(\mathcal X)\}=o(1).
\]
This proves the first limit in \eqref{emp:failure}. Evaluating the error at $a=\eta$ and using the universal upper bound $1-\eta$ gives the second.

\sechead{Proof of the two joint estimates}
We bound both events on the same probability space, with the original sample and both resampling draws. Only collisions within a column have to be excluded. Their probability is at most
\[
 pn^2\pi^2=(pn\pi)(n\pi)\le (t+1)/n\le e^{-10t}
\]
for all sufficiently large $n$, since $p=\lceil n(\log n)^3\rceil$ and $\pi=A^{-4}$. We retain the notation $N,K$ for the original row counts after one and two draws. Let $\mathbf 1$ be the vector of unit counts.

\sechead{An exponential bound for both draws}
For deterministic $u_1,\ldots,u_n$ with $\max_i|u_i|\le1/16$ and any real $b$,
\begin{equation}\label{emp:rank-counts}
 \PP_{N,K}\left(\max_{w\in\{\mathbf 1,N,K\}}\sum_i w_i u_i>b\right)
 \le 3e^{-b}\prod_i(1+u_i+9u_i^2).
\end{equation}
Indeed, put $B(x)=e^x-1$. The conditional exponential moment for $K$ is
\[
 \E_K\exp\Big(\sum_i K_i u_i\Big)
 =\Big(n^{-1}\sum_i N_i e^{u_i}\Big)^n
 \le\exp\Big(\sum_i N_i B(u_i)\Big).
\]
Repeating the calculation for $N$ bounds the joint moment by $\exp(\sum_i B(B(u_i)))$. This also bounds the moments for $N$ and $\mathbf 1$ because $B(x)\ge x$. For $|x|\le1/16$, the inequality $0\le B(y)-y\le y^2$ for $|y|\le1/2$ first gives $|B(x)|\le 2|x|$ and $x\le B(B(x))\le x+5x^2$. Hence $|B(B(x))|\le 2|x|$ and $e^{B(B(x))}\le 1+x+9x^2$. Exponential Markov bounds for the three sums give \eqref{emp:rank-counts}.

Given the marks, take $u_i=\ind_{\{i\in S\}}/16$ and $b=12t$. Each marked factor is at most $e$. On $R_n$ the bound is at most $3e^{-12t+m}\le 3e^{-10t}$. Thus, outside this exceptional event on $R_n$,
\[
 U=\sum_{i\in S}N_i\le192t,\qquad V=\sum_{i\in S}K_i\le192t .
\]

\sechead{Gaussian sums and sums of squares}
In column $j$ first restrict to $\max_i|G_{ij}|\le10t$, at cost at most $2ne^{-10t^2}$. Put $\lambda=t/\sqrt n$ and use \eqref{emp:rank-counts} with $u_i=\lambda h(G_{ij})$, where $h(x)$ is one of $\pm x,\ \pm(x^2-1)$. The smallness requirement holds eventually since $\lambda(1+100t^2)\to0$. For each choice, $\E h(G)=0$ and $\E h(G)^2\le2$. The factors on the right of \eqref{emp:rank-counts} are nonnegative everywhere. We may therefore remove the restriction when integrating that product. Independence gives an upper bound $(1+18\lambda^2)^n\le e^{18t^2}$ for its expectation.

Taking $b=100t^2$ and summing the four bounds over the columns, we obtain, for every $j$ and $w\in\{\mathbf 1,N,K\}$,
\[
 \max_i|G_{ij}|\le10t,\quad
 \Big|\sum_iw_iG_{ij}\Big|\le B_n,\quad
 \Big|\sum_iw_iG_{ij}^2-n\Big|\le B_n,\qquad B_n=100t\sqrt n ,
\]
except on a set of probability at most $p(2n+12)e^{-10t^2}\le28e^{-10t}$ for large $n$. Here $p\le2n^4$ suffices. These bounds allow the two resampled sums to share rows.

\sechead{Outer omission}
Write $\bar X_{N,j}=n^{-1}\sum_iN_iX_{ij}$. The outer draw subtracts $\bar X_j$ and the inner draw subtracts $\bar X_{N,j}$ from each original entry, since the first centering cancels on recentering. The respective numerators before taking absolute values are $\sum_i(N_i-1)X_{ij}$ and $\sum_i(K_i-N_i)X_{ij}$.

Suppose $E_0$ fails. Choose a column containing a mark in an omitted row. That mark is unique in its column. The outer absolute numerator is at least $A-2B_n$, while the denominator is at most
\[
 \sqrt{n+B_n}+\sqrt n\,|\bar X_j|\le4\sqrt n
\]
eventually, since $|\bar X_j|\le(B_n+A)/n$. Consequently $M_1>s$, as $t=o(s)$ and $s=o(L)$.

\sechead{Inner retention}
Suppose $E_1$ holds. In a column with no mark in the outer sample the inner absolute numerator is at most $2B_n$. By the reverse triangle inequality its denominator is at least
$\sqrt{n-B_n}-B_n/\sqrt n\ge\sqrt n/2$ eventually. In any other column a marked row survives both draws. Its centered magnitude, and hence the inner denominator, is at least
\[
 A-10t-|\bar X_{N,j}|\ge A/2,\qquad
 |\bar X_{N,j}|\le (B_n+192tA)/n
\]
for large $n$. The absolute numerator is at most $2B_n+(U+V)A\le2B_n+384tA$. In either case the ratio is $O(t)=o(s)$, so $M_2\le s$.

Each probability in \eqref{emp:rank-leak} is therefore at most $(1+3+28)e^{-10t}$. Dividing each by $\delta_n$ gives at most $64e^{-6t}\to0$, as required.
\end{proof}

\paragraph{A light-tail comparison for direct empirical quantiles.}
For example, suppose the iid centered, standardized rows satisfy $|Y_{ij}|\le K$ for a fixed $K$, and $d_n=\log(enp)$ satisfies $d_n^7=o(n)$. Let $L_n$ be the one-sided or absolute maximum of the linear standardized sum and $L_n^*$ its centered empirical counterpart. The Gaussian rectangle and empirical bootstrap bounds in \citet[Propositions~2.1 and~4.3]{CCK} approximate both laws by the same Gaussian maximum law, in probability conditionally for $L_n^*$. For the absolute maximum take symmetric rectangles in the original $p$ coordinates.

Here is the additional studentization argument. Write $\epsilon_n=\sqrt{d_n/n}$. Hoeffding's inequality and a union bound give $\max_j|n^{-1}\sum_iY_{ij}^2-1|=O_P(\epsilon_n)$ and $\max_j|\bar Y_j|=O_P(\epsilon_n)$. In a centered empirical draw the summands have absolute value at most $2K$, and the conditional expected average square is $n^{-1}\sum_iY_{ij}^2-\bar Y_j^2$. Conditional Hoeffding therefore gives the same scale bound for the bootstrap quadratic denominators, in joint probability. The largest absolute linear sum is $O_P(\sqrt{d_n})$ in both experiments by the same inequality. Consequently each maximum changes on insertion of its denominators by $O_P(d_n/\sqrt n)$. The Gaussian anti-concentration inequality \citep{Nazarov} bounds the probability of a strip of this width, multiplied by any fixed constant, by $O(d_n^{3/2}/\sqrt n)=o(1)$. Bounding the complement of each fixed-width event first and then increasing that constant transfers the Gaussian comparisons to the self-normalized maxima. For the empirical law, Markov's inequality transfers a joint exceptional probability to a conditional one in probability. Uniform cdf comparison now brackets every central empirical quantile between the Gaussian quantiles at ranks $a\pm o_P(1)$ and gives uniformly vanishing coverage error for the direct procedure. The $g_n$ identity transfers the same conclusion to the Student statistic.

\subsection{One-sided coverage of the full-sample ordinary wild quantile}\label{proof:wild-verified}
We give the reduction to the analytic bounds in the formal companion, including the random endpoints at which the cdf must be evaluated. The constants below depend on $M,\kappa,K,B_W,\eta$. Positive coordinatewise rescaling leaves every observed and resampled ratio unchanged, so use standardized rows $Y_i$ with unit marginal variances. Let $G(t)=P(\max_j Z_j\le t)$ for $Z\sim N(0,R)$, $q(b)=G^{-1}(b)$, and $r=D^{3/2}/\sqrt n$. The Gaussian maximum has a continuous, strictly increasing cdf because $R\succ0$. It suffices to consider $r$ smaller than a fixed constant, and $n\ge2$, as absolute coverage error is bounded by one.

\paragraph{The retained coordinates.}
Set $c=1/4$, $m=\lceil4\log(e/r)\rceil$, and put
\[
 t_0=\frac{c\sqrt n}{mD},\qquad
 t_1=\frac{c\sqrt n}{m\sqrt D},\qquad
 t_2=\frac{c\sqrt n}{\sqrt D}.
\]
Retain column $j$ if its largest absolute entry is at most $t_2$, at most one absolute entry exceeds $t_1$, and
\[
  n^{-1}\sum_iY_{ij}^2\ind_{\{t_0<|Y_{ij}|\le t_1\}}\le (mD)^{-1}.
\]
Let $S$ be the resulting random set. Write $F_{*,S}(t)$ for the conditional probability that all retained wild scores are at most $t$, taking this probability to be one for $S=\varnothing$. Every fitted score uses the actual centered column and its recomputed denominator. The trimming only enters the estimates below.

\paragraph{Three estimates used at a central level.}
Fix $a\in I_\eta$ and write $s=q(a)$. The following bounds are uniform in $a$.
\begin{enumerate}
\item The deterministic-reference comparison gives
\[
 |P(M_n\le s)-G(s)|\le C r.                                      \tag{W1}\label{w:pop}
\]
It first compares the self-normalized maximum to a maximum of sums of truncated rows. The comparison of that linear maximum with $G$ is summed over intersections of coordinate exceedances. Gaussian intersection probabilities weight the individual errors, so there is no prefactor $p$ in (W1).
\item Write $I_1,I_2$ for fixed halves of sizes differing by at most one. There are nonnegative widths $U_b=U_b((Y_i)_{i\in I_b})$ and a sample event $E$, with $P(E)\le Cr$, such that on $E^c$
\[
 |F_{*,S}(t)-G(t)|\le U_1+U_2
 \quad\text{whenever }G(t)\in I_{\eta/2}.                         \tag{W2}\label{w:fit}
\]
Moreover $\sum_b EU_b\le Cr$. For $s\ge3$, the same sum of means is at most $Cr$ under each pair of half-sample tilts $Q_{b,j}$, defined on its own half by
\[
 \frac{dQ_{b,j}}{dP^{\otimes |I_b|}}(y)\ \propto \exp\!\left\{\frac{s}{\sqrt n}\sum_{i\in I_b}y_{ij}\ind_{\{|y_{ij}|\le t_2\}}\right\}.
\]
The linear fitted comparison pays for the empirical covariance and third-order Taylor errors on retained intersections. A separate denominator comparison bounds the probability of changing a fitted decision upon replacing its quadratic scale. Their exceptional probabilities add, as do their widths on each half. Both comparisons are uniform on $I_{\eta/2}$, which permits evaluation at the two random endpoints below.
\item For any two sample-dependent thresholds with Gaussian ranks at least $\eta/2$, the joint probability of a discarded coordinate reaching the smaller of the two thresholds in the observed or fitted experiment is $O(r^2)$. This estimate integrates over data and weights. Markov's inequality therefore bounds by $O(r)$ the probability of a conditional deletion loss exceeding $r$. A column is charged only if it can affect the decision. The one-large-entry and two-large-entry estimates have different costs; the middle sum in the definition of $S$ is controlled by a two-row bound.
\end{enumerate}

\begin{lemma}[Crossing a fitted quantile]\label{proof:crossing}
Suppose $G(s)=a$ and $t_-\le s\le t_+$ are possibly random. For a lower conditional $a$-quantile $c_a^*$ write $B$ for the event that its conditional cdf fails either inequality $F_*(t_-)<a\le F_*(t_+)$. Then
\[
 |e_1^+(a)|\le |\PP(M_n\le s)-a|+\PP(B)+\PP(t_-<M_n\le t_+).
\]
\end{lemma}
\begin{proof}
Outside $B$ the quantile lies in $(t_-,t_+]$. The decisions at $s$ and at the fitted quantile can differ there only in the displayed strip. Taking expectations proves the claim, with no independence assumption.
\end{proof}

\begin{proof}[Proof of Theorem~\ref{wild:th-single}]
Put $U=U_1+U_2$, $v=\min\{\eta/8,r+U\}$ and $t_\pm=q(a\pm4v)$. Both ranks are in $I_{\eta/2}$. Define
\[
 H=\max\bigl\{|F_{*,S}(t_-)-(a-4v)|,\,
                      |F_{*,S}(t_+)-(a+4v)|\bigr\}.
\]
Apply Lemma~\ref{proof:crossing} with the full conditional cdf. Bounding the strip with the two half-sample widths and the failure event with the retained cdf gives
\begin{equation}\label{w:cross}
 |P(M_n\le c_a^*)-a|
 \le |P(M_n\le s)-a|+P\{H>r+U\}+Cr .
\end{equation}
Here is how the estimate uses the two endpoints. Off the exceptional events, when the cap is inactive the lower fitted cdf is strictly below $a$ and the upper cdf is at least $a$. Monotonicity brackets the exact left quantile between $t_-$ and $t_+$ even when the fitted law has jumps. Activation of the cap has probability $O(r)$ by the ordinary mean bound on $U$. The deletion estimate in part~3 permits using the full fitted cdf. The Gaussian inverse on the central range satisfies $\sqrt{\ell}\,|t_\pm-s|\le C v$. The crossing estimate conditions on the half that determines each width, bounds the decision change using the other half, then integrates the widths under the winning-coordinate tilts of part~2. This last step accounts for using the same observations to form $M_n$ and $c_a^*$. It is the probabilistic content of \eqref{w:cross}.

By (W2), $H\le U$ on $E^c$, so $P\{H>r+U\}\le Cr$. By (W1) and $G(s)=a$, the first term in \eqref{w:cross} is at most $Cr$. The constants are independent of $n,p,a$. Taking the supremum over $a$, and using the unit coverage bound when $r$ is bounded away from zero, proves \eqref{wild:single-rate}.
\end{proof}

\paragraph{Analytic estimates in the formal proof.}
The table identifies the intermediate results in the wild-bootstrap formalization.
\begin{center}\small
\begin{tabular}{@{}ll@{}}\toprule
Estimate & Lean declaration\\\midrule
Population reference (W1) & \texttt{population\_gaussian\_central\_reference}\\
Linear part of (W2) & \texttt{actual\_linear\_gaussian\_price}\\
Denominators in (W2) & \texttt{actual\_conditional\_denominator\_price}\\
Deletion at both thresholds & \texttt{joint\_central\_deletion\_full}\\
Random-cutoff comparison \eqref{w:cross} & \texttt{coverage\_from\_retained\_half\_widths}\\\bottomrule
\end{tabular}\end{center}

\subsection{Double calibration of the upper maximum}\label{bc:overview}
\begin{lemma}[The covariance term from a common displacement]\label{proof:covmove}
Let $Y$ be a centered vector with finite second moments, $\psi(Y)$ a centered square-integrable scalar and $g$ deterministic. For a symmetric matrix $H$ the term linear in $h$ of
$\tfrac12\E[(Y+hg\psi(Y)\one)^\top H(Y+hg\psi(Y)\one)]$
is $hg\,\E[\psi(Y)Y^\top H\one]$. When $H$ is the Hessian of a Gaussian intersection probability in its translation variable, this contraction equals $hg\,\E[\psi(Y)D_YD_{\one}F_J]$.
\end{lemma}
\begin{proof}
The two cross terms agree by symmetry of $H$, canceling the factor $1/2$. The identity for the mixed derivative follows from bilinearity of the Hessian.
\end{proof}

\begin{proof}[Proof of Theorem~\ref{wild:th-double}]
Write $r=D^3/n$, $\ell=\log(ep)$, $S_j=n^{-1/2}\sum_iY_{ij}$ and $Q_j=n^{-1}\sum_iY_{ij}^2$. Let $Z\sim N(0,R)$ and $F(s)=\PP(\max_j Z_j\le s)$. We give the reduction to the fitted and population estimates of the formal companion, specifying the estimates because the level at which the inner fit is evaluated is random. We may take $r$ smaller than a fixed positive constant. Otherwise, enlarging the constant in the theorem covers the unit bound.

\sechead{The correction at a moving boundary}
For a nonempty set $J$ define $F_J(u)=\PP(Z_j+u_j>s,\ j\in J)$ and use $D_v$ for translation in direction $v$ on the selected coordinates. All derivatives below are at zero. Put
\[
 A_J(y)=\tfrac16 D_y^3 F_J-\tfrac s2 D_yD_{y^{\circ 2}} F_J,\qquad
 L_J(y)=D_y D_{\one} F_J ,
\]
where $y^{\circ 2}$ denotes componentwise squares. Let $A_s,L_s$ be their sums with signs $(-1)^{|J|}$ through the common inclusion--exclusion order. The sum runs from $|J|=1$ through $|J|=\lceil4\log(e/\sqrt r)\rceil-1$, as in the Gaussian truncation of the companion. The final layer controls the Bonferroni remainder. Only sets of size at most $\lceil5\log(en)\rceil$ are needed. Write $B_s(V)$ for the linear response of the corresponding Gaussian sum to a change of the scatter from $R$ to $R+tV$, differentiating at $t=0$ after normalization to correlation.

The cubic term is the numerator correction. The second term in $A_J$ is the cross covariance of $Y$ and $-s(Y^{\circ 2}-\one)/2$ from linearizing the scale. Centering the squares has no effect on its expectation. If all scores also move by $g\bar\psi$, where $\bar\psi=n^{-1}\sum_i\psi(Y_i)$ and $\E\psi(Y)=0$, the cross covariance of $Y$ with $g\psi(Y)\one$ gives one more term. In fact contracting the Gaussian Hessian with
$g\E[\psi(Y)(Y\one^\top+\one Y^\top)]/2$
gives, by Lemma~\ref{proof:covmove}, $g\E[L_J(Y)\psi(Y)]$. The level to compare with the moved statistic is therefore
\begin{equation}\label{wc:moved}
 m_s=F(s)+n^{-1/2}\E[A_s(Y)+g L_s(Y)\psi(Y)] .
\end{equation}
The cubic and linear terms are worked out in \texttt{Section837Tensor} and \texttt{Section837Movement}. Their combination in \eqref{wc:moved} is called \texttt{movedLevel} in \texttt{Section839IntPopMatch}.

\sechead{Inverting the fitted calibration}
For $a\in I_\eta$ the fitted comparison (\texttt{to\_population} in \texttt{Section839Dispatch}, with centrality parameter $\eta/2$) gives a central $s$ with $f=F'(s)\asymp\sqrt\ell$ and
\[
 a=F(s)+n^{-1/2}\E[A_s(Y)+f^{-1}L_s(Y) B_s(YY^\top)] .
\]
For this $s$ it supplies a centered row function $\psi$ with bounded second moment and a coefficient $|g|\le C\sqrt\ell$ such that
\begin{equation}\label{wc:dispatch}
 |e_2^+(a)|\le Cr+
 \left|\PP\{M_n+g\bar\psi\le s\}-m_s\right|.
\end{equation}
Here and below the population estimate is for the very same score supplied by the fitted comparison. Its precise construction is \texttt{Strip.rowScore} in \texttt{Section838StripScore}. The leading term of $g\psi$ is the centered response $B_s(YY^\top)/f$. The score also retains a truncated cubic term involving $\E W^4$ and the product of the linear and quadratic responses. Truncation permits the second moment estimate under four marginal moments.

To explain the inversion in \eqref{wc:dispatch}, condition first on the original rows and compare the outer root with the inner quantile at a trial level. The inner scatter is a sum of outer weighted row products. Its linear term must be kept inside that event. The fitted expansion of this event therefore has the extra covariance contraction in \eqref{wc:moved}. Third-moment matching identifies the cubic coefficient at the two levels. Bracketing the monotone coverage curve from both sides then transfers the signed correction to the fitted outer cutoff. The bounds used in this step split $n=k+m$ with $n\le3\min(k,m)$ to estimate concentration near the two endpoints. Taking $k=\lfloor n/2\rfloor$ works for $n\ge2$. The decisions use all rows at both levels. A comparison of the two conditional cdfs at a fixed argument alone would miss the covariance contraction.

\sechead{Population estimate and summation}
We detail the second estimate used in the reduction. Let $\mathcal J$ be the set of Gaussian exceedances at $s$ and define
\[
 w(I)=\PP(\mathcal J=I)+p^{-|I|},\qquad
 w_{\ge}(J)=\sum_{I\supseteq J}w(I).
\]
For the tangent exceedance set formed from $S_j-s(Q_j-1)/2+g\bar\psi>s$, restrict temporarily to the columns retained in the tangent comparison. Denote the resulting set by $\mathcal T$. The estimate \texttt{retained\_upper} in \texttt{Section840Retained}, with the uniform constants of \texttt{population\_estimate}, is
\begin{align*}
 \big|\,\PP(J\subseteq\mathcal T)-F_J(0)
 - n^{-1/2}\E[A_J(Y)+gL_J(Y)\psi(Y)]\,\big|
 &\le Cr z^{|J|}w_{\ge}(J)
\end{align*}
for nonempty $J$ through the last comparison layer and a fixed $z\ge0$. The Fourier estimate uses the polynomial gap on these projections. In the low-frequency expansion a cubic numerator term and the two cross covariances above survive. The error from the fourth-order remainder is integrated against the Gaussian density on the intersection. Keeping this mass in the estimate is what permits summation over the coordinates.

Indeed, if $N=|\mathcal J|$, the total weight is
\[
 \sum_J z^{|J|}w_{\ge}(J)
 =\E(1+z)^N+\{1+(1+z)/p\}^p\le C .
\]
The Gaussian count bound at a central threshold follows from the spectral bounds as in the proof of Theorem~\ref{wild:th-single}. The second term is bounded by $e^{1+z}$. The upper and lower Bonferroni sums now have total comparison error $O(r)$. The last layer, the discarded columns and replacing the tangent thresholds by the exact square roots together cost $O(r)$ by \texttt{Calibrated.population\_tangent} in \texttt{Section839IntPopTangent} and the truncation bounds of \texttt{Section840Theorem42}. In this step the square-root remainder is bounded on retained columns by a constant times $|s|(Q_j-1)^2$, with the common shift kept in both comparisons. The signed sum of the row corrections is exactly $m_s-F(s)$ by linearity of expectation. We have proved
$\left|\PP\{M_n+g\bar\psi\le s\}-m_s\right|\le Cr$.
Substitute in \eqref{wc:dispatch} and take the supremum over $a$.
\end{proof}

\subsection{Pairing opposite faces of the fitted cube}\label{proof:abs}
\begin{lemma}[Opposite orientations of a fitted face]\label{proof:pair}
Suppose the probabilities for opposite orientations have expansions $P_\pm=P_0\pm hA+R_\pm$. If $|R_\pm|\le B$, their average differs from $P_0$ by at most $B$. In a row expansion with a linear score $L$ and a common quadratic displacement $Q$, the first-order contractions involving $L^{\otimes3}$ and $L\otimes Q$ have exactly these opposite signs.
\end{lemma}
\begin{proof}
Replacing $L$ by $-L$ negates the two indicated tensors while preserving $L^{\otimes2}$. The sum of the two remainders has absolute value at most $2B$. The assertion holds equally for the two transforms at each frequency before inversion.
\end{proof}

\begin{proof}[Proof of Theorem~\ref{thm:abs}]
Retain $S_j,Q_j,r$ from Section~\ref{bc:overview}. Let $s$ be the central Gaussian cube radius at level $a$. The first displacement of this radius is obtained by differentiating the Gaussian cube probability with respect to the scatter and dividing by its radial density. Specifically, differentiating $G_{R+tV}(s(t))=a$ gives
$s'(0)=-\partial_t G_{R+tV}(s)|_{t=0}/G_R'(s)$.
Moving this displacement to the left of the comparison produces a common linear functional $Z_0$ of the empirical Gram error. The estimates \texttt{Moving.linear\_error} and \texttt{Moving.cubic\_iff\_linear} in the companion reduce the uniform bound to showing, for sufficiently small $r$,
\[
 \left|\PP\!\left\{\max_j
 \left(|S_j|-\tfrac{s}{2}(Q_j-1)+Z_0\right)\le s\right\}-a\right|\le Cr .
\]
Here the functional is taken with the same truncated Gaussian derivative sum as in the fitted reduction. In particular $Z_0$ is unchanged under simultaneous sign reversal of the rows. The argument concerns a single fitted quantile.

\sechead{Cancellation on intersections}
For $J$ of size $k$ and $\sigma\in\{-1,1\}^J$, use strict exceedances with numerators $\sigma_j S_j$. Pair this intersection with the one having signs $-\sigma$. In both intersections the quadratic and common terms agree. In the row transform, the order $n^{-1/2}$ coefficient consists of three linear factors from the numerator or one such factor paired with a quadratic displacement. Both change sign by Lemma~\ref{proof:pair}. Thus the paired transform has no term of this order. This argument reverses the signs of the linear terms in the integrand and imposes no symmetry assumption on the row law.

The local estimate \texttt{Signed.stable\_intersection} bounds the difference between the average of the two restricted probabilities and its Gaussian counterpart by
\[
 C r C_0^k\,\PP\{\sigma_j Z_j>s,\ j\in J\}+
 (4k+1)e^{-(k+1)D},\qquad Z\sim N(0,R),
\]
where the reference probabilities agree by Gaussian symmetry. In the inversion giving this estimate, \texttt{Signed.row} performs the cancellation before absolute values are taken. The relative orthant estimate retains the Gaussian mass. The projected gap need only hold through the comparison order $S\log(en)$, rounded up. Restrictions on the rows and on the common shift ensure that opposite exceedances of one coordinate are disjoint there.

\sechead{Summing and restoring the unrestricted statistic}
For fixed $J$ the sum of the Gaussian probabilities over signs is $\PP(|Z_j|>s,\ j\in J)$. Write $N_\pm=\#\{j:|Z_j|>s\}$. The sum of the first errors over all layers is bounded by $Cr\,\E(1+C_0)^{N_\pm}\le C'r$ by the central Gaussian count estimate. The exponential errors contribute at most
\[
 e^{-D}\sum_{k\ge1}(4k+1)(2pe^{-D})^k/k!\le C e^{-D}\le Cr.
\]
The choice of order in \texttt{Signed.choose\_budgets} makes the Bonferroni remainder in \texttt{Signed.sieve} at most $Cr$. The two comparisons in \texttt{Signed.restore} put back the exceptional rows, omitted columns and the unrestricted common shift at cost $O(r)$. This proves the stated linear comparison, recorded in \texttt{Signed.linear\_bound}. The fitted reduction and the unit bound for the complementary range of $r$ prove the theorem.
\end{proof}

\subsection{A common scalar obstruction for wild calibration}\label{cov:singleproof}
\begin{proof}[Proof of Proposition~\ref{wild:momlow}]
\emph{Reduction to a single exceptional row.}
For every law in $\mathcal P_q$, $1\le\E X^2=1+\pi A^2\le2$ and $\E|X|^q\le 2^{q-1}(\E|G|^q+1)$. After standardization the unshifted Gaussian component has variance in $[1/2,1]$ and mass at least $1/2$. The polynomial-phase bound following \eqref{emp:cramer} gives a common gap for its lifts through degree four, since the diagonal rescalings on the coefficients have smallest singular value at least $1/4$. Taking the convex combination preserves at least half this gap. Now fix $x>0$, put $A=x\sqrt n$ and compare $\pi=0$ with $\pi=A^{-q}=\theta n^{-q/2}$, where $\theta=x^{-q}$. Both laws are in the class for all sufficiently large $n$.

Write $g_{j,n}(a)$ for conditional acceptance given exactly $j$ marked rows. It is the same function of $j$ for the two mixture experiments, defining $g_{0,n}$ under the Gaussian law. The difference in unconditional coverage is
\[
 n\pi\{g_{1,n}(a)-g_{0,n}(a)\}+O((n\pi)^2).
\]
This is Lemma~\ref{proof:onemark} with $\lambda=n\pi$. For each procedure $g_{0,n}(a)\to a$ by the calculation below with $u=0$. In that case the limiting cutoff is the Gaussian quantile, both calibration maps are the identity and the two limiting rank quantiles equal $a$. It suffices to find a fixed $x$ and an interior $a\in I_\eta$ at which $g_{1,n}$ stays separated from $a$.

\emph{Limit experiment for the single and double rules.}
Conditional on one marked row of signed size $u\sqrt n$ ($u=x$ or $-x$), the observed scalar root converges to $(Z+u)/\sqrt{1+u^2}$, $Z\sim N(0,1)$. For the one-sided statistic write $F_u(t)=\Phi(t\sqrt{1+u^2}-u)$. For the absolute statistic use $F_u(t)=\Phi(t\sqrt{1+u^2}-u)+\Phi(t\sqrt{1+u^2}+u)-1$ for $t\ge0$. In either case set
\[
 C_u(t)=E_W F_{Wu}(t),\quad c_u(b)=C_u^{-1}(b),\quad
 h_u(b)=F_u(c_u(b)),\quad k_u(b)=E_W h_{Wu}(b).
\]
The limiting conditional acceptance probabilities at signed size $u$ are $h_u(a)$ and $h_u(k_u^{-1}(a))$ for single and double calibration respectively, for all sufficiently small $|u|$ and interior $a$.

To verify this claim, omit the marked row temporarily. Off that row the Gaussian observations have empirical second moment tending to one, and maximum absolute value divided by $\sqrt n$ tending to zero. Subtraction of the full sample mean changes the regular weighted numerator by $o_P(1)$ in normalized units: the mean is $O_P((1+|u|)/\sqrt n)$ and the normalized sum of centered multipliers is tight. Its effect on the regular quadratic average and on the scaled marked row is also $o_P(1)$. Conditional on these observations and the marked weight, the Lindeberg theorem for the remaining independent weighted entries gives a standard normal numerator. The variance of their quadratic average is bounded by a constant times the maximum squared entry divided by $n$ times their empirical second moment, hence tends to zero. The limiting outer cdf is $C_u$. On an outer draw, the regular empirical second moment again tends to one and the normalized maximum tends to zero, since the weights are bounded. The outer mean is $O_P((1+|u|)/\sqrt n)$. Conditional application of the same argument gives the inner cdf $C_{Wu}$ up to an error tending to zero in probability. These arguments hold for any convergent sequence of signed marked sizes in a compact interval and thus uniformly there. Continuity gives uniform cdf convergence by finite grids. The limiting cdfs have positive continuous densities on compact central quantile intervals, so their quantiles converge there uniformly. Conditional on the outer marked weight, the limiting outer root has the continuous law $F_{Wu}$; quantile bracketing therefore gives the conditional calibration limit $k_u(b)$. In detail the expected conditional probability of an incorrect comparison is bounded by the probability of an inner-cutoff error greater than a fixed width plus the outer root's probability in the corresponding strip; these bounds vanish as $n\to\infty$ and then the width decreases to zero. The conditional version follows by Markov's inequality. A finite grid and monotonicity give uniformity in central $b$. The function $k_u$ is continuous and strictly increasing and $k_0(b)=b$. For small $|u|$ its inverse at $a$ is interior to $I_{\eta/2}$. This proves the claim, including convergence of the actual observed acceptance probability since its limiting boundary is deterministic for fixed sign. The same one-level argument holds for the uncentered weights of the two-run rule.

\emph{Separation at an interior level.}
Let $t=F_0^{-1}(b)$, $r=EW^4$, and let $\phi$ be the standard normal density. For the one-sided law the coefficients of $u,u^2,u^3,u^4$ in $F_u(t)$ are respectively
\[
 -\phi(t),\quad 0,\quad A_3(t)=(2t^2+1)\phi(t)/6,\quad
 A_4(t)=t(t^2-3)\phi(t)/12.
\]
For the absolute law the odd coefficients vanish and the fourth is $2A_4(t)$. Taylor's formula gives these identities, uniformly together with a threshold derivative on compact central intervals. Bounded weights allow termwise expectation. For the one-sided law $EW=0$, $EW^2=EW^3=1$ give
\[
 c_u(b)=t-\{A_3(t)u^3+rA_4(t)u^4\}/\phi(t)+O(u^5).
\]
Consequently $h_u(b)=b-\phi(t)u+d(b)u^4+O(u^5)$, where
$d(b)=(1-r)A_4(t)-t A_3(t)$. The last summand comes from substituting the shifted cutoff into $-\phi(t)u$. For the absolute statistic $h_u(b)=b+d(b)u^4+O(u^6)$ with $d(b)=2(1-r)A_4(t)$. Each coefficient $d$ is analytic and is nonzero at some level in every open central interval: for the one-sided case its polynomial factor has a nonzero cubic coefficient, and for the absolute case $r>1$. Thus in both cases $k_u(b)=b+r d(b)u^4+O(|u|^5)$ and $k_u^{-1}(a)=a-r d(a)u^4+O(|u|^5)$ by inversion. Averaging over the two signs, the one-spike coverage is $a+d(a)x^4+O(x^5)$ for the single rule and $a+(1-r)d(a)x^4+O(x^5)$ for the double rule. The unaveraged linear term changes by $O(x^5)$ when the calibrated level is substituted. Choose an interior level with $d(a)\ne0$ and then choose $x>0$ sufficiently small.

\emph{The two-run rule.}
Here $G(t)=2\Phi(t)-1$ on $t\ge0$ is the nonrandom Gaussian rank transform at $p=1$. In addition to its fourth coefficient $2A_4(t)$ the absolute cdf $F_u(t)$ has sixth coefficient
\[
 L_6(t)=-t(2t^4-5t^2-15)\phi(t)/45 .
\]
This follows by expanding the two normal cdfs through degree six. All odd powers vanish. For run $j$, put $r_{k,j}=EW_j^k$. In rank units, its limiting conditional $a$-quantile is
$a-2r_{4,j} A_4(t)x^4-r_{6,j}L_6(t)x^6+O(x^8)$ at $t=G^{-1}(a)$. Indeed the first perturbation to $G$ has degree four, so products from inversion start at degree eight. The two-run affine weights reproduce the fourth moment one. The beta moment identity $\E U_0^j=(1/2)_j/(2)_j$ gives $r_{6,1}=15$. Integrating $w^6 f_2(w)$ on the two intervals in Algorithm~\ref{alg:wt} gives $r_{6,2}=223/7$. Their affine combination is $r_{6,*}=(8r_{6,1}-5r_{6,2})/3=-275/21$. Evaluating the original absolute cdf at the combined rank cutoff gives one-spike acceptance $a+(1-r_{6,*})L_6(t)x^6+O(x^8)$. Choose an interior level with $L_6(t)\ne0$ and then a small fixed $x$.

For each rule we have fixed $a,x$ giving $|g_{1,n}(a)-g_{0,n}(a)|\ge c_0>0$ for all sufficiently large $n$. Since $n\pi=x^{-q} n^{1-q/2}\to0$, the binomial remainder is at most $c_0n\pi/2$ eventually. At least one of the two laws has error at least $c_0 n\pi/4$. Taking the minimum of the five positive constants and the maximum of the five sample-size thresholds gives the common bound.
\end{proof}

\subsection{Gaussian multipliers and one-sided coverage}\label{bc:gauss-proof}

We first determine the decision at the median. The only delicate point is the infimum in Algorithm~\ref{alg:wd}. Showing that $1/2$ is an admissible trial level gives just one inequality for the calibrated level. We also exclude every smaller level when the parent is nonconstant.

\begin{lemma}[Median under Gaussian refitting]\label{proof:gaussmedian}
For every scalar parent, the three rules in Proposition~\ref{wild:gaussian} use a final cutoff of zero at $a=1/2$. For a nonconstant parent the calibrated trial level in Algorithm~\ref{alg:wd} is exactly $1/2$.
\end{lemma}
\begin{proof}
For a centered residual vector $r=(r_i)$ write
\[
 Z_r=\frac{\sum_i g_i r_i}{\|r\|_2},\qquad
 U_r=\frac{\sum_i g_i r_i}{(\sum_i g_i^2r_i^2)^{1/2}}.
\]
If $r=0$, both variables are zero and the outer cutoff is zero at every admissible trial level. If $r\ne0$, then $Z_r\sim N(0,1)$ and $U_r$ has the same sign as $Z_r$ almost surely. In particular $\PP_G(U_r\le0)=1/2$. Also $\PP_G(t<U_r<0)>0$ for every $t<0$. Indeed, the denominator is positive at $g=\one$ and $\sum_i r_i=0$. A small perturbation of $\one$ in direction $-r$ puts $U_r$ in $(t,0)$ on a nonempty open set of positive Gaussian probability. Hence the lower median of $U_r$ is zero. This argument applies to the inner parent as well, so $K_{x,G}^+(1/2)=1/2$ for nonconstant $x$.

Fix $0<b<1/2$. We show that the lower $b$-quantile of $U_r$ is bounded above by a strictly negative constant depending only on $n,b$, uniformly over $r\ne0$. Choose $t<0$ with $\Phi(t)>b$ and then $L>0$ with $\PP_G(\max_i|g_i|>L)<\Phi(t)-b$. On $\{Z_r\le t,\ \max_i|g_i|\le L\}$ the numerator is negative and the denominator of $U_r$ is at most $L\|r\|_2$. Consequently
\[
 \PP_G(U_r\le t/L)\ge \Phi(t)-\PP_G(\max_i|g_i|>L)>b .
\]
For a nonconstant original parent with residuals $v$, the outer array $y_i=g_i v_i$ is nonconstant almost surely. Constancy would imply $\sum_i v_i y_i=\sum_i g_i v_i^2=0$, a null event since $\sum_i v_i^4>0$. Applying the uniform bound to the centered inner parent now gives
\[
 K_{x,G}^+(b)\le \PP_G(U_v\le t/L)<1/2 .
\]
This proves the claimed equality of trial levels, and the outer median is zero.
\end{proof}

\begin{proof}[Proof of Proposition~\ref{wild:gaussian}]
The variable $X=1-E$ has mean zero, variance one, third moment $-2$ and fourth moment $9$. It satisfies the projected condition in \eqref{wild:higher}. Indeed, the map $(x,y)\mapsto(x+y,x^2+y^2-2)$ has nonzero Jacobian off $x=y$ and is injective on each of $x<y$ and $x>y$. The sum of two independent copies of $(X,X^2-1)$ therefore has a density. Its characteristic function vanishes at infinity and has modulus strictly less than one away from the origin. Taking the square root of its modulus gives the required gap for one copy.

\sechead{Part \textup{(i)}. The common median decision}
By Lemma~\ref{proof:gaussmedian} every rule accepts precisely when $\sum_i X_i\le0$. Denote the common signed error by $e(1/2)$.

Write $T=\sum_i E_i\sim\mathrm{Gamma}(n,1)$. The denominator is positive almost surely. Hence
\[
 \tfrac12+e(1/2)
 =\PP\Big\{\sum_i X_i\le0\Big\}
 =\PP(T\ge n)=e^{-n}\sum_{j=0}^{n-1}\frac{n^j}{j!}.
\]
For a finite-sample lower bound on the deficit, $Y=\log(T/n)$ has density
$f_n(y)=c_n\exp[-n(e^y-1-y)]$, where $c_n=n^n e^{-n}/\Gamma(n)$. Concavity of $\log$ gives
$\log\Gamma(n)+\tfrac12\log n\le\int_1^n\log t\,dt$ by the trapezoidal bound. In particular $c_n\ge e^{-2}\sqrt n$. For $y>0$,
\[
 f_n(-y)-f_n(y)=f_n(-y)\{1-\exp[-2n(\sinh y-y)]\}>0.
\]
On $[1/\sqrt n,2/\sqrt n]$, $e^{-y}-1+y\le y^2/2$ gives $f_n(-y)\ge e^{-4}\sqrt n$. Since $\sinh y-y\ge y^3/6$, the factor in braces is at least $1-e^{-1/(3\sqrt n)}\ge e^{-1}/(3\sqrt n)$. Integrating on this interval yields
\[
 -e(1/2)=\tfrac12\int_0^\infty\{f_n(-y)-f_n(y)\}\,dy
 \ge \frac{e^{-5}}{6\sqrt n}.
\]
Finally the diagonal incomplete gamma expansion \citep[Eq.~8.12.15]{DLMF} gives
$\PP(T\ge n)=1/2-1/(3\sqrt{2\pi n})+O(n^{-3/2})$.
This gives \eqref{wild:gamma} for all three procedures.

\sechead{Part \textup{(ii)}. Fixed Gaussian quantiles}
Since the row law has a density, the sample is nonconstant almost surely for $n\ge2$. The variable $Z_v$ is conditionally standard normal, so $c_{1-\alpha}^{*,\mathrm{CC}}=z_\alpha$ almost surely. In the scalar expansion of Theorem~\ref{cor:two-fixed}, take $q=4$ and $\mu_{111}=-2$. For each fixed $z$ this gives
\[
 \PP(T_{n1}\le z)=\Phi(z)
    -\frac{(1+2z^2)\phi(z)}{3\sqrt n}+O(n^{-1}).
\]
Taking the complement at $z=z_\alpha$ yields \eqref{wild:cc-limit}. The signed coverage error is the negative of the rejection excess, giving the absolute-error assertion. At $\alpha=1/2$ the coefficient reduces to $1/(3\sqrt{2\pi})$, in agreement with part~\textup{(i)}.
\end{proof}

\subsection{Proof of Theorem~\ref{hw:simple} in growing dimension}\label{hw:proofsimple}

\begingroup
\def\casehead#1{\par\smallskip\indent\textbf{#1}\enspace}
\def\cG{\mathcal G}\def\mn{\mathrm{max}}\def\cov{\operatorname{Cov}}
\def\abs#1{\lvert#1\rvert}\def\sg{\mathfrak s}\def\HH{\mathcal H}
\def\bb{\mathcal B}\def\mc{\mathcal C}\def\cp{\mathcal P}\def\e{\mathrm e}
\def\ratefour{\mathfrak r}
\def\wtstep#1{\par\medskip\Needspace{5\baselineskip}\noindent\textbf{#1.}\par\nobreak\smallskip}
\def\wtsub#1{\par\smallskip\Needspace{3\baselineskip}\indent\textit{#1.}\enspace}
\wtstep{Step 1. Normalization and plan of the proof}
Multiplying a column by a positive constant leaves its self-normalized statistic and the fitted correlation unchanged, including the zero-column convention. Write $Y$ for the standardized row, $\Sigma=R$ for its covariance and $\widetilde{Y}$ for a truncated copy used only in the estimates. Write
\[
 D=\log(enp),\quad \lambda=\sqrt{\log(ep)},\quad
 \zeta=\sqrt{D/n},\quad \eps=D\zeta,\quad \ratefour=\eps^4=D^6/n^2.
\]
Write $M_6=M_6(P)$ for the largest standardized sixth marginal moment, so $M_6\le M$ in the statement. We use $M$ locally for a scatter matrix. All constants may depend on the parameters in Theorem~\ref{hw:simple}. We first prove the bound for $\eps$ sufficiently small. The unit probability bound deals with the remaining sample sizes and dimensions.

For an array $x$ let $S=n^{-1/2}\sum_i x_i$, $M=\widehat C(x)$ and
\[
 F_M(s)=\PP\{|Z_j|\le s\sqrt{M_{jj}}\text{ for every }j\},\qquad Z\sim N(0,M).
\]
When the diagonal is positive this is $G_M(s)$ in Algorithm~\ref{alg:wt}. Write $U(x)=H(x)$, $q_l(x,a)=b_{l,a}$ and $Q(x,a)=b_a$ in the calculations below. We use the identity-correlation convention of that algorithm whenever a column vanishes. The Gaussian vector can be generated as $n^{-1/2}\sum_i Z_i'x_i$ with independent standard normals $Z_i'$, so the definition is valid for $p>n$. The probabilities are measurable by integration and the lower quantiles by testing their strict upper bounds at rational arguments.
Both multipliers are bounded by four in absolute value. For the first, the beta integral for $V=U_0$ gives \(\E V^m=(1/2)_m/(2)_m\), with rising factorials. For the second, put $d=\sqrt6$ and integrate the density in Algorithm~\ref{alg:wt} on the two intervals of length \(d\). In particular for \(m=1,\ldots,4\),
\[
 \E W_2^m=\frac{(d+2)[1-(1-d)^{m+1}]+(d-2)[(1+d)^{m+1}-1]}{2d^2(m+1)}.
\]
These computations give the stated moments.

\wtsub{Where the rate comes from}
The raw rank computed using a new multiplier draw has its own random covariance. When its distribution is expanded, two corrections appear at the first even order. One is linear in the fourth-moment tensor and the other is quadratic in the third-moment tensor. Write their sum as \(h\), and the fourth-moment contribution alone as \(g\), as defined in \eqref{hdf:hg}. A separate term from the logarithm of the transform vanishes by differentiating an exact Gaussian identity on the diagonal. The two fitted distributions therefore have corrections \(h+(r_l-1)g\).

Inverting these two distributions leaves \(a-h\) in the affine combination, since
\[
 \frac{8-5}{3}=1,\qquad
 \frac{8(r_1-1)-5(r_2-1)}{3}=0.
\]
The observed probability must be expanded with this \emph{random} shift. Its deterministic center contributes \(-h_0\), while the observed expansion contributes \(+h_0\). Every surviving term containing one empirical third-moment displacement has an additional factor \(\eps\) from differentiating the square in \(h\). This is the step which converts a possible \(\eps^3\) error to \(\ratefour{}=\eps^4\).

\wtsub{How the estimates fit together}
Steps 2 and 3 select the truncation levels and approximate the moving boundaries. Steps 4--6 give relative errors for a signed intersection, retaining its Gaussian mass when the dimension increases. Step 7 sums these estimates for the fitted and observed laws. Step 8 restores the original rows. Step 9 inverts the two conditional laws and controls the probability of crossing the random cutoff.
\wtsub{Four estimates used below}
The following four estimates explain the distinction between the two probability calculations. They are proved in the steps indicated. For the notation in this guide let \(\widetilde{Y}\) be \(Y\) with entries above \(\sqrt n/D\) in absolute value set to zero, and put
\[
 d_j=\frac{D^6}{n^3}\sum_{i=1}^n|Y_{ij}|^6,\qquad
 \mathcal B=\ratefour{}+\sum_j\omega_j d_j,\qquad \omega_j\ge0,\quad \sum_j\omega_j\le C .
\]
The weights \(\omega_j\) are deterministic. Thus \(\E\mathcal B\le C\ratefour{}\) even when \(\max_j d_j\) is too large to be useful.

\casehead{1. A relative density estimate.}
Fix \(k\) selected coordinates and their signs. After replacing the thresholds by their cubic Taylor polynomials and smoothing, the actual density differs from an explicit signed Gaussian expansion by at most
\[
 C^k \phi_{z_0,A}(y)
 \begin{cases}
 \ratefour{} &\text{in the observed experiment},\\
 \mathcal B+\sum_{j\ {\rm selected}}d_j &\text{in the conditional experiment}
 \end{cases}
 \quad + e^{-a_* kD}
\]
on the central ball. Both integrals off this ball are exponentially small. See \eqref{hdf:refdensity}, \eqref{hdf:densitycompare} and \eqref{hdf:densitytail}. The Gaussian weight is crucial to summing over the selected sets.

\casehead{2. The two fitted laws.}
Uniformly on central levels, off an observed-data exception of probability \(O(\ratefour{})\), \eqref{hdf:actual} gives
\[
 \PP_{W_l}\{U(W_l Y)\le t\mid Y\}
 =t+h(\widetilde{Y},t)+(r_l-1)g(\widetilde{Y},t)+O(\mathcal B),\qquad l=1,2 .
\]
The square of each correction and of its level derivative is \(O(\mathcal B)\) by \eqref{hdf:sq}. Hence the exact combined quantile is \(a-h(\widetilde{Y},a)+O(\mathcal B)\).

\casehead{3. The observed expansion.}
The polynomial approximation \(\mathcal P_a\) to the event \(U(\widetilde{Y})\le a-h(\widetilde{Y},a)\) has probability \(a+O(\ratefour{})\) by \eqref{hdf:poplaw}. Its thresholds include the random third and fourth empirical moments. Their effects are tracked inside the Gaussian derivatives.

\casehead{4. The last comparison.}
To return to the actual decision requires \eqref{hdf:strip}, a bound of \(Cs/p\) for a single boundary interval of scaled half-width \(s\ge \ratefour{}\), still valid when two rows are fixed arbitrarily. Step 9 uses this to bound the probability of the symmetric difference with \(\mathcal P_a\) by \(C\ratefour{}\). The estimate \(\E\mathcal B=O(\ratefour{})\) alone would not imply this conclusion.

\wtsub{Notation for the two expansions}
A matrix \(M\) specifies the boundary and its Gaussian calibration. The separate symbol \(A\) specifies the covariance used to integrate the numerator. They are equated only after differentiation. In Steps 4--6, \(A\) denotes the signed principal matrix of this numerator covariance, \(t\) denotes a frequency vector and \(y\) may denote a spatial point. In the probability comparisons \(t\) denotes the scalar trial level and \(y\) the clipped data array.

\wtstep{Step 2. Two thresholds and deterministic weights}
For the small-\(\eps\) regime put
\[
L=\log(1/\eps),\quad m=\min\{\ell\in\mathbb N:\ell\ge L,\ \ell\text{ odd}\},\qquad
 H=\zeta^{-1/2},\qquad B=\frac{\sqrt n}{D}.
\]
Thus \(L\le m<L+2\), \(e^{-4m}\le \ratefour{}\), \(n=D^3e^{2L}\), \(L\le D\), and \(B/H=\eps^{-1/2}\). All statements for small \(\eps\) are uniform. In particular, for \(1\le k\le \min(m,p)\), any fixed \(a>0\) and fixed \(b,c\ge0\),
\[
 k^b e^{ck/\sqrt D}\eps^a=o(1),\qquad k^b\le C_b^k .
\]
Use these two estimates separately. A factor \(C^k\) is summable against the Gaussian intersection probabilities below, and is never presumed small. Constants \(C,c\) may change from one display to another. Fixed auxiliary constants are chosen from the theorem parameters. Euclidean vector norms are used unless otherwise indicated.
Set \(\widetilde{Y}_{ij}=Y_{ij}\ind_{\{|Y_{ij}|\le B\}}\) and \(\widetilde{Y}^0_{ij}=Y_{ij}\ind_{\{|Y_{ij}|\le H\}}\). These are auxiliary arrays only. Define
\[
 b_j=\zeta^2\sum_i |\widetilde{Y}_{ij}|^2\ind_{\{|\widetilde{Y}_{ij}|>H\}},\qquad
 d_j=\frac{D^6}{n^3}\sum_i |Y_{ij}|^6,\qquad
 N_j=\sum_i\ind_{\{|Y_{ij}|>H\}}.
\]
The bounds
\begin{equation}
 n\PP(|Y_j|>H)\le M_6\eps,\qquad
 n\PP(|Y_j|>B)\le M_6 \ratefour{},\qquad \E d_j\le M_6 \ratefour{}                       \label{hdf:rare}
\end{equation}
explain the two cutoffs. There is an event of probability at least \(1-Ce^{-AD}\), for arbitrarily large fixed \(A\), on which
\begin{align}
 \max_j N_j&\le C_A D/L,\quad
 \|\overline{\widetilde{Y}^0\widetilde{Y}^{0\top}}-\Sigma\|_{\mn}\le C_A\zeta,\quad
 \max_j\overline{|\widetilde{Y}^0_j|^4}\le C_A, \label{hdf:design}\\
 b_j&\le C_A/L,\qquad b_j^3\le C_A d_j .                            \label{hdf:key}
\end{align}
Here bars denote averages of the rows and \(\|\cdot\|_{\mn}\) is the maximum entry norm. For the count use the binomial moment generating function at \(L/2\). For the products use Bernstein's inequality with envelope \(H^2\), bounded variance and truncation bias \(O(H^{-4})\). For fourth powers the envelope is \(H^4=n/D\) and the variance is at most \(M_6 H^2\). Union bounds prove \eqref{hdf:design}. Finally \(\zeta^2B^2=1/D\) and
\[
 b_j^3\le N_j^2\zeta^6\sum_i |\widetilde{Y}_{ij}|^6\ind_{\{|\widetilde{Y}_{ij}|>H\}}
 \le \frac{C_A}{D L^2}d_j.
\]
In particular we need no uniform bound on the empirical fourth moments of \(\widetilde{Y}\).
More explicitly, the exponential estimate for \(N_j\) follows from
\(\E e^{LN_j/2}\le\exp(M_6\eps^{1/2})\).
We use the bounded-sum inequality
\[
 \PP\{|\textstyle\sum U_i|>u\}\le
 2\exp\{-u^2/[2(v+hu/3)]\},\quad v=\sum\E U_i^2,
\]
for independent centered real \(U_i\) with \(|U_i|\le h\). It follows by expanding \(\E e^{sU_i}\), using \(\ell!\ge2\cdot3^{\ell-2}\) for \(\ell\ge2\), and taking \(s=u/(v+hu/3)\) for each sign. For the two empirical bounds take \((u,h,v)=(C_A n\zeta,2H^2,Cn)\) and \((C_A n,2H^4,CnH^2)\), respectively, where the last coordinate is an upper bound. The truncation bias uses
\(\E |Y_jY_l|\ind_{\{\max(|Y_j|,|Y_l|)>H\}}\le C H^{-4}\)
by H\"older. Since \(H^2=\zeta^{-1}\) and \(n\zeta^2=D\), the exponential rate can absorb any fixed multiple of \(D\). We call a data array satisfying \eqref{hdf:design}--\eqref{hdf:key} regular.
We will use deterministic nonnegative vectors \(\omega\) with \(\sum_j\omega_j\le C\), allowed to include the uniform vector \((1/p)_j\). Write
\[
 \bb_\omega=\ratefour{}+\sum_j\omega_j d_j .
\]
Finitely many such error bounds may be combined by adding the weights. The following convention explains how weights are obtained. For a sum of products with deterministic coefficient majorants of total mass \(C\), each involving at most a fixed number of coordinate labels, a bound by \(\ratefour{}+\sum_{j\text{ in product}}d_j\) within each product sums to \(C \ratefour{}+\sum_j\omega_jd_j\). Assign the coefficient majorant to each of its labels. Later we also sum over blocks with \(O(k)\) labels and a summable mass. We always take the majorants before observing the sample.

\wtsub{Gaussian estimates}
For \(Z\sim N(0,\Sigma)\) let \(N_s^G=\#\{j:|Z_j|>s\}\). For \(s\ge0\) and every \(u>0\),
\[
 F_\Sigma(s)\le(1-2\bar\Phi(s))^{p/K},\qquad
 \E(1+u)^{N_s^G}\le[1+2((1+u)^K-1)\bar\Phi(s)]^{p/K}.
\]
Indeed, for positive smooth bounded functions bounded away from zero, set
\(v_j(t,x)=K^{-1}\log\E f_j(x+\sqrt t Z_1)^K\).
Differentiating \(\E\exp(\sum_j v_j(t,\sqrt{1-t}Z_j))\) gives the expectation of the exponential times
\((K\|v'\|^2-v'^\top\Sigma v')/2\ge0\). Here prime denotes the spatial derivative. Indeed the scalar heat equation yields \(2\partial_t v_j=v_j''+K(v_j')^2\) and the diagonal of \(\Sigma\) cancels the second derivatives. Approximation by smooth bounded functions gives the two step-function inequalities, using that single-coordinate boundaries have zero mass.

Write \(\phi\) for the standard normal density and \(\bar\Phi\) for its upper tail. We use the normal tail comparison
\(\bar\Phi(s)\asymp\phi(s)/(1+s)\) for \(s\ge0\). For the lower bound integrate over \([s,s+1/(1+s)]\). For the upper bound integrate \(x\phi(x)/s\) for \(s\ge1\) and use boundedness for \(s\le1\).
For \(0<c<1\) let \(s_c\) denote the unique positive root of \(F_\Sigma(s_c)=c\). In this notation \(s_0\) will be reserved for \(s_{\eta/32}\). The density is positive everywhere, so the roots exist. Use
\[
 s_*=s_{\eta/64},\quad \mathcal S=[s_*,s_{1-\eta/64}],\quad
 \mathcal A=[\eta/8,1-\eta/8],\quad \mathcal A_0=[\eta/4,1-\eta/4].
\]
On \(\mathcal S\), the upper bound for \(F_\Sigma\) and the union bound for its complement give \(p\bar\Phi(s)\asymp1\). The normal tail comparison then gives \(s\asymp\lambda\) and \(p\phi(s)\asymp\lambda\). For bounded \(p\) use also \(F_\Sigma(s)\le\PP(|Z_1|\le s)\) to bound \(s\) away from zero. The same estimates hold on the enlarged interval with endpoint levels \(\eta/128,1-\eta/128\). The ratio \(F_\Sigma'(s)/\phi(s)\) is nondecreasing. In the conditional law on each face, write the other coordinates as centered conditional residuals plus their conditional means \(\pm s\Sigma_{lj}\). Their required intervals are dilations by \(s\) of intervals containing zero. Summing all face densities proves the ratio claim. If \(s'\) and \(s''\) are the lower and upper endpoints of the enlarged interval, then
\(\int_{s'}^{s''}\phi(t)\,dt\le C/p\). Integration of the ratio bound from \(s'\) to \(s\in\mathcal S\) gives \(F_\Sigma'(s)\ge c p\phi(s)\). The upper bound \(2p\phi(s)\) follows by summing face densities. In particular the width of \(\mathcal S\) is \(O(1/\lambda)\).
For each signed set \(J\) of \(k\) distinct indices let \(G_J\) be its Gaussian upper intersection probability at the common threshold \(s_*\), with \(p\bar\Phi(s_*)=O(1)\). Absorb signs into the selected coordinates. Then
\begin{equation}
  \sum_{J\ne\varnothing} A^{|J|}G_J\le C_A\quad(A>0),\qquad
  G_J\ge e^{-C k\lambda^2}.                                        \label{hdf:sum}
\end{equation}
The first bound follows by expanding the generating function at \(u=A\). The second follows by integrating the density over a unit box. We set \(G_\varnothing=1\).

For an unsigned set \(I\) and a sign function \(\sigma:I\to\{-1,1\}\), write \(J=(I,\sigma)\), \(|J|=|I|=k\). The Gaussian probability \(\pi_J(A,M,z,s)\) is that
\(\sigma_j(G_j+z_j)>s\sqrt{M_{jj}}\) for every \(j\in I\), with \((G_j)_{j\in I}\sim N(0,A_{II})\). Put
\[
 {\mathcal F}(A,M,z,s)=1+\sum_{1\le |J|\le m}(-1)^{|J|}\pi_J(A,M,z,s),
 \qquad F^{[m]}_M(s)={\mathcal F}(M,M,0,s).
\]
The sum is over these signed sets. Thus throughout the proof the empty term has value one. The letter \(z\) here denotes a real mean. In the Fourier argument the transform variable will be complex.

For
\begin{equation}
 D\{\|A-\Sigma\|_{\mn}+\|M-\Sigma\|_{\mn}\}\le C/L,                  \label{hdf:chart}
\end{equation}
the selected eigenvalues stay in \([\kappa/2,2K]\) for sufficiently small \(\eps\). Indeed the perturbation in operator norm is at most \(Ck/(LD)\). We allow symmetric charts for which the selected principal matrices have these bounds, even if no full positive definite matrix is available.

Here are details for the derivative estimates. Denote a selected Gaussian probability by \(\pi_J\) and allow \(s\in\mathcal S\), \(\|z\|_\infty\le C/\lambda\). A unit box above the thresholds has probability at least \(e^{-Ck\lambda^2}\). Differentiating the density in mean and covariance gives a polynomial in the whitened coordinates times that density. A mean derivative inserts a linear factor and a covariance derivative inserts at most a quadratic factor, with coefficients controlled by the two eigenvalue bounds. More precisely, the heat identity
\(\partial_A[uu^\top]=\tfrac12\partial_z[u]^2\)
follows by differentiating the density. Polarization gives the entrywise version. Repeated mean derivatives give products of the linear forms \(u^\top A_J^{-1}(G-z)\) and contractions \(u^\top A_J^{-1}v\), by the product rule. Thus the \(L^r\) norm of the multiplier for \(a\) mean and \(b\) covariance derivatives along unit labels is at most \(C_{a,b}r^{a/2+b}\) for \(r\ge2\), by the scalar Gaussian moment bound. H\"older with \(r=\max(2,k\lambda^2)\) gives the estimate
\[
 |\partial_z^a\partial_A^b\pi_J|\le C_{a,b}
       (k\lambda^2)^{a/2+b}\pi_J
\]
for each entry. Threshold derivatives are signed mean derivatives. Along an arbitrary mean direction \(v\) the first derivative costs at most \(C\sqrt{k}\lambda\|v\|_2\pi_J\). For a symmetric covariance direction \(Q\), diagonalize its selected block to obtain a log derivative bounded by \(C k\lambda^2\sum_l|\lambda_l(Q_J)|\). The sharper bound needed here follows directly from the covariance score
\(
 [H^\top A_J^{-1/2}Q_J A_J^{-1/2}H-\operatorname{tr}(A_J^{-1}Q_J)]/2
\)
for standard normal \(H\) in \(k\) dimensions. Its \(L^r\) norm is bounded by \(C(k+r)\|Q_J\|_{\rm op}\) since \(\E e^{\|H\|^2/4}=2^{k/2}\). The covariance move in \eqref{hdf:chart} therefore costs at most \(C k^2\lambda^2/(LD)\le C'k\) in log probability. The total mean-equivalent displacement from \(s_*\) is at most \(C\sqrt k/\lambda\) in Euclidean norm. Integrating these bounds gives \(C^{-k}G_J\le\pi_J\le C^k G_J\).

Each \(M\) derivative of a face \(\sqrt{M_{jj}}s\), including repeated derivatives, costs at most \(C\lambda\), and a single \(s\) derivative replaces that factor by \(C\). Consequently, for any fixed orders, each selected derivative with \(a\) mean, \(b\) covariance, \(l\) scatter and \(d\) level-\(s\) derivatives is bounded by
\[
 C^k G_J \lambda^{a+2b+2l+d}.
\]
Polynomial factors in \(k\) and the number of contributing entry choices per selected block are absorbed into \(C^k\). The entrywise sum of the resulting deterministic bounds on the full partial sum is at most \(C\lambda^{a+2b+2l+d}\), by \eqref{hdf:sum}. All such statements refer to a fixed finite set of derivative orders.

The population errors of the sparse value and its first \(s\) derivative are \(O(\ratefour{})\) and \(O(\lambda \ratefour{})\) respectively. Apply the preceding argument to the population blocks of every size, then in the omitted layers bound \(C^k\) by \(e^{-4m}(e^4 C)^k\). The same estimate applies to the last included layer at any fitted point in \eqref{hdf:chart}. For a positive semidefinite fitted matrix, Bonferroni therefore gives an \(O(\ratefour{})\) value error relative to its full cdf without differentiating that cdf. By the summed derivative bounds, the sparse value and slope on the chart differ from their population counterparts by \(O(1/L+\ratefour{})\) and \(O(\lambda/L+\lambda \ratefour{})\). Hence \(F_M^{[m]}\) has slope at least \(c\lambda\) on \(\mathcal S\) and a unique central inverse \(s(M,a)\) there for every \(a\in\mathcal A\).

For the inverse derivative estimates scale the \(M\) and \(s\) increments by \(\lambda^{-2}\) and \(\lambda^{-1}\) respectively. In these variables all fixed derivatives have deterministic entrywise majorants of bounded total mass, and the scalar slope is bounded below. Differentiate the inverse equation recursively. The highest inverse derivative is multiplied by the slope. Every other term contains one derivative of the direct function and products of lower inverse derivatives, and the total mass of a product tensor is bounded by the product of the masses. Induction and rescaling prove
\[
 \|\partial_M^l\partial_a^r s(M,a)\|_1\le C_{l,r}\lambda^{2l-1}
 \quad(l+r\ge1).
\]
Here tensor norms sum absolute entries. In particular,
\begin{equation}
 \cG(A,M,z,a)=\mathcal F(A,M,z,s(M,a)),\qquad \cG(A,A,0,a)=a .       \label{hdf:diag}
\end{equation}

For \(a\in\mathcal A_0\), take \(C\) strictly larger than the constant in the Bonferroni error at a positive semidefinite \(M\). The true cdf is then below \(a\) at \(s(M,a-C\ratefour{})\) and above \(a\) at \(s(M,a+C\ratefour{})\). Monotonicity gives the global inclusions
\begin{equation}
 \{u\le s(M,a-C\ratefour{})\}\subseteq\{F_M(u)\le a\}
 \subseteq\{u\le s(M,a+C\ratefour{})\}.                        \label{hdf:brank}
\end{equation}
This uses only a local inverse on \(\mathcal S\). No derivative of the full rank at a singular \(M\) is taken. On nearby non-positive-semidefinite matrices the same implicit root is defined through the selected blocks. All inverse derivatives below refer to this root.

\wtstep{Step 3. Moving boundaries and their polynomial approximation}
Write \(T_d=\overline{Z^{\otimes d}}\) for empirical moments of the array in use. In a direction \(x\), let \(D_x=x\cdot\partial_z\), \(E_x=xx^\top:\partial_M\), with symmetric directions counted once. Define
\[
 B_2(x)=D_x^2/2+E_x,\quad B_3(x)=D_x^3/6+D_xE_x,\quad
 B_4(x)=D_x^4/24+D_x^2 E_x/2+E_x^2/2 .
\]
Write \(B_d[T]\) for tensor contraction, so that \(B_d[x^{\otimes d}]=B_d(x)\). For the array \(y\), with \(M_y=\overline{yy^\top}\), set
\begin{equation}
 g(y,a)=n^{-1}B_4[T_4]\cG,\qquad
 h(y,a)=g(y,a)+(2n)^{-1}B_3[T_3]^2\cG .                              \label{hdf:hg}
\end{equation}
Evaluate at \((A,M,z)=(M_y,M_y,0)\) after all constant-coefficient differentiations. The square composes operators. These are quantities in the proof only.
The operators count each symmetric off-diagonal direction once. Extending to ordered tensor coordinates by averaging over permutations gives the same contractions. For \(T_3^{\otimes 2}\) symmetrize within each group of three. The identity with a Taylor coefficient can also be seen by translating the mean by \(u x\) and moving the scatter by \(u^2xx^\top\) while keeping the numerator covariance fixed. The coefficients of \(u^2,u^3,u^4\) are exactly \(B_2,B_3,B_4\). Two independent directions with additive scatter increments give coefficient \(B_3(x)B_3(y)\) at \(u^3v^3\). Each assertion holds for each retained intersection on its own before the signed summation.

\wtsub{Two experiments and their coordinates}
In the fitted calculation condition on the full original data \(Y=(Y_i)_i\) satisfying \eqref{hdf:design}--\eqref{hdf:key}. Set \(y_{ij}=Y_{ij}\ind_{\{|Y_{ij}|\le B\}}\). In particular \(y\) is already truncated, while \(d_j\) always uses the original entries. The deterministic weights \(\omega_j\) and the realized \(d_j\) are held fixed when integrating over the multipliers. The observed experiment starts from independent clipped rows \(\widetilde{Y}_i\). We compare the arguments of the two procedures before restoring the raw rows in Step 8.

In the population experiment \(Z_i=\widetilde{Y}_i\), and we study the corrected event \(U(\widetilde{Y})+h(\widetilde{Y},a)\le a\). In the fitted experiment \(Z_i=W_i y_i\) for this fixed clipped realization, and we study \(U(Wy)\le t\). Use scaled moment slots indexed by ordered tuples, or their symmetric representatives,
\[
 V_d=\zeta^d\sum_i Z_i^{\otimes d},\qquad V_{d0}=\E V_d,\qquad
 V'=(V_d-V_{d0})_d .
\]
A slot denotes one scalar entry of one of these tensors. Use \(d=2,3,4\) in the population and \(d=2\) in the fit. In particular \(V_2=DM\). Each slot of \(V_3,V_4\) in the population has center of size \(O(\eps),O(\eps^2)\), respectively. The actual scaled data satisfy, entrywise with \(I\) the participating coordinates,
\begin{equation}
 |(V_3)_I|\le C(\eps+\sum_{j\in I} b_j^{3/2}),\qquad
 |(V_4)_I|\le C(\eps^2+\sum_{j\in I} b_j^2).                         \label{hdf:V34}
\end{equation}
Indeed the core parts follow from the empirical fourth powers. If a product contains a larger entry, dominate by its largest absolute entry raised to its degree, and use the monotonicity of finite power norms. The same comparison gives
\(D|(M_y-\Sigma)_{jl}|\le C(\eps+b_j+b_l)\).
For multiplier scatter, with conditional exception at most \(Ce^{-AD}\), this last bound still holds by bounded multiplier concentration on the core, since \(\max_j\overline{|y_j^0|^4}\le C\). These bounds hold at all intermediate points of the moment segments to their centers.

\casehead{Checking the deterministic centers.}
For a single clipped row write \(M_0=\E \widetilde{Y}\widetilde{Y}^\top\). Directly,
\[
 \|\E \widetilde{Y}\|_\infty\le M_6 B^{-5},\qquad
 \|M_0-\Sigma\|_{\mn}\le 2M_6 B^{-4},\qquad D B^{-4}=D^5/n^2\le \ratefour{} .
\]
For the product bound, if a participating entry is deleted then the product is dominated by the square of the largest deleted entry of the pair. These inequalities put the population center in \eqref{hdf:chart} even though the clipped entries were left uncentered. Throughout the probability argument \(V_0=(V_{d0})_d\) is the actual expectation in the specified experiment. No empirical moment is silently centered at a population value in the multiplier calculation.

The moving face in the population is
\(b_j^*(V)=\sqrt{M_{jj}}s(M,a-h(V,a))\),
and in the fit it is \(\sqrt{M_{jj}}s(M,t)\). The notation \(h(V,a)\) means \eqref{hdf:hg} expressed in the scaled slots. Define the polynomial
\[
 b_j^{\rm pol}(V)=b_j^*(V_0)+D^{-1/2} P_j(V'),
\]
where \(P_j\) contains the first three positive-degree Taylor terms of \(\sqrt D\, b_j^*\) at \(V_0\). All its coefficient tensors have deterministic absolute majorants of mass at most \(C\), uniformly in \(j\), the levels and the admitted designs. To check this, the \(V_2\) derivatives divide each scatter derivative by \(D\). In \eqref{hdf:hg} the norm bounds on the coefficients of \(V_4\) and \(V_3^{\otimes2}\) are respectively \(C\lambda^4/D^2\) and \(C\lambda^6/D^3\). The same bounds hold after any fixed number of \(V_2\) or level derivatives. The extra \(\sqrt D/\lambda\) in a level change is absorbed by either coefficient. Bounds of order four along the segments follow identically. All statements apply on the regular events. Extend the correction by zero outside an enlarged chart if needed.
The tensor powers in \eqref{hdf:hg} have coefficients \(D^{-2}\) and \((2D^3)^{-1}\) after scaling. Each direct \(V_2\) derivative of \(\sqrt D\,s\) costs at most \(C\lambda/\sqrt D\) at first order and \(C(\lambda/\sqrt D)^{2l-1}\) at order \(l\ge1\). A term differentiated through the level acquires at least one factor \(\lambda^4/D^2\) or \(\lambda^6/D^3\) from \(h\). It therefore absorbs the cost \(\sqrt D/\lambda\), also when \(p\) is fixed. The diagonal square root has derivatives \(O(D^{-l})\) in scaled variables for \(l\ge1\). The segment on which these derivatives are used stays in the chart. Indeed \(V_2/D\) obeys \eqref{hdf:chart} at both endpoints and \eqref{hdf:V34} holds along the segment. Hence \(h=o(1)\) uniformly there, so \(a-h\) stays in \(\mathcal A_0\) for \(a\in I_\eta\). Padded fitted levels are taken in \(\mathcal A_0\).

\wtsub{Common weights and a blockwise refinement}
For an unsigned nonempty set \(I\), write \(G_I^{\rm abs}=\sum_{\rm signs} G_J\) with underlying set \(I\). For a fixed large \(A_b\) set
\[
 \omega_l=\frac{2}{p}+\sum_{I\ni l} A_b^{2|I|}G_I^{\rm abs}.
\]
The total mass is bounded by a constant depending on \(A_b\), by \eqref{hdf:sum}. Increases in \(A_b\) preserve all upper estimates using \(\bb_\omega\). One may use the corresponding masses at any \(q\asymp\lambda\) with \(p\bar\Phi(q)\asymp1\), for example \(q=s_*\). Indeed the generating bound still holds and \(|q-s_*|\le C/\lambda\) by integration of the normal density between these thresholds. The directional mean estimate therefore compares the two selected probabilities in either direction by \(C^k\). This factor is included in the fixed base when that choice of weights is used. We always use \(q\) below the central inverse levels in question.

To track a deterministic entrywise majorant, call the sum of its entries bearing label \(l\), counted with multiplicity, its incidence at \(l\). For each direct tensor of the sparse sum divided by the powers of \(\lambda\) indicated in Step 2, its mass is bounded by \(C\) and its incidence is at most \(C\omega_l\). Indeed an entry bearing \(l\) must come from a block containing \(l\), and summing over labels inside a fixed block costs only a fixed power of the block size. A product of majorants with masses \(m_1,m_2\) and incidences \(u_{1l},u_{2l}\) has incidence at most \(m_1u_{2l}+m_2u_{1l}\). Summation, identification of repeated labels, contraction against uniformly bounded arrays, and permutation of entries obey the same upper bounds if all labels used in the contractions are recorded before summation. The inverse derivative recurrence in Step 2 thus preserves bounded mass and incidence \(C\omega_l\) at every required order. The reciprocal of the slope is bounded by a deterministic scalar once normalized. A selected probability composed with the common inverse has the same estimates with mass \(C^kG_J\) and incidence
\[
 C^kG_J\big(\omega_l+\ind_{\{l\in J\}}\big)
\]
after dividing by its derivative scales. Here and below \(l\in J\) ignores the sign. A polynomial coefficient tensor for face \(j\) has mass \(C\) and incidence \(C(\omega_l+\ind_{\{l=j\}})\), since the only extra factor is \(\sqrt{M_{jj}}\). This construction is independent of the fitted rows, random multiplier values and trial levels. The constants in these mass estimates come from \eqref{hdf:sum} at fixed bases determined by the derivatives. They are independent of subsequent increases in \(A_b\).

\wtsub{Derivatives of the two corrections on the observed path}
For a single signed block \(J\), put
\(\Pi_J(A,M,z,a)=\pi_J(A,M,z,s(M,a))\).
Its alternating sum, including the constant one, is \(\cG\). In this paragraph let \(M=V_2/D\) and evaluate at \(A=M,z=0\) \emph{after} applying the displayed operators. The two contributions to \(h\) from \(J\) are
\[
 C_{4,J}=D^{-2}B_4[V_4]\Pi_J,\qquad
 C_{33,J}=(2D^3)^{-1}B_3[V_3]^2\Pi_J .
\]
In particular the directions of the \(B\)'s differentiate the calibration inverse in the scatter argument but hold the numerator covariance fixed. Differentiating the resulting expression with respect to \(V_2\) subsequently moves both matrices.

Here is the bound on each derivative, including the marked derivatives used for the Taylor remainder. For \(e=4,6\), referring respectively to \(C_{4,J},C_{33,J}\), differentiate \(u\) times in \(V_2\), \(v\) times in \(V_3\), \(w\) times in \(V_4\) and \(r\) times in \(a\), with \(u+v+w\le4\) and \(0\le r\le 4\). On the regular segment the resulting tensor admits a deterministic entrywise bound of total mass at most
\begin{equation}
 C^kG_J(\lambda/\sqrt D)^e(\lambda^2/D)^u.             \label{hdf:sheetbound}
\end{equation}
If the sum counts only entries using coordinate \(l\), with multiplicity, multiply the bound by \(\omega_l+\ind_{\{l\in J\}}\), enlarging \(C\) if necessary. To check the assertion, expand each \(B\) into mean and scatter derivatives. Each term has \(a_1+2b_1=e\) where \(a_1\) counts mean and \(b_1\) scatter derivatives. Each extra matrix derivative in \(V_2\) is \(D^{-1}(\partial_A+\partial_M)\), and inserting a derivative of the level has cost one in the scaled variables of Step 2. Summing the absolute derivatives of \(\Pi_J\) thus costs \(C^k G_J\lambda^{e+2u}\) before the powers of \(D\). Tensor contractions against the remaining \(V_3,V_4\) are bounded by \eqref{hdf:V34}. Differentiating the contractions just frees some of their indices, with multiplicity at most two. Apply the incidence rule before contracting to obtain the marked estimate. This proves \eqref{hdf:sheetbound} pointwise along the whole segment with a common majorant.

In particular, for any \(s_l\ge0\) with \(s_l\omega_l\le1\), weighting an occurrence of \(l\) by \(s_l\) adds at most the factor \(C(1+s_l\ind_{\{l\in J\}})\) to \eqref{hdf:sheetbound}. For an unmarked derivative at the center, multiplying \eqref{hdf:sheetbound} by \(\sqrt D\) costs at most \(C^kG_J\lambda\). These bounds may use the diagonal probability of the block in place of \(G_J\), by the two-sided comparison in Step 2. Summation over signs gives the analogous absolute-intersection estimates.

One improvement will be needed in the observed expansion. At the deterministic population center, a derivative containing exactly one \(V_3\) differentiation of \(C_{33,J}\) retains a factor \(V_{30}\), of entrywise size \(O(\eps)\). The corresponding derivative of \(C_{4,J}\) is zero. With no higher-tensor differentiation the two corrections and all their scaled scatter and level derivatives gain \(O(\eps^2)\). These assertions follow by keeping the actual remaining tensors in the calculation just given.

Writing \(V^\circ=\bb_\omega\), one obtains
\begin{align}
 \lambda |b_j^*(V)-b_j^{\rm pol}(V)|&\le C(\bb_\omega+d_j),          \label{hdf:width}\\
 (|h(y,a)|+|g(y,a)|+|\partial_a h(y,a)|+|\partial_a g(y,a)|)^2
      &\le C\bb_\omega .                                            \label{hdf:sq}
\end{align}
For \eqref{hdf:width} a product of four increments is bounded by a constant times \(\eps^4+\sum_{l\in I} b_l^4\). Use \(b_l^4\le C d_l\) and the deterministic weight convention. For \eqref{hdf:sq} use \eqref{hdf:V34}, the coefficient bounds, and Cauchy--Schwarz with the coefficient majorant. Both left sides also tend uniformly to zero on the regular events by \(b_j\le C/L\). Thus a large numerical value of \(d_j\) never forces a wide interval in the comparison.
For detail, \(|V_d'|\le C(\eps+\sum_{l\ {\rm in\ slot}} b_l)\) at every participating slot on the indicated events. Use the fourth-order Taylor formula with integral remainder. The fourth power of each increment is at most \(C(\ratefour{}+\sum_l d_l)\) over its labels. Products of four increments satisfy the same estimate by arithmetic-geometric mean. Similarly a \(V_4\) entry is bounded by \(C(\eps^2+\sum_l b_l^2)\) and a product of two \(V_3\) entries by \(C(\eps^2+\sum_l b_l^3)\) over their combined labels. The squares cost \(C(\ratefour{}+\sum_l d_l)\) for either bound. For an array of coefficients \(c_i\), use
\(
 |\sum c_i u_i|^2\le(\sum|c_i|)\sum|c_i||u_i|^2
\)
and sum the incidences. This proves \eqref{hdf:width}--\eqref{hdf:sq}.

We also need a local version for fitted intersections. In \eqref{hdf:hg} replace \(\cG\) by a single selected probability using the common inverse. Denote the two resulting terms by \(g_J,h_J\). For later use define
\[
 \ell_J(y,t)=\frac1{2n^2}\sum_i B_2(y_i)^2\pi_J,\qquad
 c_{r,J}(y,t)=h_J(y,t)+(r-1)g_J(y,t)-\ell_J(y,t),
\]
where the derivatives of \(\pi_J\) include the common inverse at level \(t\), taken before evaluation. The normalization and the four-label cost for \(\ell_J\) are the same as for \(g_J\). For \(r=1,3,21/5\), put \(E_J=V^\circ+\sum_{l\in J}d_l\). The preceding proof gives
\begin{equation}
 |c_{r,J}|+|\partial_t c_{r,J}|
 \le C^k G_J \min(1,\sqrt{E_J}) .                         \label{hdf:cblock}
\end{equation}

The bound by one inside the minimum follows from the uniform boundedness of the scaled third and fourth tensors. To see the other bound, repeat the calculation of \eqref{hdf:sq} with a single selected block. The incidence at a label in \(J\) then contributes the additional \(d_l\) in \(E_J\). This covers the log correction as well, since \(B_2^2\) has the same four-label bound. The same calculation for deterministic population moments gives \(C^kG_J\eps^2\).

\wtstep{Step 4. Local inversion for polynomial faces}
This step and the next two prove the estimates used to sum the signed intersections. Throughout the Fourier calculation we use polynomial faces, with no indicator depending on a fitted quantile.

Fix a signed set \(J\) of size \(1\le k\le m\). Denote by \(S_J\) the selected signed numerator, by \(z_0=\E S_J\) and \(A=\cov(S_J)\) its mean and covariance, and write \(P=(P_j)_{j\in J}\). The variable to invert is
\[
 \mathcal Z=S_J-D^{-1/2}P(V').
\]
We use the same calculation for a single face in the population when at most two original rows are replaced by arbitrary deterministic vectors and then truncated at \(B\). In that case keep the original polynomial and center the random slots about their new means. The deterministic change in the scaled slots is \(O(1/D)\) per entry, and the change in the numerator mean is \(O(1/D)\) per coordinate. Translate the polynomial and incorporate the new constant in the threshold. All coefficient bounds persist. Only a density upper bound is needed in the fixed-row calculation.
To fix rows precisely, replace their entries by deterministic \(\widetilde{Y}\)-values and compute \(V_{d0}^{\rm new}\) with these rows included. Its difference from \(V_{d0}\) is entrywise \(O(\zeta^dB^d)=O(D^{-d/2})\). Write \(\Delta=V_0^{\rm new}-V_0\), move \(P(\Delta)/\sqrt D\) to the threshold, and use \(P(u+\Delta)-P(\Delta)\) for the centered random slots. The random numerator covariance remains uniformly elliptic, and its mean differs from the original by \(O(1/D)\). This change of variables keeps the original event fixed. All estimates used for the resulting strip will be uniform over the fixed row values and indices.

All sums of centered random increments and their moment estimates in this calculation exclude the fixed rows. This convention includes the tail counts and the sixth moments used below. In the single-face application we need only the density bound after such conditioning.

We permit in the fitted calculation deterministic shifts \(\gamma_j\) of the polynomial thresholds, with \(\lambda|\gamma_j|\le C_s\) for any fixed finite \(C_s>0\). These shifts are held fixed while taking derivatives and do not occur in \(\mathcal Z\).
Put \(w=k^{100}\ratefour{}/\lambda,\ \sigma=w/\sqrt{H_1 kD},\ T=H_1 kD/w\), with \(H_1\) sufficiently large. Convolve with \(N(0,\sigma^2 I_k)\) and shift the inequalities by \(\pm Cw\). This brackets the original intersection up to \(e^{-A_0 kD}\), with \(A_0\) as large as desired. We use different sufficiently large fixed constants in exponential estimates to pay for volume and summation.

Write \(V'=C'+E'\) by centering separately the slots made from entries at most \(H\) and the remaining products. The split for multipliers is by the underlying design. For this split, fixed rows are included only in the deterministic centers. Each uncentered tail product in absolute value is at most \(C\zeta^2\) times the sum of the squared large entries among its indices. The centered core slots have summand bound \(C\zeta\) and total variance at most \(C D^2/n\). Hence for \(r\le C_* kD\),
\begin{align}
 \big\|\|C'\|_\infty\big\|_{L^r}&\le C_{*}' k\eps,\qquad
 \big\|\|E'\|_\infty\big\|_{L^r}\le C_{*}' k/L .                      \label{hdf:mom}
\end{align}
Use Bernstein and a union bound over \(O(p^4)\) slots for the first estimate. For the second use \(\E e^{L N_j/2}\le e^{C\eps^{1/2}}\) and \(\zeta^2 B^2=1/D\), or the deterministic tail bound for multipliers. In particular the chart \(\|V'\|_\infty\le C_2\) fails with probability at most \(e^{-A_0 kD}\) on increasing \(C_2\), since \(k/L\le C\). Restrict the smoothed law to the chart, losing at most this much probability.
In more detail each centered core summand is bounded by \(C\zeta\), and for a fixed slot its squared moments sum to at most \(Cn\zeta^4=CD^2/n\). Indeed for \(d\ge2\), the extra \((\zeta H)^{d-2}\) factors in each core product are bounded and the two remaining factors use the fourth moments. In the fitted case the same bound uses empirical fourth moments on the core. Applying the bounded-sum inequality at tail probability \(2e^{-u}\) and taking a union over slots gives a bound by
\(C[\sqrt{(D+u)D^2/n}+(D+u)\zeta]\)
for the core maximum, except on a set of probability \(2e^{-u}\) after enlarging \(C\). Integrating gives the first estimate in \eqref{hdf:mom}. In the population, the tail maximum is bounded by \(C\max_j N_j/D+C D^2/n\), including the centering. The count estimate gives \(C(D+u)/L\) for the maximum count with the same exceptional probability. The fitted tails are bounded deterministically by \(C/L\). The same proofs apply to sums over any fixed subset with the original centering for those rows. In this section the bounded chart for \(V'\) is used only for polynomials, whose coefficients are already fixed. It is larger than the shrinking matrix neighborhood of Step 2.
On the chart the norm of \(P\) is at most \(C\sqrt k\). Outside a ball of radius \(H_2\sqrt{kD}\) about \(z_0\) the smoothed mass is exponentially small. Indeed a unit-direction numerator has exponential moment at any fixed multiple of \(\sqrt{kD}\) bounded by \(\exp(CkD)\) with Gaussian leading term, as shown below. Use Chernoff on a net of size \(5^k\), choosing the radius sufficiently large. For a point \(y\) in the ball put \(\theta=A^{-1}(y-z_0)\), \(z=\theta+it\), \(S_c=S_J-z_0\). All selected covariance eigenvalues are bounded above and below. Fourier inversion of the tilted smoothed law uses the integrand
\begin{equation}
 e^{-z^\top(y-z_0)+\sigma^2 z^\top z/2}
 \E[\ind_{\rm chart}\exp\{z^\top S_c-z^\top P(V')/\sqrt D\}].         \label{hdf:inv}
\end{equation}
This follows from ordinary inversion under the real tilt. Beyond \(T\), Gaussian damping handles the integral since \(\sigma T=\sqrt{H_1 kD}\) and both \(T^k,\sigma^{-k}\le e^{CkD}\). One may take the ball radius first, then \(H_1\). The term \(\theta^\top P/\sqrt D\) is at most \(C k\) on the chart.
For clarity, the density is \((2\pi)^{-k}\) times the integral over real \(t\) of \eqref{hdf:inv}. This follows by tilting the finite measure restricted to the chart and convolving with the Gaussian kernel, whose Fourier transform is integrable. The covariance \(A\) is the covariance of the selected numerator before the chart restriction. The population matrix differs on each entry from \(\Sigma\), up to signs, by \(O(B^{-4})\) and by \(O(1/n)\) if rows are fixed. In the fit \(A\) is the corresponding block of \(M_y\). Here \(D B^{-4}=D^5/n^2\le \ratefour{}\), so all required selected inverses are bounded.

The constants in the exponential remainders can be chosen in the following order. Fix the desired loss \(e^{-A_0 kD}\) per intersection, with \(A_0\) large. Fix \(H_2\) for the spatial tail using the numerator estimate at any fixed multiple of \(\sqrt{kD}\). On the bounded chart the displacement is \(O_{C_2}(\sqrt{k/D})\), so the choice of \(H_2\) works for any subsequently fixed \(C_2\) by increasing the lower cutoff on \(D\). Fix \(H_1\) large enough for smoothing and the outer frequency tails. On the ball, both the spatial volume and the frequency volume up to \(T\) are bounded by \(e^{CkD}\), since \(L\le D\). The same holds for \(\sigma^{-k}\). The tail integral of \(\exp(-\sigma^2|t|^2/2)\) outside \(T\) is bounded by \((C/\sigma)^k e^{-H_1 kD/4}\). Fixed multiplicative constants inside volumes contribute only \(e^{O(k)}\). In the rest of the proof choose exponential tolerances larger than the target by fixed multiples of \(kD\) to pay for these volumes and the real tilt cost \(e^{C(H_2)kD}\). For \(t_0=c_0\sqrt{k}D^{3/2}\) with any fixed \(c_0>0\), the relation \(T/t_0\to\infty\) follows from \(\ratefour{}=e^{-4L}\) and \(\lambda^2=D-3\log D-2L\). If \(\lambda^2<D/2\), then \(D=O(L)\), which also gives the relation.

\wtsub{Why the tilt can have either sign}
With \(x=y-z_0\), set \(\theta=A^{-1}x\) on the selected coordinates. Then
\[
 |\theta|\le (2/\kappa)|x|,\qquad
 \theta^\top x=\theta^\top A\theta\ge0,\qquad
 e^{-\theta^\top x+\theta^\top A\theta/2}=e^{-x^\top A^{-1}x/2}.
\]
For all sufficiently small \(\eps\) the same inverse bound holds when one or two rows are fixed. Inverting at each \(y\) before integrating over an orthant is important. Requiring a positive tilt in every component may fail to reproduce the joint Gaussian probability. For example, if \(\Sigma_{12}=0,\ \Sigma_{13}=\Sigma_{23}=3/5\) in dimension three and the diagonal is one, the eigenvalues are \(1,1\pm 3\sqrt2/5\). At \(x=q(1,1,1)\) the third coordinate of \(\Sigma^{-1}x\) is \(-5q/7\). No positivity of \(\theta\) is used in \eqref{hdf:inv}.

For the spatial truncation one can use the following quantitative argument. Take a \(1/2\)-net of the unit sphere of size at most \(5^k\), obtained by packing disjoint radius-\(1/4\) balls. On the chart the boundary shift is at most \(C(C_2)\sqrt{k/D}\). For each net vector \(v\), \eqref{hdf:norm} below at \(\theta=\sqrt{kD}\,v\) with no marks gives \(\E\exp(\sqrt{kD}\,v^\top S_c)\le\exp(CkD)\). The independent smoothing factor contributes at most \(\exp(\sigma^2 kD/2)\). Markov's inequality shows that the mass outside the spatial ball is at most
\(5^k\exp\{(-H_2/4+C)kD\}\)
for \(D\) large enough, yielding any prescribed exponential accuracy. The parameter in this application of \eqref{hdf:norm} has fixed unit prefactor, independently of \(H_2\).

\wtsub{A transform bound with core and tail factors}
We give details for frequencies \(|t|\le t_0=c_0\sqrt k D^{3/2}\), where \(c_0>0\) is sufficiently small. Write \(\ell\) for the number of core factors and \(s\) for the number of tail factors in an arbitrary product of slots, \(r=\ell+s\le C_* kD\). Then
\begin{equation}
 \left|\E e^{z^\top S_c}\prod_{\alpha=1}^\ell C'_{i_\alpha}
                \prod_{\alpha=1}^s E'_{j_\alpha}\right|
 \le e^{\theta^\top A\theta/2-c|t|^2+C k+C_*' r}
        (C_*' k\eps)^\ell\, T_s .                                   \label{hdf:mixed}
\end{equation}
For \(s=0\), \(T_s=1\). For \(s\ge1\), let \(I\) be the coordinate labels of the tail slots. In the fitted experiment one may take
\[
 T_s=(C\max_{j\in I} b_j)^s.
\]
In the population one may take \(T_s=\ratefour{}^{\min(s/3,1)}\), with a further factor \(e^{C k+C_*'r}\) absorbed in \eqref{hdf:mixed}. We now prove this bound.

Give each core factor a separate complex parameter of radius \(1/(C_*'' k\eps)\). The sum of their absolute values is at most \(\ell/(C_*'' k\eps)\). Denote the resulting linear combination of the centered core slots by \(vC'\). Its maximum row exponent is bounded by a small constant on choosing \(C_*''\) large. Its total squared row expectation is bounded by
\[
 C\left(\frac{\ell}{k\eps}\right)^2D^2/n\le C_*'\ell .
\]
First use the real product tilt with exponent \(\theta^\top S_c+\Re(vC')\). Its normalizing constant is bounded by
\begin{equation}
 \exp\{\theta^\top A\theta/2+C k+C_*'\ell\}.                          \label{hdf:norm}
\end{equation}
For the population numerator, the absolute third-order Taylor error in the sum of the row moment generating functions is at most
\(C k^3\eps\exp(C k/\sqrt D)=o(1)\).
This follows by \(\|\theta\|_1\le Ck\sqrt D\), the third moment and the bound \(B\). It holds also at any fixed multiple of \(\theta\), since \(k\le C L\le C D\). For the fitted numerator separate the rows containing a large entry in \(J\), at most \(CkD/L\) rows. The other rows obey the same third-order bound without the exponential loss using the core fourth powers. The total variance of the real exponent on the separated rows is at most
\[
 C k^2 D\{\sqrt{kD/(Ln)}+1/(DL)\}\le C k,
\]
by Cauchy--Schwarz on the core and \eqref{hdf:key} on the larger entries. The bounded multiplier exponential inequality on those rows proves the numerator estimate.

Under the numerator tilt the total second moments of a core slot remain at most \(C D^2/n\). In the population apply H\"older with exponents \(3/2,3\) to a fourth power and the row density, using the sixth moment and the fixed multiple tilt estimate. In the fit the deterministic core fourth powers suffice. For the linear change of a core mean in the population, interpolate the numerator tilt from zero to one. The total tilted variance of the numerator exponent is \(O(kD)\), by the same Taylor estimate for the quadratic moment with the exponential factor. In the fit the variance is bounded by the sum of the squared deterministic numerator coefficients times a constant. Cauchy--Schwarz therefore bounds the total shift for one core slot by \(C\sqrt{kD}\,D/\sqrt n=C\sqrt k\eps\). Expanding the bounded real slot exponents to second order proves \eqref{hdf:norm}.
For the normalization argument write \(a_i\) for the real numerator exponent of one row and \(b_i\) for its real core exponent. The population bound on \(\sum_i\E |a_i|^3 e^{|a_i|}\) follows by the indicated Taylor estimate. In the fit the same estimate applies on core rows, and \(\sum_i \|a_i\|_\infty^2\) on the separated rows is \(O(k)\) by the displayed variance calculation and bounded multipliers. Thus the logarithm of the product of the \(\E e^{a_i}\) is bounded by \(\theta^\top A\theta/2+Ck\), by Taylor on the core and the centered bounded-variable exponential inequality on separated rows. Under the numerator tilt, the total variance of a unit core slot is \(O(D^2/n)\), uniformly along the interpolation. In the population this follows from \(\E |\widetilde{Y}_j^0\widetilde{Y}_l^0|^3\le M_6\) and bounded \(\E e^{3a_i}\) for every row, including at intermediate tilts. The derivative of the total tilted mean of each slot is its covariance with the numerator exponent. Its bound proves \(|\sum_i\E_\theta b_i|\le C\ell\), and \(\sum_i\E_\theta b_i^2\le C_*'\ell\). Since \(\max_i |b_i|\) is bounded, expansion of \(\E_\theta e^{b_i}\) proves \eqref{hdf:norm}. Moreover, on the selected core each one-row normalizer is bounded above and the numerator exponent is bounded in absolute value by \(Ck\sqrt\zeta=o(1)\). The tilted densities there are bounded below, uniformly for the core parameters.
Expand the \(s\) centered tail sums into row assignments. In any assignment at most \(r\) rows are touched. All untouched rows still give the factor \(e^{-c|t|^2+C_*'\ell}\) under the real tilt. To see this, use \(1-|\E e^{iU}|^2=\E(1-\cos(U-U'))\) with an independent copy. In the population restrict both copies to \(\max_{j\in J}|Y_j|\le H\), and in the fit use rows with all selected entries in the core. The real tilt density there is bounded below by a constant. The imaginary core perturbation costs at most \(C_*'\ell\) in the summed inequality by the squared moment bound and the triangle inequality for complex differences. For the pure numerator use \(1-\cos u\ge u^2/2-u^4/24\). The retained quadratic form stays bounded below. In the population the variance loss is \(O(k(k\max_j\PP(|Y_j|>H))^{2/3})=o(1)\). In the fit the large-entry rows cost \(O(k\sqrt{kD/(Ln)}+k/(DL))\) in a unit direction. Removing a further \(r\) rows costs \(O(k\sqrt{r/n})\) on the core. The sum of fourth-order errors is \(O(k^2 |t|^4/n)=o(|t|^2)\) since \(k^3D^3/n=o(1)\). This proves the damping. Deterministic fixed rows in the single-face case have no effect on the argument.
Explicitly, for phases \(a,b\) the inequality
\(1-\cos(a+b)\ge \tfrac12(1-\cos a)-(1-\cos b)\)
follows from the triangle inequality for \(e^{ia}-1\). Apply it to the independent differences on the retained core pairs. The loss from the imaginary slots is at most \(C\sum_i\E|\Im b_i^{\rm full}|^2\le C_*'\ell\), where \(b_i^{\rm full}\) is the complex core exponent. On population pairs restricted to the core this comparison uses the uniform lower bound of the real tilt first, and then the original law. In the fit it uses the deterministic core rows. The lower bound for the pure numerator follows from the projected second moments and the fourth-order error above. With the independent-copy identity this bounds the product of moduli over untouched rows by \(\exp(-c|t|^2+C_*'\ell)\).
The sum of the absolute touched-row contributions is bounded by the expectation, under the same real product tilt, of the product of the sums of absolute tail increments. This is immediate by expanding those sums, including the absolute centering terms. In the fit this proves the indicated \(T_s\). For the population it suffices by H\"older to bound the \(s\)-th moment of
\(Z_j^*=\sum_i \zeta^2\widetilde{Y}_{ij}^2\ind_{|\widetilde{Y}_{ij}|>H}\) for a single label. The centering term is at most \(C D H^{-4}=C D^2/n\). For powers \(l=1,2,3\) of one nonnegative summand, the sums of tilted expectations are bounded, respectively, by
\begin{equation}
 C e^{C k/\sqrt D}\left(\frac{\eps^2}D,\ \frac{\eps^3}{D^2},\
                                      \frac{\ratefour{}}{D^3}\right)_l .        \label{hdf:powers}
\end{equation}
Use the row tilt upper bound and the sixth moment, with \(H^{-4},H^{-2},1\) for the three tail estimates. Thus the third moment of the sum is at most \(C e^{C k/\sqrt D}\ratefour{}\). For \(s>3\) expand the first three factors. After fixing their at most three row positions, the remaining factor is bounded by \(((3+N)/D)^{s-3}\), where \(N\) counts large entries of the other rows under the tilt. Its mean is at most \(C e^{C k/\sqrt D}\eps\le e^{-L/2}\), and \(\E e^{LN/4}\le C\) by independence. Hence \(\|(3+N)/D\|_{s-3}\le C(1/D+s/(LD))\le C_*'\). Powers one and two follow from the third. Cauchy's formula for the \(\ell\) core parameters now gives \eqref{hdf:mixed}.

\wtsub{Uniformity in the number of slots}
We spell out why the preceding argument has no factorial or dimension loss.
Let \(B_{\beta i}\) be a centered tail increment and \(C_{\alpha i}\) a
centered core increment, including their powers of \(\zeta\). Mark the
\(\ell\) core occurrences with distinct variables \(v_\alpha\), even when
the underlying slots agree. Write \(\mathbb Q\) for the real product tilt
at an arbitrary point of the product of circles used in \eqref{hdf:norm} and
\(U_i\) for the imaginary row phase. For a map \(f:[s]\to[n]\) put
\(I_f=\operatorname{im} f\). By independence and \(|e^{iU_i}|=1\),
\begin{align*}
 &\left|\E_{\mathbb Q}e^{i\sum_i U_i}
              \prod_\beta\sum_i B_{\beta i}\right|\\
 &\quad\le
 \sum_f\left(\prod_{i\notin I_f}|\E_{\mathbb Q}e^{iU_i}|\right)
       \prod_{i\in I_f}\E_{\mathbb Q}
              \prod_{\beta:f(\beta)=i}|B_{\beta i}|\\
 &\quad\le e^{-c|t|^2+C_*'\ell}
        \E_{\mathbb Q}\prod_\beta\sum_i|B_{\beta i}|.
\end{align*}
The last line recombines the nonnegative expansion exactly, allowing collisions.
No factor counting maps is left. The product measure may depend on the
point of the circles. The estimates of its moments were uniform there.
For a population label write \(Z=\sum_i Z_i=Z_j^*\), where
\(0\le Z_i\le D^{-1}\ind_{\{|\widetilde{Y}_{ij}|>H\}}\). If \(M_l=\sum_i
\E_{\mathbb Q} Z_i^l\), then \(\E_{\mathbb Q}Z^3\le M_3+3M_1M_2+M_1^3\).
For integer \(s>3\), expand only \(Z^3\) in \(Z^3 Z^{s-3}\). For each
ordered triple \(i_1,i_2,i_3\), the count \(N\) outside that triple is
independent of its factors. With \(r=s-3\) and \(h=L/4\),
\(N^r\le (r/(eh))^r e^{hN}\). Consequently
\[
 \E_{\mathbb Q} Z^s
 \le \E_{\mathbb Q} Z^3\,
        \left[C\{D^{-1}+r/(LD)\}\right]^r.
\]
The bracket is bounded for \(r\le C_* kD\). Centering adds at most
\(C\eps^2/D\) per slot, whose \(s\)-th power is bounded by
\(C^s \ratefour{}^{\min(s/3,1)}\). For multiple labels apply H\"older to the \(s\)
sums of absolute increments, each controlled by at most four label sums
and its centering. This incurs at most a constant per factor.
Finally the marked derivative is the coefficient of
\(v_1\cdots v_\ell\), because the derivative order is one in each
variable. Its Cauchy bound costs \((C_*''k\eps)^\ell\) exactly.
The original complex transforms of the marked sums are entire before taking
absolute values, since for fixed \(n,p\) the rows are bounded after clipping.
This proves the stated dependence in \eqref{hdf:mixed} for arbitrary
repetitions, including the empty products.

\wtstep{Step 5. Low frequencies and the terms that survive symmetry}
Choose a fixed large \(H_3\), and first let \(|t|\le H_3\sqrt{kD}\). In \eqref{hdf:inv} expand \(\exp(-z^\top P/\sqrt D)\) through power \(N=\lceil C_N kD\rceil\). The same expansion works up to \(t_0\). Here is the order of the cutoffs. Fix \(C_N\), use \eqref{hdf:mom} up to \(12N\), and remove the chart from each polynomial expectation by H\"older with exponents \(4,4,2\) for the real exponential, the Taylor polynomial and the exceptional indicator. The first two norms cost \(e^{CkD}\). For the second use \eqref{hdf:mom}, the bounded coefficient sums and
\(\|z\|_1/\sqrt D\le C kD\) on this range. Increase the chart constant \(C_2\) to achieve the desired exponential accuracy. On the chart the modulus of the exponent is at most \(C(C_2)(C k+c_0 kD)\), with the constant multiplying \(k\) determined by the real tilt. Now take \(c_0\) small enough and \(D\) large enough for the ordinary exponential Taylor remainder to be exponentially small. At low frequencies with a fixed \(H_3\) the bound is \(C(H_3,C_2)k\). The volume factors are at most \(e^{CkD}\).
Here is a quantitative choice avoiding dependence of earlier cutoffs on later analytic estimates. Let \(N=\lceil C_N kD\rceil\) with \(C_N\ge1\) fixed. Set \(U=-z^\top P(V')/\sqrt D\). For each power \(a\le N\), \(\|U^a\|_4\le(C(C_N,H_2)kD)^a\) when \(c_0\le1\), by the cubic degree and \eqref{hdf:mom}. Summing after division by \(a!\) gives \(e^{C(C_N,H_2)kD}\). The real exponential has bounded fourth norm of this same form by \eqref{hdf:norm} with no slots. Enlarge \(C_2\) by Markov's inequality at moment of order \(kD\) to pay for these two factors, all fixed volume and tilt losses, and the removal of the full chart in Step 6. On this chart first take \(c_0\) small and then \(D\) large so that \(|U|\le\nu N\) for a prescribed \(\nu>0\). The remainder is at most \(e^{\nu N}(e\nu)^{N+1}\). Any prescribed exponential accuracy follows by decreasing \(\nu\). The real-normalizer bound is unaffected by \(c_0\). The choice of \(H_3\) can now be made with constants independent of \(H_3\) in \eqref{hdf:mixed}.
In \(H_3\sqrt{kD}<|t|\le t_0\), \eqref{hdf:mixed} and the exponential series bound the modulus of the transform by
\[
 \exp\{\theta^\top A\theta/2-c|t|^2+C k+C\sqrt{k/D}\,|t|\}
\]
up to an exponentially small error. The linear term is absorbed in the quadratic. Taking \(H_3\) sufficiently large gives the required exponential accuracy. The constants in \eqref{hdf:mixed} use the spatial ball radius and \(C_N\), independently of \(H_3\).

For low frequencies first remove the monomials of total slot degree \(r\ge4\) from the polynomial expectation. For a fixed tuple of labels and \(\ell+s=r\), the last factors in \eqref{hdf:mixed} cost at most
\[
 C^r k^4\left(\ratefour{}+\sum_{j\in I}d_j\right)
\]
in the fit, and \(C^r k^4\ratefour{}\) in the population, in addition to the displayed exponential in \eqref{hdf:mixed}. Indeed if \(\ell\ge4\) retain four core factors. If \(s\ge3\) use \eqref{hdf:key} or the third-moment estimate. In the remaining cases use \(\ell/4+s/3\ge1\) and weighted arithmetic-geometric mean. At power \(a\ge1\) of the Taylor series the total coefficient mass is at most \((C k)^a/a!\) with \(a\le r\le3a\). The cost of assigning weights to the labels adds at most \(12a\). Thus the absolute errors summed over powers are bounded by
\begin{equation}
 e^{\theta^\top A\theta/2-c|t|^2}\left(C^k \ratefour{}+\sum_j w_{Jj}d_j\right),
 \qquad \sum_j w_{Jj}\le C^k,                                       \label{hdf:error}
\end{equation}
where all weights are deterministic and zero in the population.
In the fitted calculation the incidence refinement in Step 3 gives the sharper bound
\begin{equation}
 C^k\big(V^\circ+\sum_{l\in J}d_l\big)
      e^{\theta^\top A\theta/2-c|t|^2}.                       \label{hdf:refined}
\end{equation}
To see this, at power \(a\) the tensor in the expansion is an \(a\)-fold product of \(\sum_{j\in J}z_j P_j/\sqrt D\), divided by \(a!\). The mass of the latter linear combination is at most \(C k\) and its incidence at \(l\) at most \(C k(\omega_l+\ind_{\{l\in J\}})\). The product bound for incidences thus gives \(a(Ck)^a(\omega_l+\ind_{\{l\in J\}})/a!\). The choices of core and tail and the constants in \eqref{hdf:mixed} multiply this by at most \(C^{3a}\). Summation over \(a\) proves \eqref{hdf:refined}. For the finitely many low powers involving only the retained degrees below, a charge to the numerator labels adds at most \(\sum_{l\in J}d_l\) times the corresponding total mass. This also accounts for repeated labels.

The coefficient bound here uses \(\sum_{j\in I}|z_j|/\sqrt D\le C k\) at the point of evaluation. It would be too costly to take a separate supremum of every component before summing. Write \(\omega^0\) for the weights \(\omega\) at the initial base covering the deterministic derivatives in Step 3. The incidence argument permits the fixed choice \(w_{Jl}=C^k(\omega^0_l+\ind_{\{l\in J\}})\) in the fit. Its mass is at most \(C_1^k\), independently of any subsequent enlargement of the base \(A_b\).

More explicitly, put \(x=B_1k\), increasing the fixed \(B_1\) to
cover every factor \(C^{3a}\) and the core and tail choices. Then
\begin{equation}
 \sum_{a=0}^N(1+a)\frac{x^a}{a!}
 \le (1+x)e^x\le e^{2x}.                                      \label{hdf:factorials}
\end{equation}
The term with \(a\) follows by shifting the index by one.
For a bound depending on the labels of a monomial, use the sum over
the labels with multiplicity, so that the first moment \(a\) already
pays for incidence. The prefactor \(k^4\) costs at most \(e^{4k}\).
In fact the inequality for \(r\ge4\) follows by retaining only four
factors, as the other core and tail bounds are bounded by constants
each. With \(i\) retained core factors and \(4-i\) tail factors, let
\(b\) be the largest tail bound without constants. Then
\((k\eps)^i b^{4-i}\le k^4(\eps^4+b^4)\) by the weighted arithmetic-geometric
mean inequality. For fitted tails \(b^4\le C\sum_{l\ {\rm present}}d_l\).
For population tails use the bound for the entire \(s\)-fold product. Indeed,
if \(s\le3\), \(\eps^{4-s}\ratefour{}^{s/3}\le \ratefour{}\), and for \(s\ge3\)
the factor is already \(\ratefour{}\). Thus no base of the form \(k^{Ck}\) occurs.

\wtsub{The terms of slot degree at most three}
The next calculation uses a weighted degree to avoid demanding eighth moments. A linear numerator receives degree one. A slot indexed by a monomial of degree \(l\) receives degree \(l\), even for the empirical third and fourth powers. For at most three selected slot occurrences give each a separate complex argument of radius one, and put
\[
 a_i=z^\top (Z_{i,J}-\E Z_{i,J})/\sqrt n,\qquad
 c_{il}=\zeta^l v_l\cdot (Z_i^{\otimes l}-\E Z_i^{\otimes l}).
\]
Here \(Z_{i,J}\) includes the signs, and \(v_l\) includes only the selected slots. Write \(P_{di}\) for the coefficient of \(u^d\) in
\(\E\exp(u a_i+\sum_{l=2}^4 u^l c_{il})\) and \(P_d=\sum_i P_{di}\).
These are symbols at the current \(z,v\). \(P_1=0\), \(P_{2i}=\E a_i^2/2\). We call \(d-2\) the grade of a row term of weighted degree \(d\ge3\). When multiplying such terms, we add their grades.
Set
\[
 A_1=P_3,\qquad A_2=P_4-\tfrac12\sum_i P_{2i}^2,\qquad
 A_3=P_5-\sum_i P_{2i}P_{3i}.
\]
Then, writing \(vV'=\sum_{i,l} c_{il}\),
\begin{align}
 \E e^{z^\top S_c+vV'}
   =e^{z^\top A z/2}
    \{1+A_1+A_2+A_1^2/2+A_3+A_1 A_2+A_1^3/6\}
       +\mathcal E .                                                  \label{hdf:jet}
\end{align}
We need \eqref{hdf:error} for the Taylor coefficients in the slot arguments at zero. We establish precisely this form of the remainder.
We take up to three slot derivatives, including repeated derivatives and order zero. For a single term with a prescribed list of at most three slots, the fitted error uses \(C^k(\ratefour{}+\sum_{l\in I}d_l)\) where \(I\) includes the numerator labels and those slots. Upon multiplying by the polynomial coefficients and summing, the preceding incidence argument applies. It is this contracted error that satisfies \eqref{hdf:refined}.
Here are details for the row and logarithm remainders. In the population, with \(U_i\) equal to one plus the maximum absolute truncated coordinate on the at most \(k+12\) labels, the summands of degrees \(l=1,\ldots,4\) are bounded by \(C k^l\zeta^l(U_i^l+1)\). The row exponent in absolute value is at most \(C(1+k/\sqrt D)\). Expanding the ordinary exponential through power five and sorting by weighted degree, its omitted terms are bounded by
\(C k^C e^{C k/\sqrt D}\zeta^6 \E(U_i+1)^6\).
For monomials above degree six use \(\zeta B\le1\) in the excess powers. Their sum over rows is at most \(C k^C e^{C k/\sqrt D}D^3/n^2\). Each row expectation differs from one by \(O(k^C\zeta^2)\) since the first moments vanish. Taylor expansion of the logarithm costs the same order in the remainder. Products of centered expectations of total degree at least six are bounded by the sixth moment via H\"older for degrees up to six, and the log tail starts at the cube of a term of order \(\zeta^2\). This gives the stated log coefficients, with \(|A_j|\le C k^C\eps^j\) for \(j=1,2,3\). Exponentiation gives \eqref{hdf:jet} and \eqref{hdf:error}. The factor \(e^{C k/\sqrt D}\) in the remainder is harmless both for smallness, since \(k=O(L)\) and \(D\ge L\), and for summation.

\casehead{Fitted array.}
Let \(I\) collect the numerator labels and the at most six labels in the selected quadratic slots. Put \(d_*=\max_{j\in I}d_j,\ b_*=\max_{j\in I}b_j\), \(P_*=\ratefour{}+d_*\), and \(U_s=\sum_i(\zeta\max_{j\in I}|y_{ij}|)^s\). Each factor \(\zeta |y_{ij}|\) is at most \(\min(D^{-1/2},d_*^{1/6}/\sqrt D)\). The core fourth moments and the sum of the large squares yield
\[
 U_3\le C(k+6)(\eps+b_*^{3/2}),\quad
 U_4\le C(k+6)(\eps^2+b_*^2),\quad
 U_6\le(k+6)d_*/D^3,\quad U_5\le\sqrt{U_4 U_6}.
\]
For instance the core sums are bounded by \(C n\zeta^s\) per column at \(s=3,4\), and the remaining power sum is bounded by \(b_j^{s/2}\). Since \(b_*^3\le C d_*\), if \(P_*\le1\) these estimates imply
\begin{equation}
 U_{j+2}\le C(k+6)P_*^{j/4}\qquad (j=1,2,3,4).           \label{hdf:fittedpowers}
\end{equation}
Terms in the row logarithm of weighted degree \(j+2\) are bounded after summation by \(C k^C U_{j+2}\), since each row numerator factor costs at most \(Ck\zeta\max_{j\in I}|y_{ij}|\) and each quadratic factor costs its square up to constants. In particular the grade \(j\) coefficient \(A_j\) is bounded by \(C k^C P_*^{j/4}\).

First take \(d_*\le c(1+k)^{-A_*}\) with sufficiently large fixed \(A_*\) and sufficiently small fixed \(c>0\). Then these three grade bounds can be made at most one, uniformly since \(k^C\eps=o(1)\). The maximum row argument is small, so logarithms are defined at one. The summed remainder is bounded by \(C k^C U_6\le C k^C d_*/D^3\). By increasing \(A_*\) and decreasing \(c\) it too is small. This explains why all the products discarded after exponentiation can be bounded in units of \(P_*\) even though fifth powers of the untruncated design need not concentrate.

To justify the logarithmic remainder, let \(Q_{di}\) denote the sum of the absolute moment bounds for row terms of weighted degree \(d\le5\) in the exponential. In the fitted small-\(d_*\) case let \(t_i=C k\zeta\max_{j\in I}|y_{ij}|\), enlarging the constant to include the bounded multipliers. The row exponent has modulus at most \(t_i+t_i^2\), and \(Q_{di}\le C t_i^d\). The row expectation differs from one by \(O(t_i^2)\) and the degree-six remainder is \(O(t_i^6)\). Thus
\[
 \log \E e^{a_i+\sum_l c_{il}}
 =P_{2i}+P_{3i}+P_{4i}+P_{5i}
   -P_{2i}^2/2-P_{2i}P_{3i}+O(t_i^6).
\]
The logarithm is the branch at one. In the population use \(Q_{di}\le C k^C\zeta^d\) by H\"older and the already bounded degree-six tail. All products omitted from the logarithm contribute at most \(C k^C e^{C k/\sqrt D}\zeta^6\) per row. The bounds hold throughout the slot polydisc, so coefficient extraction uses Cauchy's integral formula.

For exponentiation, if \(|A_i|\le1\), \(i=1,2,3\), the discarded terms have total modulus bounded by a constant times
\[
 |A_1|^4+|A_1|^2|A_2|+|A_2|^2+
 |A_1A_3|+|A_2A_3|+|A_3|^2.
\]

Every discarded monomial contains one of these factors and the sum of the reciprocal factorial coefficients is \(e^3\). The preceding grade bounds make this \(O(k^C(\ratefour{}+d_*))\) in the small-\(d_*\) fit and \(O(k^C \ratefour{})\) in the population. Exponentiating the small logarithmic remainder costs at most twice its modulus. The leading Gaussian factor has modulus \(\exp\{\theta^\top A\theta/2-t^\top A t/2\}\).

If \(d_*>c(1+k)^{-A_*}\), a bound by \(C^k\) times Gaussian damping suffices after assigning the error to the labels in \(I\). The polynomial in \eqref{hdf:jet} is bounded by \(Ck^C\) using \(b_*\le C/L\) and \(\sum|\zeta y^0|^5\le C\sqrt\zeta\sum|\zeta y^0|^4\). Its mixed derivatives at zero have the same bound. For the actual transform derivatives at zero use \eqref{hdf:mixed} with at most three factors. Alternatively the slot arguments of radius one are bounded rowwise by \(C/D\) and their variance sum by \(C\), giving the same damping by the real-tilt argument. This proves the claimed estimate for the needed derivatives without taking any logarithm of a potentially vanishing characteristic function. In the small-\(d_*\) case the derivative bounds follow directly by Cauchy's formula at radius one. Multiplying by the at most three polynomial tensors and summing over the slot labels preserves \eqref{hdf:error} by the deterministic majorants.

\wtsub{The density corresponding to the retained coefficients}
Let \(H(z,v)\) denote the polynomial in braces in \eqref{hdf:jet}, in which the slot variables are now formal indeterminates for all the entries in \(V'\). In the three grades a single row contributes at most one, two and two slot factors, respectively, because the linear terms in a centered slot by itself vanish. The polynomial \(H\) therefore has total slot degree at most three. Define
\begin{equation}
 L_J(z)=\left[H(z,\partial_u)
                  \exp\{-z^\top P(u)/\sqrt D\}\right]_{u=0}.        \label{hdf:refsymbol}
\end{equation}
For each multi-index \(\beta\), the coefficient of \(u^\beta\) in the exponential multiplies \(\partial_v^\beta H(z,0)\). This yields \eqref{hdf:refsymbol}, including repetitions and all factorials. Terms of slot degree at most three in the exponential series are already present when \(N\ge3\), since \(P(0)=0\).

Define the signed reference density by
\begin{equation}
 g_J^{\rm ref}(y)=
 \left[H(\partial_\xi,\partial_u)\,
 \phi_{z_0+\xi-P(u)/\sqrt D,A}(y)\right]_{\xi=0,u=0},
                                                               \label{hdf:refdensity}
\end{equation}
where \(\phi_{\nu,A}\) is the Gaussian density with mean \(\nu\) and covariance \(A\). The integral with multiplier \(L_J(z)\) in the Gaussian inversion formula gives exactly \eqref{hdf:refdensity}. In fact start with the Gaussian transform of mean \(z_0+\xi-P(u)/\sqrt D\), hold the real tilt fixed, and differentiate at zero. Gaussian decay times a fixed polynomial justifies differentiation for each selected block. One can then evaluate at \(\theta=A^{-1}(y-z_0)\) for each \(y\). In particular no derivative of the chosen tilt occurs.

For \(|t|\le H_3\sqrt{kD}\), the smoothing multiplier satisfies
\[
 |e^{\sigma^2 z^\top z/2}-1|\le C\sigma^2 kD\le C k^{200}\ratefour{}^2\le C \ratefour{}.
\]
Here \(k\le L+2\). Apply this to the retained polynomial transform, which has modulus at most \(C^k\exp(\theta^\top A\theta/2-c|t|^2)\) by the bounded moment sums, also in the large-\(d_*\) case. For the remainder the multiplier itself is bounded. Thus the smoothing error retains the factor \(\exp(\theta^\top A\theta/2)\) until multiplication by the exterior factor in \eqref{hdf:inv}. No moment bound involving the untruncated \(d_*\) is needed for the retained transform.

To extend the polynomial inversion to all frequencies, use the following bound on \(|e^{z^\top A z/2} L_J(z)|\) inside the spatial ball
\[
 C^k(1+|t|/\sqrt D)^C
 e^{\theta^\top A\theta/2-c|t|^2}.
\]
This follows by homogeneity in numerator occurrences, applying the moment estimates through degree five with a unit-scaled numerator argument. The degrees are fixed. The tail beyond \(H_3\sqrt{kD}\) is therefore exponentially small at the required rate by increasing \(H_3\). No unbounded exponential of a cubic polynomial is integrated off its chart.

\wtstep{Step 6. The high-frequency estimate}
For \(t_0\le |t|\le T\) we show that the integral in \eqref{hdf:inv} is exponentially small. Use the real numerator tilt first, whose normalizer is at most \(e^{C kD}\) by \eqref{hdf:norm}. All probabilities in block selection for the population below refer to this product tilt unless specified. Frozen rows are rows integrated last. The size of the block of unfrozen rows will depend on \(t\).

\casehead{A product estimate.} Suppose each of several independent variables carries a one-variable complex factor of modulus at most one with \(|\E g_i|\le e^{-\delta_i}\) for that factor \(g_i\), where \(0\le\delta_i\le1\). Suppose the exponential of the remaining interaction is \(\exp(\sum_\alpha f_\alpha)\), with each \(f_\alpha\) depending on at most three variables and \(\sum_\alpha\|f_\alpha\|_\infty\le U\). Expand the latter exponential. At order \(l\) at most \(3l\) variables lose their contraction. Thus the modulus of the expectation is at most \(\exp(-\sum_i\delta_i+e^3 U)\). Real exponents can all be included as interactions. Norms are taken after grouping terms by row tuple, which allows the use of weighted moment bounds.
For example, if the supports of \(f_{\alpha_1},\ldots,f_{\alpha_l}\) together contain \(s\le3l\) variables, the corresponding term is bounded by
\(e^{-\sum\delta_i+s}\prod_j\|f_{\alpha_j}\|_\infty\).
This argument also applies conditionally on frozen rows whenever the retained laws form a product. The choices below need only furnish a uniform pointwise bound on the original measurable transform.
\wtsub{6.1. Population rows}
Write \(d(t)=\min(|t|^2/n,1)\), and select a preliminary block of
\[
 h_0=\lceil H_5 kD/d(t)\rceil
\]
free rows. We have \(h_0/n\le C_{H_5,c_0}/D^2\). Decompose \(V'=V_f+V_b\) into the frozen and active sums, in the original centering. When \(\|V_f\|_\infty\le C_f\), the absolute coefficient tensors of the polynomial expanded about \(V_f\) are dominated by deterministic tensors of bounded mass per face. Replace every frozen slot by \(C_f\) in the absolute tensors. Sum over the \(k\) coordinates with weights \(|t_j|/|t|\), and divide by \(\sqrt k\). Do the same for the real tilt direction, using zero weights when it vanishes. Normalize the resulting tensors by their mass bounds and sum all one-slot marginal weights to form \(\omega^{\rm act}\), with total bounded by an absolute constant. These weights are fixed independently of \(V_f\).

Write each centered row contribution to the scaled slots as \(\zeta^2 L_i'\), so \((L'_i)_d=\zeta^{d-2}(\widetilde{Y}_i^{\otimes d}-\E \widetilde{Y}_i^{\otimes d})\). Each slot has bounded third absolute moment, since \(\zeta B\le1\) and the sixth moments are bounded. Call a preliminary row good if
\begin{equation}
 \sum_l\omega_l^{\rm act} |L'_{il}|^3\le C_g k^{3/2},
 \qquad \max_{j\in J}|\widetilde{Y}_{ij}|\le C_g k^{5/12}.                         \label{hdf:good}
\end{equation}
Under the original law the failure probability is at most \(c_g k^{-3/2}\) with \(c_g\) arbitrarily small by Markov's inequality. Under the real tilt it is at most \(1/8\) by Cauchy--Schwarz and the row exponential bound. Freeze all rows outside the preliminary block and the bad rows in it, conditioning on the indicators. At least half the block remains active except with probability \(e^{-c h_0}\). This last bound follows from the binomial exponential inequality. If necessary \(H_5\) is taken large enough to pay for the tilt and the volume.

The frozen restriction \(\|V_f\|_\infty\le C_f\) fails with arbitrarily small exponential probability \(e^{-A_0 kD}\) for a sufficiently large fixed \(C_f\). To see this under the original law, the outside sum obeys the estimates of \eqref{hdf:mom}. The absolute contribution of any subset of the preliminary block is bounded per slot by a constant times
\[
 h_0\zeta^2+\zeta^2\max_j\sum_{i\text{ in block}} |\widetilde{Y}_{ij}|^2 .
\]
Its core part is bounded by \(C(h_0\zeta^2+k\eps)\) except with the required probability by Bernstein, and its tail part by \(C k/L\) by the count bound. Since \(h_0\zeta^2\le C_{H_5,c_0}/D\), the chart constant may be chosen independently of \(H_5\) once \(D\) is large. Transfer these probability estimates to the real tilt by Cauchy--Schwarz and \eqref{hdf:norm} at \(2\theta\). The same argument applies to the full chart in \eqref{hdf:inv}.
Conditional on the good-row indicators and the frozen values, the active rows are independent with their one-row tilted laws conditioned on \eqref{hdf:good}. On exceptional indicators or on the frozen complement, first keep the full chart restriction. The real boundary factor then has magnitude at most \(e^{Ck}\). These contributions are controlled by the exceptional probabilities before taking any configuration suprema.
For a good row the imaginary part of the linearized phase, up to additive constants, is
\begin{equation}
 t^\top \widetilde{Y}_{i,J}/\sqrt n
 - D^{-1/2} t^\top DP(V_f)\,\zeta^2 L'_i .                            \label{hdf:phase}
\end{equation}
Its characteristic function under the tilted good-row law has modulus at most \(1-c d(t)\). We justify this in stages. For the untruncated row the distinct linear coefficients have norm \(|t|/\sqrt n\). The higher polynomial slots cannot cancel them. Assumption $(C_4)$ extends below \(b\) with a loss at least \(c\min(1,\|\xi\|^2)\) for the full coefficient vector \(\xi\), by applying it to an integer multiple and using \(1-\cos(lu)\le l^2(1-\cos u)\) for an independent-copy difference. Replacing \(Y\) by \(\widetilde{Y}\) changes the modulus by at most
\[
 C k B^{-6}+C |t|\sqrt{k/D}\,\zeta^2 B^{-4}=o(d(t)).
\]
For a degree-\(d\) slot the bound is \(C\zeta^d B^{d-6}\le C\zeta^2 B^{-4}\) by H\"older on the participating indices. The stated little-oh follows by checking \(t_0\) for the ratio below \(\sqrt n\) and \(T\) above \(\sqrt n\).

For \(|t|\ge\sqrt n\) remove the bad rows using their small probability. For \(|t|<\sqrt n\), use the independent-copy cosine identity. The loss on pairs where either row fails \eqref{hdf:good} is at most
\[
 C d(t)\{ k(c_g k^{-3/2})^{2/3}+k\zeta^2\}.
\]
Indeed the sixth norm of a unit numerator projection is at most \(C\sqrt k\), giving the first term by H\"older. The second term bounds the full second moment of the higher-slot perturbation after division by \(|t|/\sqrt n\), by the bounded sum of coefficients and bounded slot second moments. Choosing \(c_g\) small preserves the loss. Finally the real numerator tilt on good rows has density bounded below by a positive constant relative to the original good-row law, since \(|\theta^\top \widetilde{Y}_{i,J}|/\sqrt n\le C k^{17/12}\zeta=o(1)\). The independent-copy identity transfers the contraction.
For the truncation step, the independent-copy argument applied to \(\ell=\max(1,\lceil b/\|\xi\|_2\rceil)\) gives
\[
 1-|\varphi(\xi)|^2\ge(1-\rho^2)/\ell^2
\]
for the transform of the untruncated lift at \(\xi\ne0\). The total absolute size of the nonlinear coefficients in \eqref{hdf:phase} before inserting the slots is at most \(C|t|\sqrt{k/D}\). For any participating degree-\(d\) monomial the expectation of the absolute change under clipping is at most \(C B^{d-6}\), by H\"older with the event that a participating entry was deleted. For the numerator simply charge twice the deletion probability. In the ratio of the displayed truncation loss to \(d(t)\), the terms below \(\sqrt n\) are bounded at \(t_0\) by \(CD^3/n^2\). Above \(\sqrt n\) they are bounded by \(C(k B^{-6}+k^{1/2-99}/n)\), using \(T\le C k^{-99}D^{3/2}/\ratefour{}\). These bounds tend to zero uniformly by the scale identities. The phase comparison on bad pairs uses
\(\E |v^\top \widetilde{Y}_J|^2\ind_{\rm bad}\le C k\,\PP({\rm bad})^{2/3}\)
for \(\|v\|_2=1\). The nonlinear part has second moment at most \(Ck\zeta^2|t|^2/n\) after discarding an additive constant. This proves the claimed contraction with a fixed positive constant.
By \eqref{hdf:good} and H\"older, the absolute contraction of a degree-\(l\) tensor against \(l=1,2,3\) active rows costs at most \(C k^{l/2}\) after factoring out the direction norm and \(\zeta^{2l}\). Repeated rows are allowed. With \(a_b=\sqrt k\,h_0\zeta^2\), all remaining imaginary interactions have summed norm at most
\begin{equation}
 C |t|\sqrt{k/D}\,(a_b^2+a_b^3).                                   \label{hdf:popint}
\end{equation}
All real boundary terms together cost \(C k(1+a_b)^3\). In particular the real exponential is bounded by \(e^{Ck}\) on every active configuration since \(a_b=O(\sqrt k/D)\). We may remove the full chart indicator after freezing, with exponentially small integrated error by the preceding chart estimate. This step does not require a simultaneous coordinate bound on the entire active block for every possible row realization.

For \(|t|\le\sqrt n\), the quadratic part of \eqref{hdf:popint} divided by \(kD\) is at most \(C k^{5/2}D^{5/2}/|t|^3\le C k/D^2=o(1)\). Above \(\sqrt n\), insert \(T\le C k^{-99}D^{3/2}/\ratefour{}\) and \(h_0\le C kD\) to obtain \(o(kD)\) for \eqref{hdf:popint} itself. The product estimate yields damping \(\exp(-c H_5 kD+o(kD))\). This also applies with up to two fixed rows omitted at \(k=1\).
For the tensor contraction, let \(c_{i_1,\ldots,i_d}\) be one of the absolute majorants normalized to mass at most one. H\"older on the slot tuple with this weight gives
\[
 \sum_{i_1,\ldots,i_d}c_{i_1,\ldots,i_d}
          \prod_{\ell=1}^d |L'_{r_\ell,i_\ell}|
 \le \prod_{\ell=1}^d\left(\sum_i
      \omega_i^{\rm act}|L'_{r_\ell,i}|^3\right)^{1/3}
 \le C k^{d/2}\quad(1\le d\le3),
\]

where one uses a constant factor to fill any unused H\"older exponent. Grouping by row tuples before taking suprema is crucial. In the upper range \(h_0\le C kD\), so the quadratic part of \eqref{hdf:popint} divided by \(kD\) is at most \(C k^{5/2-99}D^{-2}\). The cubic part gains an extra \(a_b=o(1)\). The frozen chart threshold may be fixed before \(H_5\) since the only growing prefactor involving it occurs in \(O(H_5/D)\). Thus the one-row loss constant is independent of \(H_5\).
\wtsub{6.2. Conditional multiplier rows}
Here an individual empirical column may have very large fourth powers. We keep all one-row powers of a multiplier in its phase. For the fixed direction \(v=t/|t|\) put
\[
 \delta_i=\min\{(|t|\,v^\top y_{i,J})^2/n,1\},\qquad
 q_*=\min\{|t|^2/n,k^{-2}\}.
\]
There is a constant \(c>0\) such that \(\sum_i\delta_i\ge c n q_*\). The core projected second moment is bounded below and its fourth moment is at most \(C k^2\). The core squared projection on the rows with any large entry in \(J\) averages at most \(C k\sqrt{kD/(Ln)}=o(1)\). Discard those rows for this calculation, then discard core projections greater in absolute value than \(C' k\). For \(C'\) large the removed second moment is small. On the remaining rows the inequality follows by comparing \(\min(q u^2,1)\) with \(u^2\min(q,1/(C' k)^2)\).

We give a selection argument uniform in the number of intersections. First
write \(x=|t|^2/n\), \(q_*=\min(x,k^{-2})\), and let \(u_i=v^\top y_{i,J}\)
on the retained core and zero elsewhere. We have
\(\sum u_i^2\ge a_0 n\) and \(\sum u_i^4\le a_4 k^2 n\) by the preceding estimates.
For \(B_0\ge\max(1,2a_4/a_0)\),
\[
 q_*u_i^2\le B_0\min(1,xu_i^2)+q_*u_i^4/(B_0 k^2).
\]
For \(u_i^2\le B_0k^2\) the first term alone suffices. For larger values
the second suffices. Thus \(\sum\delta_i\ge a_0 n q_*/(2B_0)\).

Use independent Bernoulli indicators of parameter
\[
 s=\frac{H_6 kD}{nq_*}
 =\max\{H_6 kD/|t|^2,H_6 k^3D/n\}
 \le H_6\max(c_0^{-2},k^3\eps^2)/D^2 .
\]
Here \(H_6\) is fixed before increasing the lower cutoff on \(D\). For each column put
\(A_{ji}=D\zeta^2 y_{ij}^2/2\). Clipping gives \(0\le A_{ji}\le1/2\),
and the regular scatter bound gives \(\sum_i A_{ji}\le D^2\).
In particular \(2s\sum_i A_{ji}+\log(4p)\le4D\) for large \(D\).
We will impose the column bound \(\sum_{i\in S}A_{ji}\le4D\),
which implies \(\zeta^2\sum_{i\in S}y_{ij}^2\le8\).

Here is the precise finite selection estimate. For each term indexed by
\(\alpha\), let \(T_\alpha\) be a set of two or three row indices, with
deterministic weight \(w_\alpha\ge0\). Put
\(m_s=s\sum_i\delta_i\) and let \(R_s>0\) dominate
\(\sum_\alpha w_\alpha s^{|T_\alpha|}\).
If \(m_s\ge4\log 4\), there is one subset \(S\) satisfying all three inequalities
\begin{equation}
 \sum_{i\in S}\delta_i\ge m_s/4,\qquad
 \max_j\sum_{i\in S}A_{ji}\le4D,\qquad
 \sum_{T_\alpha\subseteq S} w_\alpha\le4R_s .               \label{hdf:selection}
\end{equation}
Indeed the expectation of the negative exponential of the selected loss
is at most \(e^{-m_s/2}\), since \(1-e^{-x}\ge x/2\) on \([0,1]\).
The expectation of the exponential of a selected column sum is at most
\(\exp(2s\sum_i A_{ji})\) since \(e^x-1\le2x\) on \([0,1/2]\).
Markov's inequality charges at most \(1/4\) for the first failure and
\(1/4\) for all column failures together. The last sum has expectation
\(\sum_\alpha w_\alpha s^{|T_\alpha|}\) by independence, so the last failure
also costs at most \(1/4\). This proves \eqref{hdf:selection}.

We specify these weights before selecting \(S\). A centered scatter slot
from row \(i\) is \((W_i^2-1)\zeta^2 y_{ij}y_{il}\). Set
\(a_{i,jl}=17\zeta^2|y_{ij}y_{il}|\). Then \(\sum_i a_{i,jl}\le C D\) by
Cauchy--Schwarz, and under the column bound \(\sum_{i\in S}a_{i,jl}\le136\).
Thus on the full chart the frozen sum has norm at most \(C_2+136\).
Use this fixed radius to expand the polynomial about the frozen sum,
replacing frozen arguments by the radius and coefficients by their absolute
values. The resulting deterministic majorants \(c_{l_1\ldots l_d}\)
for each degree \(d=1,2,3\) have mass bounded by \(C\) after factoring
out \(|t|\sqrt{k/D}\), since \(\|t\|_1\le\sqrt k|t|\).
Here \(l\) denotes a pair of column indices. For each ordered row tuple
\((i_1,\ldots,i_d)\) with at least two distinct entries use its set of
distinct indices as \(T_\alpha\) and the weight
\[
 w_\alpha=|t|\sqrt{k/D}\sum_{l_1,\ldots,l_d}
        c_{l_1\ldots l_d}\prod_{\nu=1}^d a_{i_\nu,l_\nu}.
\]
This bounds the corresponding interaction for every admissible frozen
configuration. Sum first over row tuples, enlarging to all tuples in
the nonnegative sum. This gives
\begin{equation}
 \sum_\alpha w_\alpha s^{|T_\alpha|}
 \le s^2\sum_\alpha w_\alpha
 \le C |t|\sqrt{k/D}\, s^2 D^3=:R_s .                       \label{hdf:fitint}
\end{equation}
In particular a cubic tuple with a repeated index is charged at probability
\(s^2\), even when it has three factors. The selected subset is independent
of the frozen multiplier values. Its existence at each frequency suffices,
since we bound the modulus of the original measurable transform pointwise.

The bound in \eqref{hdf:fitint} is deliberately coarse. In the two ranges,
respectively, substitution gives
\begin{align*}
 q_*=|t|^2/n:\quad \frac{R_s}{kD}
 &\le C H_6^2 \frac{k^{3/2}D^{7/2}}{|t|^3}
 \le \frac{C H_6^2}{c_0^3D},\\
 q_*=k^{-2}:\quad \frac{R_s}{kD}
 &\le C H_6^2 \frac{|t| k^{11/2}D^{7/2}}{n^2}
 \le C H_6^2 H_1 \frac{k^{11/2-99}}D .
\end{align*}
The last step uses \(T\le H_1 k^{-99}D^{3/2}n^2/D^6\).
These bounds tend to zero uniformly for fixed \(H_6\).

Every selected-slot sum in absolute value is bounded by \(C\) for all multiplier configurations by the second selection property. The full chart therefore implies a bounded frozen chart, with a fixed enlarged radius available in the coefficient majorants before selection. Conversely, on the bounded frozen chart the real boundary exponential costs at most \(e^{Ck}\) for every active configuration. Remove the full chart indicator there with exponentially small integrated error. Keep all imaginary terms involving a single selected row in that row's phase. It is a polynomial of degree at most six in \(W_i\) with linear coefficient \(t^\top y_{i,J}/\sqrt n\), since all scatter powers are even. Each multiplier law has a characteristic-function gap on the vector \( (W,W^2,\ldots,W^6)\). Indeed strict inequality on compact annuli follows from the density. At infinity take any sequence of normalized coefficient vectors converging to a unit vector. Off arbitrarily small neighborhoods of the finitely many critical points of its limiting polynomial the normalized derivatives are bounded away from zero. Approximate the density in \(L^1\) by step functions and integrate by parts on these intervals. This proves decay along every such subsequence. The integer-multiple argument now gives loss \(c\delta_i\).

Write \(\alpha_i=\theta^\top y_{i,J}/\sqrt n\). Under the real numerator
tilt the row law has density proportional to \(e^{\alpha_i W_i}\) relative
to the original multiplier. For \(|\alpha_i|\le1\) the density ratio is
bounded below by \(e^{-8}\). The cosine identity with two independent copies
therefore gives, after reducing \(0<c\le1\), the uniform loss
\(\ell_i=\max(0,c\delta_i-\alpha_i^2)\). For larger \(|\alpha_i|\) this
formula gives zero and holds by the triangle inequality. Since
\(\sum_i\alpha_i^2=\theta^\top A\theta\le C_\theta kD\),
\[
 \sum_{i\in S}\ell_i\ge c\,m_s/4-\sum_i\alpha_i^2
 \ge (c a_0 H_6/(8B_0)-C_\theta)kD.
\]
Every real boundary term, including the frozen constant, is treated as an
interaction. Its total absolute norm is at most \(C_r k\), by the absolute
selected slot sums, the fixed frozen radius and
\(\|\theta\|_1/\sqrt D\le Ck\). For an everywhere bounded representative of an interaction, replace each multiplier argument of that interaction by its projection onto \([-4,4]\). This preserves its row support and changes no integral, since the tilted laws also assign full mass to this interval. The one-row oscillatory factors can be left unchanged. The frozen imaginary constant has modulus
one after exponentiation. The product estimate bounds the absolute
conditional integral over the selected rows by
\begin{equation}
 \exp\{-c\,m_s/4+\textstyle\sum_i\alpha_i^2+
           (1+2e^3)(C_r k+4R_s)\}.                              \label{hdf:selectedloss}
\end{equation}
The slightly larger interaction constant also follows from the elementary
bound at the start of Step 6. Removing the full chart
on the frozen chart costs at most \(e^{C_r k}\) times its complement
probability under the tilt, integrated over frozen values. On the
complement of the frozen chart the restricted integrand vanishes by the
column bound. The real tilt is a product law, so the same selection
works for this conditional integral. First choose \(H_6\) to exceed the
required exponential loss and the tilt and volume costs after multiplication
by \(c a_0/(8B_0)\). Then increase \(D\) to absorb the interaction term.
This order avoids any dependence of the selection constants on \(H_6\).
In both arguments one can increase \(H_5,H_6\) to dominate the real numerator normalizer, the factor at \(y\) and the volume \(e^{CkD}\). The chart complements used above are estimated before taking suprema over active configurations, by \eqref{hdf:mom} or its Bernstein proof. Their constants can be fixed first to dominate these same volume and tilt costs. Thus the integrated high frequencies cost at most \(e^{-A_0 kD}\) for any specified fixed \(A_0\).

\wtsub{Combining the frequency ranges}
Write \({\mathcal C}\) for the full bounded chart and \({\mathcal D}_f\) for the admissible frozen configurations, including the active-count test in the population. Under the real numerator tilt \(\mathbb Q\), replacing \(\ind_{\mathcal C}\) by \(\ind_{{\mathcal D}_f}\) inside the remaining expectation costs at most
\[
 e^{Ck}\{\mathbb Q({\mathcal C}^c)+\mathbb Q({\mathcal D}_f^c)\}.
\]
This follows because the real boundary factor is bounded by \(e^{Ck}\) on the union. For the fit one may omit the second probability since \({\mathcal C}\subseteq{\mathcal D}_f\). This replacement is made in the integrated expectation before using a supremum over frozen values.

Let \(B_\mathrm{sp}\) be the spatial ball above. Denote by \(f_{J,\sigma}\) the density obtained by first restricting the law to the bounded chart, without renormalizing, and then convolving with the smoothing Gaussian. Define
\[
 \mathcal R_J=\begin{cases}
 \ratefour{} &\text{for observed rows},\\
 V^\circ+\sum_{l\in J}d_l &\text{for a fixed design}.
 \end{cases}
\]
For any fixed large \(a_*>0\), by the preceding choices,
\begin{align}
 |f_{J,\sigma}(y)-g_J^{\rm ref}(y)|
 &\le C^k\mathcal R_J\,\phi_{z_0,A}(y)+e^{-a_* kD}
       &&(y\in B_\mathrm{sp}),\label{hdf:densitycompare}\\
 \int_{B_\mathrm{sp}^c}(f_{J,\sigma}+|g_J^{\rm ref}|)\,dy
 &\le e^{-a_*kD}.                                      \label{hdf:densitytail}
\end{align}
Here the exponent \(a_*\) in the pointwise bound may be increased by any fixed volume allowance before integration. We detail the combination, since an absolute error times the number of selected sets would be too large.

In the central range the difference between the polynomial transform and the expectation has the bound in \eqref{hdf:error}--\eqref{hdf:refined}. In the annulus between \(H_3\sqrt{kD}\) and \(t_0\), summing \eqref{hdf:mixed} gives a bound \(e^{\theta^\top A\theta/2+Ck-c'|t|^2}\) after absorbing the linear term. The annulus integral is at most
\(C^k e^{\theta^\top A\theta/2-c'H_3^2 kD/2}\)
plus the absolute chart and Taylor errors. The Gaussian polynomial has the same tail bound with a smaller \(c'\) by Step 5. Step 6 controls the range from \(t_0\) to \(T\). Beyond \(T\) the Gaussian smoothing factor gives the absolute estimate in Step 4. The factor \(e^{-\theta^\top(y-z_0)}\) turns the central exponential into the Gaussian weight and is at most one for the absolute errors. We have thus obtained \eqref{hdf:densitycompare}, with its normalizing constants computed below.

For \eqref{hdf:densitytail}, the bound on the actual smoothed mass is the net estimate of Step 4. For the signed reference, expand \eqref{hdf:refdensity} into mean derivatives of the Gaussian. The total absolute coefficient sum, weighting each order-\(j\) derivative by \(D^{j/2}\), is at most \(C^k\). Indeed a row numerator occurrence on replacing its symbol by \(\sqrt D\) costs \(\zeta|Z_{ij}-\E Z_{ij}|\), and a slot of degree \(l\) costs its scaled moment \(\zeta^l\) times the centered monomial. The population and fitted moment sums through degree five of Step 5 give a fixed power of \(k\), including the large-\(d_*\) case. Contracting the at most three slot derivatives with \(P\) costs another fixed power of \(k\) by Step 3, since each additional mean derivative from the face has coefficient \(D^{-1/2}\). These estimates apply after taking absolute values of all coefficients. Derivatives divided by the Gaussian density have bounded Gaussian \(L^2\) norms at each fixed order for unit coordinate directions, by the inverse covariance bound. The normal tail outside the ball is at most \(2^{k/2}e^{-c H_2^2kD}\) by the exponential moment of a squared Gaussian norm. Cauchy--Schwarz gives the required reference tail. This also justifies fixing the spatial radius before the frequency constants, since \(C^k\) can be absorbed for sufficiently large \(D\).

\wtsub{From the transform to two inequalities for a sharp event}
For a fixed signed block let \(b\) be its vector of deterministic thresholds
including any allowed shift. Write \(B_b=\{y:y_j>b_j,\ j\in J\}\),
with either endpoint convention, and let \(M_\sigma(B)\) denote the
mass of the chart-restricted smoothed law. If \(N_\sigma\) is the smoothing
noise, then
\begin{align}
 M_\sigma(B_{b+2w\mathbf1})-\tau
 \ \le\ \PP\{\mathcal Z\in B_b\}
 \ \le\ M_\sigma(B_{b-2w\mathbf1})+\tau,\qquad
 \tau=\PP(\mathrm{chart}^c)+\PP(\|N_\sigma\|_\infty>w).
 \label{hdf:bracket}
\end{align}
Indeed on the common good event the strict slack \(w\) gives both
inclusions, including when there is an atom on a face. This step does
not presume that the unsmoothed law has a density.

Write \(P_I=\mathcal R_J\) for \(J\) with underlying label set \(I\). By
\eqref{hdf:refined}, at a spatial point in the ball the integrated low-frequency
density error is bounded by
\[
 C_0^k P_I e^{-\frac12(y-z_0)^\top A^{-1}(y-z_0)}
 (2\pi)^{-k}\int_{\R^k} e^{-c|t|^2}\,dt
 \le (C_0\sqrt{K'/(2c)})^k P_I\,\phi_{z_0,A}(y),
\]
where \(\phi_{z_0,A}\) is the Gaussian density and \(A\preceq K'I\).
We used \(\det(A)^{1/2}\le (K')^{k/2}\).
In particular the spatial volume never multiplies \(P_I\).
Only the absolute exponential errors require a volume allowance.
To make the latter explicit, take a desired \(a_*>0\) and choose
a fixed \(C_v\) with the ball volume, \((1+2T)^k\) and
\((1+\sigma^{-1})^k\) bounded by \(e^{C_v kD}\). This is possible with
the same \(C_v\) for any subsequently fixed auxiliary constants by
raising the lower cutoff on \(D\), since \(L\le D\) and \(k\le D+2\).
Take the outer and inner exponential losses before integration larger
than \(a_*+3C_v\) plus the fixed real tilt costs. The preceding choices
of cutoffs permit each such fixed loss. The total absolute error is
at most \(e^{-a_*kD}\) after a further fixed allowance for addition.
Finally \(k^{100}\ratefour{}=o(1)\), so both endpoints of \eqref{hdf:bracket} are
within the Gaussian comparison neighborhood. Differentiating along
either displacement costs at most \(C^kG_J k\lambda w\le C'^kG_J \ratefour{}\).
This proves the same error on both sides of \eqref{hdf:bracket}. Absolute
intersections and the trial translations are handled below.

\wtsub{Identifying the signed reference on an orthant}
Let \(\beta=b^*(V_0)\) on the selected labels and let \(\gamma\) be a deterministic displacement. Define, for \(G\sim N(0,A)\),
\[
 \Psi_J(\xi,u;\gamma)=
 \PP\{G_j+z_{0j}+\xi_j>\beta_j+\gamma_j+P_j(u)/\sqrt D,\ j\in I\}.
\]
The signs have already been applied to the numerator. Integration of \eqref{hdf:refdensity} gives the exact identity
\begin{equation}
 \int_{B_{\beta+\gamma}}g_J^{\rm ref}(y)\,dy
 =\left[H(\partial_\xi,\partial_u)\Psi_J(\xi,u;\gamma)\right]_{\xi=u=0}.
                                                        \label{hdf:refmass}
\end{equation}
Indeed the domain is fixed, and each differentiated density in a neighborhood of zero is bounded by a polynomial times a Gaussian with enlarged variance. At \(u=0\), up to three slot derivatives are used. Thus one may replace \(\beta_j+P_j(u)/\sqrt D\) by \(b_j^*(V_0+u)\) in \eqref{hdf:refmass}. No fourth or higher derivative is being silently identified by this substitution.

The displacement in \eqref{hdf:refmass} initially includes the displacement of the actual polynomial event. Removing the smoothing shift \(\pm2w\) changes the main term by at most \(C^kG_J \ratefour{}\), as shown above. A separate, possibly much larger, displacement is kept in \(\Psi_J\) until the bound \eqref{hdf:gshift} below is imposed. In particular a bounded displacement alone cannot be discarded at rate \(\ratefour{}\).

\wtstep{Step 7. Summing the intersections and the signed correction}
The inversion calculation has two consequences. First, the probability of each polynomial intersection is the Gaussian derivative expression \eqref{hdf:jet}, acting on the intersection with its true moving faces at the center, plus an error bounded by
\begin{equation}
 G_J\left(C^k \ratefour{}+\sum_j w_{Jj} d_j\right)+e^{-A_0 kD},
 \qquad \sum_j w_{Jj}\le C^k,                                       \label{hdf:intbound}
\end{equation}
with zero weights in the population. To verify this conclusion, integrate the density error in \eqref{hdf:error} over the shifted orthant. Its Gaussian probability is at most \(C^kG_J\) by Step 2. The shift \(O(w)\) of the barriers costs \(C^k \ratefour{} G_J\) by the same Gaussian derivative bounds, also for the finitely many differentiated terms. After scaling, a numerator derivative in a row symbol costs \(C k^C\sqrt D\), and derivatives in \(V'\) of the probability cost \(C k^C\) per fixed order, times the Gaussian envelope \(C^kG_J\). This follows by the chain rule and the coefficient majorants from Step 3. Use the moment bounds through degree five from Step 5 when contracting these derivatives. In particular every retained term is at most \(C^k G_J\). Gaussian derivative integrals beyond the spatial ball are exponentially small by Cauchy--Schwarz, the Gaussian tail and the same coefficient bounds. The smooth approximation brackets open and closed intersections.
In the fitted experiment the refined form of \eqref{hdf:intbound} is
\[
 C^kG_J E_J+e^{-A_0 kD}.
\]
Indeed the contracted estimate \eqref{hdf:refined} uses \(E_J\). The Gaussian-relative bound survives integration by the same eigenvalue and shift estimates. This holds also for the deterministic translations of Step 4. For any fixed \(C_b\) take shifts, the same for either sign of a coordinate, satisfying
\begin{equation}
  \lambda|\gamma_j|\le\min\{C_s,C_b(V^\circ+d_j)\}.           \label{hdf:gshift}
\end{equation}
The expansion for the shifted polynomial intersections may then use \emph{unshifted} main terms at an additional cost at most \(C^k G_J E_J\). In fact differentiating each retained coefficient along the threshold segment inserts one mean derivative at each moved face, with total cost bounded by \(C^kG_J\lambda\sum_{j\in J}|\gamma_j|\). Step 2 allows the displacement along the entire segment. Any polynomial in \(k\) here can be absorbed into the base. When \(\gamma_j\) is chosen using the fitted array or a trial level, its value is kept fixed throughout this calculation.
Second, for just one face in the population, with up to two original rows fixed arbitrarily, we have, uniformly for \(\ratefour{}\le s\le c_*\) with \(c_*>0\) a small fixed constant,
\begin{equation}
 \PP\left\{\lambda\left|\pm S_j-b_j^{\rm pol}(V)\right|\le s\right\}
       \le C s/p .                                                   \label{hdf:strip}
\end{equation}
The polynomial and reference level are kept fixed. The fixed-row displacement described in Step 4 is \(O(1/D)\) on the numerator scale. On the interval enlarged by the smoothing width the one-dimensional Gaussian density is at most \(C\lambda/p\), by the normal tail bounds and \eqref{hdf:chart}. The derivative terms in the inverted density are bounded by the same order there because the derivatives cost powers of \(\lambda\) and the normalized face and row coefficients absorb these powers. Equivalently integrate \eqref{hdf:inv} on this interval using \eqref{hdf:mixed} at \(k=1\) and the exponential series on the low frequencies, which gives the density bound by a constant times the Gaussian density. The smoothing enlargement costs \(O(\ratefour{}/p)\). The exponential errors are smaller for large enough \(A_0\). This proves \eqref{hdf:strip}. For one fitted face, the same low-frequency estimate using \(b_j\le C/L\) for the tail slots gives \(C(s+\ratefour{})/p\) for \(0\le s\le c_*\), uniformly on regular designs. The same statements apply to a face translated by at most \(c_*/\lambda\).
For clarity, in the fixed-row calculation the low-frequency integrand in absolute value is bounded by
\(C\exp(\theta^2 A/2-c|t|^2)\) up to the exponentially small chart and Taylor truncation errors. This follows directly from \eqref{hdf:mixed} by summing the finite exponential with coefficient mass \(O(1)\). For \(k=1\) the spatial integral is over a neighborhood of the central threshold, in the ball of Step 4. After the outer tilt the bound on the smoothed density becomes \(C\exp(-(y-z_0)^2/(2A))\) plus the absolute exponential error. The shift of the threshold and of \(z_0\) from the two fixed rows costs \(O(1/D)\), and \(A=1+O(B^{-4}+1/n)\). These changes multiply the density at the interval by at most a constant. Here \(p\phi(s_*)\le C\lambda\), which proves the assertion for every deterministic choice of the fixed original rows, with the other rows drawn from their original product law.
Use Bonferroni and \eqref{hdf:sum} to sum \eqref{hdf:intbound}. The last layer costs \(O(\ratefour{})\) plus the summed weighted errors, since the generating argument in \eqref{hdf:sum} may be taken larger than \(e^4\) times the exponential base. If \(m\ge p\) the formula is exact through all subsets. The weights are deterministic and sum to a bounded constant, and \(\sum_{k\ge1}(2p)^k e^{-A_0 kD}=O(\ratefour{})\). All unshifted faces in the polynomial approximation can be taken positive on the regular event. For the use of signed inclusion-exclusion off that event, define the polynomial success event as avoidance of all \(2p\) signed exceedances. For precision, Bonferroni may be applied to the \(p\) unions of the two signs. The difference from summing just one sign per selected index requires a nonpositive polynomial face. In the population, on the chart \(\|V'\|_\infty\le C_2\) the displacement is bounded by \(C(C_2)/\sqrt D\). In the fit the same is true. Hence for each layer \(k\) the probability of such an overlap is at most \(e^{-A_0 kD}\) for large enough \(D\), by the chart estimate. This handles even bounded \(p\), since the lower central threshold remains positive.
More explicitly, inclusion-exclusion through layers \(m-1,m\) gives two bounds on the probability that no coordinate has an exceedance. Their difference is the layer-\(m\) sum. When the two signs at a single coordinate overlap, replacing the union by the two separate signed indicators costs at most \(2^k\) on the chart complement for an intersection of \(k\) coordinates. This factor is absorbed by raising the exponential tolerance. For the shifted faces first consider \(I\) such that \(\lambda|\gamma_j|\le c_*\) on this block, with \(c_*\) smaller than a fixed fraction of the positive lower bound for \(\lambda s_*\). Positivity on the chart still holds. In the other case \eqref{hdf:gshift} implies \(E_I:=V^\circ+\sum_{j\in I}d_j\ge c_*/C_b\). The absolute exceedance intersection is contained in the union of all signed intersections, even for a negative threshold. The sum of their probabilities is bounded by \(C^kG_I^{\rm abs}(1+E_I)+e^{-A_0 kD}\) by the signed estimates, including the bounded main terms. The excess from summing signs therefore costs at most \(C'^kG_I^{\rm abs}E_I+e^{-A_0 kD}\) also on this block. This argument permits a fixed cap of one even for small \(p\). The contribution of the main terms at layer \(m\) is bounded by \(e^{-4m}\sum_J(e^4 C)^{|J|}G_J\). Also, for any fixed base \(C\) and \(A_b^2\ge C\),
\begin{align}
 \sum_{1\le |J|\le m} C^{|J|}G_J E_J
 &\le V^\circ\sum_J C^{|J|}G_J+
   \sum_l d_l\sum_{I\ni l}C^{|I|}G_I^{\rm abs}
 \le C' V^\circ .                                         \label{hdf:aggregate}
\end{align}
One can first fix the constants in the width of the sandwich below, then choose \(A_b\) to cover the resulting bases. The incidence estimates used for those widths are uniform under this enlargement. In the population the corresponding sum is at most \(C'\ratefour{}\). For \(m\ge p\) all subsets are used and no last-layer estimate is necessary.

\wtsub{7.1. The conditional law}
In the fitted experiment the only slots are quadratic, and the numerator has conditional mean zero. After any deterministic shifts have been removed at the error in \eqref{hdf:gshift}, the odd grades in \eqref{hdf:jet} vanish on summing all signs of a given block. For each numerator differentiation the sign reverses under reflection, while the quadratic slot has even row degree. Expressing the grade-two terms in the unscaled variables yields the operator
\begin{equation}
 \frac1{n^2}\sum_i\left(\E B_4(Z_i)-\frac12(\E B_2(Z_i))^2\right)
     +\frac1{2n^3}\left(\sum_i\E B_3(Z_i)\right)^2 .                 \label{hdf:op}
\end{equation}
To see the scaling in this calculation, a row entry in a centered scatter slot is \(D(Z_iZ_i^\top-\E Z_iZ_i^\top)/n\). The \(V_2\) derivative of its reference face probability at fixed numerator covariance is \(D^{-1}\partial_M\). The factors \(D\) cancel, so the scatter symbol acts as \((E_{Z_i}-\E E_{Z_i})/n\). Numerator symbols act by translation, with the factor \(n^{-1/2}\) and the selected signs. This follows directly from \eqref{hdf:refmass}, before setting the numerator covariance equal to the scatter.

For the algebra, write \(u_i=D_{Z_i}/\sqrt n\), \(v_i=E_{Z_i}/n\), \(m_i=\E v_i\) and \(p_i=\E u_i^2/2\). The scatter symbol is centered. With \(\E u_i=0\) this gives, in the original derivative units,
\begin{align*}
 P_{3i}&=\E[u_i^3/6+u_i(v_i-m_i)]=n^{-3/2}\E B_3(Z_i),\\
 P_{4i}-p_i^2/2
 &=\E[u_i^4/24+u_i^2(v_i-m_i)/2+(v_i-m_i)^2/2]-p_i^2/2\\
 &=n^{-2}\{\E B_4(Z_i)-(\E B_2(Z_i))^2/2\}.
\end{align*}
The term \(A_1^2/2\) gives the second term of \eqref{hdf:op}. Absorb signs either into the selected coordinates or into the corresponding derivatives. For fixed unsigned labels \(I\), sum the main terms over all sign assignments. Odd grades vanish in that sum by reflection of the numerator about zero. The moment identities give
\(
 \E B_4(W_i y_i)=r_l B_4(y_i),\
 \E B_3(W_i y_i)= B_3(y_i),\
 \E B_2(W_i y_i)= B_2(y_i).
\)
In particular if \(\mathcal E_I^\gamma\) denotes exceedance at every coordinate in \(I\) of the shifted absolute polynomial thresholds at \(t\), then
\begin{align}
 \Big|\PP_W(\mathcal E_I^\gamma)
  -\sum_{J:\,|J|_{\rm lab}=I}
     \big\{\pi_J(t)+c_{r_l,J}(y,t)\big\}\Big|
 &\le C^k G_I^{\rm abs} E_I +e^{-A_0 kD}.                 \label{hdf:localfit}
\end{align}
Here \(|J|_{\rm lab}\) means the underlying index set, \(E_I=V^\circ+\sum_{i\in I}d_i\), and \(\pi_J(t)\) uses \(A=M=M_y,z=0\). The overlap convention above covers all possible threshold signs. For \(|t-a|\le C_1\sqrt{V^\circ}\), one may also replace \(c_{r_l,J}(y,t)\) by \(c_{r_l,J}(y,a)\) in \eqref{hdf:localfit}, since \(\sqrt{V^\circ}\sqrt{E_I}\le E_I\) in \eqref{hdf:cblock}. The main Gaussian term stays at \(t\). In the version with \(c_{r_l,J}(y,a)\), the sign-summed main term therefore consists of the sparse diagonal at \(t\), plus the fourth, paired third and log terms at \(a\) with multipliers \(r_l,1,-1\) respectively. All these estimates concern polynomial faces. There is no local comparison of exact fitted boundaries on a singular configuration.

The Gaussian heat identity \(\partial_A[xx^\top]=D_x^2/2\) implies that \(B_2(x)\) differentiates the two matrix arguments along the diagonal of \eqref{hdf:diag} at \(z=0\). For each fixed direction \(x\), holding \(x\) constant when differentiating again gives
\[
 B_2(x)^2\cG\big|_{A=M,z=0}
 =\left.\frac{d^2}{dv^2}
 \cG(M+vxx^\top,M+vxx^\top,0,t)\right|_{v=0}=0 .
\]
This uses the heat identity twice and commutation with the independent scatter derivative. Therefore the square in \(\ell_J\) contributes zero \emph{after} the alternating sum over all retained signed sets. This cancellation need not hold on any single selected set. Equations \eqref{hdf:diag}, \eqref{hdf:aggregate} and \eqref{hdf:localfit} show that the probability of avoiding all shifted polynomial exceedances is
\[
  t+h(y,t)+(r_l-1)g(y,t)+O(V^\circ).
\]
To return to the exact conditional law, take the two simultaneous shifts
\[
 \gamma_j^\pm=\pm q^{-1}\min\{1,H_b(V^\circ+d_j)\},\qquad q\asymp\lambda.
\]
We take \(q=s_*\). Take \(C_s\ge\lambda/q\) in \eqref{hdf:gshift}. On the conditional regular event the exact decision is bracketed by sparse thresholds at levels \(t\pm C\ratefour{}\). Moving between those levels and \(t\) costs \(C\ratefour{}/\lambda\) in each face by Step 2. Together with \eqref{hdf:width} this is bounded by \(C(V^\circ+d_j)/\lambda\), and is uniformly \(o(1/\lambda)\) for the actual displacements. Hence fixed \(H_b\) sufficiently large gives the asserted sandwich even when the cap binds. The exceptional probability \(Ce^{-AD}\) is paid once for this comparison. This proves, uniformly for \(t\in\mathcal A_0\),
\begin{equation}
 \PP_W\{U(Wy)\le t\}
       = t+h(y,t)+(r_l-1)g(y,t)+O(\bb_\omega).                       \label{hdf:fitlaw}
\end{equation}

\wtsub{7.2. The observed polynomial decision}
Let \(\mathcal P_a\) be the event that the observed truncated scores \(S_j\) in numerator units obey both polynomial inequalities in Step 3. In the population the three scaled slots occur. We prove
\begin{equation}
 \PP(\mathcal P_a)=a+O(\ratefour{}).                                          \label{hdf:poplaw}
\end{equation}
The centered numerator mean displacement can be set to zero and its covariance replaced by \(M_0=\E \widetilde{Y}\widetilde{Y}^\top\) in the main Gaussian terms, at cost \(O(\ratefour{})\). Indeed
\[
 \sqrt{nD}\,\|\E \widetilde{Y}\|_\infty\le C\sqrt{nD}B^{-5}\le C \ratefour{},\qquad
 D\|\E \widetilde{Y}\|_\infty^2\le C D B^{-10}\le C \ratefour{} .
\]
The change from using uncentered \(\widetilde{Y}\) in the numerator moments of orders three to five is bounded by \(C B^{-5}\) in each entry before the derivative and row factors, by expanding the centered products. In this step terms with a higher slot are treated by the weighted degree bounds below. Put \(h_0=h(V_0,a)\) in the notation of Step 3. The leading term is \(a-h_0\) by \eqref{hdf:diag}.
For the first two replacements apply Step 2 to the Gaussian center and covariance only, with the polynomial center unchanged. The derivative in the numerator mean costs \(C^kG_J\sqrt D\) and the covariance derivative \(C^kG_J D\) in the contracted expression. For the last replacement, the cost for degree \(d\) in the log symbols is bounded, apart from \(C^k G_J\), by \(C k^C n\zeta^d B^{-5}\) for \(3\le d\le5\), which is \(O(k^C \ratefour{})\). In carrying out the centering algebra use the identities \(\E u_i=0\) and \(\E(v_i-m_i)=0\) before replacing the higher moments. Thus, for example, \(P_{3i}\) retains only the mixed raw term \(\E u_i v_i\) besides the cubic term. The same bounds for the centering errors hold in mixed slots of total weighted degree at most five, by H\"older applied to the remaining factors. This convention also allows the heat cancellation in \eqref{hdf:op} to use \(M_0\) for both matrices.

\casehead{Higher empirical moments.}
Only the observed experiment contains the empirical cubic and quartic slots. The following table lists the extra contributions in the row symbols. Denote a numerator occurrence by \(N\), a scatter occurrence by \(S\), and the centered cubic and quartic occurrences by \(C_3,C_4\). The grade of a row symbol is its weighted degree minus two. Products add grades.
\begin{center}
\small\begin{tabular}{@{}clp{.47\linewidth}@{}}
\toprule
\textbf{Grade}&\textbf{Additional occurrences}&\textbf{Contribution after sign summation}\\
\midrule
1 & \(C_3\) & Zero by centering.\\
2 & \(C_4\), \(N C_3\) & Zero by centering and oddness, respectively.\\
3 & \(N C_4\) & Zero by oddness.\\
3 & \(N^2 C_3\), \(S C_3\) & Each contains one derivative in \(V_3\).\\
3 & \(A_1\) times the \(N C_3\) term & Also contains one derivative in \(V_3\).\\
\bottomrule
\end{tabular}
\end{center}

This list is exhaustive. The additional terms in \(P_5-\sum_iP_{2i}P_{3i}\) can only come from \(P_5\), since a cubic slot alone has zero expectation in \(P_{3i}\). The only remaining product with an additional occurrence is \(A_1A_2\). Two cubic slots in one row have degree six, and two in separate nonzero row symbols have total grade at least four. At zero numerator mean the sign-summed probability is even in the mean for each value of the slots. Thus an odd number of numerator derivatives gives zero even when the cutoff depends on those slots. This reflection argument is applied after the centering replacements above.

By \eqref{hdf:sheetbound} a single \(V_3\) derivative of the corrected level contributes an extra \(C\eps\) at its center, including after further scatter differentiations. The chain rule gives this same gain for the selected Gaussian probability because a level derivative has zero net power of \(\lambda\). Every grade-three term in the last two rows is therefore bounded by \(C^kG_J\eps^4\) in the absolute derivative estimate before summing, and costs \(O(\ratefour{})\) in total. This step uses the quadratic dependence on the empirical third tensor. Dropping that tensor before differentiating the event would not justify the bound.

Of the pure numerator and scatter terms, the odd grades vanish. In grade two one may set \(h=0\) inside the differentiated probability at a further cost \(O(\ratefour{})\) because its value and its derivatives in the scaled scatter at the center are \(O(\eps^2)\), and the grade costs \(O(\eps^2)\). Formula \eqref{hdf:op} on the diagonal then gives \(h_0\), using the raw population third and fourth moments of \(\widetilde{Y}\) in \eqref{hdf:hg}. This cancels the leading shift and proves \eqref{hdf:poplaw}. At no point was a random correction replaced by its expectation inside a discontinuous probability.
Specifically, the ratio \(n\zeta^{j+2}/\eps^j=D^{1-j}\) for \(j=1,2,3\) is at most one. The grades of a product add. In the estimates for the higher slots apply the chain rule to the selected probability as a function of the level \(a-h\). A level derivative has zero net power of \(\lambda\), since a threshold derivative introduces \(\lambda\) and the inverse level derivative introduces \(1/\lambda\). The same holds after dividing by the specified derivative scales in the other arguments. One cubic-slot derivative of \(h\) at the center is \(O(\eps)\) in total coefficient mass, also with any required scaled scatter derivatives. This proves the claimed extra factor. For the remaining grade-two replacement, both the change in the level and every scaled scatter derivative of \(h\) are \(O(\eps^2)\) by the coefficient bounds of Step 3. The mean value formula and the product rule therefore apply to every retained differentiated Gaussian term with the stated cost. All these comparisons take place inside the smooth Gaussian expansion.

\wtsub{7.3. A blockwise form of the population expansion}
There is an additional simplification specific to the population. At \(A=M=M_0\), averaging \(B_2(\widetilde{Y})\) gives the diagonal directional derivative in \((M_0,M_0)\), by the heat identity. For each selected Gaussian probability \(\pi_J\), the map
\[
 u\longmapsto\pi_J\big((1+u)M_0,(1+u)M_0,0,a\big)
\]
is constant near zero. Multiplication of the Gaussian by \(\sqrt{1+u}\) scales all the thresholds by exactly that factor, and leaves the common inverse unchanged, since the defining sparse sum is itself scale invariant. Differentiating twice proves \((\E B_2(\widetilde{Y}))^2\pi_J=0\) for every selected block. Thus the population log term drops out already before inclusion-exclusion. This extra cancellation uses identical row laws.

To express the expansion at the population correlation, let \(h^\Sigma_J(a)\) denote the two raw contractions defining \(h_J\), with the moments of \(\widetilde{Y}\), evaluated at the fixed pair \((\Sigma,\Sigma)\), and \(h^\Sigma(a)\) their alternating sum. The empirical correction on the observed side is unchanged. Since
\(\|M_0-\Sigma\|_{\mn}\le C B^{-4}\),
moving both deterministic matrices to \(\Sigma\) costs \(C^kG_JD B^{-4}\le C^kG_J \ratefour{}\) in the leading and differentiated terms. Indeed a matrix derivative costs at most \(CD\) in the normalized estimates and each fourth or paired third contraction is already bounded by \(C^k G_J\eps^2\). The resulting change in \(h_0\) costs \(O(\ratefour{})\), also after composition with the selected level. In particular, for the observed polynomial absolute exceedance intersection \(\mathcal E_I\) and \(\pi^\Sigma_J\) the selected probability at \((\Sigma,\Sigma,0)\), one obtains
\begin{equation}
 \left|\PP(\mathcal E_I)-\sum_{J:\,|J|_{\rm lab}=I}
 [\pi^\Sigma_J(a-h^\Sigma(a))+h^\Sigma_J(a)]\right|
 \le C^k G_I^{\rm abs}\ratefour{}+e^{-A_0 kD}.                    \label{hdf:localpop}
\end{equation}
The fourth response in this formula equals \(n\) times the expected fourth response to \(\widetilde{Y}/\sqrt n\). The paired term equals \(n^2/2\) times the expected third-by-third response to two independent copies of \(\widetilde{Y}/\sqrt n\). The coefficients here are those of ordinary powers, including their factorial divisors. Formula \eqref{hdf:localpop} concerns the auxiliary polynomial event. The comparison for the observed random decision below requires a separate one-face argument.

\wtstep{Step 8. Restoring the original rows}
A coordinate is affected if any of its entries exceeds \(B\) in absolute value. Put \(m_j=\sum_i\ind_{\{|Y_{ij}|>B\}}\),
\(A_Y=p^{-1}\sum_j m_j\), and \(L_Y=p^{-1}\sum_j(e^{K_0m_j}-1)\), where \(K_0\) is a sufficiently large fixed number. Then \(A_Y\le p^{-1}\sum_j d_j\) and
\begin{equation}
 \E A_Y\le C \ratefour{},\qquad
 0\le\E[L_Y-(e^{K_0}-1)A_Y]\le C \ratefour{}^2 .                              \label{hdf:mark}
\end{equation}
Within each column the count is binomial with parameter \(\pi_j\le M_6B^{-6}\). Apply
\((1+c\pi_j)^n-1-cn\pi_j\le C(n\pi_j)^2\), \(c=e^{K_0}-1\), and use the pointwise nonnegativity of the excess. Outside a set of probability \(O(\ratefour{})\), \(L_Y\le C(\ratefour{}+A_Y)\), by Markov. Also any fixed finite sum of the error bounds used above is below any prescribed small positive constant outside a further set of probability \(O(\ratefour{})\).

Let \(s_0\) satisfy \(F_\Sigma(s_0)=\eta/32\). For a single column with \(m'\) removed entries let \(u,v\) denote the retained sum and sum of squares, and \(z,d\) their removed counterparts. Cauchy--Schwarz gives
\[
 (u+z)^2\le (u^2/v+m')(v+d).
\]
The zero case has the natural interpretation. This holds for the original scores and after arbitrary multiplication by row weights. If \(m'\le s_0^2/2\), an exceedance at \(s_0\) requires a retained absolute score above \(\sqrt{s_0^2-m'}\). For larger \(m'\) the bound \(C e^{K_0m'}/p\) already exceeds one for sufficiently large \(K_0\).

We record the retained tail estimate for the smaller counts. In the observed experiment condition only on the locations of removed entries of this one column. The others are independent draws from the marginal conditioned on \(|Y_j|\le B\), have mean \(O(B^{-5})\), variance bounded away from zero and bounded moments through six. A lower deviation of the sum of squares by a relative \(C\zeta\) costs \(e^{-A D}\) using the core through \(H\) and Bernstein. The lost second moment is \(O(H^{-4})\). In the fitted experiment the retained design has mean square \(1+O(\zeta+1/(DL))\), while its core has mean square \(1+O(\zeta)\). The multiplier-weighted core sum of squares is at least \(n(1-C\zeta)\) except with conditional probability \(e^{-AD}\) by \eqref{hdf:design}. These lower bounds suffice.

For the centered retained numerator standardized by its standard deviation write \(\sum_i \xi_i\), \(\sum_i\E\xi_i^2=1\). In both cases \(\max_i|\xi_i|\le C/D\) and
\(\sum_i\E|\xi_i|^3\le C(n^{-1/2}+1/(D^2 L))\). In the conditional calculation bound each large cube by \(B\) times its square and use \eqref{hdf:key}. For \(0\le t\le C\sqrt D\) the log moment generating function at \(t\) is \(t^2/2+O(1)\) by Taylor's inequality. Under that tilt every row density relative to its original law is bounded above and below. On \(|u|\le2(1+t)\) the independent-copy cosine estimate gives modulus at most \(e^{-c u^2}\) for the tilted sum, since \(u\max_i|\xi_i|=o(1)\). Each interval of length \(1/(1+t)\) has tilted probability at most \(C/(1+t)\). To see this, majorize its indicator by a multiple of the squared sinc function centered on that interval with frequency scale \(1+t\), whose Fourier transform is triangular. Untilting and summing consecutive intervals above \(t\) gives \(C e^{-t^2/2}/(1+t)\) for \(t\ge1\), with the trivial bound below one. The same holds for the negative sum. A deterministic lower bound \(t_*\) for the standardized threshold is
\(\sqrt{s_0^2-m'}(1-C\zeta-C/(DL))-C\sqrt n B^{-5}\).
The difference of \(t_*^2\) from \(s_0^2\) is bounded by \(C(1+m')\). By the normal tail bounds this proves \(C e^{K_0m'}/p+Ce^{-AD}\) for the retained score and hence for both scores.

Summing only over affected columns costs \(O(\ratefour{})\) unconditionally since
\(\E[\ind_{\{m_j>0\}} e^{K_0m_j}]\le C \ratefour{}\). For a regular fitted design the conditional cost is \(O(\ratefour{}+L_Y)\). On the regular core event, with all multiplier weights nonzero in a fit, every column is nonzero before and after deletion. For any \(s\ge s_0\) the full and truncated Gaussian ranks evaluated at \(s\) differ by at most \(4\#\{j:m_j>0\}\bar\Phi(s_0)\le C A_Y\). Indeed the common columns have identical joint Gaussian marginals after standardization. The zero-column convention causes no issue on the core event, since every column there is nonzero and the weights are continuous. Off the affected-column exceedance events either both maxima are at most \(s_0\), or the maxima agree above \(s_0\). In the first case both ranks are less than \(\eta/4\) on the regular events, using the Gaussian comparison of Step 2 and smallness of \(A_Y\).
Here are the uniformity details for this comparison. In the count range in use, \(m'=O(D)\) and \(m'/n=O(\zeta^2)\). The conditional marginal variance is \(1+O(B^{-4})\) by the sixth moment. The core lower tail in the observed experiment follows with the same bounded-sum parameters as in Step 2 for the diagonal, and the conditional version uses \(\E W^2=1\), bounded weights and the empirical fourth-power bound for the core. Thus these estimates are uniform over the removed locations in the observed experiment, and over admitted deterministic designs in the fit. For standardized centered summands the total cubic remainder in the log transform is at most \(C D^{3/2}(n^{-1/2}+D^{-2}/L)=O(1)\). One can take the squared sinc function to be \((\sin x/x)^2\) with \(x=(1+t)(u-u_0)\) about the interval center \(u_0\). It is bounded away from zero on the interval. The Fourier representation follows by squaring \(\sin x/x=\frac12\int_{-1}^1 e^{ivx}\,dv\). The tilted variance sum is bounded below by comparing independent-copy differences, so the tilted modulus bound yields the asserted interval probability. The geometric sum after untilting has ratio \(e^{-t/(1+t)}\le e^{-1/2}\) for \(t\ge1\). For \(m'\le s_0^2/2\), the standardized threshold remains comparable to \(s_0\), since \(D\zeta=\eps\), \(\sqrt{nD}B^{-5}=O(\ratefour{})\) and \(D/(DL)=1/L\). Use \(p\bar\Phi(s_0)\le C\) to finish. A union over all columns of the absolute exponential errors costs at most \(Cpe^{-AD}=O(\ratefour{})\) for fixed large \(A\).

The observed exception bound uses a union bound on the affected-column events before imposing the joint data regularity conditions. For the fitted comparison the affected set is fixed conditionally on the original rows. On that set \(e^{K_0 m_j}\le (1-e^{-K_0})^{-1}(e^{K_0m_j}-1)\). Hence the estimates on \(L_Y\) and \(A_Y\) give a conditional error bounded by \(C V^\circ\). To compare low ranks, \(F_{M_{\widetilde{Y}}}(s_0)\) and the analogous multiplier rank at \(s_0\) are within \(O(1/L+\ratefour{})\) of \(\eta/32\) on their regular events. This follows from the same sparse value comparison as in Step 2 since \(s_0\in\mathcal S\). On the full array the additional error is \(C A_Y\). The strict margin below \(\eta/4\) follows by taking \(V^\circ\) small.
It follows by evaluating \eqref{hdf:fitlaw} at levels shifted by \(\pm C A_Y\) and using \eqref{hdf:sq} that, outside a data exception of probability \(O(\ratefour{})\), both actual fits satisfy
\begin{equation}
 \PP_{W_l}\{U(W_l Y)\le t\mid Y\}=t+h(\widetilde{Y},t)+(r_l-1)g(\widetilde{Y},t)+O(\bb_\omega)             \label{hdf:actual}
\end{equation}
uniformly on \([\eta/2,1-\eta/2]\). The shifted levels lie in \(\mathcal A_0\) on the indicated event. In the observed experiment the rank at any such level can be bracketed by the rank on \(\widetilde{Y}\) with level shifts \(\pm C A_Y\), outside an exception of probability \(O(\ratefour{})\). This assertion concerns central decisions, and needs no bound on the difference of the two ranks far below the central interval.

\wtstep{Step 9. Inversion and the same-sample comparison}

\begin{lemma}[Affine inversion of the two rank laws]\label{proof:affine}
Let $F_l$ be the two fitted distribution functions, $c_l=h+(r_l-1)g$ and $w>0$. Suppose $|F_l(t)-t-c_l|\le w$ at $t=a-c_l\pm2w$ for $l=1,2$. With $r_1=3$, $r_2=21/5$ and $q_l$ the lower $a$-quantile,
\[
 \left|\frac{8q_1-5q_2}{3}-(a-h)\right|\le9w.
\]
\end{lemma}
\begin{proof}
At the lower argument $F_l\le a-w<a$ and at the upper argument $F_l\ge a+w$. Thus $|q_l-a+c_l|\le2w$, including for laws with atoms. Since $8c_1-5c_2=3h$, the combined error is at most $26w/3$.
\end{proof}

Put \(h=h(\widetilde{Y},a)\), \(g=g(\widetilde{Y},a)\) and let \(w=C'\bb_\omega\) with a sufficiently large fixed constant. Restrict to the regular data event and take the bound small enough for all the levels below to remain central. Its complement costs \(O(\ratefour{})\) by \eqref{hdf:rare}. At
\(t=a-h-(r_l-1)g\pm2w\), the replacement of \(h(\widetilde{Y},t),g(\widetilde{Y},t)\) by their values at \(a\) costs at most
\(C\sqrt{\bb_\omega}(\sqrt{\bb_\omega}+w)\) by \eqref{hdf:sq}. Consequently \eqref{hdf:actual} differs from \(t+h+(r_l-1)g\) by at most \(w\) at these two arguments. Lemma~\ref{proof:affine} now gives
\[
 |q_l(Y,a)-(a-h-(r_l-1)g)|\le2w,\qquad |Q(Y,a)-(a-h)|\le9w
\]
for both runs on the same data. Indeed, choose $C'$ large enough to absorb the constant multiples of $\bb_\omega$ in the two errors. Decreasing the upper cutoff on $\bb_\omega$ then bounds the remaining term $Cw\sqrt{\bb_\omega}$ by $w/2$. The inversion uses only the two displayed evaluations of each conditional law.

\wtsub{The observed crossing with a random width}

\begin{lemma}[A random strip width from independent rows]\label{proof:distinct}
Let $d\ge0$ be a function of independent rows, $F_i\ge0$ a function of row $i$ alone and $\sum_i\E F_i\le r$ with $r>0$. Suppose that, after fixing any zero, one or two rows, the probability that $d\le\min(c_*,s)$ is at most $Cs/p$ for every deterministic $s\ge r$. Then
\[
 \PP\{d\le\min(c_*,\textstyle\sum_i F_i)\}\le C' r/p.
\]
\end{lemma}
\begin{proof}
The part $d\le r$ costs at most $Cr/p$ within the cap. For $r<d\le2F_i$ fix row $i$ and use the strip estimate at $2F_i$ when $2F_i>r$. Summation gives at most $2C\sum_i\E F_i/p$. On the remaining event $\max_i F_i<d/2$ and $d\le\sum_iF_i$, so
\[
 \sum_i F_i^2\le \tfrac12d\sum_i F_i\le\tfrac12(\sum_i F_i)^2,\qquad
 d^2\le2\sum_{i\ne j}F_iF_j .
\]
In each band $s<d\le2s$ with $s=2^u r$, $u\ge0$, fix the two rows $i,j$ in a summand. Its contribution, summed over ordered distinct pairs, is at most
\[
 \frac{2}{s^2}\sum_{i\ne j}\E[F_iF_j\ind_{\{d\le\min(c_*,2s)\}}]
 \le\frac{4C}{ps}\sum_{i\ne j}\E F_i\,\E F_j\le\frac{4Cr^2}{ps}.
\]
Summing the geometric series proves the claim. The factorization here applies only to different rows.
\end{proof}

Combining the observed rank bracket, the rank inversion of Step 2 and \eqref{hdf:width}, the actual event and \(\mathcal P_a\) can differ, off the exceptional set, only if at least one of the following \(2p\) inequalities holds.
\begin{equation}
 d_j^\pm:=\lambda|\pm S_j-b_j^{\rm pol}(V)|
 \le \min\{c_*,C(\bb_\omega+d_j)\}.                                  \label{hdf:cross}
\end{equation}
Here the numerator and polynomial use the truncated rows. The cap follows from the uniform smallness of the level shifts and of the actual Taylor remainders on the regular events. No independence is available between the two sides of \eqref{hdf:cross}.

Fix one face. The uncapped width on the right is \(\sum_i f_j(Y_i)\) for the nonnegative function
\[
 f_j(x)=C\left\{\frac{\ratefour}{n}+
       \frac{D^6}{n^3}\left(|x_j|^6+\sum_l\omega_l|x_l|^6\right)\right\}.
\]
Uniformly \(n\E f_j\le C'\ratefour{}\). By \eqref{hdf:strip} for arbitrary values of up to two original rows and all \(s\ge \ratefour{}\),
\[
 \PP\{d_j^\pm\le\min(c_*,s)\}\le Cs/p .
\]
For $s>c_*$ use the estimate at $c_*$. Apply Lemma~\ref{proof:distinct} with $F_i=f_j(Y_i)$, $d=d_j^\pm$ and $r=C''\ratefour{}\ge\ratefour{}$ dominating the summed expectations. The bound is $C\ratefour{}/p$ for each face. Summing over $2p$ faces costs $O(\ratefour{})$. This use of distinct rows explains why a sixth moment suffices even though the width depends on empirical sixth moments. In particular, the estimate never squares one row's sixth power. Writing $\mathcal A^{\rm raw}_a=\{U(Y)\le Q(Y,a)\}$, the two conclusions combine as
\[
 \big|\PP(\mathcal A^{\rm raw}_a)-a\big|
 \le\PP(\mathcal A^{\rm raw}_a\mathbin{\triangle}\mathcal P_a)
       +|\PP(\mathcal P_a)-a|
 \le C \ratefour{}=C\,\frac{\log^6(enp)}{n^2}.
\] All constants are independent of \(a,n,p\), so taking the supremum gives \eqref{hw:growing}. For the excluded range \(\eps\ge\eps_0>0\), it suffices to take \(C\ge\eps_0^{-4}\). 

\wtsub{Order of the constants}
For completeness, all choices can be made in the following order. Fix a desired final exponent \(A_0\) in the per-intersection exponential errors large enough that \(\sum_{k\ge1}(2p)^k e^{-A_0 kD}=O(\ratefour{})\), for example \(A_0=10\). Separately use a fixed large exponent in the simultaneous design and multiplier regularity bounds of Step 2. The derivative bounds on the resulting neighborhoods fix the constants in the Taylor remainders and the initial weight base. Set \(q=s_*\), and take the fitted displacements large enough to bracket those remainders and the rank approximation \eqref{hdf:brank}.

Choose the spatial radius, smoothing parameter and polynomial moment order as in Steps 4--5. Allow for the Gaussian tilt and integration volumes before choosing the exceptional probabilities. Increase the full and frozen chart radii to meet those probabilities. Decrease \(c_0\) for the exponential series. Then increase the inner Gaussian frequency radius \(H_3\), the constants for the good rows, and the two block sizes \(H_5,H_6\). The two contraction exponents can be made larger than the fixed losses of order \(kD\), and the interaction remainders in \eqref{hdf:popint} and \eqref{hdf:fitint} are then \(o(kD)\). Enlarge \(A_b\) to absorb the resulting exponential bases in \eqref{hdf:aggregate}. The estimates preceding summation used the original derivative majorants and so their bases remain unchanged. Now fix the quantile bracket constant and finally decrease the cutoff for \(\mathcal B\) and for \(\eps\). The constants are thus independent of \(n,p,P,a\). The weights and the selected rows themselves may depend on the indicated law or design.

\par\indent This completes the proof of Theorem~\ref{hw:simple}.\hfill$\square$
\endgroup

\subsection{The full polynomial condition in growing dimension}\label{hw:examples}
The joint condition \eqref{emp:cramer} with $d=4$ can be restrictive as the dimension increases. For instance, for independent standardized coordinates $Y_j$ with uniformly bounded fourth moments,
\[
 \E\left|Y_1\left(1-\frac{1}{p-1}\sum_{j=2}^p Y_j^2\right)\right|^2
 \le \frac{C}{p-1}.
\]
The displayed polynomial has coefficient norm at least one. Multiplying by a fixed scalar at least \(b\) gives characteristic functions converging to one, since \(|e^{iu}-1|\le|u|\). Such arrays do not meet $(C_4)$ uniformly. 

\paragraph{A common random scale.}
There are growing-dimensional laws satisfying $(C_4)$ with fixed parameters. Let \(Z\sim N(0,I_p)\), let \(V\) be independent uniform on \([1,2]\), and put \(Y=VZ/\sqrt{\E V^2}\). This law has covariance \(I_p\), a common marginal sixth moment, and dependent coordinates. We prove a gap uniform in \(p\).

Write a unit-norm coefficient polynomial as \(\sum_{r=1}^4 P_r(x)\) with \(P_r\) homogeneous of degree \(r\). Some \(P_r\) has squared coefficient norm at least \(1/4\). In the product Hermite basis its degree-\(r\) coefficients are identical to the ordinary monomial coefficients because the Hermite polynomials are monic. Orthogonality gives
\(\E P_r(Z)^2\ge1/4\).
There is a numerical \(C\) such that
\(\E P_r(Z)^4\le C(\E P_r(Z)^2)^2\), independently of \(p\). Here is a direct justification of the dimension independence. Define the Gaussian tensor polynomials \(I_d\) by
\[
 \exp(u^\top Z-\|u\|^2/2)=\sum_{d\ge0}I_d(u^{\otimes d})/d!
\]
and extend by polarization. Multiplication of two generating functions, then comparison of coefficients, gives
\[
 I_a(A)I_b(B)=\sum_{j\le\min(a,b)}
 j!\binom aj\binom bj I_{a+b-2j}\big({\rm sym}(A\otimes_j B)\big).
\]
The contraction \(\otimes_j\) sums over \(j\) common indices and \({\rm sym}\) averages the permutations of the remaining indices. Its symmetrized norm is at most \(\|A\|_2\|B\|_2\) in the entrywise Euclidean norm by Cauchy--Schwarz. Taking expectation of two generating functions gives orthogonality across orders and \(\|I_a(A)\|_{L^2}=\sqrt{a!}\|A\|_2\) for symmetric \(A\). Writing \(P_r\) as a sum of these polynomials of orders zero to four and applying the product formula to its square gives \(\|P_r^2\|_{L^2}\le C\|P_r\|_{L^2}^2\), as claimed.

By Cauchy--Schwarz applied above half the second moment, \(\PP(|P_r(Z)|\ge1/\sqrt8)\ge c>0\). Conditional on such \(Z\), the phase for a frequency of norm at least one is a polynomial in \(V\) with nonconstant coefficient norm bounded below by a numerical constant. The one-dimensional polynomial oscillation argument in Step~6.2 of Section~\ref{hw:proofsimple} applies to the uniform density on \([1,2]\) and gives conditional modulus at most \(1-c'\). On the complement use one. Thus $(C_4)$ holds with \(b=1,\rho=1-cc'\) uniformly in \(p\).

\subsection{A refinement with fixed dimension and law}\label{hw:fixed}

For clarity we give the separate argument behind the fixed-law comparison following Theorem~\ref{hw:simple}. Fix $p,P$ and put $L_n=\log(en)$, $\delta=1/n$. We use $U=H(\mathcal X)$ and $Q=b_a$ from Algorithm~\ref{alg:wt}. All constants here may depend on $p,P$ and $\eta$.

\sechead{The two signed estimates}
Smooth the indicator of the Gaussian-calibrated box at level $t$ in the numerator variable with a probability kernel of frequency support $\|z\|_\infty\le n^4$ and mass $O(n^{-2})$ outside $\|x\|_\infty\le n^{-2}$. Such a kernel is obtained by scaling the square of the inverse transform of a smooth compactly supported function and normalizing. Multiply by a smooth cutoff of the scatter which equals one near its population value and vanishes outside a compact positive definite neighborhood. Denote this function by $B_t$ and write $\mathcal D B_a=(B_{a+\delta}-B_a)/\delta$. Set
\[
 W=n^{-2}+n^{-3}\sum_{i,j}|X_{ij}|^6,\qquad \E W\le Cn^{-2}.
\]
Here $W$ is an error bound, distinct from a multiplier. For the fixed-law argument we use the following two intermediate estimates of the companion, stated in probability notation. The signed expansion in \texttt{Section829PointPlus} and the approximation by empirical moments in \texttt{Section829Construction} give a correction $h$ and a function $H_0$ of the empirical moments through degree four satisfying
\begin{align*}
 \PP_P(U\le Q)-a
 &=\E[\ind_{\{U\le Q\}}-B_a+h\mathcal D B_a]+O(n^{-2}),\\
 |H_0|&\le\eta/8,\quad H_0^2\le CW,\quad |h-H_0|\le CW,\quad
 |Q-(a-H_0)|\le CW .
\end{align*}
The quantile inequality holds outside an event of probability $O(n^{-2})$. The quadratic term in the third empirical moments is first summed over distinct rows. Restoring the diagonal costs at most $Cn^{-3}\sum_i\|X_i\|^6\le C_p W$. Only the auxiliary correction is clipped.

Put $b_*=a-H_0$ and $Z=|U-b_*|$. The estimates for moving boxes in \texttt{Section829Unified} give an event $G$ with $\PP_P(G^c)=O(n^{-2})$ such that, uniformly over $a\in I_\eta$,
\begin{align*}
 \big|\E[\ind_{\{U\le b_*\}}-B_a+h\mathcal D B_a]\big|
 &\le C L_n^2/n^2,\\
 \E[W^j\ind_{G\cap\{Z\le r\}}]&\le C L_n^2 n^{-2j}r,
 \qquad j=0,1,\quad n^{-2}\le r\le 1 .
\end{align*}
To see how the logarithms arise, the Fourier transform of the box and its first two level derivatives are bounded by
$C(1+\|z\|_\infty)^k\prod_i(1+|z_i|)^{-1}$ for $0\le k\le2$. Its second derivative bound integrates to $O_{p,P,\eta}(L_n^2)$ on $\|z\|_\infty\le C\sqrt{L_n}$, where the constant depends on the fixed dimension. Taylor expansion at $a$ cancels the linear term against $H_0\mathcal D B_a$, leaving $O(H_0^2+\delta|H_0|)$ times this bound. At higher frequencies the joint gap for the numerator and the empirical moments gives exponential damping after smoothing in the moment variables. For the second estimate one subtracts an inner box at $b_*-2r$ from an outer box at $b_*+r$, with the same smoothing. Inserting the weight $W$ in this calculation singles out at most one observation in each summand. This gives the factor $n^{-2}$ for $j=1$ without assuming independence of $U$ and $W$.

\sechead{From deterministic widths to the random width}
Off the exceptional sets, a change of decision between $Q$ and $b_*$ requires $Z\le CW$. The range $Z\le n^{-2}$ costs $O(L_n^2/n^2)$ by the unweighted estimate. On $r<Z\le 2r$ the probability of a change on $G$ is at most
\[
 \frac C r\E[W\ind_{G\cap\{Z\le 2r\}}]\le C L_n^2/n^2.
\]
There are $O(L_n)$ dyadic intervals from $n^{-2}$ to one. Summing, adding the exceptional probabilities and using the signed estimate proves
$\|e_{\rm two}^\pm\|_\eta\le C_{p,P,\eta}L_n^3/n^2$. This argument uses constants for a fixed dimension and law. Equation~\eqref{hw:growing} uses a common constant over the entire class.

\subsection{An atom at the nominal median}\label{proof:aux}
The following calculation gives a direct finite-sample explanation for a root-$n$ obstruction with discrete rows.

\paragraph{A lattice obstruction at the nominal median.}
Take $p=1$, even $n\ge2$, independent fair signs $X_i$ and the default weights \eqref{wild:weights}. Let $m(X)$ be the exact conditional median of the single bootstrap statistic. For a mixed sample every centered residual is nonzero. The vector of weighted residuals then has a density strictly positive on an open ball about zero, since the weight density is strictly positive on $(-1,3)$. Its ratio $v\mapsto\one^\top v/\|v\|_2$ has an atomless law: each level set has Lebesgue measure zero, by the nonzero polynomial $(\one^\top v)^2-t^2\|v\|_2^2$ for $n\ge2$. Every open subinterval of $(-\sqrt n,\sqrt n)$ has positive probability by restricting directions inside the ball. The conditional median is therefore unique. For a constant sample all residuals vanish and its median is zero by convention. Sign reversal of the data now gives $m(-X)=-m(X)$ in every case.

Let $N_+$ denote the number of positive signs. When $N_+=n/2$, sign reversal is a permutation, so $m(X)=T_n=0$. The variable $T_n-m(X)$ is symmetric by sign reversal of the full sample. Consequently the error occurs at the particular nominal level $a=1/2$:
\[
 e_1^+(1/2)=\tfrac12 P\{T_n=m(X)\}
 \ \ge\ \tfrac12\,2^{-n}\binom{n}{n/2}
 \ \sim\ (2\pi n)^{-1/2}.
\]
Here the asymptotic equivalence applies to the displayed lower bound. Since $1/2\in I_\eta$ for every $0<\eta<1/2$, the same lower bound holds for $\|e_1^+\|_\eta$. Thus a smooth matching multiplier cannot by itself remove the sampling lattice error.

\Needspace{7\baselineskip}
\section*{Use of AI}
The author obtained all the results with the help of ChatGPT Astra 6.2 and 6.3. In particular, ChatGPT was used in preparing the arguments present in the paper, in Lean formalizations and exposition of all the results. The Lean formalization and the correspondence between the formal declarations and the results in Sections~\ref{sec:pop-main}--\ref{sec:wild} are available in the  GitHub repository
\url{https://github.com/masterplayer91/Self-Normalisation-Edgeworth-expansion-and-Bootstrap}

\end{document}